\documentclass[11pt]{article}
\usepackage[a4paper,left=25mm,right=25mm,top=25mm,bottom=25mm,headheight=14pt,headsep=6mm]{geometry}
\usepackage{amsmath,amsthm,amssymb}
\usepackage{booktabs}
\usepackage[hidelinks,bookmarksdepth=2]{hyperref}
\makeatletter
\renewenvironment{proof}[1][\proofname]{%
   \par\pushQED{\qed}\normalfont%
   \topsep6\p@\@plus6\p@\relax
   \trivlist\item[\hskip\labelsep\bfseries#1\@addpunct{.}]%
   \ignorespaces
}{%
   \popQED\endtrivlist\@endpefalse
}
\makeatother

\newcommand{\R}{\mathbb R}
\newcommand{\E}{\mathbb E}
\newcommand{\PP}{\mathbb P}
\newcommand{\Q}{\mathbb Q}
\newcommand{\F}{\mathcal F}
\newcommand{\1}{\mathbf1}
\newcommand{\dd}{\,d}
\newcommand{\ind}{\mathbf1}
\newcommand{\tem}{C_{\rm tem}^+}
\newcommand{\W}{\mathcal W}
\newcommand{\osc}{R}
\newcommand{\Var}{\operatorname{Var}}
\newcommand{\wk}[2]{\mathcal I_{#1,#2}}
\numberwithin{equation}{section}
\newtheorem{theorem}{Theorem}[section]
\newtheorem{proposition}[theorem]{Proposition}
\newtheorem{lemma}[theorem]{Lemma}
\newtheorem{corollary}[theorem]{Corollary}
\newtheorem{auxlemma}{Lemma}[theorem]

\newcommand{\pair}[2]{\langle #1,#2\rangle}
\newcommand{\Z}{\mathbb Z}
\theoremstyle{remark}
\newtheorem{remark}[theorem]{Remark}
\hypersetup{pdftitle={Pathwise Uniqueness and Nonuniqueness for the Nonnegative Stochastic Heat Equation},pdfauthor={Jieliang Hong, Jie Xiong, Jiayu Zheng},bookmarksnumbered=true}
\newcommand{\papermsc}{Primary 60H15, Secondary 35R60, 60J68}
\newcommand{\paperkeywords}{Nonnegative stochastic heat equation, pathwise uniqueness, pathwise nonuniqueness, joint uniqueness in law, space--time white noise, small-value estimates, super-Brownian motion}
\hypersetup{pdfsubject={MSC 2020: \papermsc},pdfkeywords={\paperkeywords}}
\newcommand{\papertitle}{Pathwise Uniqueness and Nonuniqueness for the\\[3pt]Nonnegative Stochastic Heat Equation}
\title{\papertitle}
\author{%
  Jieliang Hong\thanks{Department of Mathematics, Southern University of Science and Technology, Shenzhen, China.\newline
    \hspace*{1.8em}\texttt{hongjl@sustech.edu.cn} (J.~Hong), \texttt{xiongj@sustech.edu.cn} (J.~Xiong).}%
  \qquad Jie Xiong\footnotemark[1]%
  \qquad Jiayu Zheng\thanks{Faculty of Computational Mathematics and Cybernetics, Shenzhen MSU-BIT University,\newline
    \hspace*{1.8em}Shenzhen 518172, China.\quad \texttt{jyzheng@smbu.edu.cn} (J.~Zheng).}%
}
\date{}
\makeatletter
\renewcommand{\@maketitle}{%
  \renewcommand{\thefootnote}{\ifcase\value{footnote}\or\ensuremath{\ast}\or\ensuremath{\dagger}\fi}%
  \begin{center}
  \vspace*{2mm}
  {\Large\bfseries \@title\par}
  \ifx\@author\@empty\else
    \vspace{.7em}{\large\begin{tabular}[t]{c}\@author\end{tabular}\par}
  \fi
  \end{center}}
\makeatother
\makeatletter
\def\ps@sections{%
  \def\@oddhead{\normalfont\small\itshape\rightmark\hfil\normalfont\small\thepage}%
  \let\@evenhead\@oddhead
  \let\@oddfoot\@empty\let\@evenfoot\@empty
  \def\sectionmark##1{\markboth{\thesection.\enspace ##1}{\thesection.\enspace ##1}}%
  \def\subsectionmark##1{}}
\makeatother
\allowdisplaybreaks[1]
\begin{document}
\setlength{\abovedisplayskip}{8pt plus 2pt minus 3pt}
\setlength{\belowdisplayskip}{8pt plus 2pt minus 3pt}
\setlength{\abovedisplayshortskip}{3pt plus 2pt}
\setlength{\belowdisplayshortskip}{5pt plus 2pt minus 2pt}
\maketitle
\thispagestyle{plain}
\begingroup
\renewcommand{\thefootnote}{}
\footnotetext[0]{\hangindent=1.8em This work was supported by the National Key R\&D Program of China (2022YFA1006102) and the National Natural Science Foundation of China (Nos.~12471418 and~12571150).}
\endgroup
\begin{abstract}
We study the nonnegative stochastic heat equation on the line with diffusion coefficient $u^\gamma$ and space--time white noise.
We prove that there exist constants $1/2<\gamma_1<\gamma_2<3/4$ such that, for every nonzero continuous tempered initial density, pathwise uniqueness fails for $0<\gamma\le\gamma_1$ and holds for $\gamma_2\le\gamma\le1$.
In the first range no strong solution exists on any positive time interval.
In the second we establish comparison and an $L^1$ contraction.

We also prove a stronger form of the small-value criterion for pathwise uniqueness conjectured by Mueller, Mytnik and Perkins (2017).
For each $0<\gamma<1$, pathwise uniqueness for all initial densities is equivalent to the measurability of the single event $\{U_1(0)=0\}$ with respect to the noise up to time one when $U_0\equiv1$.

For every $0<\gamma\le1$, the joint law of the solution and the noise is unique.
More generally, we prove weak existence and joint uniqueness in law for any continuous nondecreasing diffusion coefficient of at most linear growth that vanishes at zero, allowing a time-independent immigration rate $\psi\in C_c^+(\R)$.
\end{abstract}
\begin{quote}
\footnotesize
\emph{Mathematics Subject Classification (2020).} \papermsc.\par
\end{quote}

\section{Introduction}\label{s1}

Suppose a population on the line starts at density one and evolves according to
\[
 \partial_t U=\tfrac12\Delta U+U^\gamma\dot W,\qquad U\ge0 ,
\]
where $W$ is space--time white noise.
If we observe the noise up to time one, can we tell whether the density at the origin is zero at that time?
One might expect this question to be easier than recovering the entire field from the noise.
We will show that for $0<\gamma<1$ an affirmative answer implies pathwise uniqueness for \emph{every} continuous tempered initial density.

There are two natural powers at which to ask this question.
At $\gamma=1/2$ we have the density equation for one-dimensional super-Brownian motion \cite{KS,Reimers}.
Li and Sun \cite[Theorem~1.2]{LS} recently proved pathwise nonuniqueness for the initial function $(1-|x|)_+$.
At $\gamma=3/4$, Li, Xiong and Yang \cite[Theorem~1.2]{LXY} proved pathwise uniqueness even for real-valued solutions with coefficient $|u|^\gamma$.
We show that each answer persists for an interval of powers strictly between $1/2$ and $3/4$.

\subsection{The equation and the two ranges of powers}

Let $C_{\rm tem}$ be the space of continuous functions $g$ on $\R$ for which $|g|_{\lambda,\infty}=\sup_y e^{-\lambda|y|}|g(y)|$ is finite for every $\lambda>0$.
We equip it with the topology defined by these seminorms and write $\tem$ for its nonnegative cone.
Let $p_t(y)=(2\pi t)^{-1/2}e^{-y^2/(2t)}$ and $P_tg=p_t*g$.
For deterministic $f\in\tem$, a solution is a predictable process with paths in $C(\R_+,\tem)$ satisfying
\begin{equation}\label{e1.1}
 U_t(x)=P_t f(x)+\int_0^t\!\int_\R p_{t-s}(x-y)U_s(y)^\gamma\,W(ds,dy).
\end{equation}
The stochastic integral is in the sense of Walsh \cite[Chapter~2]{Walsh}.
Future increments of $W$ are independent of the past of the filtration in use.
We use the usual augmentation, which preserves this independence by continuity of the Brownian coordinates.

Pathwise uniqueness means that two solutions on the same filtered probability space with the same initial function and noise are indistinguishable.
A strong solution is adapted to the completed filtration $(\W_t)$ generated by $W$.
We specify the joint law of $(U,W)$ by recording the field path and the Brownian coordinates of $W$ in a fixed smooth orthonormal basis of $L^2(\R)$.
We use the same conventions on finite intervals.

\begin{theorem}[Pathwise uniqueness and nonuniqueness]\label{t1.1}
For every $0<\gamma\le1$ and $f\in\tem$, a solution of \eqref{e1.1} exists and the joint law of $(U,W)$ is unique.
For $f=0$ the only solution is the zero process. There are constants
\[
             \tfrac12<\gamma_1<\gamma_2<\tfrac34
\]
such that the following statements hold.
\begin{enumerate}
\item[(i)] If $0<\gamma\le\gamma_1$ and $f\ne0$, pathwise uniqueness fails and there is no strong solution on any interval $[0,T]$, $T>0$.
More precisely, there are two solutions $X,Y$ from $f$ driven by the same white noise, conditionally independent and identically distributed given that noise, such that for every $t>0$ and $x\in\R$ there exist $c,h>0$ with
\begin{equation}\label{e1.2}
 \PP\{X_t(x)>c,\ Y_v(z)=0\text{ for all }v\in[t,t+h],\ |z-x|\le\sqrt h\}>0.
\end{equation}

\item[(ii)] If $\gamma_2\le\gamma\le1$, each $f\in\tem$ admits a pathwise unique strong solution.
For any two solutions from $f,g\in\tem$ driven by the same white noise,
\begin{equation}\label{e1.3}
 \E|U^f_t(x)-U^g_t(x)|\le P_t|f-g|(x),\qquad t\ge0,\ x\in\R .
\end{equation}
In particular, if $f\le g$ then $U^f_t(x)\le U^g_t(x)$ for all $t,x$ almost surely.
\end{enumerate}
\end{theorem}

The pair in (i) is the same for all observation points, although the event and the constants in \eqref{e1.2} may depend on $(t,x)$.
In particular, $\E\int_Q |X_t(x)-Y_t(x)|^2\,dt\,dx>0$ on every bounded rectangle $Q$ of positive area in positive time.
In (ii), integration gives $\E\|U_t^f-U_t^g\|_1\le\|f-g\|_1$ whenever $f-g$ is integrable.

\begin{center}
\refstepcounter{table}\label{tab1}
\textbf{Table \thetable.} Pathwise uniqueness for \eqref{e1.1} with $f\ne0$\par\smallskip
\small
\renewcommand{\arraystretch}{1.1}
\begin{tabular*}{\linewidth}{@{}l@{\extracolsep{\fill}}ll@{}}
\toprule
Power & Uniqueness & Scope \\
\midrule
$0<\gamma<1/2$ & Fails & Nonzero initial data without immigration \\
$\gamma=1/2$ & Fails & Tent function in \cite{LS}, all nonzero data here \\
$1/2<\gamma\le\gamma_1$ & Fails & Local separation as in \eqref{e1.2} \\
$\gamma_1<\gamma<\gamma_2$ & Open here & Criteria in Theorems~\ref{t1.3} and~\ref{t1.5} \\
$\gamma_2\le\gamma<3/4$ & Holds & Comparison and contraction as in \eqref{e1.3} \\
$\gamma=3/4$ & Holds & Critical case of \cite{LXY} \\
$3/4<\gamma\le1$ & Holds & H\"older case of \cite{MP} and the Lipschitz endpoint \\
\bottomrule
\end{tabular*}
\end{center}

\begin{remark}[A conjectured critical exponent]\label{r1.2}
Table~\ref{tab1} leaves open whether pathwise uniqueness is monotone in $\gamma$ between $\gamma_1$ and $\gamma_2$.
We conjecture that there is a critical exponent $\tfrac12<\gamma_c<\tfrac34$ such that, for every nonzero $f\in\tem$,
\[
 \text{pathwise uniqueness for \eqref{e1.1}}\quad
 \begin{cases}
   \text{fails} & \text{if } 0<\gamma<\gamma_c,\\
   \text{holds} & \text{if } \gamma_c<\gamma\le1.
 \end{cases}
\]
By Theorem~\ref{t1.1}, any such exponent must lie in $[\gamma_1,\gamma_2]$. Its location and the behaviour at $\gamma_c$ remain open.
\end{remark}

\paragraph{Why nonnegativity matters.}
For the scalar equation $dX_t=|X_t|^\gamma\,dB_t$, the threshold for pathwise uniqueness among real-valued solutions is $1/2$ \cite{BBC,YW}.
Nonnegative solutions are pathwise unique for all $0<\gamma\le1$.
They agree up to the first visit to zero by local Lipschitz continuity, and a nonnegative local martingale stays at zero once it reaches it.
For the heat equation,
\[
 \E[U_{t+h}(x)\mid\F_t]=P_hU_t(x),\qquad h>0,
\]
by Lemma~\ref{l2.1}. Even if $U_t(x)=0$, this conditional mean is positive whenever mass remains elsewhere.

For the real-valued heat equation with coefficient $|u|^\gamma$, pathwise uniqueness holds above $3/4$ by Mytnik and Perkins \cite[Theorem~1.2]{MP} and at $3/4$ by \cite{LXY}.
Below $3/4$, Mueller, Mytnik and Perkins \cite[Theorem~1.1]{MMP} constructed a nonzero solution from zero.
Theorem~\ref{t1.1}(ii) shows that restricting attention to nonnegative solutions restores uniqueness on an interval below $3/4$.
For spatially coloured noise with covariance bounded in absolute value by $C(1+|x-y|^{-\alpha})$, $0<\alpha<1$, the sufficient condition $\gamma>1/2+\alpha/4$ of Rippl and Sturm \cite[Theorem~1.2]{RS} improves the bound in \cite[Theorem~1.4]{MPS}.
A Dirac covariance requires a separate argument.

\subsection{The joint law of the solution and the noise}

For $0<\gamma<1/2$, Burdzy, Mueller and Perkins \cite[Theorem~2 and the two subsequent remarks]{BMP} proved pathwise nonuniqueness from zero in the presence of immigration.
They asked whether nonuniqueness persists when immigration is removed and the initial function is nonzero, and whether uniqueness in law can fail in their immigration model.
Theorem~\ref{t1.1}(i) answers the first question affirmatively.
Our next theorem gives uniqueness in law in both models, including in the rapidly decreasing path space of \cite{BMP} for the data considered there.

For $1/2<\gamma<1$, Mytnik \cite[Theorem~1.1]{M98} established uniqueness in law by approximate duality under rapid decay and moment assumptions.
For the difficulty below $1/2$ see also Hughes and Ortgiese \cite[discussion of (1.8)]{HO}.
At $\gamma=1/2$ the log-Laplace functional determines the law of the population.
To study pathwise uniqueness we must specify the noise.
Xiong \cite[(1.9) and Theorem~1.3]{Xiong} proved strong existence and uniqueness for the distribution function driven by noise indexed by mass.
The noise in \eqref{e1.1} is indexed by position.

Let $\psi\in C_c^+(\R)$ be a deterministic, time-independent immigration rate.
We now allow immigration and replace the power in \eqref{e1.1} by a function $\sigma$, obtaining
\begin{equation}\label{e1.4}
 U_t(x)=P_tf(x)+\int_0^t P_{t-s}\psi(x)\,ds
      +\int_0^t\!\int_\R p_{t-s}(x-y)\sigma(U_s(y))\,W(ds,dy).
\end{equation}

\begin{theorem}[Joint uniqueness in law]\label{t1.2}
Suppose $\sigma\colon[0,\infty)\to[0,\infty)$ is continuous and nondecreasing, $\sigma(0)=0$ and $\sigma(u)\le C(1+u)$.
For each $f\in\tem$ and $\psi\in C_c^+(\R)$, equation \eqref{e1.4} has a nonnegative continuous tempered solution.
All such solutions have the same joint law with $W$ on every finite time interval and on the half-line.
\end{theorem}
Theorem~\ref{t1.2} requires no positive H\"older exponent at zero. For example, take $\sigma(0)=0$ and $\sigma(u)=1/\log(e+1/u)$ for $u>0$.
This coefficient is bounded, continuous and nondecreasing, yet $\sigma(u)/u^\alpha\to\infty$ as $u\downarrow0$ for every $\alpha>0$.

For $\sigma(u)=u^\gamma$ the theorem includes the immigration problem of \cite{BMP}.
At the square-root power Chen \cite[Theorem~1]{Chen} proved pathwise nonuniqueness from zero for any nonzero $\psi\in C_c^+(\R)$.
All our pathwise results concern \eqref{e1.1}, with $\psi=0$.

Li, Xiong and Yang \cite[Theorem~1.2]{Branch} allow spatial dependence in $\sqrt{uG(x,u)}$ and do not require monotonicity of $uG(x,u)$.
Their assumptions include boundedness and strict positivity of $G$.
For $\gamma<1/2$, the choice $G(x,u)=u^{2\gamma-1}$ is singular at zero.

The proof in Section~\ref{s2} first determines the law of the field by evaluating a single lattice semigroup along two barriers.
Where $\sigma(U)>0$ the field determines the noise.
On the remaining set a change of measure identifies the conditional Gaussian law of the missing part of the noise.
This argument also covers coefficients which vanish on an interval.

\subsection{What can be determined from the noise?}

By joint uniqueness we can compare solutions by sampling twice from the conditional law of $U$ given $W$.
The expected squared difference at a point is twice the expected conditional variance there.
We will use this observation both for the density and for the indicator that it vanishes.

Write $\PP_f$ for the joint law at a fixed power. For $t>0$ and $x\in\R$ define
\[
\begin{aligned}
 q_{t,x}&=\PP_f(U_t(x)=0\mid\W_t),\\
 Z_\gamma(f,t,x)&=\E_f[q_{t,x}(1-q_{t,x})],\qquad
 V_\gamma(f,t,x)=\E_f\Var(U_t(x)\mid\W_t).
\end{aligned}
\]
These are the expected conditional variances of $\1_{\{U_t(x)=0\}}$ and $U_t(x)$, respectively.
\begin{theorem}[A test at one point]\label{t1.3}
Fix $0<\gamma<1$. Exactly one of the following alternatives holds.
\begin{enumerate}
\item[(a)] There is pathwise uniqueness for every $f\in\tem$. Both $Z_\gamma$ and $V_\gamma$ vanish identically.
\item[(b)] For every $0\ne f\in\tem$, $t>0$ and $x\in\R$, there are $0<c\le C<\infty$ such that for each $D\in\{V_\gamma,Z_\gamma\}$,
\begin{equation}\label{e1.5}
 c\rho\le D(\rho f,t,x)\le C\rho,\qquad 0<\rho\le1 .
\end{equation}
Two conditionally independent copies given the noise satisfy \eqref{e1.2} for every such $f$.
\end{enumerate}
At each fixed $(t,x)$ with $t>0$, both $V_\gamma(f,t,x)$ and $Z_\gamma(f,t,x)$ are upper semicontinuous in $(f,\gamma)$ and continuous in $f$ at fixed $\gamma$.
\end{theorem}

In particular, for $f\equiv1$ and any fixed $0<\gamma<1$,
\[
 \{U_1(0)=0\}\in\W_1
 \quad\Longleftrightarrow\quad
 \text{pathwise uniqueness holds for every } g\in\tem .
\]
Indeed, measurability is equivalent to $Z_\gamma(\mathbf1,1,0)=0$.
In case (b), $\PP_f(0<q_{t,x}<1)>0$ for every nonzero $f$ and every prescribed $(t,x)$ with $t>0$.
A short common drift turns a separation of two solutions into a difference of their zero sets.
A second use of such a drift, after rescaling, transfers the separation from one initial profile to any other nonzero profile.

Section~\ref{s4.2} also gives quantitative bounds in the initial function.
For fixed $\gamma,t,x$ as in the theorem and any $\lambda>0$, $\sqrt{V_\gamma}$ is locally $1/2$-H\"older and $Z_\gamma$ is Lipschitz with respect to $|\cdot|_{\lambda,\infty}$.
In case \textup{(b)}, \eqref{e1.5} shows that the exponent $1/2$ for $\sqrt{V_\gamma}$ is sharp at zero.

We next consider approximation on a fixed probability space.
For $\eta>0$ let $U^\eta$ be the strong solution from $f$ driven by $W$ with coefficient $\sigma_{\eta,\gamma}(u)=(u_++\eta)^\gamma-\eta^\gamma$.

\begin{corollary}[Approximation with a fixed noise]\label{c1.4}
In case \textup{(b)} of Theorem~\ref{t1.3}, fix $f\ne0$, $t>0$ and $x\in\R$.
Let $U$ be any solution from $f$ driven by $W$.
As $\eta\downarrow0$, $(U^\eta,W)$ converges in law to $(U,W)$, but no sequence $\eta_n\downarrow0$ gives convergence of $U^{\eta_n}_t(x)$ in probability. Moreover,
\[
 \lim_{\eta\downarrow0}\E|U^\eta_t(x)-U_t(x)|^2
 =\lim_{\eta\downarrow0}\lim_{\xi\downarrow0}\E|U^\eta_t(x)-U^\xi_t(x)|^2
 =2V_\gamma(f,t,x)>0 .
\]
\end{corollary}

The minimum mean square error in predicting $U_t(x)$ from the noise up to time $t$ is $V_\gamma(f,t,x)$, half the limiting error above.
By \eqref{e1.5} this minimum is of order $\rho$ for initial density $\rho f$ as $\rho\downarrow0$.

A second way to detect the two alternatives is to condition the noise on positivity of the density at a single point.
Theorem~\ref{tB.1} in Appendix~\ref{sB} gives a criterion in terms of a one-dimensional Gaussian conditional distribution.

\subsection{Pathwise uniqueness from small values on one cylinder}

Away from zero the coefficient is locally Lipschitz.
At a common zero the two noise coefficients agree.
The loss in a short-time comparison therefore comes from points where the larger density is positive and small.
Mueller, Mytnik and Perkins \cite[(1.17) and the following paragraph]{Boundary} conjectured that a pointwise bound of the form
\[
 \PP_f(0<U_t(x)\le b)\le C b^\alpha,\qquad \alpha>3-4\gamma,
\]
for all sufficiently small $b>0$ would imply pathwise uniqueness.
They also conjectured that pathwise uniqueness holds for $\gamma$ sufficiently close to $3/4$ from below.

Theorem~\ref{t1.5}, proved in Section~\ref{s4.6}, strengthens the first conjecture in our setting.
In place of a pointwise bound we consider the expected area of the set where $0<U_t(x)\le b$ in a single space--time rectangle.
It suffices that this expectation be $o(b^{3-4\gamma})$ along a sequence $b\downarrow0$.
An estimate for \emph{one} nonzero $f\in\tem$ gives pathwise uniqueness for \emph{every} $g\in\tem$.

A cylinder $Q$ will mean a compact rectangle of positive area in $(0,\infty)\times\R$. For $0<\gamma<1$ set
\[
 k=\frac1{4(1-\gamma)},\qquad a=k+\frac12,\qquad p_\gamma=3-4\gamma,
 \qquad k(1+p_\gamma)=1 .
\]
Write $w_A(z)=z/(1+z)^{1+A}$ for $A>0$ and put
\[
 O_Q^f(b)=\int_Q\PP_f(0<U_t(x)\le b)\,dt\,dx,\qquad
\wk{A}{Q}^f(b)=\int_Q\E_f w_A(U_t(x)/b)\,dt\,dx .
\]
By Fubini's theorem, $O_Q^f(b)$ is the expected area just described.
The weighted integral $\wk{A}{Q}^f(b)$ arises in the comparison estimate of Proposition~\ref{p3.3}.

\begin{theorem}[The small-value criterion on one cylinder]\label{t1.5}
Let $0<\gamma<3/4$. Suppose that for one nonzero $f\in\tem$ and one cylinder $Q$,
\begin{equation}\label{e1.6}
       \liminf_{b\downarrow0} b^{-p_\gamma} O_Q^f(b)=0.
\end{equation}
Then pathwise uniqueness holds for every initial function $g\in\tem$. The same conclusion holds if $O_Q^f$ in \eqref{e1.6} is replaced by $\wk{A}{Q}^f$ for some $A>0$.

If pathwise uniqueness fails, then for every nonzero $f\in\tem$ and every cylinder $Q$ there exist $\zeta\in(0,1)$ and $c,b_0>0$ such that
\begin{equation}\label{e1.7}
 \int_Q\PP_f\{\zeta b\le U_t(x)\le b\}\,dt\,dx
      \ge c b^{p_\gamma}\qquad(0<b<b_0).
\end{equation}
\end{theorem}

To see how Theorem~\ref{t1.5} implies the criterion in \cite[(1.17)]{Boundary}, suppose the pointwise bound holds throughout $Q$ for a fixed nonzero $f$ and a common exponent $\alpha>p_\gamma$.
Both the constant $C$ and the range of $b$ may depend on $(t,x)$.
Indeed, for each $b>0$ the function $(t,x)\mapsto\PP_f(0<U_t(x)<b)$ is lower semicontinuous. The closed sets
\[
 F_n=\{(t,x)\in Q:\ \PP_f(0<U_t(x)<b)\le n b^\alpha
                       \text{ for all rational }0<b<1/n\}
\]
cover $Q$. By Baire's theorem some $F_n$ contains a smaller cylinder $Q'$.
Taking rational levels decreasing to $b$ gives $\PP_f(0<U_t(x)\le b)\le n b^\alpha$ throughout $Q'$ for $0<b<1/n$. Hence
\[
 b^{-p_\gamma}O_{Q'}^f(b)\le n|Q'|\,b^{\alpha-p_\gamma}\longrightarrow0
 \qquad\text{as }b\downarrow0,
\]
so \eqref{e1.6} holds on $Q'$.

The second conjecture follows by combining Theorems~\ref{t1.5} and~\ref{t3.5}.
The latter gives a pointwise upper bound with an exponent $\delta>0$ independent of $\gamma$ in a neighbourhood of $3/4$.
Since $p_\gamma\downarrow0$ as $\gamma\uparrow3/4$, we have $\delta>p_\gamma$ for all $\gamma$ sufficiently close to $3/4$ from below.
At $\gamma=2/3$ we would need, for example, $O_Q^f(b_n)=o(b_n^{1/3})$ along some sequence $b_n\downarrow0$.
The bound proved here does not give that rate.

\subsection{The two uses of the small-value exponent}

We explain why $p_\gamma=3-4\gamma$ enters both proofs.
A time interval of length $h$ has spatial scale $\sqrt h$, density scale $b=h^k$ and mass scale $h^a$.
These scales preserve the unregularized equation.

\paragraph{Comparison.}
We use the short-time comparison of \cite{LXY}, truncating the secant slope of $u^\gamma$ at $h^{-1/4}$.
For two solutions $U,V$ driven by the same noise the remainder is supported on $\{0<U\vee V\le b\}$.
In Proposition~\ref{p3.3} we divide space into intervals of length $\sqrt h$.
The probability that a given interval contributes at all supplies an extra factor in the estimate for the error.
After integration over a cylinder, the error is bounded by a constant times $b$ times the weighted occupation integral, up to a term of order $bh$.
Dividing by $h$ produces $b/h=b^{-p_\gamma}$.

Theorem~\ref{t3.5} controls this occupation integral by looking backwards from a fixed $(t,x)$.
Two heat averages at each scale describe the profile.
All visits of these averages to an intermediate range can be bounded in terms of the same terminal value $U_t(x)$.
This proves the upper bound needed for Theorem~\ref{t1.1}(ii).
Section~\ref{s4} explains how a short common drift transfers separation from one initial profile to another and why a single observation cylinder suffices in Theorem~\ref{t1.5}.

\paragraph{Nonuniqueness.}
Both constructions start from the tent function.
Following \cite{LS}, we perturb the noise in a Lipschitz approximation using independent random signs.
Averaging over the signs preserves the law of a single field.
To measure the effect of one sign we first apply only that perturbation, with either sign.
This gives an ordered pair whose difference has mass $M_t$.
We study the growth of $M_t$ under the probability with density $M_t/M_0$.

When $\gamma<1/2$ we have $a<1$, so we can fit order $h^{-a}$ disjoint intervals of length $h$ into a bounded time interval.
The difficulty is the singular drift added to the smaller field by the change of measure.
Section~\ref{s5} estimates the entropy of the fraction of the difference mass in a spatial interval, averaging over its radius.
Combined with a bound on peaks in intervals of small mass, this gives the growth estimate used in Section~\ref{s6}.

When $\gamma>1/2$, $a>1$. One perturbation per time interval gives total variation at most $O(h^{a-1})$, which tends to zero.
Proposition~\ref{p7.1} then rules out separation.
We need many spatial sites at the same time.
Reducing the spatial scale by a factor of $L$ gives order $L^3$ possible children per site.
Put $p_*=2\ell-1\in(0,1)$, where $-\ell$ is the principal eigenvalue in Lemma~\ref{lA.1}.
For each sufficiently large dyadic $L$, Proposition~\ref{p7.2} and Section~\ref{s7.3} give the following bound for $\gamma$ sufficiently close to $1/2$ and sufficiently small regularization at the parent scale.
Given the history at an eligible parent, each child passes the tests with probability at least $cL^{-p_*}$.

The density scale is multiplied by $L^{-2k}$, so we write $\delta_{\rm sel}=p_*/(2k)$.
The conditional expected number of children that pass is at least $c'L^{3-2k\delta_{\rm sel}}$, while the mass per perturbation is multiplied by $L^{-2a}$.
The difference between the two exponents is
\begin{equation}\label{e1.8}
 3-2k\delta_{\rm sel}-2a=2k(p_\gamma-\delta_{\rm sel}).
\end{equation}
Thus $p_\gamma$ enters both arguments. The exponent $\delta_{\rm sel}$ describes a conditional lower bound for the child tests at a fixed scale ratio, whereas $\delta_{g,G}$ in Theorem~\ref{t3.5} gives an upper bound for the small-value probability at a single point.

At $\gamma=1/2$ the difference in \eqref{e1.8} is $1-p_*>0$.
We can therefore choose $2<\beta<3-p_*$, fix a sufficiently large dyadic $L$ and then restrict $\gamma$ to a right neighbourhood of $1/2$ so that the bound holds and $2a<\beta$.
Proposition~\ref{p7.3} allows us to select enough sites in chronological order while controlling how many lie in each parabolic ball.

Section~\ref{s8} addresses two further difficulties.
The integral producing logarithmic growth at $1/2$ can become finite as soon as the power changes \cite[Remark~4.5]{LS}.
We choose a finite truncation giving enough growth before restricting the power.
Also, changing one sign can alter the stopping times at other sites and all later choices of sites.
We estimate both effects before passing to a common-noise limit.
Theorem~\ref{t1.3} then gives nonuniqueness from every nonzero initial density.

\subsection*{Guide to the proofs}
\begingroup
\small
\newcommand{\guideentry}[2]{\hyperref[#1]{\ref*{#1}}&
  \hyperref[#1]{\nameref*{#1}}&#2&\pageref{#1}\\}
\renewcommand{\arraystretch}{1.09}
\noindent\begin{tabular*}{\linewidth}{@{}l@{\quad}l@{\extracolsep{\fill}}lr@{}}
\toprule
& Section & Main results & Page\\
\midrule
\guideentry{s2}{\ref{t1.2}}
\guideentry{s3}{\ref{t1.1}(ii), \ref{t3.5}}
\guideentry{s4}{\ref{t1.3}--\ref{t1.5}}
\guideentry{s5}{\ref{p5.6}, \ref{p5.9}}
\guideentry{s6}{\ref{t1.1}(i), $\gamma<1/2$}
\guideentry{s7}{\ref{p7.2}, \ref{p7.3}}
\guideentry{s8}{\ref{t1.1}(i), $1/2\le\gamma\le\gamma_1$}
\guideentry{sA}{\ref{lA.1}}
\guideentry{sB}{\ref{tB.1}, \ref{cB.2}}
& \hyperref[bibstart]{References}&&\pageref{bibstart}\\
\bottomrule
\end{tabular*}
\endgroup
\par

\section{Existence and uniqueness in law}\label{s2}

We prove Theorem~\ref{t1.2} for the full class of nondecreasing coefficients in \eqref{e1.4}.
The main step is to determine the Laplace functionals of the field.
We compare any solution with a diffusion on a finite lattice.
Two deterministic barriers give the drift and variance terms in this comparison the same sign, even at the ends of the lattice.
Once we know the law of the field, a change of measure identifies the conditional law of the noise on the set where the coefficient vanishes.

For the unforced power equation, weak existence also follows from Shiga \cite[Theorem~2.6]{Shiga}, by taking the diffusion coefficient $\sqrt2\,z_+^\gamma$, zero drift and running the solution at time $t/2$.
We give the compactness argument since later we need to retain a common white noise in a limit of several fields with small additional drifts.

We write $\pair{v}{\phi}=\int v(y)\phi(y)\,dy$, with the same notation for integration against a measure.
Spatial integrals without limits are over $\R$, and $\|\cdot\|_p$ on profiles denotes the spatial $L^p$ norm.
The weights $1/n$, $n\ge1$, define the topology of $C_{\rm tem}$.
The map $g\mapsto(e^{-|\cdot|/n}g)_{n\ge1}$ identifies it with a closed subspace of the countable product of copies of $C_0(\R)$.
In particular, $C_{\rm tem}$ and its nonnegative cone are Polish.
When we assert uniformity over a compact interval of powers, constants may depend on that interval.

\subsection{Moments and compactness}\label{s2.1}

Mytnik and Neuman \cite[Remark~1.3, (1.9)]{MN} record the weighted supremum bound in \eqref{e2.1} for every continuous tempered solution under a linear growth condition.
Mytnik and Perkins \cite[(2.25)]{MP} give a uniform bound for their approximating solutions.
For spatially correlated noise see Mytnik, Perkins and Sturm \cite[Proposition~1.8(a)]{MPS}.
We give the proof to make clear how the bound depends on the initial function, the immigration rate and the noise coefficient.

\begin{lemma}[Moments of the weighted supremum]\label{l2.1}
Let $U$ solve \eqref{e1.4} and write $m_t=P_tf+\int_0^tP_{t-s}\psi\,ds$. For $0\le t\le T<\infty$, $\lambda>0$, $p\ge2$ and $x\in\R$,
\begin{equation}\label{e2.1}
 \E\sup_{s\le T}|U_s|_{\lambda,\infty}^p<\infty,\qquad
 \E U_t(x)=m_t(x).
\end{equation}
The bound is uniform for $f$ in bounded subsets of $\tem$, bounded $\|\psi\|_\infty$ and a common linear growth bound on the coefficients.
In particular, when $\psi=0$ the mean is $P_tf(x)$ and the estimate holds uniformly for
\begin{equation}\label{e2.2}
 \sigma_{\eta,\gamma}(z)=(z_++\eta)^\gamma-\eta^\gamma,
 \qquad \eta\ge0,\quad 0<\gamma\le1 .
\end{equation}
\end{lemma}

\begin{proof}
We use only linear growth. For \eqref{e2.2} this follows from $0\le\sigma_{\eta,\gamma}(z)\le z^\gamma\le1+z$ for $z\ge0$.
Fix $T>0$, $\rho>0$ and $q\ge2$. For $n>|f|_{\rho,\infty}$ set
\[
 \tau_n=\inf\{s\ge0:|U_s|_{\rho,\infty}\ge n\},\qquad
 H_n(t)=\sup_x e^{-2\rho|x|}
       \|\1_{\{t\le\tau_n\}}U_t(x)\|_{L^q(\PP)}^2 .
\]
Continuity gives $\tau_n\uparrow\infty$ almost surely and $H_n\le n^2$.
The spatial supremum can be taken over rational points by Fatou's lemma.
For a fixed terminal point $(t,x)$ stop the integral with kernel $p_{t-s}(x-y)$ at $\tau_n$, keeping $t$ fixed.
On $\{t\le\tau_n\}$ the stopped integral agrees with the original one.
The Burkholder--Davis--Gundy and Minkowski inequalities give
\[
\begin{aligned}
 \|\1_{\{t\le\tau_n\}} U_t(x)\|_{L^q(\PP)}^2
 &\le 2m_t(x)^2
  +C_q\int_0^t\!\int_\R p_{t-s}(x-y)^2
        \|\1_{\{s\le\tau_n\}}\sigma(U_s(y))\|_{L^q(\PP)}^2\,dy\,ds .
\end{aligned}
\]
For $0<r\le T$,
\[
 |m_r|_{\rho,\infty}\le C_{\rho,T}|f|_{\rho,\infty}+T\|\psi\|_\infty,
 \qquad \int p_r(z)^2 e^{2\rho|z|}\,dz\le C_{\rho,T} r^{-1/2}.
\]
Multiplying by $e^{-2\rho|x|}$ and taking the supremum gives
\[
 H_n(t)\le C+C\int_0^t(t-s)^{-1/2}H_n(s)\,ds .
\]
Here and below, for $K(s)=s^{-1/2}$ we use
$\int_0^t K^{*j}(s)\,ds=\pi^{j/2}t^{j/2}/\Gamma(1+j/2)$, where $K^{*j}$ is the $j$-fold convolution.
On iterating the inequality the remainder tends to zero for fixed $n$, since $H_n\le n^2$.
The sum of the other terms is bounded independently of $n$.
Fatou's lemma now yields
\begin{equation}\label{e2.3}
 \sup_{t\le T,\,x\in\R}e^{-\rho|x|}\|U_t(x)\|_{L^q(\PP)}\le C.
\end{equation}
For $q=2$ this makes the stochastic integral square integrable at each point and proves the mean identity.

To pass to the supremum write $Z_t(x)=U_t(x)-m_t(x)$. We claim that for $0\le s\le t\le T$ and $|x-y|\le1$,
\begin{equation}\label{e2.4}
 \|Z_t(x)-Z_s(y)\|_{L^q(\PP)}
 \le C e^{\rho|x|}\big(|x-y|^{1/2}+|t-s|^{1/4}\big).
\end{equation}
Indeed, put $\|g\|_{2,\rho}^2=\int |g(z)|^2 e^{2\rho|z|}\,dz$. The Gaussian kernel and its derivatives satisfy
\[
 \|p_r\|_{2,\rho}^2\le Cr^{-1/2},\qquad
 \|\partial_zp_r\|_{2,\rho}^2\le Cr^{-3/2},\qquad
 \|\partial_rp_r\|_{2,\rho}^2\le Cr^{-5/2}.
\]
Translation by at most one costs a factor at most $e^\rho$ in this norm.
For $|d|\le1$ and $0<r\le r+h\le T$, the triangle inequality and integration of the derivatives give
\[
\begin{aligned}
 \|p_r(\cdot+d)-p_r\|_{2,\rho}^2&\le C(r^{-1/2}\wedge d^2r^{-3/2}),\\
 \|p_{r+h}-p_r\|_{2,\rho}^2&\le C(r^{-1/2}\wedge h^2r^{-5/2}).
\end{aligned}
\]
By \eqref{e2.3} and the martingale inequality, the squared $L^q$ norm of the spatial increment, divided by $e^{2\rho|x|}$, is bounded by a constant times the integral in $r$ of the first bound.
Splitting at $d^2$ gives $O(|d|)$. For the time increment split at $h=t-s$.
This gives $O(\sqrt h)$ over the common time interval, and the new time interval contributes at most $C\int_0^h r^{-1/2}\,dr$.
This proves \eqref{e2.4}. For bounded $f$, the constants in \eqref{e2.3} and \eqref{e2.4} are uniform over $0<\rho\le1$, since $|f|_{\rho,\infty}\le\|f\|_\infty$ and the weighted kernel norms are bounded by those for $\rho=1$.
Letting $\rho\downarrow0$ at each fixed point gives both estimates with $\rho=0$.

Fix $0<\rho<\lambda$ and $q>\max\{p,8\}$.
On $D_j=[0,T]\times[j,j+1]$, $j\in\Z$, divide each side into $2^m$ equal parts and let $M_{j,m}$ be the largest absolute increment of $Z$ along a grid edge.
There are at most $C2^{2m}$ edges, so \eqref{e2.4} gives
\[
 \|M_{j,m}\|_{L^q(\PP)}
 \le C e^{\rho|j|}2^{-m(1/4-2/q)} .
\]
Each grid point can be joined to a point of the preceding grid by at most two edges. Since $Z_0=0$, continuity and Minkowski's inequality give
\[
 \left\|\sup_{D_j}|Z|\right\|_{L^q(\PP)}
 \le 2\sum_{m\ge0}\|M_{j,m}\|_{L^q(\PP)}\le C e^{\rho|j|}.
\]
Consequently
\[
 \E\sup_{t\le T}|Z_t|_{\lambda,\infty}^p
 \le e^{p\lambda}\sum_{j\in\Z}e^{-p\lambda|j|}
         \E\sup_{D_j}|Z|^p
 \le C\sum_{j\in\Z}e^{-p(\lambda-\rho)|j|}<\infty .
\]
The bound on $m$ completes the proof.
\end{proof}

\emph{Tightness.} Suppose the initial functions converge in $\tem$, the coefficients have a common linear growth bound and $\psi$ is fixed.
On the rescaled unit square, the oscillation between points at distance at most $2^{-m_0}$ is bounded by a constant times $\sum_{m\ge m_0}M_{j,m}$.
Indeed the grid projections at level $m_0$ are at most two edges apart.
This gives tightness of $Z$ on compact rectangles.
The tail of the last series in the proof controls the weighted supremum outside $[-J,J]$ uniformly as $J\to\infty$.
The deterministic parts converge by the weighted heat semigroup bound.
Using the countably many weights $1/n$ and integer horizons gives tightness of the fields in $C(\R_+,\tem)$.

\emph{Rapid decay for powers.} Fix $f$ and $\psi$, with $e^{\lambda|\cdot|}f$ bounded for every $\lambda>0$.
In \eqref{e2.2} let $\eta\ge0$ vary and let $\gamma$ range over a fixed compact subinterval of $(0,1]$.
The laws of the solutions are tight in the space of continuous rapidly decreasing paths with seminorms $\sup_{s\le T,y}e^{\lambda|y|}|U_s(y)|$.
Indeed $\sup_{s\le T,y}e^{q\rho|y|}m_s(y)<\infty$ for all $q,\rho>0$ since $\psi$ has compact support.
Choose $q>8$ so that $q\gamma\ge1$ throughout this interval. Then
\[
 \|\sigma_{\eta,\gamma}(U_s(y))\|_{L^q(\PP)}^2
 \le \big(m_s(y)+\E U_s(y)^q\big)^{2/q}
 \le m_s(y)^{2/q}+\|U_s(y)\|_{L^q(\PP)}^2 .
\]
For $w_n(y)=e^{2\rho|y|}\wedge n$, the quantity $\sup_y w_n(y)\|U_t(y)\|_{L^q(\PP)}^2$ is bounded on $[0,T]$ at fixed $n$ by \eqref{e2.3} with $\rho=0$.
Since $w_n(x)/w_n(y)\le e^{2\rho|x-y|}$, it satisfies the same convolution inequality as $H_n$ with constants independent of $n$ and $\eta$.
Letting $n\uparrow\infty$ gives \eqref{e2.3} with weight $e^{\rho|x|}$.
The coefficient has the same decay by the last display.
Thus the right sides in \eqref{e2.4} and in the strip estimate now have factors $e^{-\rho|x|}$ and $e^{-\rho|j|}$.
Taking $\rho>\lambda$ gives summable tails.
The moment bounds pass to weak limits by lower semicontinuity, since countably many evaluations suffice for each supremum.

\subsection{Lipschitz equations and comparison}\label{s2.2}

We record the facts about Lipschitz equations needed both for existence and for the perturbations used later.
For the square-root regularization see Li and Sun \cite[Lemma~2.1, Remark~2.2 and Lemma~2.3(i)]{LS}.
We allow a predictable coefficient $c(t,y,z)$, uniformly Lipschitz in $z$ and zero at $z=0$.
In particular, we may take $c(t,y,z)=\sigma_\eta(z)=\sigma_{\eta,\gamma}(z)$ for fixed $\eta>0$.
Suppressing the space and time arguments, consider
\[
 dX=\tfrac12\Delta X\,dt+c(X)\,dW+(b c(X)+S)\,dt,\qquad X_0=v ,
\]
where $b$ is bounded and predictable, and $S$ is a prescribed predictable source of bounded space--time support with uniformly bounded pointwise moments of all finite orders.

We first take $v$ bounded, continuous and integrable.
Global Lipschitz continuity gives a Picard contraction both in space--time $L^2(\PP\times dt\times dy)$ and in the supremum of the pointwise $L^p(\PP)$ norms on each finite horizon, after exponential discounting in time.
Indeed the drift uses $L^2$ and $L^\infty$ contractivity of $P_t$, and the squared stochastic estimate uses $\|p_t\|_2^2=Ct^{-1/2}$.
The discounted integrals of both time kernels tend to zero as the discount increases.
The kernel estimates in the proof of Lemma~\ref{l2.1} give a continuous version.
For the drift one uses the corresponding $L^1$ estimates, obtained by integrating $\|\partial_x p_t\|_1\le Ct^{-1/2}$ and $\|\partial_t p_t\|_1\le Ct^{-1}$ away from zero.

\emph{Comparison.} For two inputs and sources ordered in the same direction, use the same $b,c,W$.
The difference $Z$ solves a linear equation with noise coefficient $\alpha Z$, drift $\beta Z+S^1-S^2$ and nonnegative initial data, where $\alpha$ is the bounded predictable secant slope of $c$, set to zero when the values agree, and $\beta=b\alpha$.
We prove positivity for any bounded predictable $\alpha,\beta$, which also allows a bounded linear killing term.

Keep the first $j$ noise coordinates in a smooth bounded orthonormal basis $(e_i)$ of $L^2(\R)$ and replace the generator by $A_n=n(P_{1/n}-I)$.
For fixed $n,j$, stochastic Fubini gives a scalar semimartingale version of $Z_t(x)$ for almost every $x$.
Choose smooth $\varphi_m$ with $\varphi_m(0)=\varphi_m'(0)=0$, $0\le\varphi_m''\le2\ind_{[-2m,0]}$ and $\varphi_m''(r)\to2\ind_{\{r<0\}}$ for every $r$.
Apply It\^o's formula to $\varphi_m(Z_t(x))$ and take expectations before integrating in $x$.
The stochastic integrals have mean zero since $\varphi_m'$ is bounded for fixed $m$.
Since $|\varphi_m'(r)|\le2|r|$ and $A_n$ is bounded on $L^2$, the space--time $L^2$ estimates give dominated convergence in the drift and bracket terms.
On the left use Fatou's lemma and $\varphi_m(r)\to(r^-)^2$.
The contribution of the generator is nonpositive since
\[
 -2\pair{Z^-}{A_n Z}
 \le 2n\pair{Z^-}{P_{1/n}Z^--Z^-}\le0 .
\]
The source contributes a nonpositive term, and the linear drift and bracket terms together are bounded above by
$\big(2\|\beta\|_\infty+\|\alpha\|_\infty^2\sum_{i\le j}\|e_i\|_\infty^2\big)\|Z^-\|_2^2$. Gronwall's inequality gives positivity.

At fixed $j$, $e^{tA_n}$ converges strongly on $L^2$ to $P_t$ by the Poisson mixture formula.
The isometry and Gronwall's inequality for the mild equations give convergence in space--time mean square.
Next let $j\to\infty$. Parseval's identity on the limiting integrand makes the contribution of the omitted coordinates tend to zero, by domination by the full heat-convolution isometry.
The squared error from the retained coordinates is bounded by convolution of the squared error with $Ct^{-1/2}$.
Exponential discounting absorbs this term and the drift error.
Positivity therefore passes to the white-noise limit and holds simultaneously everywhere by continuity.

The construction extends to tempered initial data, possibly random and measurable at the starting time, with finite moments of all the weighted norms.
Use the additional weight $e^{-\lambda|x|}$ in the pointwise Picard estimates.
For the same coefficients and source, the isometry and convolution iteration give
\[
 \sup_{t\le T,x\in\R}e^{-2\lambda|x|}\E|X^v_t(x)-X^{v'}_t(x)|^2
 \le C\,\E|v-v'|_{\lambda,\infty}^2 .
\]
Truncating both inputs by the same compact cutoffs gives comparison by dominated convergence.
In particular the regularizations preserve nonnegativity for $v,S\ge0$.
At $\gamma=1$ the coefficient $z_+$ is already Lipschitz, so Picard iteration gives strong existence and uniqueness.
For $\psi=0$, comparison with the solutions from $f\vee g$ and $f\wedge g$, followed by \eqref{e2.1}, proves \eqref{e1.3} at this endpoint.

\emph{Profiles at deterministic times.} For later restarts we need $X_t$ bounded and integrable on the whole line at each fixed $t>0$ when $v\ge0$ is bounded, continuous and integrable, $c=\sigma_\eta$ and $b=S=0$.
As in \cite[Lemma~2.1(iii)]{LS}, put $H_t(y)=\|X_t(y)\|_{L^p(\PP)}^2$ for $p>4$.
Since $\sigma_\eta$ is Lipschitz and vanishes at zero, $p_r^2\le(2\pi r)^{-1/2}p_r$ gives
\[
 H_t\le 2\|v\|_\infty P_tv+
 C_{\eta,p}\int_0^t(t-s)^{-1/2}P_{t-s}H_s\,ds .
\]
In each iterate the semigroup property gives the same spatial factor $P_tv$.
The time convolutions are summable as in Lemma~\ref{l2.1}, and the remainder vanishes by the uniform pointwise bound for bounded data.
Thus $H_t\le C_{\eta,p,T,v}P_tv$ for $t\le T$.

Fix $t>0$ and write $a=P_t v$. We have $\E\|X_t\|_p^p\le C\int a^{p/2}<\infty$.
By \eqref{e2.4} with $\rho=0$ and $\|\partial_x P_t v\|_\infty\le Ct^{-1/2}\|v\|_\infty$, the $p$th moment of the increment over $|y-z|\le1$ is at most $C_t|y-z|^{p/2}$.
Taking the geometric mean with the bound from $H_t$ gives
\[
\begin{aligned}
 \E|X_t(y)-X_t(z)|^p
 &\le C_t|y-z|^{p/4}\big(a(y)^{p/2}+a(z)^{p/2}\big)^{1/2}\\
 &\le C'_t|y-z|^{p/4}\big(a(y)+a(z)\big),
\end{aligned}
\]
since $a$ is bounded and $p/4>1$. For $1/p<s<1/4$, the expected $p$th power of the fractional seminorm over $|y-z|\le1$ is therefore bounded by $C_t\|a\|_1\int_0^1 r^{p/4-1-sp}\,dr<\infty$.
The part with $|y-z|>1$ is bounded by $C_{s,p}\E\|X_t\|_p^p$.
The embedding $W^{s,p}(\R)\subset C^{s-1/p}(\R)$ of Di Nezza, Palatucci and Valdinoci \cite[Theorem~8.2]{DPV} gives a bounded representative, which agrees everywhere with the continuous field.
Finally $\E\|X_t\|_1=\|v\|_1$ by nonnegativity and \eqref{e2.1}.

By Girsanov's theorem, the almost sure membership of $X_t$ in $C_b(\R)\cap L^1(\R)$ persists under bounded predictable noise shifts of bounded space--time support.
At a deterministic restart time we may condition on the past and use the fresh noise.
The constants at fixed regularization may depend on the observed profile.
One can first restrict its supremum and $L^1$ norms to be at most an integer and then let the integer increase, as in \cite[Remark~2.2]{LS}.
The moment bounds for the forced equations can likewise be used conditionally.

Bounded integrable profiles form a Borel subset of $\tem$ by rational evaluations and integration over compact intervals.
At fixed $\eta$, the unforced path law is a Borel kernel of the initial profile.
Indeed, the last weighted estimate for differences gives mean square continuity in the input at each evaluation under a common noise.
The finite-dimensional laws are thus weakly continuous and rational evaluations generate the path sigma-field.
See \cite[Lemma~1.37]{Kallenberg}.

\subsection{The mass martingale and scaling}\label{s2.3}

Suppose $Z$ is a nonnegative solution of the heat equation with additive drift $F$ and noise integrand $j$, with $\|Z_0\|_1<\infty$ almost surely and
\[
 \E\int_0^T(\|Z_s\|_2^2+\|j_s\|_2^2)\,ds<\infty,\qquad
 \int_0^T\|F_s\|_1\,ds<\infty\quad\text{a.s.}
\]
This includes differences of ordered Lipschitz regularizations from bounded integrable profiles with the sources of Section~\ref{s2.2} and noise shifts of bounded space--time support.
Test the weak equation against smooth cutoffs $\chi_R(y)=\chi(y/R)$ increasing to one.
The Laplacian error vanishes uniformly in time since $\|\chi_R''\|_2=O(R^{-3/2})$, and the drift converges uniformly by absolute integrability.
Doob's inequality bounds the mean squared supremum of the stochastic error by $4\E\int_0^T\|(1-\chi_R)j_s\|_2^2\,ds\to0$.
Taking an almost surely uniformly convergent subsequence and using monotonicity on the left gives, simultaneously for $0\le t\le T$,
\begin{equation}\label{e2.5}
 \|Z_t\|_1=\|Z_0\|_1+\int_0^t\!\int F_s(y)\,dy\,ds
                     +\int_0^t\!\int j_s(y)\,W(ds,dy).
\end{equation}
In particular, at fixed $\eta>0$ the mass of an ordered difference for the unforced regularization is a continuous square-integrable martingale for deterministic bounded integrable starting profiles, or conditionally on such profiles.
This argument does not require the square-root bracket bound in \cite[Lemma~2.3(ii)]{LS}.

For $0<\gamma<1$, the field $r^{-2k}X_{s+r^2t}(x+ry)$ solves the same unforced power equation with initial profile $r^{-2k}X_s(x+r\,\cdot)$ and regularization parameter $\eta/r^{2k}$, including $\eta=0$.
Indeed white noise on the corresponding sets is multiplied by $r^{-3/2}$ and $2k(1-\gamma)=1/2$.

\subsection{Passage to a common white noise}\label{s2.4}

Consider a finite family of nonnegative fields on a common filtered space for each $n$.
We suppress the component index. Suppose the marginal law of each $U^{(n)}$ is a solution law of \eqref{e1.4} with $f_n\to f$ in $\tem$, fixed $\psi$ and continuous $\sigma_n\to\sigma$ locally uniformly on $[0,\infty)$, with a common linear growth bound.
This includes \eqref{e2.2} with $\gamma_n\to\gamma\in(0,1]$ and $\eta_n\to0$, allowing $\eta_n=0$.
In the joint filtration the fields are driven by the same white noise, with possible additional drifts.
For each $\phi\in C_c^\infty(\R)$ let $A_n(t)$ denote the additional drift integrated up to $t$ against $\phi$.
Assume $\E\sup_{t\le T}|A_n(t)|^2\to0$ for every $T<\infty$.

The marginal estimates give tightness of the entire family together with the countably many noise coordinates $B_l=W(e_l)$.
The moment bound in \eqref{e2.1} passes to the limit by lower semicontinuity.
We show that in every joint limit the same coordinates drive all the fields.
Following Li and Sun \cite[proof of Lemma~5.4, Steps~2--3]{LS}, put
\[
 N_t(U)=\pair{U_t-U_0}{\phi}
 -\tfrac12\int_0^t\pair{U_r}{\phi''}\,dr-t\pair{\psi}{\phi}.
\]
Write $N_n=N(U^{(n)})$ and $a_n=\phi\sigma_n(U^{(n)})$.
In the joint filtration $N_n-A_n$ is a martingale with bracket density $\|a_n\|_2^2$ and cross bracket density $\pair{a_n}{e_l}$ with $B_l$.
At any $t\le T$, suppressing the time argument and using probability norms, we have
\[
\begin{aligned}
 \|(N_n-A_n)^2-N_n^2\|_1
 &\le 2\|N_n\|_2\|A_n\|_2+\|A_n\|_2^2,\\
 \|A_n B_l\|_1&\le \sqrt T\,\|A_n\|_2 .
\end{aligned}
\]
Both bounds vanish uniformly in $t$ by \eqref{e2.1} and the drift hypothesis. Moreover,
\[
 \E\int_0^T\|a_n(r)-\phi\,\sigma(U_r^{(n)})\|_2^2\,dr\longrightarrow0
\]
by locally uniform convergence on $[0,\infty)$, linear growth and the uniform fourth moment on the support of $\phi$.
Cauchy--Schwarz thus permits replacement of the integrands in both compensators in $L^1$.

Apply the martingale criterion of Criens, Pfaffelhuber and Schmidt \cite[Corollary~3.17 and Proposition~3.18, (3.6)]{CPS} on the joint continuous path space.
For $N=N(U)$ and $a=\phi\sigma(U)$ use the five processes
\[
\begin{gathered}
 N_t,\qquad N_t^2-\int_0^t\|a_r\|_2^2\,dr,\qquad
 N_tB_l(t)-\int_0^t\pair{a_r}{e_l}\,dr,\\
 B_l(t),\qquad B_l(t)B_j(t)-\delta_{lj}t .
\end{gathered}
\]
At fixed times these are continuous path functionals.
They are uniformly integrable under the approximating laws on each bounded time interval by \eqref{e2.1} with $p=4$ and the Brownian fourth moments.
Bounded continuous cylinder functions of the joint past form a determining class, and the estimates above give the required $L^1$ approximations by martingales.
Thus all five processes are martingales under the limiting law, also in the usual augmentation by continuity in $L^1$.

By L\'evy's characterization every finite set of distinct coordinates is a standard Brownian motion in this filtration. The three identities involving $N$ give
\[
 \E\left|N_t-\sum_{l=1}^m\int_0^t\langle a_r,e_l\rangle\,dB_l(r)\right|^2
 =\E\int_0^t\sum_{l>m}|\langle a_r,e_l\rangle|^2\,dr\longrightarrow0
\]
by Parseval and integrability. The same coordinates therefore drive every component.

To recover the mild equation, fix $t>0$, $x\in\R$ and $\delta>0$.
By time discretization we may use the tests $\chi_R(y)p_{t-r+\delta}(x-y)$, $0\le r\le t$, in the weak equation.
As $R\to\infty$ both spatial cutoff errors vanish by Gaussian decay and the weighted first moments.
The stochastic term converges by the isometry. We obtain
\[
 \begin{aligned}
 P_\delta U_t(x)&=P_{t+\delta}f(x)+\int_0^tP_{t-r+\delta}\psi(x)\,dr\\
  &\quad+\int_0^t\!\int p_{t-r+\delta}(x-y)\sigma(U_r(y))\,W(dr,dy).
 \end{aligned}
\]
Let $\delta\downarrow0$. The left side converges by continuity and tempered growth.
The stochastic integral converges in mean square, since the squared kernels integrated against an exponential weight are bounded by $C_{t,x}(t-r)^{-1/2}$ for $\delta\le1$.
A countable dense set of points and continuity give the field identity.
Conversely \eqref{e1.4} implies the weak equation by stochastic Fubini and the heat semigroup identity, with integrability supplied by Lemma~\ref{l2.1}.

Applied to a single regularized field, this argument gives weak existence for all powers.
Once Theorem~\ref{t1.2} is proved, it also gives continuity of the joint law of the field and noise in $(f,\gamma)\in\tem\times(0,1]$ for fixed $\psi$.
Indeed every subsequential limit has the same joint law.
The argument works on each finite horizon and on the half-line by diagonal extraction.

\subsection{One-sided smoothing and the finite lattice}\label{s2.5}

We now turn to the general coefficient $\sigma$ of Theorem~\ref{t1.2}. The weak form of \eqref{e1.4} for $\varphi\in C_c^\infty(\R)$ is
\begin{equation}\label{e2.6}
 \pair{X_t}{\varphi}=\pair{f}{\varphi}
 +\int_0^t\!\left(\tfrac12\pair{X_r}{\varphi''}+\pair{\psi}{\varphi}\right)dr
 +\int_0^t\!\int_\R \varphi(y) \sigma(X_r(y))\,W(dr,dy).
\end{equation}

Extend $\sigma$ by zero on $(-\infty,0)$, and let $\kappa_\delta$ be a smooth probability density supported in $(0,\delta)$, $0<\delta<1$. For $L>1$ set
\begin{equation}\label{e2.7}
 \widehat\sigma_\delta(r)
   =\int_0^\delta\kappa_\delta(w)\min\{\sigma(r-w),\sigma(L)\}\,dw,
 \qquad v=\widehat\sigma_\delta^2 .
\end{equation}
Both functions are smooth, bounded with bounded derivatives of every order and zero on $(-\infty,0]$.
The dependence on $L$ is suppressed.
For $\delta=1/n$, $L=n$, $n\ge2$, the coefficients $\widehat\sigma_\delta$ have a common linear growth bound and converge to $\sigma$ uniformly on compact sets.
The Lipschitz construction of Section~\ref{s2.2}, with source $\psi$ on each finite time interval, gives nonnegative solutions by comparison with zero.
Section~\ref{s2.4} now proves existence in Theorem~\ref{t1.2}.

For uniqueness, the advantage of smoothing on one side is the implication
\begin{equation}\label{e2.8}
 0\le u\le L,\quad b\le u,\quad c\ge u+\delta
 \quad\Longrightarrow\quad v(b)\le \sigma(u)^2\le v(c).
\end{equation}
Indeed $b-w\le u\le c-w$ on the support of $\kappa_\delta$, and $\sigma$ is nondecreasing.
This also works for $b<0$. For a signed field with coefficient $|u|^\gamma$, the ordering would fail on the negative half-line.

For $h=1/n$ and $x_i=ih$ let
\[
 (A_h z)_i=(z_{i-1}-2z_i+z_{i+1})/(2h^2).
\]
On $\Lambda=\{-m,\ldots,m\}$ let $A$ be the same operator with exterior values set to zero.
Our comparison uses the backward equation for a diffusion on $\Lambda$.
We adapt the argument of Li, Xiong and Yang \cite[Lemmas~4.6 and C.1]{Branch}.
Their derivative estimates concern the nonnegative orthant.
Our lower barrier can have negative coordinates, so we prove the derivative signs on the whole state space in Lemma~\ref{l2.2}.

Let $\phi\in C_c^\infty(\R)$ be nonnegative, $\phi_i=\phi(x_i)$, and $\psi_i=\psi(x_i)$.
Choose a smooth positive decreasing convex function $g$ equal to $e^{-r}$ for $r\ge0$, affine on $(-\infty,-1]$, with bounded derivatives of all positive orders.
For example, take $g''$ equal to $e^{-r}$ times a smooth cutoff from zero to one on $[-1,0]$, and prescribe $g(0)=1$, $g'(0)=-1$. Define
\begin{equation}\label{e2.9}
 F_h(z)=g\left(h\sum_{i\in\Lambda}\phi_i z_i\right),
 \qquad U(t,z)=\E_z F_h(Z_t),\qquad z\in\R^\Lambda ,
\end{equation}
where the auxiliary process is
\[
 dZ_i=((AZ)_i+\psi_i)\,dt+h^{-1/2}\widehat\sigma_\delta(Z_i)\,dB_i
\]
with independent Brownian motions. Dependence on $h,\Lambda,\delta,L,\phi$ is suppressed in $U$.

\begin{lemma}[Derivative signs on the whole lattice state space]\label{l2.2}
With $\mathcal L=(Az+\psi)\cdot\nabla+(2h)^{-1}\sum_i v(z_i)\partial_{ii}$, one has $\partial_t U=\mathcal LU$, $U(0,\cdot)=F_h$ and
\begin{equation}\label{e2.10}
 \partial_i U\le0,\qquad \partial_{ij} U\ge0
 \qquad (i,j\in\Lambda,\ z\in\R^\Lambda,\ t\ge0).
\end{equation}
For $z\ge0$, $0\le U(t,z)\le1$. For $b\ge0$ and $z\ge-b$ coordinatewise,
\begin{equation}\label{e2.11}
 0\le U(t,z)\le 1+\|g'\|_\infty h\sum_{i\in\Lambda}\phi_i(e^{tA}b)_i .
\end{equation}
\end{lemma}

\begin{proof}
Fix the mesh, the volume and the smoothing parameters.
The coefficients of the diffusion are globally Lipschitz, with bounded derivatives of all positive orders.
The solution is differentiable in its initial state through order four in every $L^r$, $2\le r<\infty$, on finite time intervals.
Indeed the first difference quotients solve linear equations with bounded secant coefficients.
The martingale inequality and Gronwall's inequality give bounds in every such moment and convergence to the first variation.
At each higher order the inhomogeneous terms are finite sums of products of lower variations and bounded derivatives of the coefficients.
The same argument, with higher moments for the factors, gives the claim inductively and yields continuity in time and initial state.

Since $F_h$ has at most linear growth and bounded derivatives of positive order, $U$ has continuous bounded spatial derivatives through order four on each finite time interval.
The semigroup property and It\^o's formula applied to $U(t,\cdot)$ give the backward equation.
Differentiating its integral form twice, we find for $H_{ij}=\partial_{ij}U$ that
\begin{align}
 \partial_t H_{ij}
 &=\left(\mathcal L+A^{(i)}+A^{(j)}
       +\frac{v'(z_i)\partial_i+v'(z_j)\partial_j}{2h}\right) H_{ij}
       +\frac{\ind_{\{i=j\}}}{2h}v''(z_i)H_{ij}.\label{e2.12}
\end{align}
Here $A^{(i)}$ acts on the first index and we used symmetry of $A$.
Each differentiation contributes a drift involving $v'$.
The potential involving $v''$ occurs only when the indices agree.

Take two independent continuous-time walks $I,J$ with generator $A$, killed upon exit and independent of the Brownian motions.
Until the first killing time $\zeta$, let $\widehat Z$ solve the equation for $Z$ with the additional drift $(\ind_{\{I=k\}}+\ind_{\{J=k\}})v'(\widehat Z_k)/(2h)$ in coordinate $k$.
The additional drifts are bounded and Lipschitz at fixed mesh.
It\^o's formula with time remaining $t-r$ gives
\[
 H_{ij}(t,z)=\E_{z,i,j}\left[
 \ind_{\{t<\zeta\}}
 \exp\left\{\frac1{2h}\int_0^t\ind_{\{I_r=J_r\}}v''(\widehat Z_{I_r}(r))\,dr\right\}
 \partial_{I_tJ_t}F_h(\widehat Z_t)\right],
\]
with zero payoff on killed paths. Boundedness of the potential and derivatives justifies taking expectations.
The exponential is positive regardless of the sign of $v''$, and $\partial_{ij}F_h(z)=h^2\phi_i\phi_j g''(h\sum_k\phi_k z_k)\ge0$.
The first derivative equation has just one walk, the additional drift $v'(z_i)\partial_i/(2h)$ and no potential.
Its representation gives
\[
 0\le-\partial_i U(t,z)\le\|g'\|_\infty h(e^{tA}\phi)_i .
\]
This proves \eqref{e2.10}.

The diffusion started at zero remains nonnegative.
Indeed in It\^o's formula for $\sum_i(Z_i^-)^2$, justified by smooth approximation, the bracket term vanishes because $\widehat\sigma_\delta$ vanishes on $(-\infty,0]$.
Immigration contributes a nonpositive term and $-\pair{Z^-}{AZ}\le\pair{Z^-}{AZ^-}\le0$ in the Euclidean inner product.
Hence $U(t,0)\le1$. Monotonicity and the gradient bound integrated from $0$ to $-b$ give \eqref{e2.11} by symmetry of $e^{tA}$.
\end{proof}

\subsection{A linear lattice equation driven by the given solution}\label{s2.6}

We next approximate a given solution $X$ by lattice semimartingales to which the backward equation applies.
They use the coefficient evaluated on $X$ itself.
The resulting equation is linear, and the cell averages of $\sigma(X)^2$ in its brackets can be compared with $v$ by \eqref{e2.8}.

Fix a deterministic starting time $s\ge0$ and a horizon $T>0$.
Write $X_r$ for the original field at $s+r$, $W$ for the shifted noise and $\F_r$ for the shifted filtration.
The initial profile $\xi=X_0$ may thus be random. For $K\ge1$ put
\[
 \theta=\inf\{r\ge0:|X_r|_{1/2,\infty}\ge K\},\qquad
 a(r,y)=\ind_{\{0<r\le\theta\}}\sigma(X_r(y)),
\]
with $\inf\varnothing=\infty$. Linear growth gives $|a(r,y)|^2\le C(1+K^2 e^{|y|})$. Define
\begin{equation}\label{e2.13}
 \bar X_t(x)=P_t\xi(x)+\int_0^t P_{t-r}\psi(x)\,dr
       +\int_0^t\!\int_\R p_{t-r}(x-y)a(r,y)\,W(dr,dy).
\end{equation}
For each fixed $(t,x)$, the shifted mild equation agrees with this expression on $\{t\le\theta\}$, since we have stopped the stochastic integral in its integration variable.
The shifted equation follows from \eqref{e2.6} by the heat-kernel test in Section~\ref{s2.4}.
One can also apply that test up to $t\wedge\theta$ directly, using the bound on $a^2$ with weight $e^{|y|}$.
By the increment estimate below, $\bar X_t(x)$ is continuous in $t$ for each fixed $x$.
Continuity of both sides gives equality through $\theta$, first at rational times and then by passage to the limit from below, with equality at zero also when $\theta=0$.
We use this simultaneously at the countably many grid points below.

Let $\pi_t^h(k)$ be the probability of displacement $k$ in lattice units for the continuous-time symmetric walk jumping by $\pm1$ at rates $1/(2h^2)$ each.
Write $S_t^h=e^{tA_h}$ on the infinite lattice.
On $C_j=[x_j-h/2,x_j+h/2)$ put
\[
 K_t^h(y)=h^{-1}\pi_t^h(j),\qquad
 M_j(t)=\frac1h\int_0^t\!\int_{C_j}a(r,y)\,W(dr,dy).
\]
Define, with $\xi_i=\xi(x_i)$,
\begin{equation}\label{e2.14}
 Y_i(t)=(S_t^h\xi)_i+\int_0^t(S_{t-r}^h\psi)_i\,dr+
       \int_0^t\!\int_\R K_{t-r}^h(y-x_i)a(r,y)\,W(dr,dy).
\end{equation}
Here and below $S_t^h$ applied to a function uses its sampled values. For each fixed $h$ the coordinates are continuous semimartingales with
\begin{align}
 dY_i&=((A_hY)_i+\psi_i)\,dt+dM_i,\qquad Y_i(0)=\xi_i,\label{e2.15}\\
 d[M_i,M_j]_t&=\frac{\ind_{\{i=j\}}}{h}\,q_i(t)\,dt,\qquad
 q_i(t)=\frac1h\int_{C_i}a(t,y)^2\,dy .\label{e2.16}
\end{align}
To obtain \eqref{e2.15}, use the integrated heat equation for $K_t^h$ and stochastic Fubini.
At fixed $h$ the time derivative is a linear combination of three translates.
Their weighted squared integrals are bounded on $[0,T]$ by $\sup K_t^h\le1/h$ and the walk exponential moments below.
Disjointness of the cells gives \eqref{e2.16}.
Only the orthogonality of the $M_i$ is needed.

\begin{lemma}[Approximation up to the localization time]\label{l2.3}
For every fixed $R,K,T$, as $h=1/n\downarrow0$,
\begin{equation}\label{e2.17}
 \max_{|x_i|\le R}\ \sup_{0\le t\le T\wedge\theta}
 \ \sup_{y\in\overline C_i}|Y_i(t)-X_t(y)|
 \longrightarrow0\qquad\text{in probability}.
\end{equation}
\end{lemma}

\begin{proof}
First, for every $\ell>0$,
\[
 \sum_j\pi_t^h(j)e^{\ell|x_j|}
 \le 2\exp\{t(\cosh(\ell h)-1)/h^2\}\le C_{\ell,T}.
\]
For $b\in C_{\rm tem}$, $S_t^h b$ converges to $P_t b$ at the grid points uniformly on $[0,T]\times[-R,R]$.
For smooth compactly supported $b$ this follows by variation of constants from the $O(h^2)$ consistency error for $A_hP_tb$, since $\|(P_t b)^{(4)}\|_\infty\le\|b^{(4)}\|_\infty$.
For general $b$ use smooth compactly supported approximations in $|\cdot|_{1,\infty}$ and the exponential moments of both semigroups.
This applies path by path to $\xi$ and also to $\psi$.

We give the estimates for the stochastic terms to handle the growing number of grid points and the time supremum. For $0<d\le T$ one has
\begin{align}
 \int_0^T\|K_u^h-p_u\|_2^2\,du &\le C h,\label{e2.18}\\
 \int_0^T\|L_{u+d}-L_u\|_2^2\,du+\int_0^d\|L_u\|_2^2\,du
       &\le C\sqrt d,\qquad L=K^h\text{ or }p.\label{e2.19}
\end{align}
For the Fourier transform with phase $e^{-i\zeta y}$,
\[
 \widehat K_u^h(\zeta)=\operatorname{sinc}(h\zeta/2)e^{-u b_h(\zeta)},
 \qquad b_h(\zeta)=\frac{1-\cos(h\zeta)}{h^2},
 \quad\operatorname{sinc}(v)=\frac{\sin v}{v}.
\]
Use the continuous value at zero. On $|\zeta|\le\pi/h$, $b_h(\zeta)\asymp\zeta^2$ and $|b_h(\zeta)-\zeta^2/2|\le Ch^2\zeta^4$.
Thus the Fourier transform of $K_u^h-p_u$ is bounded in absolute value by $Ch^2\zeta^2(1+u\zeta^2)e^{-cu\zeta^2}$.
Integrating its square in $u$ gives at most $Ch^4\zeta^2$, with integral $O(h)$ over this band.

Outside this band the Gaussian term costs at most $C\int_{|\zeta|>\pi/h}\zeta^{-2}\,d\zeta=O(h)$.
For the lattice term write $\zeta=w+2\pi k/h$, $|w|\le\pi/h$, $k\ne0$.
The sinc factor is bounded by $Ch|w|/|k|$ and $b_h(\zeta)=b_h(w)$.
Thus the time and frequency integral on band $k$ is at most $Ch/k^2$.
Summation and Plancherel prove \eqref{e2.18}.

For the first integral in \eqref{e2.19}, the sum over bands of the squared sinc factors is bounded. Integrating first in $u$ reduces the estimate to
\[
 C\int_\R \min(1,d^2 w^4)\,w^{-2}\,dw\le C\sqrt d .
\]
For $p$ the calculation uses just the Gaussian multiplier.
Fourier inversion on the lattice gives $\sup_j\pi_u^h(j)/h\le(2\pi)^{-1}\int_{-\pi/h}^{\pi/h}e^{-u b_h(w)}dw \le C u^{-1/2}$.
The corresponding bound for $p_u$ is immediate.
This proves the second estimate in \eqref{e2.19} and, by exponential moments, for either kernel
\[
 \int L_u(y)^2 e^{\ell|y|}\,dy\le C_{\ell,T}u^{-1/2},
                 \qquad 0<u\le2T .
\]

By Cauchy--Schwarz in space and time the versions of \eqref{e2.18} and \eqref{e2.19} with weight $e^{|y|}$ on the squared integrands have bounds $C_T h^{1/2}$ and $C_T d^{1/4}$, respectively.
Use the unweighted estimates for one factor and the integrated estimate at exponent $2$ for the other.
Translating the kernels to $x_i$ in a compact interval costs a bounded factor.
Let $E_i^h(t)$ be the difference of the stochastic integrals in \eqref{e2.14} and \eqref{e2.13} at $x_i$.
For every $l\ge2$ the martingale inequality at fixed terminal kernels gives
\[
 \|E_i^h(t)\|_{L^l}\le C h^{1/4},\qquad
 \|E_i^h(t)-E_i^h(r)\|_{L^l}\le C|t-r|^{1/8}.
\]
The latter holds also for each convolution separately.
The minimum of the two bounds for the difference increment is at most $C h^{1/8}|t-r|^{1/16}$.
Chaining over dyadic time partitions, using $E_i^h(0)=0$, gives
\[
 \left\|\sup_{t\le T}|E_i^h(t)|\right\|_{L^l}
 \le C h^{1/8}\sum_{j\ge0}2^{-j(1/16-1/l)}\le C' h^{1/8},\quad l>16.
\]
Taking the maximum over $O_R(h^{-1})$ sites costs at most a factor $C_R h^{-1/l}$.
The resulting bound $C_{K,R,T,l}h^{1/8-1/l}$ tends to zero.
Uniform continuity of $X$ on compact rectangles now gives \eqref{e2.17}.
\end{proof}

\subsection{Two barriers and uniqueness of the field law}\label{s2.7}

Our aim is to compare the Laplace transform of $X_T$ with the same deterministic function of $\xi$ for every solution.
We keep the time shift of Section~\ref{s2.6} and multiply by any $[0,1]$-valued $\F_0$-measurable variable $B$ to allow for observations before the shift.
Fix $K,\delta$ as above and $\phi\ge0$ as in Section~\ref{s2.5}.
Choose $R$ so large that $\operatorname{supp}\phi\subset(-R+1,R-1)$ and
\begin{equation}\label{e2.20}
 K e^{|x|/2}+\delta\le 2\delta\cosh(x)\qquad (|x|\ge R).
\end{equation}
Take $m=\lceil R/h\rceil$, $\Lambda=\{-m,\ldots,m\}$ and $L>K e^{(R+2)/2}$.
This cap bounds $X$ on all cells of $\Lambda$ at positive times through $\theta$, independently of $0<h\le1$.
Form the backward function $U$ of \eqref{e2.9} with these parameters.
On the infinite grid put
\begin{equation}\label{e2.21}
 D_i(t)=2\delta e^t\cosh(x_i),\qquad
 (\partial_t-A_h)D_i=\left(1-\frac{\cosh h-1}{h^2}\right)D_i\ge0 .
\end{equation}
The last inequality holds for $0<h\le1$ by the power series.
In particular $(\partial_t-A)D\ge0$ on the finite box, since the exterior values of $D$ are positive.
The positivity of $e^{tA}$ implies
\begin{equation}\label{e2.22}
 e^{(T-t)A}D(t)\le D(T),\qquad 0\le t\le T,
\end{equation}
where $D$ is restricted to $\Lambda$.

For the field $Y$ of \eqref{e2.14} stop at
\[
 \tau=T\wedge\theta\wedge
 \inf\left\{t\ge0:
   \max_{|i|\le m+1}\ \sup_{y\in\overline C_i}|Y_i(t)-X_t(y)|\ge\delta
 \right\}.
\]
All the maxima are adapted and continuous. We have
\begin{equation}\label{e2.23}
 \limsup_{h\downarrow0}\PP(\tau<T)\le\PP(\theta\le T)
\end{equation}
by Lemma~\ref{l2.3} with $R+2$ in place of $R$. Put $Y^\pm_i(t)=Y_i(t)\pm D_i(t)$. Since $D_i(t)\ge2\delta$, for $0<t<\tau$ and $i\in\Lambda$ we have
\[
 Y^-_i(t)\le X_t(y),\qquad
 Y^+_i(t)\ge X_t(y)+\delta\qquad(y\in C_i).
\]
By \eqref{e2.8}, averaging the resulting bounds on $\sigma(X_t(y))^2$ over $C_i$ gives
\begin{equation}\label{e2.24}
 v(Y^-_i(t))\le q_i(t)\le v(Y^+_i(t)).
\end{equation}

The drift of $Y^\pm$ restricted to $\Lambda$ differs from $AY^\pm+\psi$ by the vector
\begin{equation}\label{e2.25}
 b_i^\pm(t)=\pm(\partial_t-A_h)D_i(t)+
 \frac1{2h^2}\left(\ind_{\{i=m\}}Y^\pm_{m+1}(t)
              +\ind_{\{i=-m\}}Y^\pm_{-m-1}(t)\right).
\end{equation}
At the two exterior sites use the centre of the cell in the definition of $\tau$.
Then $|Y_i(t)|\le K e^{|x_i|/2}+\delta\le D_i(t)$ by \eqref{e2.20}.
The boundary contribution in \eqref{e2.25} therefore has the same sign as the first term, so $b^-\le0\le b^+$.

Apply It\^o's formula to $U(T-t,Y^\pm(t))$ up to $\tau$. By \eqref{e2.16}, the drift at $0<t<\tau$ is precisely
\begin{equation}\label{e2.26}
 \sum_{i\in\Lambda}b_i^\pm(t)\,\partial_i U
 +\frac{1}{2h}\sum_{i\in\Lambda}
        \big(q_i(t)-v(Y^\pm_i(t))\big)\partial_{ii} U ,
\end{equation}
where the derivatives are evaluated at $(T-t,Y^\pm(t))$.
By \eqref{e2.10} and \eqref{e2.24}, both sums are nonnegative for $Y^-$ and nonpositive for $Y^+$.
Hence we need no bound on second derivatives uniform in the mesh.
At fixed parameters the stopped stochastic integrals are true martingales by \eqref{e2.16}, the stopped bound on $X$ and the gradient bound in Lemma~\ref{l2.2}.
Monotonicity at time zero now gives
\begin{align}
 \E[B\,U(T-\tau,Y^+(\tau))]
 &\le \E[B\,U(T,\xi+D(0))]\nonumber\\
 &\le \E[B\,U(T,\xi)]\le \E[B\,U(T,\xi-D(0))]\nonumber\\
 &\le \E[B\,U(T-\tau,Y^-(\tau))].\label{e2.27}
\end{align}
The arguments $\xi$ in the lattice functions denote the vector $(\xi(x_i):i\in\Lambda)$.

We need an estimate on the two outer terms that remains valid for arbitrarily large $R$.
At the stop $Y^\pm_i(\tau)\ge-2D_i(\tau)$ by continuity and nonnegativity of $X$.
When $\tau=0$ this follows directly from $Y_i(0)=\xi_i\ge0$, even if the cell oscillation already exceeds $\delta$.
By \eqref{e2.11} and \eqref{e2.22},
\begin{equation}\label{e2.28}
 0\le U(T-\tau,Y^\pm(\tau))\le
 1+2\|g'\|_\infty h\sum_i\phi_iD_i(T)\le1+C_{\phi,T}\delta .
\end{equation}
Only the values of $D(T)$ on the support of $\phi$ enter here.
The affine extension of the exponential thus gives a bound independent of the radius, the stopping level and the mesh.

On $\{\tau=T\}$ the same quantities equal $F_h(Y^\pm(T))$, and
\[
 \left|F_h(Y^\pm(T))-\exp\left\{-h\sum_i\phi_i X_T(x_i)\right\}\right|
 \le\|g'\|_\infty h\sum_i\phi_i(\delta+D_i(T))\le C_{\phi,T}\delta .
\]
The exponential of the Riemann sum converges in $L^1$ to $e^{-\pair{X_T}{\phi}}$ by bounded convergence.
Put $H_h=\exp\{-h\sum_i\phi_i X_T(x_i)\}$.
On $\{\tau<T\}$, both $H_h$ and the two stopped values in \eqref{e2.28} belong to $[0,1+C_{\phi,T}\delta]$.
Since $0\le B\le1$, the two outer terms in \eqref{e2.27} each differ from $\E[BH_h]$ by at most
\[
 C_{\phi,T}\delta+(1+C_{\phi,T}\delta)\PP(\tau<T).
\]
The same bound holds for the middle term, with $C_{\phi,T}$ independent of $K,R,L,h$.
Taking the upper limit and using \eqref{e2.23} gives
\begin{equation}\label{e2.29}
 \limsup_{h\downarrow0}
 \left|\E[B e^{-\pair{X_T}{\phi}}]-\E[B\,U(T,\xi)]\right|
 \le C_{\phi,T}\delta+(1+C_{\phi,T}\delta)\PP(\theta\le T).
\end{equation}

\begin{proof}[Proof of uniqueness in law for the field in Theorem~\ref{t1.2}]
Consider two solutions $X^1,X^2$ in the original time coordinates.
Fix $0<t_1<\cdots<t_k$ and nonnegative $\phi_1,\ldots,\phi_k\in C_c^\infty(\R)$.
Suppose the joint laws of the profiles at the first $k-1$ times agree.
Apply \eqref{e2.29} to each solution with $s=t_{k-1}$, $T=t_k-s$, $\phi=\phi_k$, $\xi=X_s^j$ and
\[
 B^j=\exp\left\{-\sum_{\ell<k}\pair{X^j_{t_\ell}}{\phi_\ell}\right\}
\]
for $j=1,2$. When $k=1$ take $s=0$, $B^j=1$ and $\xi=f$.
At every fixed $h,\delta,K,R,L$ the expectations of $B^j U(T,X_s^j)$ agree by the induction hypothesis.
Thus the difference of the joint Laplace transforms is bounded in absolute value by
\[
 2C_{\phi,T}\delta+
 (1+C_{\phi,T}\delta)
 \sum_{j=1}^2\PP_j\left(\sup_{s\le t\le s+T}|X^j_t|_{1/2,\infty}\ge K\right).
\]
We have first let $h\downarrow0$ with $K,\delta,R,L$ fixed and common to the two solutions.
Now let $K\uparrow\infty$, choosing a new common $R,L$ for each $K$.
The probabilities vanish by continuity of the paths in $C_{\rm tem}$.
Finally let $\delta\downarrow0$. This comparison uses no convergence theorem for the nonlinear lattice semigroups.

Finite nonnegative linear combinations of tests are admissible, so uniqueness of finite-dimensional Laplace transforms gives equality of the joint laws of their integrals.
Smooth nonnegative approximate identities at rational points recover the joint laws of the values there.
These evaluations generate the Borel sigma-field of $\tem$ since it is separable and each defining seminorm is a supremum over rational points.
This completes the induction. Taking rational times determines the law on continuous path space.
\end{proof}

\subsection{The joint law with the noise}\label{s2.8}

For the implication from uniqueness in law to joint uniqueness see Cherny \cite[Theorem~3.1]{Cherny} for Brownian equations in finite dimensions and Criens and Ritter \cite[Theorem~2.3]{CR} for a class of semilinear equations on Banach spaces.
We give a direct proof on our tempered path space.
The relevant random set is $\{\sigma(X)=0\}$, which can contain points where $X$ is strictly positive.

\begin{proof}[Completion of the proof of Theorem~\ref{t1.2}]
Fix a finite horizon and a smooth deterministic space--time test $b$ with compact support in this interval and in space.
Write $\mathcal Z=\{(r,y):\sigma(X_r(y))=0\}$. We have
\[
 W(b)=W(b\ind_{\mathcal Z^c})+W(b\ind_{\mathcal Z}).
\]

The first summand is determined by $X$.
Indeed, let $M(dr,dy)=\sigma(X_r(y))\,W(dr,dy)$.
Its increments against smooth compactly supported spatial tests are functions of $X$ by \eqref{e2.6}.
The isometry and dominated convergence give
\[
 \int \frac{b}{\sigma(X)+\epsilon}\,dM
 \longrightarrow W(b\ind_{\mathcal Z^c})\quad\text{in }L^2 .
\]
At fixed $\epsilon>0$ approximate the integrand by using left endpoints in time and smooth partitions of unity in space, sampling at deterministic points.
On a fixed compact neighbourhood of the support the approximations converge uniformly almost surely by continuity, and all are bounded by $\|b\|_\infty/\epsilon$.
The expected integral of $\sigma(X)^2$ there is finite by Lemma~\ref{l2.1}.
Let $\mu$ be the common law of the field on this horizon.
The approximating integrals are the same Borel functions of the field for every solution, by \eqref{e2.6}.
Taking the approximation limit at fixed $\epsilon$ and then letting $\epsilon\downarrow0$ along a sequence gives a limit in $L^2(\mu)$.
Any Borel representative $H_b$ of this limit satisfies $H_b(X)=W(b\ind_{\mathcal Z^c})$ almost surely under each solution law.

For the second summand put $J=W(b\ind_{\mathcal Z})$ and $V=\int b^2\ind_{\mathcal Z}\,dr\,dy$.
For each real $\lambda$ the exponential with terminal value $\exp(\lambda J-\lambda^2V/2)$ is a true martingale since $V\le\int b^2\,dr\,dy$.
Under the corresponding probability measure, $W-\lambda b\ind_{\mathcal Z}\,dr\,dy$ is white noise by Girsanov's theorem applied to the Brownian coordinates.
The drift correction in \eqref{e2.6} vanishes because $\sigma(X)\ind_{\mathcal Z}=0$.
The likelihood has second moment at most $\exp(\lambda^2\int b^2\,dr\,dy)$, by factoring its square into the exponential martingale at $2\lambda$ and $\exp(\lambda^2 V)$.
By Cauchy--Schwarz and \eqref{e2.1} with $p=4$, the weighted second moments of the field remain finite under the new measure.
Linear growth and the squared heat kernel bound in Lemma~\ref{l2.1} therefore give square integrability of the mild stochastic integrals there.
The drift correction in each convolution vanishes pointwise because $\sigma(X)\ind_{\mathcal Z}=0$.
Uniqueness of the field law therefore gives
\[
 \E[\exp(\lambda J-\lambda^2 V/2)\mid X]=1 .
\]
Take the identities first for rational $\lambda$ on a common event of probability one.
The conditional exponential moments at all positive and negative integers are finite there, so continuity gives the identities for every real $\lambda$.
Given $X$, the variable $J$ is thus centred Gaussian with variance $V$.
For finitely many tests $b_1,\ldots,b_m$, apply this argument to their rational linear combinations and extend by continuity of characteristic functions.
For $u\in\R^m$ this gives
\[
 \E\!\left[\exp\!\left(i\sum_{j=1}^m u_jW(b_j)\right)\middle|X\right]
 =\exp\!\left\{i\sum_{j=1}^m u_jH_{b_j}(X)
   -\frac12\int_{\mathcal Z}\!\left(\sum_{j=1}^m u_j b_j\right)^2\,dr\,dy\right\}.
\]
The right side is the same function of the field $\mu$-almost surely for all solutions.
Approximating $\ind_{(0,t]}e_l$ in space--time $L^2$ by smooth tests for rational $t$ identifies the joint law with the continuous Brownian coordinates.
Restriction to finite horizons determines the law on the half-line.
\end{proof}

For the powers and rapidly decreasing initial data, Section~\ref{s2.1} also gives continuous paths in the rapidly decreasing space used by Burdzy, Mueller and Perkins \cite[Theorem~1]{BMP}, including the case of immigration.
Its inclusion into the continuous tempered path space is a continuous injection of Polish spaces and hence has Borel image.
Thus the law just identified determines the law there as well.
In particular each member of the pair in Theorem~\ref{t1.1}(i) has this path property for rapidly decreasing initial data.

\subsection{Two solutions conditional on the noise}

We use the conditional coupling of Kurtz \cite[Theorem~1.5 and Lemmas~2.11--2.12]{Kurtz}.
The point to check is that the noise remains white in the filtration of both fields.

\begin{lemma}[Conditional copies]\label{l2.4}
For the equation of Theorem~\ref{t1.2}, two conditionally independent copies of the field given the entire noise are solutions driven by that noise in their common filtration.
For fixed data, pathwise uniqueness, existence of a strong solution and almost sure concentration of the conditional law of the field given the noise at a single path are equivalent.
The assertions hold on any prescribed interval $[0,T]$ and on the half-line.
\end{lemma}

\begin{proof}
Write the joint law on the path spaces of the Brownian coordinates and the field as $\mu(dw)K(w,du)$.
If $F$ is a bounded Borel function of the field through time $s$, then
\[
 \int F(u)K(W,du)=\E[F(U)\mid\W_s]\quad\text{a.s.}
\]
Indeed, test against products of bounded functions of the noise through $s$ and of subsequent noise increments.
Independence gives the identity, since these products determine the full noise sigma-field.
Under $\mu(dw)K(w,du)K(w,dv)$ the conditional expectation of $F(u)G(v)$ given the noise, for two such past functions, is therefore measurable with respect to the noise through $s$.
A monotone class argument gives independence of later noise increments from the joint past.
Each marginal retains \eqref{e2.6}, since its stochastic integrals for fixed tests are limits in probability of predictable simple integrals determined by that marginal.
Section~\ref{s2.4} then gives the two mild solutions.

Pathwise uniqueness puts the conditional product on the diagonal, so $K(w,\cdot)$ is a point mass for $\mu$-almost every $w$, by a countable separating class.
The location of the atom is a Borel function of $w$ after modification on a null set, since the map taking a path to its Dirac measure is a Borel isomorphism onto its image.
The displayed identity gives adaptation to the completed noise filtration.
Transferring this function to any realization of the noise gives a strong solution by the same predictable approximations.

Conversely, a strong solution has joint law with the noise concentrated on the graph of a Borel function.
By Theorem~\ref{t1.2} every solution is concentrated on this same graph, proving pathwise uniqueness.
\end{proof}

\section{Comparison and pathwise uniqueness via small values}\label{s3}

We return to \eqref{e1.1} without immigration.
For comparison with a common Lipschitz coefficient and measure initial data, see Chen and Kim \cite[Theorem~1.1]{CK} for the ordinary Laplacian.
For $3/4<\gamma\le1$, comparison for strong solutions of \eqref{e1.1} follows from Mytnik and Neuman \cite[Theorem~1.4]{MN} by taking $\sigma(t,x,u)=(u_+)^\gamma$ and $b_1=b_2=0$.

We will prove \eqref{e1.3} for \emph{any} two solutions driven by the same white noise when $\gamma$ is sufficiently close to $3/4$ from below.
Proposition~\ref{p3.3} bounds the error in a short-time comparison by a weighted occupation integral for each solution separately.
Theorem~\ref{t3.5} gives a power bound on these integrals with an exponent bounded away from zero as $\gamma\uparrow3/4$.
Neither step requires uniqueness in law.
Throughout this section $0<\gamma<1$ unless we explicitly consider the Lipschitz endpoint.

\subsection{Conditional moments and the probability of hitting a box}

\begin{lemma}[Conditional moments]\label{l3.1}
Let $U$ be a nonnegative continuous tempered solution of the mild equation \eqref{e1.1} with $U^\gamma$ in the stochastic integral replaced by a predictable $j$ satisfying $|j|\le U^\gamma$.
The initial profile may be $\F_0$-measurable.
Assume the weighted supremum moment bounds in \eqref{e2.1}.
For deterministic $s\ge0$ write $\E_s=\E[\cdot\mid\F_s]$ and $m_l=P_l U_s$.
Then $\E_s U_{s+l}(y)=m_l(y)$ and, for each integer $n\ge2$,
\begin{equation}\label{e3.1}
 \E_s|U_{s+l}(y)-m_l(y)|^n
 \le C_n\{m_l(y)^{n\gamma}l^{n/4}+m_l(y)l^{k(n-1)}\},
 \qquad l>0,\ y\in\R .
\end{equation}
The constants are uniform for $\gamma$ in compact subintervals of $(0,1)$.
\end{lemma}

\begin{proof}
Restarting the mild equation at $s$ gives the heat mean.
Suppose first that $n\gamma\ge1$. Fix a finite horizon $T$ and, for $c,\eta>0$, put $M_r=P_r(U_s+\eta e^{c|\cdot|})$.
Let $Z$ be the supremum over $0<r\le T$ and $z\in\R$ of
\[
 \frac{\E_s U_{s+r}(z)^n}{M_r(z)(M_r(z)+r^k)^{n-1}} .
\]
The conditional moment of the weighted path supremum and $M_r(z)\ge\eta e^{c|z|}$ give $Z<\infty$ a.s.
We take continuous versions of these conditional moments on compact sets by integrating against the conditional law of the path and using dominated convergence.
Thus a countable dense set suffices for the supremum.

With $\xi=(n\gamma-1)/(n-1)$, interpolation between the first and $n$th moments gives
\[
 (\E_s U_{s+r}(z)^{n\gamma})^{2/n}
 \le C_n(1+Z)^{2\xi/n}
 \{M_r(z)^{2\gamma}+M_r(z)^{2/n}r^{2k(\gamma-1/n)}\}.
\]
For $0<r<l\le T$ and $0<\alpha\le2$, we claim that
\[
 \int p_{l-r}(y-z)^2 M_r(z)^\alpha\,dz
 \le C M_l(y)^\alpha (l-r)^{-1/2}
                (l/r)^{(\alpha-1)_+/2}.
\]
For $\alpha\le1$ use $p_{l-r}^2\le C(l-r)^{-1/2}p_{l-r}$ and Jensen's inequality.
For $\alpha>1$, completing the square shows that $g(z)=p_{l-r}(y-z)M_r(z)/M_l(y)$ is a mixture of Gaussian densities of variance $r(l-r)/l$.
After dividing by $M_l(y)^\alpha$, the integral is bounded by $\|g\|_\infty^{\alpha-1}\|p_{l-r}\|_\infty^{2-\alpha}$.

Apply conditional BDG and Minkowski, and use the kernel estimate with $\alpha=2\gamma$ and $2/n$. Since $2k(1-\gamma)=1/2$, integration in $r$ gives
\[
 \E_s|U_{s+l}(y)-m_l(y)|^n
 \le C_n(1+Z)^\xi
       \{M_l(y)^{n\gamma}l^{n/4}+M_l(y)l^{k(n-1)}\}.
\]
As $M_l^{n\gamma-1}l^{n/4}\le(M_l+l^k)^{n-1}$, adding the mean term and taking the supremum gives $Z\le C_n(1+(1+Z)^\xi)$.
Now $\xi<1$, uniformly on the indicated compact sets.
Absorb this term and let $\eta\downarrow0$.

If $n\gamma<1$, Jensen's inequality gives $(\E_s U_{s+r}(z)^{n\gamma})^{2/n}\le m_r(z)^{2\gamma}$.
The same kernel estimate with $m$ in place of $M$ gives the first term in \eqref{e3.1} alone.
\end{proof}

The lemma applies to the unforced regularizations and to differences of ordered solutions at fixed regularization.
For such a field $X$ from $v$, or a solution of \eqref{e1.1}, put $m_s=P_s v$ and $d=2\gamma-1$. Then
\begin{equation}\label{e3.2}
\begin{aligned}
 \E X_s(y)^2&\le C\{m_s(y)^2+s^k m_s(y)\},\\
 \E X_s(y)^{1+d}&\le C\{m_s(y)^{1+d}+s^{kd}m_s(y)\}
                   \qquad(\gamma\ge1/2).
\end{aligned}
\end{equation}
The first bound holds for all $0<\gamma<1$.
Indeed take $N\ge2$ with $N\gamma\ge1$.
For $Y=s^{-k}X_s(y)$ and $u=s^{-k}m_s(y)$, \eqref{e3.1} gives $\E Y^N\le C(u^N+u)$, since $1\le N\gamma\le N$.
Interpolation with $\E Y=u$ gives both estimates, also conditionally at a deterministic restart.

The next lemma uses the exact coefficient $u^\gamma$.
It bounds the probability that the field is positive anywhere in a space--time box by a single heat average of the earlier profile.

\begin{lemma}[Hitting a box]\label{l3.2}
Let $u$ solve \eqref{e1.1}. For $A>2$ there is a constant $C=C(\gamma,A)$ such that for deterministic $s\ge0,h>0,x\in\R$,
\[
 \PP\left(\sup_{\substack{s+h\le r\le s+2h\\ |y-x|\le\sqrt h}}u_r(y)>0
                 \,\middle|\,\F_s\right)
 \le 1\wedge\big(C h^{-k}P_{Ah}u_s(x)\big).
\]
The constant is uniform for $\gamma$ in compact subintervals of $(0,1)$.
\end{lemma}

\begin{proof}
Rescale to $h^{-k}u_{s+hr}(x+\sqrt h\,y)$ and condition on the initial sigma-field.
We can now take $s=x=0$ and $h=1$. Put $\alpha=2\gamma$, fix $0<g\le\gamma\le G<1$ and put $M=P_Au_0(0)$.
It suffices to work on $\{M\le1\}$. We test the field against weights that tend to infinity on the box.

Choose $1<c<A/2$, put $a(r)=1/[2(A-cr)]$ and, for $m\ge4$, set
\[
 d_n=n^{-1}+(1-r)_+^2+(|y|-1)_+^4,\qquad
 w_n=e^{-a(r)y^2}d_n^{-m},\qquad F_n=(\partial_r+\tfrac12\Delta)w_n .
\]
The weights are $C^{1,2}$. For large $|y|$, uniformly in $n$ and $0\le r\le2$, $F_n/w_n=(2a^2-a')y^2+O(1)$ with $a'=2ca^2$.
Hence $(F_n)_+$ vanishes outside a fixed interval $I=[-R,R]$.
On $I$, differentiation gives
\[
 c_I d_n^{-m}\le w_n\le C_I d_n^{-m},\qquad
 (F_n)_+\le C_I w_n d_n^{-2}.
\]
For $Z_r=\langle u_r,w_n(r,\cdot)\rangle$, the drift and bracket rates are $\langle u_r,F_n\rangle$ and $D_r=\int w_n^2 u_r^\alpha$, respectively.
The Gaussian tails and \eqref{e2.1} justify compact approximation and give integrable bracket for each $n$.
Write $\sigma=\inf\{r\in[0,2]: Z_r\ge1\}$, with $\inf\varnothing=\infty$.
We bound the hitting probability on $\{Z_0<1\}$.

\emph{Case $\alpha\ge1$.} Choose $m\ge\max(4,2G/(1-G))$.
Since $m(2/\alpha-1)\ge2$, we may multiply $w_n$ and $F_n$ by a fixed large constant to get $(F_n)_+\le\epsilon w_n^{2/\alpha}$ on $I$ for any prescribed $\epsilon>0$.
The choice is uniform since $1-2/\alpha\le 1-1/G<0$.

Take $H(z)=z-c_0 z^{3-\alpha}$ with $c_0>0$ small enough that $1/2\le H'\le1$ on $[0,2]$.
Up to $\sigma$ put $z=Z_r+\delta$, $0<\delta<1$.
By H\"older's inequality the drift of $H(z)$ is at most
\[
 \epsilon\max(1,|I|)D_r^{1/\alpha}-c_1 z^{1-\alpha}D_r
 =z\{\epsilon\max(1,|I|)v^{1/\alpha}-c_1v\},\qquad v=D_r/z^\alpha ,
\]
where $c_1>0$ is uniform. For $\epsilon\max(1,|I|)\le c_1$ the braces are bounded above by $c_1$.
Since $z\le2H(z)$, conditional Gronwall followed by $\delta\downarrow0$ gives $\PP(\sigma\le2\mid\F_0)\le C Z_0$.

\emph{Case $\alpha<1$.} Take $m=4$ and $H(z)=1-e^{-Kz}$.
For $r\le1/2$, $(F_n)_+\le Cw_n$, so the drift of $H(Z_r)$ is at most $C H(Z_r)$.
For $r\ge1/2$ and $y\in I$ split at $u=d_n^{-2}$. Below this level,
\[
 (F_n)_+u\le C d_n^{-6-2(1-\alpha)}u^\alpha\le C' w_n^2u^\alpha ,
\]
since $d_n$ is bounded on $I$. Above it, $(F_n)_+u\le C d_n^{-6}u\le C u^4$.
For $K\ge2C'$ the bracket term absorbs the first bound and the remaining drift is at most $C_K\int_I u_r(y)^4\,dy$.

For $1/2\le r\le2$ and $y\in I$ we have $P_ru_0(y)\le C_I M$ by comparison of Gaussian kernels.
Take an integer $N\ge4$ with $Ng\ge1$.
Lemma~\ref{l3.1} and $M\le1$ give $\E_0 u_r(y)^4\le\E_0(u_r(y)+u_r(y)^N)\le C_I M$.
Taking stopped expectations gives $\PP(\sigma\le2\mid\F_0)\le C(Z_0+M)$.

In both cases $Z_0\le C M$, which also covers $Z_0\ge1$.
On $[1,2]\times[-1,1]$ we have $w_n\ge c n^m$.
Positivity at a single point of this closed box gives a positive integral over $[-1,1]$ at that time by continuity.
The increasing events of reaching level one by time two therefore cover the required event.
\end{proof}

\subsection{A local comparison estimate}\label{s3.2}

Let $U,V$ be any two solutions of \eqref{e1.1} driven by the same white noise.
We allow $\F_0$-measurable initial profiles $U_0,V_0$ provided the weighted moment bounds in \eqref{e2.1} hold and $W$ is white noise in the joint filtration. Set
\[
 D=U-V,\quad d(t,x)=\E|D_t(x)|,\quad L=U\vee V,\quad
 W_{A,Q}(b)=\int_Q\E\{w_A(U/b)+w_A(V/b)\}.
\]
We write $Q\Subset Q'$ if $Q$ lies in the interior of $Q'$.

\begin{proposition}[The error in a short-time comparison]\label{p3.3}
For $Q\Subset Q'$, $A>0$, $b=h^k$ and all sufficiently small $h$,
\begin{equation}\label{e3.3}
 \int_Q[d(t,x)-P_h d(t-h,\cdot)(x)]_+\,dt\,dx
 \le C b\{W_{A,Q'}(b)+h\}.
\end{equation}
\end{proposition}

\emph{Linear comparison.} Fix $(t,x)\in Q$ and put $s=t-2h$.
Following the truncation argument in \cite[proof of Proposition~3.1, Step~2]{LXY}, we define a predictable coefficient on $[t-h,t]$ by
\[
 c=\begin{cases}
     \displaystyle\min\left\{h^{-1/4},\frac{U^\gamma-V^\gamma}{U-V}\right\}
         &\text{on }\{U\ne V\},\\[3pt]
     0   &\text{on }\{U=V\}
   \end{cases}.
\]
Since the secant is at most $L^{\gamma-1}$ when $L>0$, and $b^{\gamma-1}=h^{-1/4}$,
\[
 G_h=U^\gamma-V^\gamma-cD,\qquad
 |G_h|\le b^\gamma\ind_{\{0<L\le b\}} .
\]
Let $Z$ solve the linear heat equation from $D_{t-h}$ with noise integrand $cZ$.
Apply \cite[Proposition~2.1(i)]{LXY} to the positive and negative parts of the initial profile separately.
For fixed $h$, $c$ is bounded, and \eqref{e2.1} at weight $\lambda/4$ gives a finite second moment in $L^2(e^{-\lambda\sqrt{1+y^2}}dy)$.
Both solutions have nonnegative continuous versions by Section~\ref{s2.2}.
Taking the heat mean of their sum gives
\[
 \E|Z_t(x)|\le P_hd(t-h,\cdot)(x).
\]

For $j\in\mathbb Z$ put $z=x+j\sqrt h$ and $I_j=[z-\sqrt h/2,z+\sqrt h/2)$.
Split the forcing according to the cell and the larger field by setting
\[
 G_{h,j,U}=\ind_{I_j}\ind_{\{U>V\}}G_h,\qquad
 G_{h,j,V}=\ind_{I_j}\ind_{\{V>U\}}G_h .
\]
Here the first indicator acts on the spatial variable, and $G_h=0$ wherever $U=V$.
For $F=U,V$ let $Y_{j,F}$ start from zero at $t-h$ with noise integrand $cY_{j,F}+G_{h,j,F}$.
The conditional isometry and $p_l^2=(2\sqrt{\pi l})^{-1}p_{l/2}$ give
\begin{equation}\label{e3.4}
 \E_s|Y_{j,F}(t,x)|^2\le
 \int_0^h J_h(l)P_{l/2}\E_s |G_{h,j,F}(t-l,\cdot)|^2(x)\,dl ,
 \quad J_h=\sum_{n\ge1}h^{-(n-1)/2}K^{*n},
\end{equation}
where $K(l)=(\pi l)^{-1/2}$. Indeed use $(u+v)^2\le2(u^2+v^2)$ and iterate the linear term.
The spatial variances add and $\int_0^h K^{*n}=h^{n/2}/\Gamma(1+n/2)$.
Thus $\int_0^h J_h\le C\sqrt h$. Bounded forcing gives a uniform second moment at fixed $h$ by Picard iteration, so the remainder vanishes.

For the cells $|j|>J$ the combined forcing is bounded by $b^\gamma$ and vanishes within $(J+1/2)\sqrt h$ of $x$.
Applying \eqref{e3.4} to this forcing bounds the mean squared error by $C b^2 e^{-c_2J^2}$, since $b^{2\gamma}\sqrt h=b^2$.
Hence $D_t(x)-Z_t(x)=\sum_{F=U,V}\sum_j Y_{j,F}(t,x)$ in $L^2$.

For fixed $j$ and $F$ put
\[
 m=b^{-1}P_{h/2}F_s(z),\qquad M=b^{-1}P_{4h}F_s(z).
\]
The conditional second moment bound gives a factor $M^{1/2}$ in the estimate of $\E_s|Y_{j,F}(t,x)|$ when $M$ is small.
The probability that the cell supplies any forcing gives a second such factor.
Write
\[
 A_r=\int_{t-h}^r\!\int |G_{h,j,F}(v,y)|^2\,dy\,dv,\qquad t-h\le r\le t.
\]

\begin{auxlemma}[Localization of the forcing in one cell]\label{l3cell}
For each $j$ and either choice of $F$, $Y_{j,F}(t,x)=0$ almost surely on $\{A_t=0\}$.
For every $A>0$, with constants independent of $j$ and $h$,
\begin{equation}\label{e3.5}
\begin{aligned}
 \E_s|Y_{j,F}(t,x)|
 &\le \PP(A_t>0\mid\F_s)^{1/2}\big(\E_s|Y_{j,F}(t,x)|^2\big)^{1/2}\\
 &\le C b e^{-c_3 j^2}\min(1,m^{-A},M).
\end{aligned}
\end{equation}
Here and below inverse powers at zero are interpreted as infinity.
\end{auxlemma}

\begin{proof}
We have $M\ge m/\sqrt8$ and, for $y\in I_j$ and $h\le r\le2h$,
\[
 c_1m\le u:=b^{-1}P_rF_s(y)\le C_1M
\]
by comparison of Gaussian kernels. If $u\ge2$, Lemma~\ref{l3.1} bounds $\PP(F_{s+r}(y)\le b\mid\F_s)$ by $C_n(u^{-n(1-\gamma)}+u^{1-n})$ for every integer $n\ge2$.
Also, Lemma~\ref{l3.2} with heat parameter $4$ bounds the conditional probability of any positive value of $F$ on the cell during the block by $CM$.
Taking $n$ sufficiently large and using $P_{l/2}\ind_{I_j}(x)\le C e^{-c_2j^2}$ for $0<l\le h$ in \eqref{e3.4}, we get
\[
 \E_s |Y_{j,F}(t,x)|^2\le C b^2 e^{-c_2j^2}\min(1,m^{-2A},M).
\]

Following the stopping argument in \cite[proof of Lemma~4.1, Step~1]{LS}, put
\[
 \tau=t\wedge\inf\{r\in[t-h,t]: A_r>0\}.
\]
Since $A_r$ is continuous, adapted and nondecreasing, $\{\tau<r\}=\{A_r>0\}$ for $t-h<r\le t$.
Right continuity of the filtration makes $\tau$ a stopping time, and $A_\tau=0$.

Fix $r\in[t-h,t]$ and $y\in\R$. Stop the stochastic integral defining $Y_{j,F}(r,y)$ at $\tau$ in its integration variable, keeping the terminal kernel $p_{r-v}(y-\cdot)$ fixed.
The stopped value agrees with $Y_{j,F}(r,y)$ on $\{r\le\tau\}$ and the stopped $G_{h,j,F}$ term has zero second moment.
Dropping the terminal indicator before applying the isometry shows that $J(r,y)=\E[\ind_{\{r\le\tau\}}|Y_{j,F}(r,y)|^2]$ satisfies
\[
 J(r,y)\le h^{-1/2}\int_{t-h}^r\!\int p_{r-v}(y-z')^2 J(v,z')\,dz'\,dv .
\]
Starting with $J\le C_h$ and iterating $n$ times gives $J(r,y)\le C_h 2^{-n}/\Gamma(1+n/2)$.
In particular $Y_{j,F}(t,x)=0$ on $\{\tau=t\}=\{A_t=0\}$.
Since $A_t>0$ requires $F$ to be positive somewhere on the cell, Lemma~\ref{l3.2} gives $\PP(A_t>0\mid\F_s)\le 1\wedge(CM)$.
Conditional Cauchy--Schwarz and the second moment bound yield \eqref{e3.5}.
\end{proof}

When $m$ is small and $M$ is large, both $w_A(m)$ and $w_A(M)$ can be small even though $\min(1,m^{-A},M)=1$.
We retain a signed difference of bounded functions of the two averages so that integration in time controls this contribution.

\begin{auxlemma}[Comparison of the two heat averages]\label{l3averages}
Fix $A>0$ and put $F_0(u)=1-e^{-u}$. For $X=b^{-1}F_{s+rh}(z)$ with $r=1/2$ or $4$ and $v=\E_s X$, we have
\begin{equation}\label{e3.6}
 w_A(v)\le C_A\E_s w_A(X),\qquad
 0\le F_0(v)-\E_s F_0(X)\le C_A w_A(v).
\end{equation}
For any $m,M\ge0$ with $M\ge m/\sqrt8$,
\begin{equation}\label{e3.7}
 \min(1,m^{-A},M)
 \le C_A\{w_A(m)+w_A(M)\}+C_0\{F_0(M)-F_0(m)\}.
\end{equation}
\end{auxlemma}

\begin{proof}
By \eqref{e3.2}, $\E_s X^2\le C v(1+v)$, so at least $v/2$ of the first moment comes from $X\le2C(1+v)$.
This proves the first inequality. The Jensen gap is at most $v$ for $v\le1$.
For $v>1$ it is at most $e^{-v/2}+\PP(X<v/2\mid\F_s)$, which suffices by Lemma~\ref{l3.1}.

To prove \eqref{e3.7}, for $m\ge1$ use $m^{-A}\le C_Aw_A(m)$, and for $M\le1$ use $M\le C_Aw_A(M)$.
If $m<1<M$, either $m\ge1/2$ or $F_0(M)-F_0(m)$ has a fixed positive lower bound.
Having fixed $C_0$ in the latter case, absorb the negative part in all cases by increasing $C_A$, since $(F_0(m)-F_0(M))_+\le\min(m,e^{-m/\sqrt8})$.
\end{proof}

\begin{proof}[Proof of Proposition~\ref{p3.3}]
The bound on $\E|Z_t(x)|$ and the decomposition of $D_t(x)-Z_t(x)$ give
\[
 [d(t,x)-P_hd(t-h,\cdot)(x)]_+
 \le \sum_{F=U,V}\sum_{j\in\Z}\E|Y_{j,F}(t,x)| ,
\]
where the outer sum records the two choices of the larger field.
Apply Lemma~\ref{l3cell} to each term and Lemma~\ref{l3averages} to the resulting minimum.
For $|j|\sqrt h$ less than a fixed spatial margin, both shifted cylinders lie in $Q'$.
Integrating \eqref{e3.7} in expectation over $Q$ costs $C_AW_{A,Q'}(b)$ for the weights by \eqref{e3.6}.
In the signed difference use
\[
 F_0(M)-F_0(m)
 \le C_A w_A(M)+\E_s\!\left[
 F_0(F_{s+4h}(z)/b)-F_0(F_{s+h/2}(z)/b)\right].
\]
The two bounded integrands differ by a time translation of $7h/2$, so the integral of their difference is $O_Q(h)$.
Sum \eqref{e3.5} over these cells and both fields.
The remaining cells cost $Cb e^{-c/h}$ by the Gaussian bound.
This proves \eqref{e3.3}.
\end{proof}

\begin{corollary}[A local heat inequality]\label{c3.4}
Suppose on a cylinder $Q'$ that $\liminf_{b\downarrow0} b^{-p_\gamma} W_{A,Q'}(b)=0$ for some $A>0$.
Then $\partial_t d\le\Delta d/2$ in distributions in its interior.
If the hypothesis holds on every cylinder, then for each $t\ge0$ and $x\in\R$,
\[
 d(t,x)\le P_t d(0,\cdot)(x),\qquad
 \E\big[|D_t(x)|\mid\F_0\big]\le P_t|D_0|(x)\quad\text{a.s.}
\]
For deterministic initial profiles the first inequality is \eqref{e1.3}.
\end{corollary}
\begin{proof}
Multiply the signed difference in \eqref{e3.3} by a nonnegative smooth test $\phi$ supported in the interior of $Q'$, choose $Q$ around its support and divide by $h=b^{1+p_\gamma}$.
Along the given subsequence the upper bound tends to zero.
Moving the heat operator and time shift onto the test gives $-\partial_t\phi-\Delta\phi/2$ in the limit.
Outside a fixed enlargement the difference quotients have uniform Gaussian tails, so \eqref{e2.1} allows passage to the limit.

If the inequality holds throughout positive time, convolve $d$ in space and time with a nonnegative compactly supported smooth approximate identity on $[s,t]$ for $s>0$.
The convolutions $d_\epsilon$ are smooth subsolutions for small $\epsilon$.
Differentiating $P_{t-r}d_\epsilon(r,\cdot)(x)$ on $[s,t]$ gives a nonpositive derivative, with the heat tails controlling integration by parts.
Letting $\epsilon\downarrow0$ and then $s\downarrow0$, we obtain $d(t,x)\le P_t d(0,\cdot)(x)$ by continuity and the exponential bounds.

For $B\in\F_0$ with $\PP(B)>0$, apply this inequality under $\PP(\cdot\mid B)$.
The noise remains white in the joint filtration and the moment bounds remain finite.
On each cylinder the new occupation integral is at most $W_{A,Q'}(b)/\PP(B)$, so the same sequence of thresholds works there.
Multiplying by $\PP(B)$ and using Tonelli's theorem gives
\[
 \E[\ind_B|D_t(x)|]\le \E\big[\ind_B P_t|D_0|(x)\big].
\]
Since $B$ was arbitrary, this proves the conditional bound.
\end{proof}

For later use, if $O_Q^f(b)\le C b^\delta$, then $\wk{A}{Q}^f(b)\le C' b^\delta$ for $A>\delta$.
Indeed the contribution below $b$ is at most $O_Q^f(b)$ and on $2^j b<U\le 2^{j+1}b$ the bound is $2^{-jA} O_Q^f(2^{j+1}b)$.
Extend the power estimate trivially to arguments greater than one and sum.
The atom at zero contributes nothing.

\subsection{A uniform upper bound for small positive values}
\label{s3.3}

Fix a terminal point $(t,x)$. At each scale we look at two heat averages of the rescaled field one unit of rescaled time before $t$.
Outside an intermediate range a function of these averages contracts in conditional expectation.
To control the number of visits to that range, we use the fact that the terminal values at all scales are multiples of the same $U_t(x)$.

\begin{theorem}[An upper bound for small positive values]\label{t3.5}
Fix $0<g<1/2<G<1$. There is $\delta_{g,G}>0$ such that, for every $g\le\gamma\le G$ and every solution of \eqref{e1.1},
\[
 \sup_{(t,x)\in Q}\PP(0<U_t(x)\le b)\le C_{Q,f,g,G}\, b^{\delta_{g,G}},
 \qquad 0<b\le1,
\]
on every compact $Q\subset(0,\infty)\times\R$. The constant is uniform on bounded subsets of $C_{\rm tem}^+$.
\end{theorem}

\begin{proof}
Work on a unit interval with initial profile $v$, allowing $v$ to be known at the starting time.
Write $\E_0,\PP_0$ for conditional expectation and probability there.
With $j=2\gamma$ and $u_l=P_l v$, Lemma~\ref{l3.1} gives, uniformly over the stated powers and $0<l\le1$,
\begin{equation}\label{e3.8}
 \E_0 U_l(y)=u_l(y),\qquad
 \E_0|U_l(y)-u_l(y)|^2\le C_{g,G}\big(u_l(y)^j+u_l(y)\big).
\end{equation}

\emph{Contraction outside an intermediate range.} Put $A=4^k$ and $A_*=4^{1/[4(1-G)]}$. For one step let
\[
 v'(y)=A U_{3/4}(y/2),\qquad \bar m=P_1 v(0),\qquad m=P_8v(0).
\]
Primes on $\bar m,m$ denote the same averages of $v'$. Thus $\bar m\le\sqrt8\,m$, $\sqrt2\le A\le A_*$ and
\begin{equation}\label{e3.9}
 \bar m'=A\E[U_1(0)\mid\F_{3/4}],\qquad
 \E_0 m'=A P_{11/4}v(0)\le C_*m^\rho \bar m^{1-\rho},
 \quad \rho=8/11 .
\end{equation}
For the last inequality apply H\"older to the heat kernels, using $4/11=\rho/8+1-\rho$. We also have $\E_0 m'\le C_* m$ after increasing $C_*$.

We will need to prescribe the contraction rate in Section~\ref{s4.5}.
Fix any $\lambda\in(0,1)$. Take $\theta=1/4$ and $D>0$ sufficiently large that $C_*^\theta(5/4)^{-D}<\lambda/2$. Put
\[
 L(v)=m^\theta(1+\bar m)^{-D},\qquad
 \mathcal K=\{v:\bar m\ge c,\ m\le B\}.
\]
We claim that for suitable $c>0$, $B<\infty$ and $C<\infty$, depending only on $g,G,\lambda,D$,
\begin{equation}\label{e3.10}
 \E_0 L(v')\le\lambda L(v)+C\mathbf1_{\{v\in\mathcal K\}} .
\end{equation}

For $\bar m\ge1$, Lemma~\ref{l3.1} and conditional Jensen applied to \eqref{e3.9} give
\[
 \PP_0(\bar m'<5\bar m/4)+\PP_0(U_1(0)<\bar m/2)
 \le C_n\{\bar m^{-n(1-G)}+\bar m^{1-n}\}\le C_D \bar m^{-2D}.
\]
Indeed $A\ge\sqrt2>5/4$ and we can fix an integer $n$ with $\min(n(1-G),n-1)\ge2D$. Splitting according to the first event and using H\"older gives
\[
 \frac{\E_0L(v')}{L(v)}
 \le C_*^\theta\left(\frac{1+\bar m}{1+5\bar m/4}\right)^D
     +C(1+\bar m)^D \bar m^{-2D(1-\theta)}.
\]
The right side is less than $\lambda$ for all sufficiently large $\bar m$. For bounded $\bar m$ the ratio tends to zero as $\bar m/m\to0$, by \eqref{e3.9}.

It remains to deal with small $m$. We prove $\E_0 (m')^\theta=o(m^\theta)$ uniformly as $m\downarrow0$.
Split $m'=A P_2U_{3/4}(0)$ at $|y|=R$ into $m'_{\rm in}+m'_{\rm out}$.
The conditional mean of the exterior term is at most $C e^{-c_1R^2}m$ since outside this interval $p_2\le C e^{-c_1R^2}p_{8-3/4}$.

The probability that the interior term is positive is at most $C_R m$ by Lemma~\ref{l3.2}.
Indeed, use $h=1/2$ and heat parameter $4$, cover $[-R,R]$ by finitely many intervals of radius $\sqrt h$, and use $p_2(z-y)\le C_R p_8(y)$ for their centres $z$.
Hence H\"older's inequality on the interior and Jensen's inequality on the exterior yield
\[
 \E_0(m')^\theta
 \le (C_*m)^\theta(C_Rm)^{1-\theta}
       +C e^{-c_1\theta R^2} m^\theta .
\]
Choose $R$ large and then $m$ small.
At $m=0$ the next profile vanishes almost surely by its heat mean.
For the remaining profiles, $\bar m$ is bounded above and both $m$ and $\bar m/m$ are bounded away from zero.
These lie in a set $\mathcal K$ as above, on which $\E_0 L(v')\le(C_*B)^\theta$.
This proves \eqref{e3.10}.

\emph{Counting visits to $\mathcal K$.} From now on take $\lambda=1/2$.
To detect a visit using only the terminal value, let $r(z)=e^{-z}-e^{-5z/4}$ for $z\ge0$. We have
\begin{equation}\label{e3.11}
 c_2\mathbf1_{\{v\in\mathcal K\}}
 \le \E_0 r(U_1(0))\le C L(v).
\end{equation}
Indeed on $\mathcal K$ the mean $\bar m$ lies in $[c,\sqrt8 B]$ and the second moment is bounded by \eqref{e3.8}.
Paley--Zygmund followed by Markov's inequality puts uniformly positive probability in a fixed compact subinterval of $(0,\infty)$.
For $\bar m\le1$ use $r(z)\le z$ and $\bar m\le\sqrt8\,m$.
For $\bar m>1$ split at $U_1(0)=\bar m/2$. The preceding high moment estimate bounds the expectation by $e^{-\bar m/2}+C_D \bar m^{-2D}\le C L(v)$.

Now fix $(t,x)$, set $h_n=t4^{-n}$, $s_n=t-h_n$ and write
\[
 v_n(y)=h_n^{-k}U_{s_n}(x+\sqrt{h_n}\,y),\qquad
 Z=t^{-k}U_t(x),\qquad \mathcal H_n=\F_{s_n}.
\]
On $[s_n,t]$ the rescaled field $h_n^{-k}U_{s_n+h_n u}(x+\sqrt{h_n}\,y)$ solves the same equation on $0\le u\le1$ from $v_n$.
Since $s_{n+1}=s_n+3h_n/4$, the next profile $v_n^\prime$ is exactly $v_{n+1}$.
The terminal value at the origin is $A^n Z$.
Thus \eqref{e3.10} and \eqref{e3.11} apply conditionally on $\mathcal H_n$, and, path by path, $A\ge\sqrt2>5/4$ gives
\[
 \sum_{i\ge n}r(A^i Z)
 \le\sum_{i\ge n}\big(e^{-A^i Z}-e^{-A^{i+1}Z}\big)\le1 .
\]
Put $L_i=L(v_i)$ and $\tau=\inf\{i\ge n:v_i\in\mathcal K\}$.
By \eqref{e3.10}, $(L_{i\wedge\tau})_{i\ge n}$ is a nonnegative supermartingale.
Since $m\ge \bar m/\sqrt8$ and $\bar m\le\sqrt8 B$ on $\mathcal K$, we have $\inf_{\mathcal K}L>0$. Consequently
\[
 \PP(\tau<\infty\mid\mathcal H_n)\le L_n/\inf_{\mathcal K}L .
\]
Multiply the lower bound in \eqref{e3.11} at index $i$ by the $\mathcal H_i$-measurable indicator $\mathbf1_{\{\tau\le i\}}$.
The sum of the resulting terminal terms is at most $\mathbf1_{\{\tau<\infty\}}$, so
\[
 c_2\E\left[\sum_{i\ge n}\mathbf1_{\{v_i\in\mathcal K\}}
                     \,\middle|\,\mathcal H_n\right]
 \le \E\left[\sum_{i\ge n}\mathbf1_{\{\tau\le i\}}r(A^i Z)
                     \,\middle|\,\mathcal H_n\right]\le C L_n .
\]
Summing \eqref{e3.10} conditionally from $n$ through $N-1$ now bounds $(1-\lambda)\E[\sum_{i=n}^N L_i\mid\mathcal H_n]$ by a constant times $L_n$.
Letting $N\uparrow\infty$, we obtain, for some $C_0>1$ depending only on $g,G$,
\[
 S_n=\E\left[\sum_{i\ge n}L_i\,\middle|\,\mathcal H_n\right]
 \le C_0 L_n,\qquad
 \E[S_{n+1}\mid\mathcal H_n]=S_n-L_n\le(1-C_0^{-1})S_n .
\]
Write $\eta=1-C_0^{-1}$. Iteration and the upper bound in \eqref{e3.11} give $\E r(A^n Z)\le C\eta^n L(v_0)$.
On $A^{-i-1}<Z\le A^{-i}$ we have $A^i Z\in[A_*^{-1},1]$, where $r$ has a positive minimum.
Summing over $i\ge n$ gives
\[
 \PP(0<Z\le A^{-n})\le C\eta^n L(v_0).
\]
Set $\delta_{g,G}=-\log\eta/\log A_*>0$.
If $A^{-n-1}<z\le A^{-n}$ then $\eta^n\le\eta^{-1}z^{\delta_{g,G}}$.
Take $z=bt^{-k}$, using the trivial probability bound when $z>1$.
Since $P_8v_0(0)=t^{-k}P_{8t}f(x)$ is bounded uniformly on the stated sets, this proves the theorem.
\end{proof}

The freedom to choose $\lambda$ in \eqref{e3.10} does not give a corresponding choice of $\delta_{g,G}$.
Changing $\lambda$ changes the function $L$ and the set $\mathcal K$, and hence the constants in \eqref{e3.11} and the bound $S_n\le C_0 L_n$.
For Theorem~\ref{t1.1}(ii) we need only a positive exponent uniform in $\gamma\in[1/4,3/4]$.

\begin{proof}[Proof of Theorem~\ref{t1.1}(ii)]
Take $\delta=\delta_{1/4,3/4}$ from Theorem~\ref{t3.5} and choose
\[
 \gamma_2=\frac34-\min\left\{\frac1{16},\frac{\delta}{8}\right\}.
\]
For $\gamma_2\le\gamma\le3/4$ we have $p_\gamma\le p_{\gamma_2}=\min\{1/4,\delta/2\}<\delta$.
The observation after Corollary~\ref{c3.4} gives $W_{A,Q}(b)=O_Q(b^\delta)$ for both fields together, with $A>\delta$.
For $3/4<\gamma<1$ the weight is bounded and $p_\gamma<0$.
In both cases Corollary~\ref{c3.4} gives \eqref{e1.3}.

When $f\le g$, combining \eqref{e1.3} with the heat mean gives $2\E(U^f_t(x)-U^g_t(x))^+\le P_t(|f-g|+f-g)(x)=0$.
Continuity extends comparison from a countable dense set to all $(t,x)$ simultaneously.
Taking $f=g$ gives pathwise uniqueness.
The endpoint $\gamma=1$ was treated in Section~\ref{s2.2}.
Strong existence for the whole interval now follows from Lemma~\ref{l2.4}.
\end{proof}

\section{Local tests for pathwise uniqueness}\label{s4}

Fix $0<\gamma<1$. Suppose that for some initial function two solutions driven by the same noise can differ.
We will show that for any nonzero initial function, even the event that the solution vanishes at a prescribed point in space and time cannot be recovered from the noise.
For the one-point test we use a short change of drift twice.
First we separate the zero sets of two fields whose values differ.
Then we bring a single field close to a profile from which separation is known to occur.
The latter argument will also allow us to test the occupation condition on a single cylinder.

\subsection{A short change of drift and separation of the zero sets}

Write $\alpha=1-\gamma$. For the ordinary differential equation $\dot z=g z^\gamma/s$, we have $(z^\alpha)'=\alpha g/s$ as long as $z>0$.
On an interval of length $s$ we can thus prescribe the change in $z^\alpha$.
The following lemma shows how to use this observation for the stochastic heat equation.
We state it for random initial data, since the drift will usually be chosen from an observed profile.

\begin{lemma}[A short change of drift]\label{l4.1}
Let $U$ solve \eqref{e1.1} from an $\F_0$-measurable profile $v$, with the path moments of \eqref{e2.1}.
Let $D$ be a compact interval and $g$ an $\F_0$-measurable continuous function supported on $D$, with $\|g\|_\infty\le L$ for a deterministic $L$.
Suppose that, for some $\delta>0$,
\[
 v^\alpha+\alpha u g\ge\delta^\alpha\quad\text{on }\{g\ne0\},
 \qquad 0\le u\le1.
\]
For $0<s\le1$ within the time horizon define
\[
 \frac{d\Q_s}{d\PP}
 =\exp\left\{\frac1s\int_0^s\!\int g(y)\,W(dl,dy)
                     -\frac{\|g\|_2^2}{2s}\right\},\qquad
 w_u=(v^\alpha+\alpha u g)^{1/\alpha}.
\]
Then
\[
 \sup_{0\le u\le1,\,y\in D}\E_{\Q_s}|U_{su}(y)-w_u(y)|
       \longrightarrow0\qquad(s\downarrow0).
\]
The convergence is uniform for families with common $D,L,\delta$ if $\E v(y)^2\le C e^{y^2/7}$ and the restrictions of $v,g$ to a fixed compact neighbourhood of $D$ belong almost surely to a common compact set of continuous functions.
\end{lemma}

\begin{proof}
The likelihood has conditional mean one and conditional second moment $\exp(\|g\|_2^2/s)$ given $\F_0$.
Thus $\Q_s$ is equivalent to $\PP$ and leaves the initial law unchanged.
By Girsanov's theorem $W(dl,dy)-s^{-1}\mathbf1_{(0,s]}(l)g(y)\,dl\,dy$ is white noise under $\Q_s$, and the field $X_u=U_{su}$ satisfies
\[
 X_u=P_{su}v+\int_0^u P_{s(u-l)}(g X_l^\gamma)\,dl+N_u,
\]
where $N$ is the stochastic convolution over $[0,su]$ with the new white noise.

We give a moment bound that also applies to the noncompact family of profiles used below.
Let $H(y)=e^{y^2/7}$ or $e^{2\lambda|y|}$, $\lambda>0$, and suppose $\E v^2\le C H$.
For a single input the latter bound follows from the path moments.
Jensen's inequality for the drift and the isometry with $p_r^2\le C r^{-1/2}p_r$ give, for $F_u=\E_{\Q_s}X_u^2$,
\[
 F_u\le C P_{su}H+
 C_L\int_0^u\big(1+\sqrt{s}\,(u-l)^{-1/2}\big)
              P_{s(u-l)}(1+F_l)\,dl .
\]
Divide by $P_{su}H$ and use the semigroup property.
For each input and fixed $s$, the supremum of the ratio is finite by H\"older's inequality with the likelihood and the path moments.
Iteration as in Lemma~\ref{l2.1} yields
\[
 F_u\le C_L' P_{su}H,\qquad
 \sup_{u\le1,\,y\in D}\|N_u(y)\|_{L^2(\Q_s)}\le C_{D,L}s^{1/4}.
\]
Here $P_l(e^{|\cdot|^2/7})(y)\le C e^{y^2/5}$ for $l\le1$.
If $g\le0$, the mean satisfies $\E_{\Q_s}U_l\le P_l\E v$ and the second moment bound holds independently of $L$ throughout $0\le l\le1$ within the horizon.
Indeed $U_l$ lies between zero and its initial heat flow plus the new stochastic convolution, also after the drift ends.
Squaring this upper bound gives the same iteration in the original time variable with only the kernel $C(l-r)^{-1/2}$.

Now $\partial_u w_u=g w_u^\gamma$. The errors in replacing $P_{su}v$ by $v$ and $P_{s(u-l)}(g w_l^\gamma)$ by $g w_l^\gamma$ tend to zero in mean uniformly on $D$ and for $0\le l\le u\le1$.
For a fixed input use continuity and dominated convergence under the unchanged initial law.
For the families in the statement, compactness gives uniform continuity on a neighbourhood of $D$, and $\E v^2\le C e^{y^2/7}$ controls the heat integral from outside that neighbourhood. Finally,
\[
 |z^\gamma-w^\gamma|\le w^{\gamma-1}|z-w|
       \le \delta^{\gamma-1}|z-w|\qquad (z\ge0,\ w\ge\delta).
\]
This bound is needed only where $g\ne0$.
Subtracting the integral equation for $w$ and applying Gronwall's inequality to $\sup_{y\in D}\E_{\Q_s}|X_u(y)-w_u(y)|$ proves the claim.
\end{proof}

\begin{corollary}[Separation of the zero sets]\label{c4.2}
Let $0<\gamma<1$ and let $X,Y$ be two nonnegative solutions with the same noise and finite moments of all orders in the tempered path norms.
If they differ with positive probability before $T$, then, possibly interchanging them, there exist deterministic $t,x,h$ and $c>0$ with $0<t<t+h<T$ such that
\[
 \mathbb P\left(X_t(x)>c,\quad
   Y_v(z)=0\text{ for all }t\le v\le t+h,\ |z-x|\le\sqrt h\right)>0.
\]
In particular, almost sure agreement of the zero events at each deterministic point of a countable dense set in $(0,T)\times\mathbb R$ implies indistinguishability on $[0,T]$.
\end{corollary}
\begin{proof}
By continuity we may choose a deterministic $t_0<T$, a compact interval $D$ about $x$ and constants $d,K>0$ such that, writing time from $t_0$, the event
\[
 X_0\ge Y_0+d\ \text{on }D,\qquad
 X_0(y)+Y_0(y)\le K e^{|y|}\ \text{for all }y
\]
has positive probability. Condition on this event in the starting sigma-field.
Choose a continuous cutoff $0\le\chi\le1$ supported in $D$ and equal to one on a smaller interval $J$ about $x$.
For $0<\delta<1$ use the same drift for both fields in Lemma~\ref{l4.1}, with
\[
 g=-\chi (Y_0^\alpha-\delta^\alpha)_+/\alpha .
\]
The approximating profile $w_u^Y$ is at least $\delta$ where $g\ne0$ and $w_1^Y\le\delta$ on $J$. On $D$,
\[
 X_0^\alpha-Y_0^\alpha
 \ge \alpha d\big(\sup_{y\in D}K e^{|y|}\big)^{-\gamma},
\]
so $w_u^X\ge c_1>0$ there independently of $\delta$.

After time $s$ the equation is unforced under $\Q_s$.
For all sufficiently small $h>0$ and then sufficiently small $s$ at fixed $\delta$, the heat mean gives $\E_{\Q_s}X_{s+h}(x)\ge c_1/2$.
The second moment bound in Lemma~\ref{l4.1} gives $\Q_s(X_{s+h}(x)>c_1/4)\ge c_2>0$ independently of $h,s,\delta$.
On the other hand, Lemma~\ref{l3.2} applied to $Y$ at time $s$ gives
\[
\begin{aligned}
 &\Q_s\left(\sup_{s+h\le v\le s+2h,\,|z-x|\le\sqrt h}Y_v(z)>0\right)\\
 &\hspace{25mm}\le C h^{-k}P_{4h}(\E_{\Q_s}Y_s)(x)
     \le C h^{-k}(2\delta+C_K e^{-c_J/h}).
\end{aligned}
\]
Here we used the approximation on $J$ and the exponential mean bound off $J$.
Choose $h$ small, then $\delta$ small, and finally $s$ small enough that the last bound is less than $c_2/2$ and $s+2h<\min(1,T-t_0)$.
Equivalence of laws proves the assertion with $t=t_0+s+h$.
On this event continuity gives a point inside the box from any prescribed countable dense set at which $X>0$ and $Y=0$.
\end{proof}

\subsection{Prediction from the noise and restart}\label{s4.2}

The absolute prediction error
\[
 R(f,t,x)=\inf_G \E_f|U_t(x)-G(W_{\le t})|
\]
is particularly convenient when the initial function is varied.
We may take bounded continuous functions of finitely many noise coordinates for $G$, since these are dense in $L^1$ of the noise law.
With squared loss the corresponding infimum is $V_\gamma(f,t,x)$.
Both errors vanish precisely when $U_t(x)$ is $\W_t$-measurable, and $R^2\le V_\gamma$.
For each fixed bounded continuous predictor the two expected losses are continuous in $(f,\gamma)$ by Section~\ref{s2.4} and uniform integrability.
Hence $V_\gamma$ is upper semicontinuous.

\paragraph{A coupling for two prescribed initial functions.}
For each $f,g\in\tem$ we can choose a coupling, with a common noise, such that
\[
 \E|U^f_t(x)-U^g_t(x)|\le P_t|f-g|(x).
\]
Indeed, use \eqref{e2.2} with $\eta>0$ simultaneously from $f,g,f\wedge g,f\vee g$, multiplying all four initial functions by the same compactly supported cutoff $0\le\chi_n\le1$.
Lipschitz comparison bounds the absolute difference by the gap between the two extreme fields.
Take expectations using the heat mean, then let the cutoffs increase to one and the regularization decrease to zero along a jointly convergent subsequence as in Section~\ref{s2.4}.
Theorem~\ref{t1.2} identifies each joint law with the noise.
Only the existence of this coupling is used here.
The contraction \eqref{e1.3} applies to every pair driven by the same noise in the range of powers of Theorem~\ref{t1.1}(ii).

Using the same predictor for the two fields and taking infima gives
\begin{equation}\label{e4.1}
 |R(f,t,x)-R(g,t,x)|\le P_t|f-g|(x).
\end{equation}
Allowing the entire noise as input leaves the infimum unchanged, since the future increments are independent of the joint past.
Thus $L^1$ continuity of the field gives continuity of $R$ in $(t,x)$.
The bound \eqref{e4.1} is locally uniform for $t>0$ and $x$ in compact sets, so $R$ is jointly continuous in $(f,t,x)$ at fixed power.

\paragraph{Quantitative continuity in the initial function.}
Fix $0<\gamma<1$, $t>0$ and $x\in\R$. Write
\[
 V(f)=V_\gamma(f,t,x),\qquad Z(f)=Z_\gamma(f,t,x),\qquad D=P_t|f-g|(x).
\]
We use the preceding coupling and let $\Pi$ denote conditional expectation given the common noise through time $t$.
The upper bounds below hold uniformly for $\gamma$ in compact subintervals of $(0,1)$.

At each stage of the approximation the gap $Y$ between the two extreme fields dominates the absolute difference of the other two.
It starts from $\chi_n|f-g|$ and its noise coefficient is bounded by $Y^\gamma$.
Apply \eqref{e3.2} to $Y$ before taking the joint limit. Since $P_t(\chi_n|f-g|)(x)\le D$, the Portmanteau theorem gives
\[
 \E|U^f_t(x)-U^g_t(x)|^2\le C(D^2+t^kD).
\]
By joint uniqueness in law, $\sqrt{V(f)}=\|(I-\Pi)U^f_t(x)\|_2$.
Thus the reverse triangle inequality and orthogonal projection give
\[
 \big|\sqrt{V(f)}-\sqrt{V(g)}\big|
 \le\|(I-\Pi)(U^f_t(x)-U^g_t(x))\|_2
 \le C(D^2+t^kD)^{1/2}.
\]
For $f,g$ in a bounded subset of $\tem$ and $(t,x)$ in a compact subset of $(0,\infty)\times\R$, this is at most $C'D^{1/2}$.
The same conclusion holds on each ball for $|\cdot|_{\lambda,\infty}$, since $D\le |f-g|_{\lambda,\infty}P_t(e^{\lambda|\cdot|})(x)$.
In case \textup{(b)} of Theorem~\ref{t1.3}, take $f=\rho f_0$ and $g=0$ with $0\ne f_0\in\tem$.
Then $D=\rho P_t f_0(x)$ and $\sqrt{V(\rho f_0)}$ is of order $\rho^{1/2}$ by \eqref{e1.5}, proved below.

\paragraph{The zero event.}
Put $H(v)=\PP_v(U_t(x)=0)$. We first show that
\[
 H(v+w)+1\ge H(v)+H(w),\qquad v,w\in\tem .
\]
Fix $0\le\phi\in C_c^\infty(\R)$. Write $U_h(t,\cdot)$ for the backward function in \eqref{e2.9} with $\psi=0$, restricting initial functions to the grid.
By \eqref{e2.10}, the mixed derivative of $(r,s)\mapsto U_h(t,rv+sw)$ is $\sum_{i,j}v_iw_j\partial_{ij}U_h\ge0$.
Integration over $[0,1]^2$ gives
\[
 U_h(t,v+w)+U_h(t,0)\ge U_h(t,v)+U_h(t,w).
\]
Apply \eqref{e2.29} with $B=1$ to all four deterministic inputs using common parameters.
First let $h\downarrow0$, then let $K\uparrow\infty$ with $R,L$ chosen for each $K$ as in Section~\ref{s2.7}, and finally let $\delta\downarrow0$.
The same inequality follows for $v\mapsto\E_v\exp\{-\langle U_t,\phi\rangle\}$.
For fixed $\lambda>0$, approximate $\lambda\delta_x$ by nonnegative smooth densities of mass $\lambda$ supported on shrinking intervals about $x$.
Continuity of $U_t$ and bounded convergence give the inequality for $v\mapsto\E_v e^{-\lambda U_t(x)}$.
Let $\lambda\uparrow\infty$ and use $H(0)=1$ to obtain the claim.

Set $I_f=\ind_{\{U^f_t(x)=0\}}$ and $q_f=\Pi I_f$, and similarly for $g$.
The order of the four fields is preserved in the joint limit.
Since $z\mapsto z(1-z)$ is $1$-Lipschitz on $[0,1]$ and $f\vee g=(f\wedge g)+|f-g|$, we have
\[
\begin{aligned}
 |Z(f)-Z(g)|&\le\E|q_f-q_g|\le\E|I_f-I_g|\\
 &\le H(f\wedge g)-H(f\vee g)
 \le \PP_{|f-g|}(U_t(x)>0).
\end{aligned}
\]
For $0<r\le1$ set $h=rt/2$. Apply Lemma~\ref{l3.2} at time $t-h$ with heat parameter $3$.
Taking expectations and using $P_{3h}P_{t-h}=P_{(1+r)t}$ yields
\[
 |Z(f)-Z(g)|\le C(rt)^{-k}P_{(1+r)t}|f-g|(x).
\]
Taking $r=1$ gives the Lipschitz bound for each $|\cdot|_{\lambda,\infty}$, locally uniformly in $(t,x)$ at positive times.

We can also express the bound in terms of $D$ alone on the bounded sets of initial functions and compact sets of observation points above.
For $0<r<1$ put $\theta=(1-r)/(1+r)$. Since $1/(1+r)=\theta+(1-\theta)/2$, H\"older's inequality gives
\[
 P_{(1+r)t}|f-g|(x)\le C D^\theta \big(P_{2t}|f-g|(x)\big)^{1-\theta}.
\]
For $D>0$ take $r=(2+\log_+(1/D))^{-1}$.
Then $(1-\theta)\log_+(1/D)\le2$, so
\[
 |Z(f)-Z(g)|\le C D\big(2+\log_+(1/D)\big)^k .
\]
If $D=0$, strict positivity of the heat kernel gives $f=g$.
The same bounds for $|Z(f)-Z(g)|$ apply to $\big|\sqrt{Z(f)}-\sqrt{Z(g)}\big|^2$.

\paragraph{Varying the power.}
To prove joint upper semicontinuity of $Z_\gamma$ in $(f,\gamma)$, consider a convergent sequence of initial functions and powers with limiting power in $(0,1)$.
Choose $0<g_0<1/2<G_0<1$ so that $[g_0,G_0]$ contains the powers and their limit.
For a fixed bounded continuous predictor, replacing $I_f$ by $(1-U_t^f(x)/b)_+$ changes the expected squared loss by $O(b^{\delta_{g_0,G_0}})$ uniformly along the sequence and at its limit, by Theorem~\ref{t3.5}.
The approximating loss is continuous by joint convergence in law.
Letting $b\downarrow0$ gives continuity of the loss for this predictor.
Taking the infimum over predictors proves the assertion.

\paragraph{Conditional copies.}
For the conditional copies $(X,Y)$ of Lemma~\ref{l2.4} we have
\[
 \E_f|X_t(x)-Y_t(x)|^2=2V_\gamma(f,t,x),\qquad
 \E_f|X_t(x)-Y_t(x)|\ge R(f,t,x).
\]
Under the conditional product law each fixed value of the second copy is a constant predictor for the first.
A conditional median, chosen measurably as the lower $1/2$-quantile, minimizes the conditional absolute loss.
This proves the inequality. The squared difference of the zero indicators has mean $2Z_\gamma(f,t,x)$.
If $R(f,t,x)=0$ at every rational observation point, joint uniqueness gives the same Borel function of the noise for each such observation in every solution from $f$.
Continuity then gives pathwise uniqueness from $f$.

\paragraph{Restart at a deterministic time.}
Given $\F_s$, the conditional law of the future field and of the noise shifted to time $s$ is the joint solution law from $U_s$.
We verify this for the filtration of the given solution.
The future field and the shifted Brownian coordinates take values in a standard Borel space, so a regular conditional law exists by \cite[Theorems~5.3--5.4]{Kallenberg}, taking the identity map into $(\Omega,\F_s)$ as the conditioning variable.

Condition the martingale identities of Section~\ref{s2.4} for the shifted processes, starting with $U_s$ and $B_l(s+\cdot)-B_l(s)$.
Use rational elapsed times, a countable determining algebra of past cylinders and, for each integer $m\ge1$, a countable $C^2$-dense subset of $C_c^\infty((-m,m))$.
On a common set of full probability these identities hold under the conditional law, the initial profile equals $U_s$, and the conditional path moments in \eqref{e2.1} are finite for integer horizons and orders and weights $1/m$.
Approximation and continuity give all the identities.
Reconstruction as in Section~\ref{s2.4} and Theorem~\ref{t1.2} identify the conditional law.

Revealing the profile at $s$ can only reduce the prediction error. More precisely,
\begin{equation}\label{e4.2}
 D(f,s+t,x)\ge \E_f D(U_s,t,x),\qquad D=R,V_\gamma,Z_\gamma .
\end{equation}
For $R$ use absolute loss and for $V_\gamma,Z_\gamma$ use squared loss, predicting $U_{s+t}(x)$ in the first two cases and its zero indicator in the third.
All three errors are Borel functions of the initial profile by the continuity just proved.
Fix a bounded continuous predictor based on the noise through $s+t$.
With the past held fixed, it is a predictor using only the fresh noise.
The conditional expected loss given $\F_s$ is therefore at least $D(U_s,t,x)$.
Take expectations and then the infimum to obtain \eqref{e4.2}.

\subsection{Reaching a prescribed profile}

Write $\nu=2k$. By \eqref{e4.1}, it suffices to approach the desired profile in a heat-kernel average.

\begin{lemma}[Reaching a prescribed profile]\label{l4.3}
Fix $f\ne0$, $s_0>0$, $x_0\in\R$, a compactly supported $g\in\tem$ and $\epsilon>0$.
Fix $B>0$. For every sufficiently small $r>0$ there is a deterministic $s_*\in(s_0,s_0+r^2)$ such that with positive probability
\[
 P_B|w-g|(0)<\epsilon,\qquad
 w(y)=r^{-\nu}U_{s_*}(x_0+ry).
\]
\end{lemma}
\begin{proof}
Since $\E_f U_{s_0}(x_0)=P_{s_0}f(x_0)>0$, we may condition on an event of positive probability in $\F_{s_0}$ on which $U_{s_0}\ge d>0$ on a fixed neighbourhood of $x_0$ and $|U_{s_0}|_{1,\infty}\le C$.
In the units $(r^2,r,r^\nu)$ about $(s_0,x_0)$ let $X$ be the rescaled solution and $v$ its initial profile.
We have $v(y)\le C' r^{-\nu}e^{r|y|}$. Choose
\[
 A=C_0\sqrt{\log(1/r)},\qquad C_0^2/(2B)>\nu,\qquad 0<\delta<\epsilon/8.
\]
Since $r(A+1)\to0$, for small $r$ we have $v\ge g+\delta$ on $D=[-A-1,A+1]$, and $g$ vanishes off $[-A,A]$.
Let $0\le\chi\le1$ be a continuous cutoff supported in $D$ and equal to one on $[-A,A]$.

At fixed $r$ apply Lemma~\ref{l4.1} to $X$ with drift function
\[
 -\chi\,\frac{v^\alpha-(g+\delta)^\alpha}{\alpha}.
\]
The approximating profile stays above $\delta$ on $D$ and ends at $g+\delta$ on $[-A,A]$.
Outside this last interval the mean bound for nonpositive drift gives, uniformly in $s\le1$,
\[
 \int_{|y|>A} p_B(y)\E_{\Q_s}X_s(y)\,dy
 \le C r^{-\nu}\int_{|y|>A}p_B(y)e^{|y|}\,dy=o(1)
 \qquad(r\downarrow0).
\]
Choose $r$ small first and then $s\in(0,1)$ small enough to have $\E_{\Q_s}P_B|X_s-g|(0)<\epsilon/2$.
Markov's inequality and equivalence of laws give the result for $s_*=s_0+r^2s$.

At fixed $r$ this works for every sufficiently small $s>0$.
For starting profiles in a common compact subset of $\tem$ with a common lower bound $d>0$ on the same neighbourhood of $x_0$, the choices are uniform by Lemma~\ref{l4.1}.
For fixed $r,s$ the likelihood has second moment at most $\exp(C_r/s)$.
Cauchy--Schwarz therefore gives a uniform positive lower bound on the original conditional probability.
\end{proof}

\subsection{From one initial function to all nonzero initial functions}
\begin{proof}[Proof of Theorem~\ref{t1.3}]
In the uniqueness case the conditional copies must coincide. Both variances are then zero.

\emph{Propagation of a separation.}
If pathwise uniqueness fails, some $\osc(g,t,x)>0$. Parabolic scaling preserves the noise sigma-field under the invertible time and space change. In particular
\[
 \osc(f,r^2,x)=r^\nu\osc(r^{-\nu}f(x+r\,\cdot),1,0).
\]
Thus, by scaling and \eqref{e4.1}, we may truncate the rescaled input to obtain a compactly supported $g$ with $R_g=\osc(g,1,0)>0$.
Now fix $f\ne0$, $x_0\in\R$ and a target time $t>0$.
Apply Lemma~\ref{l4.3} with $B=1$, $s_0=t/2$, $\epsilon<R_g/4$ and $r$ so small that $r_0=s_*+r^2<t$.
On the event of that lemma,
\[
 \osc(U_{s_*},r^2,x_0)\ge r^\nu(R_g-\epsilon).
\]
By \eqref{e4.2}, $R(f,r_0,x_0)>0$. The conditional copies $X,Y$ from $f$ therefore have positive mean squared difference at $(r_0,x_0)$.
Since the power is strictly increasing, the mean squared difference of their noise coefficients is positive there and, by continuity, in a neighbourhood of that point.
The isometry now gives
\[
 \E|X_t(x)-Y_t(x)|^2
 =\int_0^t\!\int p_{t-v}(x-y)^2\E|X_v(y)^\gamma-Y_v(y)^\gamma|^2\,dy\,dv>0
\]
for every $x$. Thus $R(f,t,x)>0$ for every nonzero $f$ and every positive-time point.

\emph{Separation of the zero indicators.} Fix $0\ne f\in\tem$, $T>0$ and $x\in\R$. For the conditional copies from $f$,
\[
 \inf_{T/2\le r\le T}\E_f(X_r(x)-Y_r(x))_+
 \ge \tfrac12\inf_{T/2\le r\le T}R(f,r,x)>0.
\]
Here we used equality of the means and continuity of $R$.
By the second moment bound there is a fixed positive gap at $x$ with probability bounded below, uniformly in $r$.
Restricting the two profiles at $r$ to a compact set of sufficiently high probability, we find $p,d>0$ and an interval $J$ about $x$ such that, with probability at least $p$, both profiles belong to that set and $X_r\ge Y_r+d$ on $J$.
Indeed a compact set of paths of high probability gives a compact set of profiles by evaluation over $[T/2,T]$.

Condition on this event in $\F_r$. The common compact set of profiles makes the approximation in Lemma~\ref{l4.1} uniform in $r$ for the drift in Corollary~\ref{c4.2}.
In that proof we can therefore choose $h$, then $\delta$, then $s$ independently of $r$, with $h+s<T/2$.
Take $r=T-h-s$. Equivalence of laws gives \eqref{e1.2} at the prescribed time $T$.
In particular $Z_\gamma(f,T,x)>0$.

By continuity of $R$ and $Z_\gamma$ in the initial function and $V_\gamma\ge R^2$, every compact set $K_0\subset\tem\setminus\{0\}$ satisfies
\begin{equation}\label{e4.3}
 \inf_{f\in K_0}\min\{V_\gamma(f,T,x),Z_\gamma(f,T,x)\}>0.
\end{equation}

\emph{Small amplitudes.} Write $U$ for the solution from $\rho f$, $0<\rho\le1$.
The lower bounds in \eqref{e1.5} will follow by restarting halfway to $t$, provided the profile then belongs to a fixed compact set away from zero with probability of order $\rho$.

For every integer $n\ge2$, $\lambda>0$ and bounded time interval, $\E U_v(y)^n\le C_{\lambda,n}\rho e^{\lambda|y|}$.
Indeed apply Lemma~\ref{l3.1} at any integer $N\ge n$ with $N\gamma\ge1$.
The heat mean is $\rho P_vf(y)$ and $\rho^{N\gamma}\le \rho$.
Bound $(P_v f(y))^N$ by using the weight $\lambda/N$ for $f$.
The claim follows from $z^n\le z+z^N$ for $z\ge0$.
In particular, Lemma~\ref{l3.2} and the second moment bound yield
\[
 Z_\gamma(\rho f,t,x)\le\PP(U_t(x)>0)\le C \rho,\qquad
 V_\gamma(\rho f,t,x)\le\E U_t(x)^2\le C \rho .
\]

Put $S=t/2$. As $\E U_S(x)=\rho P_Sf(x)>0$ and $\PP(U_S(x)>0)\le C \rho$ by Lemma~\ref{l3.2}, the mean below a small fixed $d>0$ is at most $\rho P_Sf(x)/2$.
Cauchy--Schwarz gives $\PP(U_S(x)\ge d)\ge c_0 \rho$.
For every integer $n>8$ with $n\gamma\ge1$ and every $j\in\mathbb Z$,
\[
 \E\|U_S\|_{C^{1/4}([j,j+1])}^{n}\le C_{\lambda,n,S}\rho e^{\lambda |j|}.
\]
Indeed the squared spatial kernel difference integrated to $S$ with exponential weight centred at one endpoint has mass at most $C|y-y'|$ for $|y-y'|\le1$, by splitting at $|y-y'|^2$ and using the heat derivative bound on longer scales.
For the kernel difference $K$, BDG and Jensen's inequality with respect to the probability measure proportional to $K^2\,dr\,dz$ bound the stochastic increment moment by
\[
 C_n\left(\int K^2\,dr\,dz\right)^{n/2-1}
        \int K^2\,\E U_r(z)^{n\gamma}\,dr\,dz
 \le C_{\lambda,n,S}\rho e^{\lambda|j|}|y-y'|^{n/2},
\]
since $n\gamma\ge1$ and $U^{n\gamma}\le U+U^n$.
On $J_j=[j,j+1]$ the derivative of $\rho P_S f$ is bounded by $C_{\lambda,n,S}\rho e^{\lambda|j|/n}$, by integrating the absolute heat kernel derivative against the weight for $f$.
As $\rho^n\le \rho$, the full increment satisfies the same bound.
Put $s_n=1/4+1/n$. Applying \cite[Theorem~8.2]{DPV} on the unit interval and translating, we obtain
\[
\begin{aligned}
 \E\|U_S\|_{C^{1/4}(J_j)}^n
 &\le C_n\E\|U_S\|_{W^{s_n,n}(J_j)}^n\\
 &\le C_{\lambda,n,S}\rho e^{\lambda|j|}
       \left(1+\int_0^1 r^{n/2-1-n s_n}\,dr\right).
\end{aligned}
\]
Here $s_n-1/n=1/4$ and $n/2-1-n s_n=n/4-2>-1$. Keeping the same moment order in this embedding preserves the factor $\rho$ needed below.

For each integer $m\ge1$ impose norm bounds $K_m e^{|j|/m}$ on all strips.
With $\lambda=n/(2m)$ choose $K_m$ so that violations at that $m$ cost probability at most $2^{-m-1}c_0 \rho$.
These simultaneous closed bounds and the condition of value at least $d$ at $x$ define a compact set $K_0$ in $C_{\rm tem}^+\setminus\{0\}$ by local equicontinuity and common tails for every exponential weight.
Thus $\PP(U_S\in K_0)\ge c_0\rho/2$. Apply \eqref{e4.2} and \eqref{e4.3} with $T=t-S$ to finish the proof.
\end{proof}

In particular the set of powers with pathwise uniqueness is a relative $G_\delta$ in $(0,1)$, since it equals $\bigcap_{n\ge1}\{\gamma:V_\gamma(\mathbf1,1,0)<1/n\}$.

\subsection{Removing the weight in the occupation criterion}\label{s4.5}

Proposition~\ref{p3.3} uses a weight to compare heat averages of different widths.
To remove it, we return to the rescaled profiles of Section~\ref{s3.3}.
We work at a fixed power. The constants below may depend on that power.

\begin{proposition}[Comparison with a fixed interval of small values]\label{p4.4}
Fix $0<\gamma<1$, $0\ne f\in\tem$ and a cylinder $Q$. There are $J>0$, $0<\zeta<1$, $C<\infty$ and $b_0>0$ such that, uniformly in $(t,x)\in Q$ and $0<b<b_0$,
\begin{equation}\label{e4.4}
 \PP_f(0<U_t(x)\le b)+\E_f w_J(U_t(x)/b)
 \le C\PP_f(\zeta b\le U_t(x)\le b).
\end{equation}
\end{proposition}

\begin{proof}
Recall that $h_i=t4^{-i}$, $v_i(y)=h_i^{-k}U_{t-h_i}(x+\sqrt{h_i}\,y)$ and $\mathcal H_i=\F_{t-h_i}$. Write $\bar m(v)=P_1v(0)$, $m(v)=P_8v(0)$ and put
\[
 \mathcal K(c,B)=\{v\in\tem:\bar m(v)\ge c,\ m(v)\le B\},\qquad
 \mathcal K_0=\mathcal K(1/2,2).
\]
From $\mathcal K_0$ we need one fixed positive probability of a return.
Outside a possibly much larger set $\mathcal K(c,B)$ we need a contraction at a rate chosen after this return probability is known.

\paragraph{A uniform return.}
For any $c>0$ and $B<\infty$ there are an integer $d\ge1$ and $q>0$ such that for every $i$,
\begin{equation}\label{e4.5}
 \PP(v_{i+d}\in\mathcal K_0\mid\mathcal H_i)\ge q
 \quad\text{on }\{v_i\in\mathcal K(c,B)\}.
\end{equation}
Start at $v=v_i\in\mathcal K(c,B)$ in unit coordinates and write $X$ for the field.
By the restart argument preceding \eqref{e4.2} we may hold $v$ fixed.
The bound $P_8v(0)\le B$ makes the contribution to $P_1v(0)$ from outside a sufficiently large fixed interval at most $c/2$.
For $1/2\le u\le1$ the ratio $p_u/p_1$ has a positive minimum on that interval, so $P_uv(0)$ is bounded below uniformly in $v,u$.
For $1/4\le u\le1$ the Gaussian kernel ratio and Lemma~\ref{l3.1} give
\[
 P_uv(y)\le C B e^{y^2/14},\qquad
 \|X_u(y)\|_{L^n(\PP)}\le C_{n,B}e^{y^2/14},\qquad n\ge2.
\]
For an integer $n>8$ it follows that
\[
 \sup_{1/2\le u\le1}\E\|X_u\|_{C^{1/4}([-1,1])}^n\le C_{n,B}.
\]
In fact, restart at $1/4$. The spatial derivative of the heat part has bounded $L^n(\PP)$ norm on $[-1,1]$.
In the stochastic convolution split at time distance $|y-y'|^2$ from $u$.
Use the two heat kernels separately on the shorter scales and $|\partial_zp_l(z)|\le C l^{-1/2}p_{2l}(z)$ on the longer scales.
Since $\int p_{2l}(y-z)^2 e^{z^2/7}\,dz\le C l^{-1/2}$ for $|y|\le1$ and $0<l\le1$, the squared $L^n(\PP)$ norm of the increment is bounded, for $0<\Delta=|y-y'|\le1$, by
\[
 C_{n,B}\left(\int_0^{\Delta^2}l^{-1/2}\,dl+
                    \Delta^2\int_{\Delta^2}^1 l^{-3/2}\,dl\right)
 \le C'_{n,B}\Delta .
\]
The $L^n(\PP)$ norms of the maximum dyadic increments, multiplied by $2^{j/4}$, sum to at most $C\sum_{j\ge0}2^{j(1/n-1/4)}<\infty$.

By Paley--Zygmund at zero and the preceding norm bound, there are $p_0,d_0>0$, $0<\ell_0<1/4$ and $K<\infty$ such that for all these $u,v$ the event
\[
 E=\left\{\inf_{|y|\le 2\ell_0}X_u(y)\ge d_0,\
              \|X_u\|_{C^{1/4}([-1,1])}\le K\right\}
\]
has probability at least $p_0$. Choose $r=2^{-d}$ small with $r^{2k}<d_0$.
Put $u=1-r^2-\tau$ for $0<\tau<r^2$, so that $u\ge1/2$.
Condition on $E$, write $V=X_u$ and apply Lemma~\ref{l4.1} over the next interval of length $\tau$ with
\[
 g=-\chi (V^\alpha-r^{2k\alpha})_+/\alpha ,
\]
where $0\le\chi\le1$ is continuous, supported in $D=[-2\ell_0,2\ell_0]$ and equal to one on $[-\ell_0,\ell_0]$.
Denote the tilted conditional expectation by $\E_*$ and put $Y_l=X_{u+l}$.

We check the uniformity of this approximation.
On $[-1,1]$ the H\"older bound on $E$ puts $V$ and hence $g$ in fixed compact families.
Globally, the only information about the input $v$ comes from its two heat averages.
The second moment estimate above and $\PP_v(E)\ge p_0$ give $\E_* V(y)^2\le C e^{y^2/7}$ because the tilt leaves the law at time $u$ unchanged.
Thus the proof of Lemma~\ref{l4.1} gives
\[
 \E_*Y_l(y)^2\le C P_l(e^{|\cdot|^2/7})(y)
                 \le C' e^{y^2/5},\qquad 0\le l\le\tau .
\]
The approximating profile stays above $r^{2k}$ on $D$ and ends at $r^{2k}$ on $[-\ell_0,\ell_0]$. At fixed $r$, the lemma yields
\[
 \sup_{|y|\le\ell_0}\E_*|Y_\tau(y)-r^{2k}|\longrightarrow0
 \qquad(\tau\downarrow0)
\]
uniformly in $v$, including the above dependence of $u$ on $\tau$.
For $j=1,8$, the second moment bound gives
\[
 r^{-2k}\int_{|y|>\ell_0}p_{jr^2}(y)\E_*|Y_\tau(y)-r^{2k}|\,dy
 \le C r^{-2k}\exp(-c'\ell_0^2/r^2)
\]
for small $r$. Choose $r$ small first and then $\tau$ small enough that the sum over $j=1,8$ of the two averages over the whole line is less than $1/4$.
Since $v_{i+d}(y)=r^{-2k}Y_\tau(ry)$, Markov's inequality gives tilted probability at least $1/2$ of belonging to $\mathcal K_0$.
The likelihood has conditional second moment at most $\exp(C/\tau)$.
Cauchy--Schwarz gives \eqref{e4.5} with $q=p_0 e^{-C/\tau}/4$.

\paragraph{The terminal value after a visit.}
Apply \eqref{e4.5} to $\mathcal K_0$ itself, obtaining $d_*,q_*$ with $0<q_*<1$, and put $\eta_0=q_*^{1/d_*}$.
We claim that for each $\mathcal K=\mathcal K(c,B)$ there are $0<d_1<C_1<\infty$ and $c_1>0$ such that for every $0\le i\le n$,
\begin{equation}\label{e4.6}
 \PP(d_1 A^{-n}\le Z\le C_1 A^{-n}\mid\mathcal H_i)
 \ge c_1\eta_0^{n-i}\mathbf1_{\{v_i\in\mathcal K\}},
 \qquad Z=t^{-k}U_t(x),\quad A=4^k .
\end{equation}
On either $\mathcal K$ or $\mathcal K_0$ the terminal value in unit coordinates has mean bounded below and second moment bounded above.
Paley--Zygmund and Markov's inequality put it in $[d_1,C_2]$ with probability bounded below, for some $0<d_1<C_2$.
Let $d,q$ be as in \eqref{e4.5} for $\mathcal K$.
If $n-i<d$, apply this observation to $A^iZ$.
Otherwise require a visit to $\mathcal K_0$ at $i+d$ followed by $\lfloor(n-i-d)/d_*\rfloor$ returns spaced $d_*$ steps apart.
The conditional probability of these visits on $\{v_i\in\mathcal K\}$ is at least
\[
 q q_*^{\lfloor(n-i-d)/d_*\rfloor}\ge q\eta_0^{n-i}.
\]
At the last visit, say at $l$, apply the observation to $A^l Z$. Since $n-l<d_*$, this proves \eqref{e4.6} with $C_1=C_2 A^{\max(d,d_*)}$.

\paragraph{Summing over the possible visits.}
Now choose $0<\lambda<\eta_0$. Take $D$ and $\mathcal K=\mathcal K(c,B)$ from \eqref{e3.10} for this $\lambda$, so that $L(v)=m(v)^{1/4}(1+\bar m(v))^{-D}$.
We may enlarge $\mathcal K$ to include all $v_0$ for $(t,x)\in Q$, since $\bar m(v_0)=t^{-k}P_tf(x)$ has a positive minimum there and $m(v_0)=t^{-k}P_{8t}f(x)$ is bounded.
The constants in \eqref{e4.6} may now change, but $\eta_0$ is fixed.

For $J\ge D$ and a solution $X$ from $v$ we have
\[
 \PP_v(0<X_1(0)\le A)+\E_v w_J(X_1(0))\le C L(v).
\]
For $\bar m(v)\le2A$, the first term is bounded by $1\wedge (C m(v))$ by Lemma~\ref{l3.2} with heat parameter $8$, and the second by $1\wedge \bar m(v)$.
For $\bar m(v)>2A$ split at $\bar m(v)/2$ and use Lemma~\ref{l3.1} with a sufficiently high order for the lower tail.
In both cases use $\bar m(v)\le\sqrt8\,m(v)$.

Fix an integer $j\ge0$ with $C_1 A^{1-j}\le1$.
Set $E_{n+j}=\{d_1\le A^{n+j}Z\le C_1\}$.
By \eqref{e4.6} at index $n+j$, $\PP(v_i\in\mathcal K)\le c_1^{-1}\eta_0^{-(n+j-i)}\PP(E_{n+j})$ for $0\le i\le n$.
This includes $i=0$ where the left side is one.
Iterating \eqref{e3.10} gives
\[
\begin{aligned}
 \E L(v_n)&\le \lambda^n L(v_0)+C\sum_{i=0}^{n-1}\lambda^{n-1-i}\PP(v_i\in\mathcal K)\\
 &\le C'\eta_0^{-j}\PP(E_{n+j})
     \left((\lambda/\eta_0)^n+\eta_0^{-1}\sum_{l=0}^{n-1}(\lambda/\eta_0)^l\right)
 \le C''\PP(E_{n+j}).
\end{aligned}
\]
For $b$ small enough choose $n\ge0$ with $t^kA^{-n-1}<b\le t^k A^{-n}$.
The terminal estimate conditional on $\mathcal H_n$ bounds the left side of \eqref{e4.4} by $C\E L(v_n)$, since $U_t(x)/b$ differs from $A^nZ$ by a factor in $[1,A]$.
On $E_{n+j}$ we have $d_1 A^{-j}b\le U_t(x)\le b$.
Taking $\zeta=d_1A^{-j}$ proves the claim.
\end{proof}

The two terms on the left of \eqref{e4.4} control the change in the small-value probability as the threshold decreases.

\begin{corollary}[Two-sided comparison across scales]\label{c4scales}
Let $\gamma,f,Q,J,\zeta,b_0$ be as in Proposition~\ref{p4.4} and put $F_{t,x}(b)=\PP_f(0<U_t(x)\le b)$.
There are constants $\alpha>0$ and $0<c\le C<\infty$ such that, uniformly for $(t,x)\in Q$ and $0<r\le b<b_0$,
\[
 c\left(\frac rb\right)^J F_{t,x}(b)
 \le F_{t,x}(r)
 \le C\left(\frac rb\right)^\alpha F_{t,x}(b).
\]
\end{corollary}
\begin{proof}
Fix $(t,x)\in Q$, abbreviate $U=U_t(x)$ and $F=F_{t,x}$, and take the constant $C_0$ in \eqref{e4.4} at least two.
Let $\lambda=\zeta/2$ and $\theta=1-C_0^{-1}$.
The events $\{0<U\le\lambda b\}$ and $\{\zeta b\le U\le b\}$ are disjoint, so \eqref{e4.4} gives $F(\lambda b)\le\theta F(b)$.
Set $\alpha=\log\theta/\log\lambda$.
For $\lambda^{n+1}<r/b\le\lambda^n$ with $n\ge0$, iteration gives
\[
 F(r)\le\theta^n F(b)\le\theta^{-1}(r/b)^\alpha F(b).
\]

On $\{\zeta b\le U\le b\}$ we have $\zeta\le U/r\le b/r$, whence
\[
 w_J(U/r)=\frac{U/r}{1+U/r}(1+U/r)^{-J}
 \ge \frac{\zeta}{1+\zeta}\,2^{-J}(r/b)^J.
\]
Applying \eqref{e4.4} at $r$ and then at $b$ gives
\[
 C_0 F(r)\ge \E_f w_J(U/r)
 \ge \frac{\zeta\,2^{-J}}{1+\zeta}(r/b)^J\,C_0^{-1} F(b).
\]
This proves the lower bound.
\end{proof}

\subsection{A single observation cylinder}\label{s4.6}
The heat-weighted approximation in Lemma~\ref{l4.3} will also control the loss from imposing a lateral boundary on a short time interval.

\begin{proof}[Proof of Theorem~\ref{t1.5}]
We first prove the assertion with the weighted integral.
Suppose that $\liminf_{b\downarrow0} b^{-p_\gamma}\wk{A}{Q}^f(b)=0$ for one $f\ne0$, one $Q$ and one $A>0$, and suppose that uniqueness fails.
Choose a compactly supported $g$ with $R_g=R(g,1,0)>0$.
Place $(s_0,x_0)$ in the interior of $Q$ and choose a bounded open interval $I$ about $x_0$ with closure in the spatial interior.
Apply Lemma~\ref{l4.3} with $B=1$, $\epsilon<R_g/10$ and $r$ small enough that $s_*+r^2$ is in the temporal interior of $Q$.
Let $H_r$ be the event in that lemma.

Under $\PP_f(\,\cdot\mid H_r)$ write the joint law of the starting profile $U_{s_*}$, the shifted noise and the continuation, in elapsed time, as
\[
 \mu_r(dv)\,\mathsf W(dw)\,K(v,w,du).
\]
Here $\mu_r$ is the conditional law of $U_{s_*}$ given $H_r$, and $\mathsf W$ is the white noise law. The first two factors form a product since $H_r\in\F_{s_*}$ and the future noise is independent of $\F_{s_*}$.
By the restart argument in Section~\ref{s4.2}, for $\mu_r$-almost every $v$ the law $\mathsf W(dw)K(v,w,du)$ is the joint solution law from $v$.

Given $(v,w)$, draw two independent paths from $K(v,w,\cdot)$ and denote the continuations in the original time variable by $X,Y$.
For any bounded Borel function of a path through elapsed time $s$, its integral against $K(v,w,du)$ depends only on $v$ and the noise through $s$, up to null sets.
This follows from independence of later increments as in Lemma~\ref{l2.4}.
Multiplying two such conditional expectations shows that later noise increments remain independent of the joint past, including the starting profile.
Thus both continuations are solutions driven by the same white noise in their joint filtration.
Each has the conditional marginal law just described and finite path moments since $\PP_f(H_r)>0$.
Write $d(s,y)=\E|X_s(y)-Y_s(y)|$ for $s\ge s_*$.
On every subcylinder $Q'\subset Q$ strictly after $s_*$, the resulting pair therefore satisfies
\[
 W_{A,Q'}(b)\le\frac{2\wk{A}{Q}^f(b)}{\PP_f(H_r)} .
\]
Fix $r$ and take a sequence $b\downarrow0$ along which $b^{-p_\gamma}\wk{A}{Q}^f(b)\to0$.
The denominator is independent of $b$, so Corollary~\ref{c3.4} makes $d$ a heat subsolution in the interior of $Q$ after $s_*$.
In this law $d(s_*,\cdot)=0$ and
\[
 d(s_*+r^2,x_0)\ge \int R(v,r^2,x_0)\,\mu_r(dv)
                   \ge r^\nu(R_g-\epsilon)
\]
by the conditional-copy bound, scaling and \eqref{e4.1}. We next bound the same difference by the contribution from the lateral boundary of $I$.

Write $F_r=\E_f[U_{s_*}\mid H_r]$. Then $w(u,y)=2P_u F_r(y)-d(s_*+u,y)$ is a nonnegative continuous heat supersolution on $I$, with initial data $2F_r$.
Thus $w(u,x_0)\ge 2P_u^I F_r(x_0)$ for $0<u\le r^2$, where $P^I$ denotes the heat semigroup killed on leaving $I$.
Indeed, compare $w$ with the killed heat flow from a continuous compactly supported function in $I$ below $2F_r$.
Convolve the difference with a smooth nonnegative approximate identity on interior rectangles and apply the classical minimum principle there.
As the rectangles exhaust the cylinder and the smoothing radius tends to zero, continuity and the nonnegative parabolic boundary values give the comparison.
Increase the initial functions to $2F_r$ on $I$.

Set $J_r=(I-x_0)/r$ and $\widetilde F_r(y)=r^{-\nu}F_r(x_0+ry)$. By conditional Jensen and the definition of $H_r$,
$P_1|\widetilde F_r-g|(0)\le\epsilon$. If $\tau_{J_r}$ is the exit time of a Brownian motion started at zero, scaling and positivity of the difference kernel give
\[
\begin{aligned}
 R_g-\epsilon
 &\le r^{-\nu}d(s_*+r^2,x_0)
 \le 2(P_1-P_1^{J_r})\widetilde F_r(0)\\
 &\le 2\epsilon+2\E_0[g(B_1)\ind_{\{\tau_{J_r}\le1\}}]
 \le 2\epsilon+2\|g\|_\infty\PP_0(\tau_{J_r}\le1).
\end{aligned}
\]
Now let $r\downarrow0$. Since $x_0$ is interior to $I$, the exit probability tends to zero, contradicting $\epsilon<R_g/10$.
No lower bound on $\PP_f(H_r)$ uniform in $r$ is needed.

For the unweighted criterion take $J,\zeta,C$ from Proposition~\ref{p4.4}. Integration of \eqref{e4.4} gives
\[
 \wk{J}{Q}^f(b)\le C\int_Q\PP_f(\zeta b\le U_t(x)\le b)\,dt\,dx
           \le C O_Q^f(b).
\]
Thus \eqref{e1.6} implies the weighted hypothesis for $A=J$.
If uniqueness fails, the weighted assertion forces $\liminf_{b\downarrow0} b^{-p_\gamma}\wk{J}{Q}^f(b)>0$ for each nonzero $f$ and each $Q$.
The first inequality gives \eqref{e1.7}.
\end{proof}

As a consequence of \eqref{e1.7}, we obtain a lower bound on truncated negative moments.
If uniqueness fails, then for every such $f,Q$ and all sufficiently small $\rho>0$,
\[
 \int_Q\E_f\big[U_t(x)^{-p_\gamma}
                     \mathbf1_{\{\rho<U_t(x)\le1\}}\big]\,dt\,dx
 \ge c'\log(1/\rho).
\]
Here and below the integrand is zero off the indicated event.
Indeed, take $0<b_*<b_0\wedge1$ and sum \eqref{e1.7} over the disjoint intervals $[\zeta b_j,b_j]$ with $b_j=b_*(\zeta/2)^j$ and $\zeta b_j>\rho$.
Each contributes at least $c$.

\subsection{Lipschitz approximations driven by one noise}
\begin{proof}[Proof of Corollary~\ref{c1.4}]
Fix $0\ne f\in\tem$, $t>0$ and $x\in\R$ in case \textup{(b)} of Theorem~\ref{t1.3}, and put $v_{t,x}=V_\gamma(f,t,x)>0$.

Write $Z_\eta=U^\eta_t(x)$ and let $G(W)=\E[U_t(x)\mid\W_t]$ be the common Borel version given by joint uniqueness in law.
Orthogonal projection gives, for every $A\in L^2(\W_t)$,
\[
 \E|U_t(x)-A|^2=v_{t,x}+\E|G(W)-A|^2 .
\]
Thus $G(W)$ attains the minimum $v_{t,x}$.

By Section~\ref{s2.4} and Theorem~\ref{t1.2}, $(U^\eta,W)$ converges in law to $(U,W)$.
Testing against bounded continuous functions of finitely many noise coordinates through $t$ and using the uniform second moment gives
$Z_\eta\rightharpoonup G(W)$ in $L^2(\W_t)$ by density.
The uniform fourth moment gives $\E Z_\eta^2\to\E U_t(x)^2$. Hence
\[
 \lim_{\eta\downarrow0}\E|Z_\eta-G(W)|^2
 =\E U_t(x)^2-\E G(W)^2=v_{t,x}.
\]
Taking $A=Z_\eta$ in the projection identity proves the first limit.
For fixed $\eta$, the same weak convergence and second moment convergence give
\[
 \lim_{\xi\downarrow0}\E|Z_\eta-Z_\xi|^2
 =\E|Z_\eta-G(W)|^2+v_{t,x}.
\]
Now let $\eta\downarrow0$. Finally, convergence in probability along a subsequence would imply strong $L^2$ convergence to the weak limit by the uniform fourth moment, contradicting $v_{t,x}>0$.
\end{proof}

\section{Growth of an ordered difference below the square root}\label{s5}

In this section and Section~\ref{s6} fix $0<\gamma<1/2$. We return to $\sigma_\eta$ in \eqref{e2.2} and set
\begin{equation}\label{e5.1}
 p=2\gamma,\qquad q=2-p,\qquad k=\frac1{2q},\qquad a=k+\tfrac12 .
\end{equation}
Under the change of variables $h^{-k}X_{s+ht}(x+\sqrt h\,y)$ the regularization becomes $\eta/h^k$ and spatial mass is divided by $h^a$.
Indeed white noise on the corresponding sets is multiplied by $h^{-3/4}$ and $k(1-\gamma)=1/4$.
The inequality $a<1$ will allow us to leave a gap between successive perturbations.

Let $M$ be the mass of the difference of two ordered solutions.
Under the law weighted by $M_1$, the mean increase in $\log M$ can be made arbitrarily large by taking the initial difference and the regularization sufficiently small (Proposition~\ref{p5.6}).
To see why, consider intervals on which the lower solution has little mass.
A second coupling gives a lower bound on the fraction of the difference in such intervals.
If the upper solution also stays low there, the large secant slope of $u^\gamma$ forces a large quadratic variation.
We control the exceptional peaks below and estimate the quadratic variation by entropy in Lemma~\ref{l5.5}.
Iteration then gives a lower bound on $M$ throughout a time interval (Proposition~\ref{p5.9}).

\subsection{Small mass and high peaks on an interval}\label{s5.1}

\begin{lemma}[Small interval mass]\label{l5.1}
Fix $0<b_0<1/8$, $R\ge1$ and $D>0$. Let $Y$ denote the unforced regularized solution from a bounded continuous nonnegative integrable function $Y_0$ with $\langle Y_0,e^{-b_0(\cdot)^2}\rangle\le R$. Set
\[
 b_s=\frac{b_0}{1-2b_0s},\qquad
 S(Y)=\sup_{1/4\le s\le1,\,x\in\mathbb R}e^{-x^2}Y_s(x).
\]
For $l\ge16$ and $\eta>0$,
\begin{equation}\label{e5.2}
 \sup_{0<s\le1,\,x\in\mathbb R}\sqrt{s}\,e^{-b_sx^2}
        \|Y_s(x)\|_{L^l}
     +\|S(Y)\|_{L^l}
 \le C_{\gamma,b_0}(1+R)l^{2/q}.
\end{equation}
In particular, if $X$ is another such solution with $X_0=Y_0+Z_0$, $Z_0\ge0$ and $\int Z_0\le1$, then for every $d>0$,
\begin{equation}\label{e5.3}
 \left\|\sup_{1/2\le s\le1,\,|x|\le d}
   \big(1+X_s(x)+Y_s(x)\big)\right\|_{L^l}
 \le C_{\gamma,b_0}e^{d^2}(1+R)l^{2/q}.
\end{equation}
For $J=[-D,D]$ there exist constants $c>0$ and $C<\infty$, depending only on $\gamma,b_0,R,D$, such that
\begin{equation}\label{e5.4}
 \inf_{1/2\le t\le1}\mathbb E\exp\{-\lambda Y_t(J)\}
      \ge c-C\eta^p\lambda^2,\qquad \lambda\ge1 .
\end{equation}
Thus for every finite $L\ge1$ the lower bound is at least $c/2$ simultaneously on $[1,L]$ once $\eta^pL^2\le c/(2C)$.
\end{lemma}

\begin{proof}
Write $H_l$ for the first term on the left of \eqref{e5.2}.
It is finite at fixed $\eta$ and fixed bounded input by the Lipschitz moment estimate.
Completing the square gives
\[
 P_sY_0(x)\le (2\pi s)^{-1/2}R e^{b_sx^2},\qquad
 P_{s-r}\!\left(e^{p b_r(\cdot)^2}\right)(x)
 \le C e^{b_s x^2}\quad(0<r<s\le1),
\]
since $p\le1$ and $b_r/(1-2b_r(s-r))=b_s$.

For a continuous martingale $N$ starting at zero the bound
\[
 \|N_t\|_l^2\le \tfrac12 l(l-1)\left(\tfrac{l}{l-1}\right)^{l-2}
 \|[N]_t\|_{l/2}\quad (l\ge 2)
\]
follows from It\^o's formula for $|N|^l$, H\"older's inequality on $\sup_{r\le t}|N_r|^{l-2}[N]_t$ and Doob's inequality, first with bounded stops.
Apply it to the stochastic integral at each fixed space--time point.

The resulting $L^l$ bound, Minkowski's inequality and $0\le\sigma_\eta(u)\le u^\gamma$ for $u\ge0$ give, for the stochastic convolution $I_s(x)=Y_s(x)-P_sY_0(x)$,
\[
 \|I_s(x)\|_{L^l}^2
 \le C l^2 H_l^p e^{b_sx^2}
       \int_0^s (s-r)^{-1/2}r^{-\gamma}\,dr
 \le C_\gamma l^2 H_l^p e^{b_sx^2}.
\]
Here we used $p_u^2\le C u^{-1/2}p_u$ and $1/2-\gamma>0$. It follows that $H_l\le C R+C_\gamma l H_l^\gamma$, so $H_l\le C_\gamma(R+l^{2/q})$.

For the supremum in \eqref{e5.2} we need the same dependence on $l$.
On the strip $[1/4,1]\times[n,n+1]$ put $A_n=\exp((|n|+1)^2/6)$.
For $(s,x),(s',x')$ in this strip,
\begin{equation}\label{e5.5}
 \|I_s(x)-I_{s'}(x')\|_{L^l}
   \le C_\gamma A_n l H_l^\gamma
       \big(|s-s'|^{1/4}+|x-x'|^{1/2}\big).
\end{equation}
Indeed, for $u>0$ the spatial kernel difference is bounded by
\[
 C\min(1,|x-x'|/\sqrt u)
     \big(p_{2u}(x-y)+p_{2u}(x'-y)\big).
\]
For $|x-x'|\le\sqrt u$ this follows by differentiation and the Gaussian bound along the intervening segment.
For larger increments use the sum of the two kernels.
The identity $p_{2u}^2=C u^{-1/2}p_u$ leaves the same Gaussian convolution as above.
For a time increment $h>0$, $u=s-r$ and $s+h\le1$, the bound $|\partial_v p_v|\le C v^{-1}p_{2v}$ gives $|p_{u+h}-p_u|\le C(h/u)p_{2(u+h)}$ for $u\ge h$.
For $u<h$ bound the kernels separately.
In both cases the squared kernel convolutions have weight at most $C e^{b_{s+h}x^2}$.
To check the powers, for $r\ge s/2$ one may bound $r^{-\gamma}$ by a constant and use
\[
 \int_0^1u^{-1/2}\min(1,|x-x'|^2/u)\,du\le C|x-x'|,
 \qquad
 \int_0^1u^{-1/2}\min(1,h^2/u^2)\,du\le C\sqrt h.
\]
The extra interval of length $h$ contributes at most $C\sqrt h$.
For $r<s/2$ one has $u\ge1/8$ and $r^{-\gamma}$ is integrable.
These estimates and $b_s\le1/6$ give \eqref{e5.5}.

Refine each strip by dyadic grids of mesh comparable to $2^{-j}$.
The $L^l$ norm of the maximum of the increments along the $O(2^{2j})$ grid edges is bounded by $C_\gamma A_n l H_l^\gamma 2^{-j(1/4-2/l)}$.
Summation, continuity, the estimate at a corner and the deterministic heat bound show that
\[
 \left\|\sup_{[1/4,1]\times[n,n+1]} Y\right\|_{L^l}
 \le C_\gamma A_n(1+R)l^{2/q}.
\]
The sum of $A_n\sup_{x\in[n,n+1]} e^{-x^2}$ over all integers is finite.
This proves \eqref{e5.2}, and applying it also to $X$ with $R+1$ proves \eqref{e5.3}.
In particular, Markov's inequality with $l$ proportional to $B^{q/2}$, with a sufficiently small proportionality constant depending on $R$, gives
\begin{equation}\label{e5.6}
 \mathbb P\{S(Y)\ge B\}\le C_R\exp(-c_R B^{q/2}),\qquad B\ge1.
\end{equation}

Fix $h=1/4$, $t\in[1/2,1]$ and $B\ge1$. Write $\alpha_0=1-p$ and $b(x)=\tfrac12 B^{-\alpha_0}e^{-\alpha_0 x^2}$. For $0\le u\le B e^{x^2}$ we have
\[
 \sigma_\eta(u)^2\ge\tfrac12(u+\eta)^p-\eta^p
      \ge b(x)u-\eta^p.
\]
Choose $\chi\in C_c^\infty(\mathbb R)$, $0\le\chi\le1$, identically one on $J$ and supported in $J'=[-D-1,D+1]$. Let $V$ be the bounded nonnegative solution of
\[
 \partial_s V=\tfrac12\Delta V-\tfrac12 b V^2,\qquad V_0=\lambda\chi.
\]
Local iteration and $0\le V_s\le\lambda P_s\chi$ give existence up to $h$. The bound we need is uniform in $\lambda$. In fact,
\begin{equation}\label{e5.7}
 V_s(x)\le C_D B^{\alpha_0} s^{-1}
       \exp\{-\operatorname{dist}(x,J')^2/(4s)\},\qquad 0<s\le h .
\end{equation}
Calling the right side $F$ and writing $w=\operatorname{dist}(x,J')/\sqrt{s}$, the expression $s(\partial_s F-\tfrac12\Delta F+\tfrac12 b F^2)/F$ is $-3/4+w^2/8+\tfrac12 sb F$ outside $J'$ and $-1+\tfrac12 sb F$ in its interior.
Where $w^2\le6$, the factor $e^{-\alpha_0 x^2}$ has a positive lower bound depending only on $D$ for $s\le1$.
Thus both expressions are nonnegative for large $C_D$.
The one-sided spatial derivatives agree at each endpoint, so the inequality holds distributionally there as well.
Compare to $F(s+\delta,x)$ for $0<\delta<1-h$ small enough that $F(\delta,\cdot)\ge\lambda\chi$, and let $\delta\downarrow0$.

Let $\tau$ be the first time in $[t-h,t]$ at which $\sup_x e^{-x^2}Y_r(x)\ge B$, capped at $t$.
This supremum is continuous by the tempered path property.
Apply It\^o's formula to $\exp(-\langle Y_r,V_{t-r}\rangle)$ up to $\tau$, starting at $t-h$.
The drift before $\tau$ is
\[
 \tfrac12 e^{-\langle Y_r,V_{t-r}\rangle}
  \big\langle\sigma_\eta(Y_r)^2-bY_r,V_{t-r}^2\big\rangle
       \ge-\tfrac12\eta^p\|V_{t-r}\|_2^2.
\]
For fixed $\lambda,\eta$ the calculation follows by spatial cutoffs.
Indeed $V_s$ has uniformly bounded $L^1$ and $L^2$ norms, and $\partial_xV_s$ has uniformly bounded $L^1$ norm by the mild formula and $\|\partial_xp_s\|_1\le Cs^{-1/2}$.
The fixed-input pointwise moment bounds therefore remove the cutoff terms in $L^1$ and the stochastic cutoff in mean square.
Also $\int_0^h\|V_s\|_2^2\,ds\le h\lambda^2\|\chi\|_2^2$.
The stopped exponential is at most one, and $Y_t(J)\le\langle Y_t,\chi\rangle$.
Consequently, by Jensen's inequality and the heat mean,
\begin{align*}
 \mathbb E e^{-\lambda Y_t(J)}
 &\ge \exp\{-\langle P_{t-h}Y_0,V_h\rangle\}
        -\mathbb P\{S(Y)\ge B\}-C_D\eta^p\lambda^2\\
 &\ge e^{-C_{R,D} B^{\alpha_0}}
        -C_R e^{-c_R B^{q/2}}-C_D\eta^p\lambda^2.
\end{align*}
The last line uses \eqref{e5.7}, the heat bound with $b_{t-h}\le1/6$, and \eqref{e5.6}.
Since $q/2-\alpha_0=\gamma>0$, one fixed sufficiently large $B$ leaves a strictly positive difference between the first two terms.
\end{proof}

The same backward heat martingale will be used twice.
Here we compare the height at a point with the mass on a neighbouring interval.
In Section~\ref{s6} we compare heat averages at successive scales.

\begin{lemma}[Backward heat tests]\label{l5.2}
Let $X$ be an unforced regularized solution from bounded continuous nonnegative integrable data. For a compactly supported probability measure $\mu$ and $T>0$ put
\[
 F_s=\langle X_s,P_{T-s}\mu\rangle\quad(0\le s<T),\qquad
 F_T=\int X_T(y)\,\mu(dy).
\]
Then $F$ is a continuous nonnegative martingale and for almost every $s<T$,
\begin{equation}\label{e5.8}
 \frac{d[F]_s}{ds}
 =\int (P_{T-s}\mu)(y)^2\sigma_\eta(X_s(y))^2\,dy
 \le (2\pi(T-s))^{-1/2} F_s^{2\gamma}.
\end{equation}
For $0\le v<w\le T$, let $A=\int_v^w(2\pi(T-s))^{-1/2}\,ds$ and $\alpha=1-\gamma=q/2$. There is a constant $c>0$ depending only on $\gamma$ such that
\begin{equation}\label{e5.9}
 \PP\big(|F_w^\alpha-F_v^\alpha|>z\sqrt A\mid\F_v\big)
     \le 3e^{-cz^2},\qquad z>0 .
\end{equation}
These bounds apply also after conditioning on the starting profile at a deterministic restart.
\end{lemma}

\begin{proof}
The mild equation gives $F_s-F_0$ as the white noise integral through $s$ with integrand $(P_{T-r}\mu)(y)\sigma_\eta(X_r(y))$.
Stochastic Fubini and the isometry apply up to $T$ since the pointwise second moments are bounded for fixed input and regularization, $\int_0^T\|p_{T-r}\|_2^2\,dr<\infty$ and $\mu$ is a probability measure.
Continuity at $T$ also follows from the tempered path property and compact support of $\mu$.
For \eqref{e5.8}, use $\|P_{T-s}\mu\|_\infty\le(2\pi(T-s))^{-1/2}$ and Jensen's inequality for the concave power $2\gamma$ against the probability density $P_{T-s}\mu$.

For $b>0$, It\^o's formula for $(F+b)^\alpha$ on $[v,w]$ gives a nonpositive drift and a martingale with bracket at most $\alpha^2 A$, by \eqref{e5.8}.
The conditional exponential inequality followed by $b\downarrow0$ bounds the upper tail.
For the lower tail put $x=F_v$. We need only consider $x^\alpha\ge z\sqrt A>0$.
Since $r^\alpha\ge r$ on $[0,1]$, a drop of $z\sqrt A$ in $F^\alpha$ requires a drop of at least $z\sqrt A\,x^\gamma$ in $F$.
A rise from $x$ to $2x$ is at least as large.
Stop $F$ when it reaches $2x$. Its bracket increment is at most $(2x)^{2\gamma} A$, so the two-sided exponential inequality gives the remaining bound in \eqref{e5.9}.
\end{proof}

If one endpoint value is at most $b>0$ and the other at least $2b$, then $|F_w^\alpha-F_v^\alpha|\ge(2^\alpha-1)b^\alpha$.
For $w-v\le u$ we have $A\le C\sqrt u$, so \eqref{e5.9} with half this threshold gives
\begin{align}
 \PP\{F_v\le b,\ F_w\ge2b\}&\le C\exp(-c b^q/\sqrt u),\label{e5.10}\\
 \PP\{F_v\ge2b,\ F_w\le b\}&\le C\exp(-c b^q/\sqrt u).\label{e5.11}
\end{align}

\begin{lemma}[Peaks on an interval of small mass]\label{l5.3}
Let $X$ be as in \eqref{e5.3}. For every fixed $B>0$ there are constants $C_B,c_B>0$, depending only on $B,\gamma,b_0,R$, such that for $J=[-d,d]$, $1\le d\le2$, $1/2\le t\le1$, $\lambda\ge1$ and $\eta>0$,
\begin{equation}\label{e5.12}
 \PP\{X_t(J)\le2/\lambda,\ \sup_{x\in J}X_t(x)\ge B\}
    \le C_B e^{-c_B\lambda}.
\end{equation}
\end{lemma}

\begin{proof}
Fix $x\in J$ and put $r=2K/(\lambda B)$, with $K$ a constant to be chosen.
We take $\lambda$ large enough that $r^2<1/16$.
We will show that a peak of height $B$ typically puts mass of order $Br$ in $J$, even at an endpoint.
To rule out a contribution from far outside $J$, we compare two Gaussian averages at time $t-r^2$.

Let $u_j=2^jr^2$, $H_j=4^j B$ and $n=\min\{j:u_j\ge1/16\}$, so $u_n<1/8$. Set
\[
 N_j=P_{u_j}X_{t-u_j}(x),\qquad L_j=P_{2u_j}X_{t-u_j}(x).
\]
On $B/2\le X_t(x)\le 2B$, outside a set of probability at most $C_B e^{-c_B/r}$, we claim that
\begin{equation}\label{e5.13}
 N_0\ge B/4,\qquad L_0\le C_0 B
\end{equation}
for a fixed large $C_0$. Apply \eqref{e5.10} and \eqref{e5.11} with terminal measure $\delta_x$ at $t$ to obtain $N_0\ge B/4$ and $N_j\le4H_j$ for $0\le j\le n$.
For $j<n$ apply \eqref{e5.10} with terminal measure $\delta_x$ at $t+u_j$, between $t-2u_j$ and $t-u_j$. This gives
\[
 L_j>C_0 H_j\quad\Longrightarrow\quad
 P_{3u_j}X_{t-2u_j}(x)> C_0 H_j/2 .
\]
The total probability of exceptions in these tests is bounded by $C\sum_{j\ge0}\exp(-c H_j^q/\sqrt{u_j})\le C_B e^{-c_B/r}$ for $C_0\ge1$.

Since $p_{3u}\le C p_{2u}^{1/3}p_{4u}^{2/3}$, H\"older's inequality bounds the last heat average by $C N_{j+1}^{1/3}L_{j+1}^{2/3}$.
Choose $C_0/2>4C\,4^{1/3}C_0^{2/3}$.
Then $L_j>C_0 H_j$ forces $L_{j+1}>C_0 H_{j+1}$.
But $L_n\le C S(X)$ by Gaussian integration, since $2u_n<1/4$ and $|x|\le2$.
Now $4^n\ge16^{-2}r^{-4}$ and \eqref{e5.6} with $R+1$ give
\[
 \PP(L_n>C_0 H_n)\le C_B e^{-c_B r^{-2q}}\le C_B e^{-c_B/r},
\]
proving \eqref{e5.13}.

Choose $E$ so that $\sqrt2 C_0 e^{-E^2/4}\le1/8$.
On \eqref{e5.13}, comparison with the kernel of $L_0$ shows that $|y-x|>Er$ contributes at most $B/8$ to $N_0$.
Take $\mu$ uniform on a one-sided interval of length $r$ in $J$ with endpoint $x$. For $|y-x|\le Er$,
\[
 (P_{r^2}\mu)(y)\ge e^{-E-1/2}p_{r^2}(x-y).
\]
The test with this $\mu$ and terminal time $t$ therefore satisfies $F_{t-r^2}\ge c_0 B$, where $c_0=e^{-E-1/2}/8$.
On $X_t(J)\le2/\lambda$ we have $F_t\le B/K$.
Fix $K\ge2/c_0$. By \eqref{e5.11} and the preceding exceptional probability bound,
\[
 \sup_{x\in J}\PP\{X_t(J)\le2/\lambda,\ B/2\le X_t(x)\le2B\}
 \le C_B e^{-c_B\lambda}.
\]

Subdivide $J$ into $\lceil4\lambda^6\rceil$ equal intervals.
On each the $L^l$ norm of the oscillation of $X_t$ is at most $C_R l^{2/q}\lambda^{-3}$ for $l\ge16$.
Indeed, on an interval of length $d'\le\lambda^{-6}$, \eqref{e5.5} bounds the norm of the largest dyadic edge increment of the stochastic convolution at level $j$ by $C_R l^{2/q}\sqrt{d'}\,2^{-j(1/2-1/l)}$.
Sum in $j$ and use $|\partial_xP_tX_0|\le C_R$ on $[-2,2]$.
With $l=\lceil\lambda\rceil$ the oscillation bound tends to zero since $2/q-3<0$.
Markov's inequality and a union bound give probability at most $C_B e^{-c_B\lambda}$ that any oscillation exceeds $B/2$.
On the event in \eqref{e5.12}, the minimum is at most $1/(d\lambda)<B$ for large $\lambda$, so continuity gives a point with value $B$.
Outside the oscillation exception some grid point has value in $[B/2,2B]$.
Summing the pointwise bound over the grid and increasing $C_B$ for bounded $\lambda$ proves the result.
\end{proof}

\subsection{A comparison of two marginal expectations}\label{s5.2}
Let $X,Y$ be the unforced regularized solutions driven by the same white noise, started from nonnegative bounded continuous integrable functions $X_0\ge Y_0$. Set
\[
 Z=X-Y,\quad M_t=\int Z_t,\quad z=M_0>0,\quad
 A_t=M_t/z,\quad g=\sigma_\eta(X)-\sigma_\eta(Y).
\]
By comparison and \eqref{e2.5}, $A$ is a nonnegative square-integrable martingale on $[0,1]$.
Let $d\mathbb Q=A_1\,d\mathbb P$ and let $\rho_t=Z_t/M_t$ on $\{M_t>0\}$.
Set $\rho_t=0$ at zero mass. For $I_r=[-r,r]$ put $m_t(r)=\rho_t(I_r)$.
For the estimates on one scale assume
\begin{equation}\label{e5.14}
 0<z\le1,\quad \int y^2 Z_0(y)\,dy\le Rz,\qquad
 \int e^{-b_0y^2}Y_0(y)\,dy\le R,\qquad 0<b_0<1/8,\quad R\ge1 .
\end{equation}

\begin{lemma}[Mass of the difference on a low-mass interval]\label{l5.4}
For every $b_{\min}\in(0,1)$ and all sufficiently small $\eta>0$ depending only on $b_{\min},\gamma,b_0,R$, one has
\begin{equation}\label{e5.15}
 \mathbb E_{\mathbb Q}\left[m_t(r)\mathbf1_{\{Y_t(I_r)\le b\}}\right]
 \ge c b,\qquad b_{\min}\le b\le1,\quad
 1/2\le t\le1,\quad 1\le r\le2,
\end{equation}
where $c>0$ depends only on $\gamma,b_0,R$.
\end{lemma}
\begin{proof}
Use Lemma~\ref{l5.1} with $D=2$ and $\lambda=C_0/b_{\min}$.
First take $C_0$ large and then $\eta$ small.
Since $Y_t(I_r)\le Y_t(I_2)$ and $e^{-\lambda u}\le\mathbf1_{\{u\le b/2\}}+e^{-C_0/2}$,
\begin{equation}\label{e5.16}
 \mathbb P(Y_t(I_r)\le b/2)\ge c_0>0
\end{equation}
uniformly in the indicated parameters.

To exploit \eqref{e5.16}, we first compute the difference of two marginal expectations in a coupling for which the extra mass has an independent driving noise.
On a product extension, keep $Y$ driven by $W$ and take an independent white noise $W'$.
With $v(y)=\sigma_\eta(y)^2$, introduce, for $d>0$,
\[
 c_d(y,u)=\sqrt{v(y+u_+)-v(y)+d}-\sqrt d,\qquad y\ge0.
\]
We only need an increment bound on $v$, which need not be concave near zero.
Its derivative on the positive half-line is $2\gamma\sigma_\eta(y)(y+\eta)^{\gamma-1}\le p(y+\eta)^{p-1}$.
It is bounded at fixed $\eta$, and integration gives $0\le v(y+u)-v(y)\le u^p$ for $u\ge0$.
Thus $c_d$ is uniformly Lipschitz in $u$ for fixed $\eta,d$, vanishes at zero, and $c_d(y,u)^2\le u_+^p$.
Let $D$ start from $Z_0$ with heat drift and noise $c_d(Y,D)\,dW'$.
It is nonnegative. Conditional on the entire first noise the field $Y$ is fixed, and this is the Lipschitz equation with a deterministic time-space dependent coefficient.
The conditional assertion follows also by carrying out Picard iteration on the product space.
In the original product filtration both fields are adapted.

Write $\mathbb E'$ for this conditional expectation.
For fixed $t,r$ the nonnegative martingale $S_s=\langle D_s,P_{t-s}\mathbf1_{I_r}\rangle$, $0\le s\le t$, satisfies $c_R z\le S_0\le z$, using $Z_0([-\sqrt{2R},\sqrt{2R}])\ge z/2$ and the heat kernel lower bound.
The backward heat formula for this test follows by approximation of the indicator using the conditional spatial second moment estimate.
In particular the stochastic integrands converge in mean square by domination by $C_{\eta,d}D_s(y)^2$ for their squared error.
The bracket rate is bounded by $4^{1-p}S_s^p$ by Jensen, since the test is at most one and has integral at most four.
It\^o's formula at exponent $3-p$ gives
\[
 \mathbb E' S_t^{3-p}\le S_0^{3-p}+C\int_0^t\mathbb E' S_s\,ds
       \le C z .
\]
One may stop at levels tending to infinity and use Fatou.
The martingale is square integrable at fixed regularization by the spatial estimate.
Choose a fixed $L\ge1$ so large that $\mathbb E'[S_t\mathbf1_{\{S_t>L\}}]\le c_R z/2$.
On $0\le S_t\le L$, $\min(S_t,b/2)\ge b S_t/(2L)$, hence $\mathbb E'\min(S_t,b/2)\ge c' b z$.

We verify the upper marginal as $d\downarrow0$.
The sum $\widetilde X=Y+D$ is driven by a white noise $\widetilde W$ with amplitude $H=(\sigma_\eta(Y)^2+c_d(Y,D)^2)^{1/2}$.
Indeed integrate the predictable unit vector $(\sigma_\eta(Y),c_d(Y,D))/H$ against $(W,W')$, using $(1,0)$ when $H=0$.
For tests $\phi_1,\phi_2$ the bracket of the two integrated coordinates is $t\langle\phi_1,\phi_2\rangle$ because the squared weights sum to one.
These deterministic brackets give white noise by L\'evy's characterization.
Put $a_0=v(Y+D)-v(Y)$. The bound
\[
 0\le \sqrt{a_0}-(\sqrt{a_0+d}-\sqrt d)\le\sqrt d
\]
and the Lipschitz property of the Euclidean norm show that $|H-\sigma_\eta(\widetilde X)|\le\sqrt d$.
The unforced regularized solution $\bar X$ from $X_0$ driven by $\widetilde W$ satisfies
\[
 \sup_{s\le1,x}\mathbb E|\bar X_s(x)-\widetilde X_s(x)|^2
 \le C_\eta d .
\]
This follows from the isometry and iteration of the kernel $C_\eta s^{-1/2}$.
At fixed $\eta$, $\bar X$ has the law of $X$ by the Lipschitz construction.
On $I_r$ the expected absolute mass error is at most $4\sqrt{C_\eta d}$.
We send $d$ to zero at fixed $\eta$ and $z$.
Thus for $F(u)=(b-u)_+$, conditioning as above and then letting $d\downarrow0$ gives
\[
 \mathbb E\big[F(Y_t(I_r))-F(X_t(I_r))\big]
 \ge c' b z\,\mathbb P(Y_t(I_r)\le b/2)\ge c b z .
\]
Here $F(Y_t(I_r))-F(Y_t(I_r)+S_t)$ is nonnegative and dominates $\min(S_t,b/2)$ on $\{Y_t(I_r)\le b/2\}$.
Returning to the original coupling is legitimate because the left side depends only on the marginals.
For the ordered pair driven by the same noise the difference inside the expectation is at most $Z_t(I_r)\mathbf1_{\{Y_t(I_r)\le b\}}$.

At $M_t=0$ the nonnegative difference is identically zero. Using the density at time $t$ therefore gives, for every $E\in\mathcal F_t$,
\[
 \E_{\mathbb Q}[m_t(r)\ind_E]=z^{-1}\E_{\mathbb P}[Z_t(I_r)\ind_E].
\]
This proves \eqref{e5.15}.
\end{proof}

\subsection{Stopping the change of measure}\label{s5.3}
We record the change of measure for later use, including in Section~\ref{s8}.
It requires only \eqref{e2.5} for the unforced ordered pair and $z>0$.
Under $\PP$ the continuous nonnegative martingale $M$ is absorbed at zero.
Since $\Q(M_1=0)=0$, its minimum on $[0,1]$ is strictly positive under $\Q$.
Thus $\E_{\PP}\int_0^1\|g_s\|_2^2\,ds<\infty$ implies $\int_0^1\|g_s/M_s\|_2^2\,ds<\infty$ almost surely under $\Q$.

For each noise coordinate $B_l=W(e_l)$, the predictable covariation with the density $A$ has differential $z^{-1}\langle g_s,e_l\rangle\,ds$.
Its total variation is integrable under $\PP$ by Cauchy--Schwarz.
Lenglart's change of measure theorem \cite[Theorem~2 and Proposition~2]{Lenglart}, valid under absolute continuity $\Q\ll\PP$, gives continuous $\Q$-local martingales
\[
 B_l^\Q(t)=B_l(t)-\int_0^t\langle g_s/M_s,e_l\rangle\,ds,\qquad
 [B_l^\Q,B_j^\Q]_t=\delta_{lj}t .
\]
Indeed one may first stop when $M$ falls to $1/m$ or $\int_0^\cdot\|g_s/M_s\|_2^2\,ds$ reaches $m$.
The product rule cancels the covariation against the drift multiplied by $A$, and the stops exhaust $[0,1]$ under $\Q$.
L\'evy's characterization on each finite set of coordinates proves that $W^\Q=W-(g/M)\,dt\,dx$ is white noise.
The noise decomposition extends from simple predictable integrands to those of almost surely finite space--time $L^2$ norm under $\PP$.
Indeed approximation in this norm in $\PP$-probability also holds in $\Q$-probability.
The stochastic integrals converge by localization of their brackets and the drift integrals by Cauchy--Schwarz.

Fix $K\ge2$ and set $B_K=\mathbb E_{\mathbb P}[A_1\min(K,\log_+ A_1)]$, with the product zero at zero.
Suppose $B_K\le B<\infty$. The truncation provides an entropy bound up to a level that the density is unlikely to reach under $\Q$.
For $\tau=\inf\{t\in[0,1]:A_t\ge e^{K/2}\}$ with $\inf\varnothing=\infty$, put $A^*_t=A_{t\wedge\tau}$.
The convex function equal to $v\log v$ through $e^K$ and to its tangent thereafter is bounded above by $v\min(K,\log_+v)+v$.
Conditional Jensen at $t\wedge\tau$ gives
\begin{equation}\label{e5.17}
 \mathbb E_{\mathbb P} A^*_t\log A^*_t\le 1+B,\qquad
 \mathbb Q(\tau\le1)\le 2(B+1+1/e)/K.
\end{equation}
The second bound uses $\mathbb Q(\tau\le1)=\E_{\mathbb P}[A^*_1\ind_{\{\tau\le1\}}]$, $\log A^*_1=K/2$ on this event, the first bound at $t=1$ and $v\log v\ge-1/e$ on the complement of the stopping event.

Write $u_s=g_s/M_s$ at positive mass and $u_s=0$ otherwise.
Apply It\^o's formula under $\PP$ to $(A^*_t+b)\log(A^*_t+b)$, then let $b\downarrow0$.
Use bounded convergence for the entropy and monotone convergence for the bracket.
The limiting bracket integrand before the stop is $A_s\|u_s\|_2^2$, since $g_s=0$ when $M_s=0$.
Changing measure at each time gives
\begin{equation}\label{e5.18}
 \tfrac12\E_{\Q}\int_0^1\ind_{\{s<\tau\}}\|u_s\|_2^2\,ds
 =\E_{\PP} A^*_1\log A^*_1\le 1+B .
\end{equation}

\subsection{An entropy estimate for intervals}

The total energy in \eqref{e5.18} does not distinguish intervals carrying very little of the difference.
We need to divide the energy on $I_r$ by the fraction $m_t(r)$ of the difference it carries, with a small cutoff $\delta$.
Averaging the entropy of $m_t(r)$ over $r$ introduces a derivative with respect to the radius.
The spatial increments of $\rho_t$ control this derivative and keep the cost logarithmic in $1/\delta$.

\begin{lemma}[Interval entropy]\label{l5.5}
Under \eqref{e5.18}, for $0<\delta\le1$,
\begin{equation}\label{e5.19}
 \int_{1/2}^1\!\int_1^2
 \mathbb E_{\mathbb Q}\left[
   \mathbf 1_{\{t<\tau\}}
   \frac{\int_{I_r} u_t(y)^2\,dy}{m_t(r)+\delta}
 \right]dr\,dt
 \le C(1+B)\log(e/\delta).
\end{equation}
The constant is independent of the initial profiles, the regularization, $K$, and $\delta$.
\end{lemma}

\begin{proof}
For this proof only, continue $\rho_t$ after $\tau$ by $P_{t-\tau}\rho_\tau$ and put $m_t(r)=\rho_t(I_r)$ for the continued density.
This leaves \eqref{e5.19} unchanged.
Under $\Q$ the density is continuous in $L^1$ by joint continuity, positivity of $M$ and Scheff\'e's lemma through the stop, and by strong continuity of the heat semigroup afterwards.

For $m_f=\langle\rho_t,f\rangle$, the correction in It\^o's quotient rule before the stop is $m_f\|u_t\|_2^2-\int f u_t^2$.
The shift from $W$ to $W^\Q$ adds its negative, so for $f\in C_c^\infty(\R)$,
\begin{equation}\label{e5.20}
 d\langle\rho_t,f\rangle
 =\tfrac12\langle\rho_t,f''\rangle\,dt+
 \mathbf 1_{\{t<\tau\}}\int_{\mathbb R}
 (f(y)-\langle\rho_t,f\rangle)u_t(y)\,W^{\mathbb Q}(dt,dy).
\end{equation}
We localize away from $M=0$ as in Section~\ref{s5.3} and use the heat equation after the stop.
In stochastic integrals we use the predictable indicator of $t\le\tau$, which agrees with the displayed indicator off the graph of $\tau$.
Bounded $C^2$ tests with bounded derivatives follow by smooth spatial cutoffs, the unit mass of $\rho_t$, and \eqref{e5.18}.

\paragraph{Spatial increments.}
Apply \eqref{e5.20} to $f(y)=e^{-i\xi y}$, using real and imaginary parts. With $a_s=\mathbf 1_{\{s<\tau\}}\|u_s\|_2^2$, the mild form and the isometry give
\[
 \mathbb E_{\mathbb Q}|\widehat\rho_t(\xi)|^2
 \le e^{-t\xi^2}+4\int_0^t e^{-(t-s)\xi^2}
                 \mathbb E_{\mathbb Q}a_s\,ds.
\]
Integrating in time yields
\[
 \int_0^1\mathbb E_{\mathbb Q}|\widehat\rho_t(\xi)|^2\,dt
       \le C(1+B)(1+\xi^2)^{-1}.
\]
In particular Plancherel's theorem and $|e^{i\xi h}-1|^2\le\min\{4,\xi^2 h^2\}$ imply, for $0<|h|\le1$,
\begin{equation}\label{e5.21}
 \mathbb E_{\mathbb Q}\int_0^1
   \|\rho_t(\cdot+h)-\rho_t\|_2^2\,dt\le C(1+B)|h|.
\end{equation}
Also $\mathbb E_{\mathbb Q}\int_0^1\|\rho_t\|_{H^{2/5}}^2\,dt \le C(1+B)$.
The one-dimensional embedding $H^{2/5}\subset L^8$ and interpolation with $\|\rho_t\|_1=1$ show that
\begin{equation}\label{e5.22}
 \mathbb E_{\mathbb Q}\int_0^1
 (\|\rho_t\|_2^2+\|\rho_t\|_{5/2}^{5/2})\,dt\le C(1+B),
 \qquad \|\rho_t\|_{5/2}^{5/2}\le\|\rho_t\|_8^{12/7}.
\end{equation}

\paragraph{The derivative with respect to the radius.}
We claim
\begin{equation}\label{e5.23}
 \mathbb E_{\mathbb Q}\int_0^1\!\int_{1/2}^{5/2}
     \frac{(\partial_r m_t(r))^2}{m_t(r)+\delta}\,dr\,dt
       \le C(1+B)\log(e/\delta).
\end{equation}
Fix $t$, suppress it from the notation, and use $m'(r)=\rho(r)+\rho(-r)$ almost everywhere.
By reflection and the inequality $(a+b)^2\le2(a^2+b^2)$ it suffices to treat $l^2/(m+\delta)$ with $l=\rho(r)$.
Where $l\le1$, this is bounded by $m'/(m+\delta)$, whose integral is at most $\log((1+\delta)/\delta)$.
Where $l>\delta^{-2}$ it is bounded by $l^{5/2}$.
Where $m+\delta\ge1/16$ it is at most $16l^2$.
These contributions satisfy the claim by \eqref{e5.22}.

On the remaining set, $1<l\le\delta^{-2}$ and $h=4(m+\delta)/l$ satisfies $4\delta^3\le h\le1/4$.
Since $[r-h,r-h/2]\subset I_r$, the average of $\rho(r-u)$ over $h/2\le u\le h$ is at most $2m/h\le l/2$. Hence
\[
 \int_{h/2}^h\frac{|\rho(r)-\rho(r-u)|^2}{u^2}\,du
   \ge \frac{l^2}{8h}
   =\frac{l^3}{32(m+\delta)}
   \ge \frac{l^2}{32(m+\delta)}.
\]
Enlarge this integration range to $[2\delta^3,1/4]$ whenever the remaining set is nonempty.
Integrating in $r,t$ and taking expectations, \eqref{e5.21} bounds the contribution by $C(1+B)\int_{2\delta^3}^{1/4}du/u$.
This proves \eqref{e5.23}.

\paragraph{Entropy of the interval mass.}
As a distribution in $r>0$, \eqref{e5.20} implies
\[
 dm_t(r)=\tfrac12\partial_r^2 m_t(r)\,dt+
           \int_{\mathbb R}D_t(r,y)\,W^{\mathbb Q}(dt,dy),
 \qquad
 D_t(r,y)=\mathbf 1_{\{t<\tau\}}
  (\mathbf 1_{I_r}(y)-m_t(r))u_t(y).
\]
Indeed, for $v\in C_c^\infty((0,\infty))$ the corresponding spatial test is $f(y)=\int_{|y|}^\infty v(r)\,dr$, which is constant near zero.
It satisfies $f''(y)=\int_{|y|}^\infty v''(r)\,dr$.
Stochastic Fubini follows from \eqref{e5.18}.
Choose $0\le\zeta\le1$ smooth with compact support in $(1/2,5/2)$ and equal to one on $[1,2]$.
Put $F(v)=(v+\delta)\log(v+\delta)$ for $0\le v\le1$.
Applying It\^o's formula and integrating by parts in $r$ yields
\begin{align*}
 &\mathbb E_{\mathbb Q}\int_{1/2}^1\!\int
       \zeta\,\frac{\|D_t(r,\cdot)\|_2^2}{m_t(r)+\delta}\,dr\,dt\\
 &=2\mathbb E_{\mathbb Q}\int\zeta
       [F(m_1)-F(m_{1/2})]\,dr
   -\mathbb E_{\mathbb Q}\int_{1/2}^1\!\int\zeta'' F(m_t)\,dr\,dt
   +\mathbb E_{\mathbb Q}\int_{1/2}^1\!\int
          \zeta\,\frac{(\partial_r m_t)^2}{m_t+\delta}\,dr\,dt .
\end{align*}
To justify the calculation, convolve the distributional equation in $r$ with a smooth nonnegative compactly supported approximate identity on a neighbourhood of the support of $\zeta$.
Denote the convolutions by $m^\epsilon$ and $D^\epsilon$.
Choose a bounded open interval $J$ containing $\operatorname{supp}\zeta$ with $\overline J\subset(0,\infty)$.
Since $\partial_r m_t(r)=\rho_t(r)+\rho_t(-r)$ almost everywhere,
\[
 \int_J |\partial_r m_t(r)|^2\,dr\le 2\|\rho_t\|_2^2,\qquad
 \int_J\|D_t(r,\cdot)\|_2^2\,dr\le |J|a_t .
\]
Both right sides are integrable in time and expectation by \eqref{e5.22} and \eqref{e5.18}.
For small $\epsilon$, $0\le m^\epsilon\le1$ on $\operatorname{supp}\zeta$.
The bound on $F'$ at fixed $\delta$ and the second estimate justify stochastic Fubini and give a martingale of mean zero after integration in $r$.
On $\operatorname{supp}\zeta$, $\partial_r m^\epsilon$ and $D^\epsilon$ converge in $L^2$ with respect to $d\Q\,dt\,dr$ and $d\Q\,dt\,dr\,dy$, respectively.
Their squares converge in $L^1$.
Since $m_t^\epsilon(r)\to m_t(r)$ by continuity in $r$, we can now use dominated convergence against the limiting squares, with $F''\le1/\delta$.
Bounded convergence applies to the endpoint terms and the term involving $\zeta''$.

The right side is bounded by $C(1+B)\log(e/\delta)$ by \eqref{e5.23} and uniform boundedness of $F$.
On $m_t(r)\le1/2$, $\|D_t(r,\cdot)\|_2^2$ dominates $\tfrac14\mathbf 1_{\{t<\tau\}}\int_{I_r}u_t^2$.
On $m_t(r)>1/2$ the desired integrand is bounded by twice $a_t$.
Now \eqref{e5.18} proves \eqref{e5.19}.
\end{proof}

\subsection{Arbitrarily large gain on one scale}

The key inequality here is $q-1=1-2\gamma>0$.
On intervals where the upper solution stays below a fixed height $H$, the secant estimate in \eqref{e5.26} gives a factor $H^{q-1}$ in front of the entropy bound.
We can therefore make its coefficient small before choosing the number of mass levels.
At $\gamma=1/2$ this factor is one, which is why we use a different estimate in Section~\ref{s8}.

\begin{proposition}[Logarithmic gain on one scale]\label{p5.6}
Under \eqref{e5.14}, for each $L>0$ there exist $K\ge2$, $z_*>0$ and $\eta_*>0$ depending only on $L,\gamma,b_0,R$ such that for $0<z\le z_*$ and $0<\eta\le\eta_*$,
\begin{equation}\label{e5.24}
 \mathbb E_{\mathbb Q}\min\{K,\log A_1\}\ge L .
\end{equation}
\end{proposition}

\begin{proof}
It suffices to rule out $B_K\le B:=L+1$ for the constants we choose, since $\mathbb E_{\mathbb Q}\min(K,\log A_1) =B_K-\mathbb E_{\mathbb P}[A_1(-\log A_1)_+]\ge B_K-1/e$.
Take $b_j=2^{-j}$ for $1\le j\le n$, with $n$ to be fixed, and $\delta=b_n$. We shall require
\[
 0<\eta\le\min(\delta,H),\qquad z e^{K/2}\le\delta ,
\]
where $0<H<1$ is a height to be chosen first.
We also impose the restriction of Lemma~\ref{l5.4} with $b_{\min}=\delta$.
We use the ratio $m_t(r)=Z_t(I_r)/M_t$ and the stopping time $\tau$ of Section~\ref{s5.3}.

For $1/2\le t\le1$, $1\le r\le2$ let
\[
 D_j=\{t<\tau,\ Y_t(I_r)\le b_j,\ \sup_{I_r} X_t<H\}.
\]
Before $\tau$, $M_t\le z e^{K/2}\le\delta$.
Thus $Y_t(I_r)\le b_j$ implies $X_t(I_r)\le2b_j$ there.
The contribution lost to high peaks will be bounded independently of $n$. Indeed, set
\[
 V=\sum_{j=1}^n b_j^{-1}
 \mathbf1_{\{ X_t(I_r)\le2b_j,\ \sup_{I_r} X_t\ge H\}} .
\]
For every outcome the sum is at most twice its largest nonzero summand, with the empty sum taken as zero.
Applying Lemma~\ref{l5.3} with $B=H$ and $\lambda=b_j^{-1}$, and summing over $b_j^{-1}>u/2$, gives $\mathbb P\{V>u\}\le C_H e^{-c_Hu}$ for $u\ge1$.
Thus $\mathbb E_{\mathbb P} e^{c_H V/2}\le C'_H$.
By \eqref{e5.17} and the entropy inequality for the probability density $A^*_t$,
\[
 \mathbb E_{\mathbb Q}[\mathbf1_{\{t<\tau\}} V]
 \le \mathbb E_{\mathbb P}[A^*_t V]
 \le C_H(1+B).
\]
The first inequality uses $A_t=A^*_t$ before stopping. The second follows by Jensen under the density $A^*_t$, applied to $\exp(c_H V/2)/A^*_t$.

Since $0\le m_t(r)\le1$, \eqref{e5.15} gives
\begin{align}
 \sum_{j=1}^n b_j^{-1}\mathbb E_{\mathbb Q}
  [\mathbf1_{D_j}(m_t(r)-\delta)_+]
 &\ge c n-\frac{2}{\delta}\mathbb Q(\tau\le1)-2-C_H(1+B).
 \label{e5.25}
\end{align}
Indeed, to apply \eqref{e5.15} discard $t\ge\tau$, then discard peaks of height at least $H$ and subtract $\delta$ on each remaining event.
The first and last losses use $\sum_{j=1}^n b_j^{-1}\le2/\delta$.

For the upper bound, the lower secant inequality gives $u_t\ge\gamma (X_t+\eta)^{\gamma-1}\rho_t$ before stopping. Hence
\[
 m_t(r)^2\le \gamma^{-2}
       \int_{I_r}u_t^2\,dy\int_{I_r}(X_t+\eta)^q\,dy .
\]
On $D_j$ the last integral is at most $(2H)^{q-1}(2b_j+4\eta)\le 6(2H)^{q-1}b_j$.
Using $(m-\delta)_+\le m^2/(m+\delta)$, and taking the largest index for which $D_j$ holds, gives the pathwise inequality
\begin{equation}\label{e5.26}
 \sum_{j=1}^n b_j^{-1}\mathbf1_{D_j}(m_t(r)-\delta)_+
 \le C_\gamma H^{q-1}\mathbf1_{\{t<\tau\}}
                 \frac{\int_{I_r}u_t^2\,dy}{m_t(r)+\delta}.
\end{equation}
Indeed the sum on the left is at most twice its largest term. This leaves the integrand of \eqref{e5.19} without an extra factor of $n$.

Integrate \eqref{e5.25} and the expectation of \eqref{e5.26} over the indicated $t,r$ rectangle. Using \eqref{e5.19} and \eqref{e5.17} we obtain
\[
 \tfrac12 c n\le C_\gamma (1+B) H^{q-1}(1+n)
   +C_H(1+B)+1+\frac{2(B+1+1/e)}{K\delta}.
\]
First fix $H$ so small that the coefficient of $n$ on the right is less than $c/8$.
This uses $q>1$. Next choose $n$ large enough for the remaining terms independent of $K$ to be less than $cn/8$ after removal of the term linear in $n$.
Then choose $K$ large enough that the last term is at most $cn/8$.
Finally impose the restrictions on $z,\eta$ at the start of the proof.
They give positive thresholds independent of the profiles.
The displayed inequality is now impossible, proving \eqref{e5.24}.
\end{proof}

\begin{remark}
With $n$ mass levels the entropy bound in \eqref{e5.19} costs $\log(e/\delta)=1+n\log2$.
Once $H$ is fixed, the loss from peaks is bounded independently of $n$.
The constants in \eqref{e5.12} may therefore depend on $H$, provided that estimate holds at arbitrarily small fixed heights.
\end{remark}

\subsection{From one scale to a time interval}\label{s5.6}

To iterate Proposition~\ref{p5.6} we adapt the argument of Li and Sun \cite[Section~4]{LS}.
When $\gamma<1/2$ the extra drift of the lower solution under $\Q$ may be large near zero.
We shall control this drift on any sequence of scales along which the desired lower bound on the mass fails.

Keep \eqref{e5.1} and write
\[
 \nu_\gamma=\frac{1-p}{2-p}\in(0,1/2),\qquad
 h_j=2^{-j},\quad \varepsilon=h_N,\qquad
 B_j^b(v,x)=h_j^{-a}\int_{\R}e^{-b(y-x)^2/h_j}v(y)\,dy.
\]
In particular $a=1-\nu_\gamma/2<1$ and $aq=1+(1-p)/2$.

\subsubsection{The change of measure for an ordered pair}
Consider again the unforced ordered pair of Section~\ref{s5.2} with $M_0>0$, now without the restrictions in \eqref{e5.14}.
Put $u_s=g_s/M_s$ at positive mass and zero otherwise.
Substitution of $W=W^\Q+u\,ds\,dy$ from Section~\ref{s5.3} in the equations for $Y$ and $M$ gives, under $\Q$,
\begin{align}
 dY&=\tfrac12\Delta Y\,ds+\sigma_\eta(Y)W^{\mathbb Q}(ds,dy)
                       +\sigma_\eta(Y)u\,ds,\label{e5.27}\\
 \log(M_t/M_s)&=L_t-L_s+\tfrac12([L]_t-[L]_s),\qquad
 L_t=\int_0^t\!\int u_v(y)W^{\mathbb Q}(dv,dy).\label{e5.28}
\end{align}
Also, for $0\le s\le t\le1$ and every nonnegative Borel $\phi$,
\begin{equation}\label{e5.29}
 \mathbb E_{\mathbb Q}[\langle\rho_t,\phi\rangle\mid\mathcal F_s]
 =\langle\rho_s,P_{t-s}\phi\rangle .
\end{equation}
Indeed the density $M_t/M_s$ cancels the denominator of $\rho_t$, and the conditional first moment of the unforced difference is the heat evolution of $Z_s$.
Truncation proves the assertion for unbounded tests.
The identities \eqref{e5.27}--\eqref{e5.29} hold at fixed regularization for every $0<\gamma<1$.

\subsubsection{Accumulating the logarithmic increments}

The next argument also applies above the square root.
A step from $t_j=h_j-\varepsilon$ to $t_{j-1}$ takes time $h_j$.
Thus the indices decrease as time increases.
Let $M$ be any continuous nonnegative $\PP$-martingale with deterministic $M_0>0$, and put $d\Q=(M_1/M_0)\,d\PP$.
For this lemma allow $0<a\le9/8$ and fix $\kappa>0$, $K\ge2$. Under $\Q$ define
\[
 \Gamma_j=\log(M_{t_j}/h_j^a),\qquad
 \Lambda_j=\min\{K,\log(M_{t_{j-1}}/M_{t_j})\},\qquad
 \mu_j=\E_\Q[\Lambda_j\mid\F_{t_j}],
\]
where $\Gamma_j$ is defined for $0\le j\le N$ and $\Lambda_j,\mu_j$ for $1\le j\le N$.
The lemma says that a drop below a power of $\varepsilon+s$ requires many steps with small expected gain while the normalized mass is small.

\begin{lemma}[Accumulation of logarithmic increments]\label{l5.8}
Suppose $M_0\ge c_0\varepsilon^a$ for a fixed $c_0>0$.
Choose $z_*>0$ and $\zeta,\zeta'>0$ with $5\zeta+\zeta'<\min(1,(\kappa/2)\log2)$.
Call index $j$ bad if $\Gamma_j\le\log z_*$ and $\mu_j<4$.
For each $\delta'\in(0,1)$ there exist $d\in(0,\min(c_0,z_*))$ and $c_*>0$, independent of $N$ and of $a$ in the stated range, with the following property.
Outside a set of $\Q$-probability at most $2\delta'$, if
\[
 M_s\le c_*(\varepsilon+s)^{a+\kappa}\quad\text{for some }0\le s\le1-\varepsilon ,
\]
then there is an index $j$ with $M_{t_j}<d h_j^{a+\kappa/2}$. For the largest such index $i$, some $n$ with $i<n\le N$ satisfies
\[
 \#\{i<j\le n\colon j\text{ is bad}\}>\zeta(n+1).
\]
\end{lemma}
\begin{proof}
On $\{M_{t_j}>0\}$ put $R=M_{t_{j-1}}/M_{t_j}$.
Conditional change of measure gives $\Q(\Lambda_j<-v\mid\F_{t_j})=\E_{\PP}[R\mathbf1_{\{R<e^{-v}\}}\mid\F_{t_j}]\le e^{-v}$ for $v>0$.
Hence $-1\le\mu_j\le K$. The same tail bound controls the conditional expectation of $|\Lambda_j-\mu_j|^2 e^{|\Lambda_j-\mu_j|/2}$ by $C_K$.
Taylor expansion gives
\[
 \E_\Q[e^{-\lambda(\Lambda_j-\mu_j)}\mid\F_{t_j}]
 \le e^{C_K\lambda^2}\qquad(0<\lambda\le1/2).
\]
Fix $\lambda$ with $C_K\lambda\le\zeta'/2$. Conditioning successively at $t_{i+1},\ldots,t_n$ gives, outside a set of probability at most $\delta'$,
\[
 \sum_{j=i+1}^n(\Lambda_j-\mu_j)\ge-C_3-\zeta'n
 \qquad(0\le i<n\le N).
\]
Indeed at each step the terms of larger index are measurable.
The sum of the failure probabilities is bounded by $\sum_{n\ge1}n\exp\{-\lambda(C_3+\zeta'n/2)\}$, which is less than $\delta'$ for large $C_3$.

Choose $d<\min(c_0,z_*)$. If $i$ is the largest violating index on the grid, then $i<N$ and $\Gamma_i<\log d-(\kappa/2)i\log2$.
Let $n>i$ be the first index with $\Gamma_n>\log z_*$, or $N$ if there is none.
Thus $\Gamma_n\ge\min(\log c_0,\log z_*)$.
If at most $\zeta(n+1)$ indices in $(i,n]$ are bad, all other indices except possibly $n$ have $\mu_j\ge4$.
Telescoping $\Gamma_{j-1}-\Gamma_j\ge\Lambda_j-a\log2$ gives
\[
 \Gamma_i\ge\Gamma_n+(4-a\log2)(n-i)-5-5\zeta(n+1)-C_3-\zeta'n
 \ge-C_4-(5\zeta+\zeta')i .
\]
Here $4-a\log2>1$. This is impossible if $d<e^{-C_4}$. All deviation bounds hold simultaneously for deterministic index pairs, so $i$ need not be a stopping time.

Finally, stopping the density at the first passage below $e^{-v}M_{t_j}$ under $\PP$ gives
\[
 \Q\left(\inf_{t_j\le s\le t_{j-1}}M_s\le e^{-v}M_{t_j}\,\middle|\,\F_{t_j}\right)\le e^{-v}.
\]
Take $v=C_5+(\kappa/2)j\log2$ and sum over $j$, at cost at most $\delta'$ for large $C_5$.
If all grid inequalities hold, then $M_s\ge d e^{-C_5}h_j^{a+\kappa}$ on each interval.
As $\varepsilon+s\le2h_j$, we may take $c_*=2^{-1-9/8-\kappa}d e^{-C_5}$.
\end{proof}

\subsection{Control of the background and growth of the difference}\label{s5.7}

We now apply Proposition~\ref{p5.6} with $L=4$.
Take $b=1/32$ and $b'=3/25$, so that $b'<1/8$ and $b'/(1+2b')\ge b$.
For each $R\ge1$ there are $K\ge 2$, $z_*>0$ and $\eta_*>0$ such that
\begin{equation}\label{e5.30}
 \mathbb E_{\mathbb Q}\!
 \left[\min\{K,\log(M_1/M_0)\}\right]\ge4
\end{equation}
whenever $0<\eta\le\eta_*$, $0<M_0\le z_*$, $\int e^{-b'y^2}Y_0(y)\,dy\le R$ and $\int y^2\rho_0(y)\,dy\le R$.

\begin{proposition}[Growth over successive scales]\label{p5.9}
With \eqref{e5.30} as above, fix $c_0,C_0,b_3>0$, $0<\kappa<1-a$ and $0<\delta<1$. Suppose
\begin{gather}
 c_0\varepsilon^a\le M_0\le C_0\varepsilon^a,\qquad
 \int e^{b_3 y^2/\varepsilon}\rho_0(y)\,dy\le C_0,\label{e5.31}\\
 \sum_{j=0}^n B_j^b(Y_0,0)\le C_0(n+1)\qquad(0\le n\le N).
 \label{e5.32}
\end{gather}
There are $c_*,\xi_*>0$, independent of $N$ and of the profiles, such that $\eta/\varepsilon^k\le\xi_*$ implies
\[
 \mathbb Q\left(M_s>c_*(\varepsilon+s)^{a+\kappa}
        \text{ for every }0\le s\le1-\varepsilon\right)\ge1-\delta.
\]
\end{proposition}

\begin{proof}
We write $t_j=h_j-\varepsilon$ and $A=a+\kappa/2$.
All high probability events below can be intersected with total error probability at most $\delta$ by assigning cost $\delta/6$ to each of the six estimates.
Constants denoted by $C$ may change at each occurrence and may depend on $\gamma,c_0,C_0,b,b',b_3,\kappa,\delta$.
The bounds preceding the use of \eqref{e5.30} are independent of $K,z_*,\eta_*$ and of the size of the lower barrier.

\paragraph{Energy on a failing sequence of scales.}
For $1\le l\le N$ put $E_l=[L]_{t_{l-1}}-[L]_{t_l}$. For all $0\le i<n\le N$ simultaneously, except on an event of probability at most $\delta/6$,
\begin{equation}\label{e5.33}
 \log(M_{t_i}/M_{t_n})\ge\frac14\sum_{l=i+1}^n E_l-C(n+1).
\end{equation}
For each pair this follows by applying Markov's inequality to $\exp\{-(L_{t_i}-L_{t_n})/2-([L]_{t_i}-[L]_{t_n})/8\}$, whose expectation is at most one.
Sum $n e^{-C(n+1)/2}$ over $n$.

For a number $d\in(0,c_0)$ to be fixed later, suppose some index violates $M_{t_j}\ge d h_j^A$.
Let $i$ be the largest violating index.
Then $i<N$ by \eqref{e5.31}, and for every $n>i$, $\log(M_{t_i}/M_{t_n})\le A(n-i)\log 2$.
Thus \eqref{e5.33} gives
\begin{equation}\label{e5.34}
 \sum_{l=i+1}^n E_l\le C(n+1)\qquad(i<n\le N).
\end{equation}
The constant is independent of $d$. We make all further probability estimates simultaneously for deterministic index pairs before choosing $i$.

\paragraph{Drift under the change of measure.}
The secant inequality gives $u\le\gamma (Y+\eta)^{\gamma-1}\rho$. For $Y>0$,
\[
 \sigma_\eta(Y)u\le
 \min\{Y^\gamma u,\gamma Y^{2\gamma-1}\rho\}
 \le C\rho^{1-2\nu_\gamma}u^{2\nu_\gamma}.
\]
The powers $2\nu_\gamma$ and $1-2\nu_\gamma$ of the respective bounds eliminate $Y$ since $2\nu_\gamma\gamma+(1-2\nu_\gamma)(2\gamma-1)=0$.
The inequality holds also at $Y=0$. Put $w_{j,s}=P_{t_j-s}(e^{-b'\cdot^2/h_j})$ for $s\le t_j$.
We have $0\le w_{j,s}\le1$, $\int w_{j,s}=C\sqrt{h_j}$ and $w_{j,0}\le e^{-b\cdot^2/h_j}$.
For $l>j$, H\"older's inequality with reciprocal exponents $1-2\nu_\gamma,\nu_\gamma,\nu_\gamma$ gives
\begin{align*}
 &\int_{t_l}^{t_{l-1}}\!\int w_{j,s}\sigma_\eta(Y_s)u_s\,dy\,ds\\
 &\quad\le C
  \left(\int_{t_l}^{t_{l-1}}\!\int\rho_s\right)^{1-2\nu_\gamma}
  E_l^{\nu_\gamma}
  \left(\int_{t_l}^{t_{l-1}}\!\int w_{j,s}^{1/\nu_\gamma}\right)^{\nu_\gamma}
 \le C h_l^{1-\nu_\gamma} h_j^{\nu_\gamma/2}E_l^{\nu_\gamma} .
\end{align*}
Since $1-\nu_\gamma+\nu_\gamma/2=a$, the normalized drift $D_j$ through $t_j$ satisfies
\begin{equation}\label{e5.35}
 D_j=h_j^{-a}\int_0^{t_j}\!\int w_{j,s}\sigma_\eta(Y_s)u_s\,dy\,ds
 \le C\sum_{l>j}2^{-(l-j)(1-\nu_\gamma)}E_l^{\nu_\gamma} .
\end{equation}
On \eqref{e5.34}, $D_j\le C(j+1)^{\nu_\gamma}$ for $j>i$.
Furthermore $\sum_{j=i+1}^n D_j\le C(n+1)$ for every $n>i$.
Indeed terms with $l\le n$ contribute at most $C\sum_{l=i+1}^n(1+E_l)$, and terms with $l>n$ contribute at most $C\sum_{l>n}2^{-(l-n)(1-\nu_\gamma)}(l+1)^{\nu_\gamma}$.

\paragraph{Noise under the change of measure.}
Define
\[
 V_j=\sup_{s\le t_j}h_j^{-a}\langle Y_s,w_{j,s}\rangle,\qquad
 N_j(t)=h_j^{-a}\int_0^{t\wedge t_j}\!\int
                    w_{j,s}\sigma_\eta(Y_s)\,dW^{\mathbb Q}.
\]
Testing \eqref{e5.27} against $w_{j,s}$ gives
\[
 V_j\le B_j^b(Y_0,0)+D_j+\sup_{s\le t_j} N_j(s).
\]
The tests can be justified by cutoffs in the fixed-regularization equation under $\mathbb P$ followed by the localized change of measure.
By $\sigma_\eta(y)^2\le y^p$, concavity and $-2a+ap+(1-p)/2=-1$,
\[
 \frac{d[N_j]_s}{ds}\le
 h_j^{-2a}\left(\int w_{j,s}\right)^{1-p}
 \langle Y_s,w_{j,s}\rangle^p\mathbf1_{\{s\le t_j\}}
 \le C h_j^{-1}V_j^p\mathbf1_{\{s\le t_j\}} .
\]
Stop $\exp\{N_j-[N_j]/2\}$ at the first time its exponent reaches $C(j+1)$.
Summing $e^{-C(j+1)}$ over $j$ shows that, except at cost $\delta/6$, simultaneously $\sup_s N_j(s)\le C(j+1)+CV_j^p$.
Therefore \eqref{e5.32}, \eqref{e5.35} and $p<1$ give $V_j\le C(j+1)$ for $j>i$ on the failing sequence.

For each deterministic $0\le i<n\le N$ the sum $N^{i,n}=\sum_{j=i+1}^n N_j$ has bracket bounded by
\[
 [N^{i,n}]_1\le C\sum_{j,l=i+1}^n
   2^{-|j-l|/2}(V_jV_l)^{p/2}.
\]

Indeed Cauchy--Schwarz in space gives a factor $(h_j h_l)^{-1/2}$, and the time intervals overlap for at most $h_j\wedge h_l$.
Using $2(V_jV_l)^{p/2}\le V_j^p+V_l^p$ and summing the geometric weights gives
\[
 [N^{i,n}]_1\le C\sum_{j=i+1}^n V_j^p .
\]
On the preceding good events, whenever $i$ is the largest violating index, the bound $V_j\le C(j+1)$ for $j>i$ makes the last expression at most $C_1(n+1)^{1+p}$ with a deterministic $C_1$ independent of $d$ and $N$.
For each deterministic pair the probability that $N^{i,n}(1)>C_2(n+1)$ and $[N^{i,n}]_1\le C_1(n+1)^{1+p}$ is at most $\exp\{-C_2^2(n+1)^{1-p}/(2C_1)\}$ by the exponential martingale inequality.
For each $n$ there are at most $n+1$ choices of $i$. Since $p=2\gamma<1$, the series $\sum_{n\ge0}(n+1)\exp\{-c(n+1)^{1-p}\}$ converges for every $c>0$.
We can thus choose $C_2$ so that the probability of the union over all deterministic pairs is at most $\delta/6$, uniformly in $N$.

Now take $i$ to be the last violating index.
We sum the terminal values of the backward heat tests as in \cite[proof of Proposition~4.3, Step~1]{LS}.
Since $w_{j,t_j}(y)=e^{-b'y^2/h_j}$, we have
\[
 Y_j^*:=B_j^{b'}(Y_{t_j},0)
 =h_j^{-a}\langle Y_0,w_{j,0}\rangle+D_j+N_j(1).
\]
This includes $j=N$, when both integrals vanish.
Sum over $i<j\le n$. The initial terms are bounded by \eqref{e5.32} since $w_{j,0}\le e^{-b|\cdot|^2/h_j}$.
The drift sum is bounded by the estimate following \eqref{e5.35}, and the terminal martingale sum is $N^{i,n}(1)\le C_2(n+1)$ by the preceding bound for all deterministic pairs. Hence
\begin{equation}\label{e5.36}
 \sum_{j=i+1}^n Y_j^*\le C(n+1)\qquad(i<n\le N).
\end{equation}
Summing the individual bounds on $V_j$ instead would only give a quadratic bound.

\paragraph{Spatial moments of the normalized difference.}
Let $R_j=h_j^{-1}\int y^2\rho_{t_j}(y)\,dy$.
For $l\ge j$, \eqref{e5.29} gives $\mathbb E_{\mathbb Q}[R_j\mid\mathcal F_{t_l}] =(h_l/h_j)R_l+1-h_l/h_j$.
By Jensen's inequality and the heat moments,
\[
 \E_{\mathbb Q} R_j^2\le h_j^{-2}
 \int (y^4+6t_jy^2+3t_j^2)\rho_0(y)\,dy\le C,\qquad
 \operatorname{Cov}_{\mathbb Q}(R_j,R_l)=2^{j-l}\operatorname{Var}_{\mathbb Q}(R_l)\quad(l\ge j).
\]
Here $\varepsilon\le h_j$, $t_j\le h_j$ and \eqref{e5.31} controls the initial moments.
Thus the variance of $\sum_{j=0}^n R_j$ is bounded by $C(n+1)$.
Apply Chebyshev's inequality at lengths $m=n+1$ equal to powers of two or $N+1$.
The probabilities of exceeding the mean by $C_3 m$ sum to at most $C C_3^{-2}\sum_m m^{-1}\le 3C C_3^{-2}$.
Each intermediate length is at least half the next tested length, so nonnegativity gives, at cost $\delta/6$,
\[
 \sum_{j=0}^n R_j\le C(n+1)\qquad(0\le n\le N).
\]
In conjunction with \eqref{e5.36}, for any $\zeta>0$ we may now fix $R$ so large that on every failing sequence
\begin{equation}\label{e5.37}
 \#\{i<j\le n:Y_j^*+R_j>R\}\le\zeta(n+1)
 \qquad(i<n\le N).
\end{equation}

\paragraph{Accumulation of the gain.}
Take $\delta'=\delta/6$ and $\zeta,\zeta'$ as in Lemma~\ref{l5.8}.
Fix $R$ as in \eqref{e5.37}, then $K,z_*,\eta_*$ as in \eqref{e5.30}.
Suppose $\eta/\varepsilon^k\le\eta_*$.
At $t_j$ the conditional law under $\PP$ restarts from the two observed profiles with fresh white noise.
In the coordinates $h_j^{-k}X_{t_j+h_js}(\sqrt{h_j}y)$ and likewise for $Y$, the initial mass difference becomes $e^{\Gamma_j}$, the regularization becomes $\eta/h_j^k\le\eta_*$, and the two initial bounds are exactly $Y_j^*,R_j$.

For $1\le j\le N$ put $T_j=M_{t_{j-1}}/M_{t_j}$ on $\{M_{t_j}>0\}$ and set it to zero elsewhere.
Since the density process is $M_t/M_0$, Bayes' formula gives
\[
 \mu_j=\E_{\PP}\!\left[T_j\min\{K,\log T_j\}\mid\F_{t_j}\right]
 \qquad\Q\text{-a.s.}
\]
The product is defined to be zero at $T_j=0$ and lies between $-1/e$ and $KT_j$.
The event $\{M_{t_j}>0\}$ has full $\Q$-probability.
Since $t_{j-1}-t_j=h_j$, the conditional expectation is exactly the tilted expectation in \eqref{e5.30} for the rescaled pair.
Thus $\mu_j\ge4$ whenever $\Gamma_j\le\log z_*$ and $Y_j^*+R_j\le R$.
The boundedness and integrability of the restarting profiles follow from Section~\ref{s2.2}.
Thus every bad index in Lemma~\ref{l5.8} has $Y_j^*+R_j>R$.

The first four exceptional sets above have total probability at most $4\delta/6$.
On their complement \eqref{e5.37} holds for the largest violating index with the $d$ chosen by Lemma~\ref{l5.8}, since the preceding bounds are independent of $d$.
The lemma excludes failure in continuous time at an additional cost of at most $2\delta/6$.
This proves the proposition with $\xi_*=\eta_*$.
\end{proof}

\begin{corollary}[Separation in the presence of further sources]\label{c5.10}
Fix $0<\delta<1/4$ in Proposition~\ref{p5.9}.
Keep all its hypotheses, in particular $\eta/\varepsilon^k\le\xi_*$.
From the same ordered profiles let $\widetilde X,\widetilde Y$ evolve with the same driving white noise and additional predictable sources $F_X,F_Y$, respectively.
As usual at fixed regularization assume the sources have support in a fixed compact space--time set and bounded pointwise moments of all finite orders.
Suppose almost surely
\begin{equation}\label{e5.38}
 \int_0^t\!\int(|F_X|+|F_Y|)\,dy\,ds\le C_B t
 \qquad(0\le t\le 1-\varepsilon).
\end{equation}
Let $h(t)=\varepsilon+t$ and $\tau=\inf\{s\in[0,1-\varepsilon]:M_s\le c_* h(s)^{a+\kappa}\}$ with $\inf\varnothing=\infty$.
The event $E_t=\{t<\tau\}$ depends only on the unforced pair.
For $H\in(0,1/4)$ sufficiently small in terms of $C_B$ and the parameters in Proposition~\ref{p5.9}, all $\varepsilon<H$ and all $H\le t\le2H$,
\begin{align}
 \mathbb E_{\mathbb P}\left[\mathbf1_{E_t}
     \int_{-1}^1(\widetilde X_t-\widetilde Y_t)(y)\,dy\right]
   &\ge M_0/2,\label{e5.39}\\
 \mathbb P(E_t)&\le C_H\varepsilon^a.\label{e5.40}
\end{align}
All constants are independent of the subsequent choice of sources subject to \eqref{e5.38}.
\end{corollary}

\begin{proof}
Let $X^-$ start from $X_0$ with source $\min(F_X,0)$, and $Y^+$ start from $Y_0$ with source $\max(F_Y,0)$.
They use the same noise as the four fields above.
The sources are treated as given predictable processes even if they depend on the perturbed fields.
By comparison $X^-$ lies below both $X$ and $\widetilde X$, and $Y^+$ lies above both $Y$ and $\widetilde Y$. In particular
\[
 D=(X-X^-)+(Y^+-Y)\ge0,\qquad
 \widetilde X-\widetilde Y\ge Z-D.
\]
By \eqref{e2.5} the mass of $D$ starts at zero and has nonnegative drift $S_s=\int(\max(F_Y,0)-\min(F_X,0))\,dy$.
Its martingale part is square integrable by Lipschitz continuity at fixed regularization and the spatial $L^2$ estimates.
Only the differences need to be nonnegative.
Stopping at $t\wedge\tau$, dropping the nonnegative terminal term on $\{\tau\le t\}$ and changing measure in the drift give
\begin{align*}
 \mathbb E_{\mathbb P}[\mathbf1_{E_t}\|D_t\|_1]
 &\le \mathbb E_{\mathbb P}\int_0^t\mathbf1_{E_s}S_s\,ds
  =M_0\mathbb E_{\mathbb Q}\int_0^t\mathbf1_{E_s}\frac{S_s}{M_s}\,ds\\
 &\le C M_0 h(t)^{1-a-\kappa}.
\end{align*}
For the last step put $l=2^{-j}h(t)$ and use the intervals $l/2<h(s)\le l$, $j\ge0$.
The integrated source there is at most $C_B l$ by \eqref{e5.38}.
The last constant may be taken to be
\[
 \frac{C_B 2^{a+\kappa}}{c_*(1-2^{-(1-a-\kappa)})},
\]
which is finite since $a+\kappa<1$. Also \eqref{e5.29}, \eqref{e5.31} and the Gaussian tail estimate yield
\begin{align*}
 \mathbb E_{\mathbb P}\left[\mathbf1_{E_t}\int_{-1}^1Z_t(y)\,dy\right]
 &\ge M_0\big(1-\mathbb Q(E_t^c)
       -\langle\rho_0,P_t\mathbf1_{\{|y|>1\}}\rangle\big)\\
 &\ge M_0\big(1-\delta-C e^{-c/h(t)}\big).
\end{align*}
For the last inequality split the initial mass at $|y|=1/2$ and use \eqref{e5.31} outside, and the Gaussian tail for the displacement inside.
Taking $H$ small proves \eqref{e5.39}.
Markov's inequality and $\mathbb E_{\mathbb P}M_t=M_0$ prove \eqref{e5.40}.
\end{proof}

We may apply \eqref{e5.39}--\eqref{e5.40} conditionally on the starting profiles and independent auxiliary choices whenever the profiles satisfy the stated bounds and the future noise remains white in the resulting filtration.
Under the conditional law the sources must be predictable, have the stated support and moment bounds, and satisfy \eqref{e5.38} almost surely.
At fixed regularization the moment bounds may depend on the observed profiles, since the sources enter the final estimates only through $C_B$.

\section{Nonuniqueness below the square root}\label{s6}

Fix $0<\gamma<1/2$ and start from the tent function $f(y)=(1-|y|)_+$.
A perturbation lasting $\varepsilon$ can create a mass difference of order $m=\varepsilon^a$.
Since $a=k+1/2<1$, we can place order $m^{-1}$ disjoint perturbation intervals in a bounded time interval.
We first select a centre from the observed profile, then apply Section~\ref{s5} to the resulting difference and sum the contributions of the individual signs.
Only the last step uses the entire white noise.

\subsection{Changing the noise on one time interval}\label{s6.1}

We use the change of noise of Li and Sun \cite[Lemma~4.1 and Section~5]{LS}.
A single centre will suffice in this section.
In Section~\ref{s8} we will need several centres at once, so we give the construction for a finite family.
The argument on one interval works for all $0<\gamma<1$.

Let $I=(l,l+\varepsilon]$ with $l$ deterministic.
Given the history $\mathcal G_l$ at $l$, fix a nonnegative bounded continuous integrable profile and finitely many centres $x_i$.
The future noise and the independent fair signs $e_i$ are independent of this history and of one another.
Take $w\in C_c^\infty((-2,2))$ nonnegative, positive on $[-1,1]$, with $\|w\|_2=1$. For $D>1$ set
\[
 w_i(y)=\varepsilon^{-1/4}w((y-x_i)/\sqrt\varepsilon),
 \qquad \lambda=(2D)^{-1},\qquad m=\varepsilon^a .
\]
Assume the $w_i$ have disjoint supports.
Write $\sigma_\eta=\sigma_{\eta,\gamma}$ and let $X$ solve the regularized equation with the shifted noise $W'$ defined on $I$ by
\[
 \begin{aligned}
 W'(dt,dy)&=W(dt,dy)+\sum_i b_i(t,y)\,dt\,dy,
 & C_i(t)&=\int_l^t\!\int w_i\,dW',\\
 b_i(t,y)&=\frac{e_i\lambda w_i(y)}{\sqrt\varepsilon
             (1+e_i\lambda C_i(t)/\sqrt\varepsilon)}
                  \ind_{\{t\le\nu_i\}},
 & F_i(t,y)&=b_i(t,y)\sigma_\eta(X_t(y)).
 \end{aligned}
\]
Here $\nu_i$ is the first time in the interval at which
\[
 |C_i(t)|\ge D\sqrt\varepsilon
 \quad\text{or}\quad
 \int_l^t\!\int w_i(y)\sigma_\eta(X_r(y))\,dy\,dr\ge Dm\sqrt\varepsilon ,
\]
with $\nu_i=l+\varepsilon$ if neither threshold is reached.
Evaluate the fraction only through $\nu_i$, when its parenthesis is at least $1/2$.
Thus the first threshold controls the likelihood, and the second bounds the total variation of the source $F_i$.

\begin{lemma}[A change of noise at disjoint sites]\label{l6.1}
The shifted system has a unique strong construction. For each site,
\begin{equation}\label{e6.1}
 e_i F_i\ge0,\qquad \int_I\!\int|F_i|\le m.
\end{equation}
Use bars for the corresponding quantities computed from an unforced reference field $\bar X$ and its driving noise $\bar W$.
In particular the $\bar\nu_i$ are computed from this same pair, without using the signs.
Given $\mathcal G_l$ and the signs, the law of $(X,W')$ restricted to $I$ through $t$ has density
\begin{equation}\label{e6.2}
 \prod_i\bar L_i(t),\qquad
 \bar L_i(t)=1+e_i\lambda\bar C_i(t\wedge\bar\nu_i)/\sqrt\varepsilon
\end{equation}
relative to the reference law. Averaging over the signs recovers that law. For each bounded deterministic Borel test $\phi$,
\[
 \E\left[\int_I\langle F_i(t),\phi\rangle\,dt\ \middle|\ \mathcal G_l\right]=0.
\]
\end{lemma}

\begin{proof}
First clip the parenthesis in the denominator below by $1/2$ and keep all sites active.
Disjointness reduces the coordinates to scalar equations with bounded Lipschitz drifts.
The resulting bounded predictable multiplier determines $X$ by Section~\ref{s2.2}.
At the first threshold switch off every site that reaches it.
The coordinates still active are unchanged by the removal of the other sites.
Solve again from $l$ with these updated multipliers and repeat, at most once per site.

To check consistency, if the multipliers for two fields agree through a stopping time $\nu$, then
\[
 J(t)=\sup_y\E\big[\ind_{\{t\le\nu\}}|X_t(y)-\widetilde X_t(y)|^2\big]
 \le C\int_l^t(1+(t-r)^{-1/2})J(r)\,dr .
\]
Here the input is fixed and the constant may depend on the regularization and mesh.
For each terminal kernel, stop the integrands with $\ind_{\{r\le\nu\}}$ before applying the isometry.
On $\{t\le\nu\}$ this leaves the integral unchanged.
Exponential discount gives $J=0$, and continuity gives agreement through the stop.
This proves existence and uniqueness by induction.
Both bounds in \eqref{e6.1} follow from the thresholds and $2\lambda D=1$.

Each $\bar L_i$ is a martingale in $[1/2,3/2]$.
Their martingale parts are orthogonal since the supports are disjoint, even though the stopping times depend on the common field.
Hence their product is a martingale for the fixed finite family.
Under its terminal density, Girsanov's theorem makes $\bar W-\sum_i\bar b_i\,dt\,dy$ white, where $\bar b_i$ is evaluated on the reference path with the prescribed signs.
The construction above identifies the resulting joint law, proving \eqref{e6.2}.
On each reference path the sign average of the product is one.

Finally, writing $\overline{\E}$ for reference expectation given the input, the factor $\bar L_i(t)$ cancels the denominator of the active multiplier, so
\[
 \E[\langle F_i(t),\phi\rangle\mid\mathcal G_l,(e_j)_j]
 =\frac{e_i\lambda}{\sqrt\varepsilon}\,
 \overline{\E}\!\left[\ind_{\{t\le\bar\nu_i\}}
       \langle w_i\sigma_\eta(\bar X_t),\phi\rangle
       \prod_{j\ne i}\bar L_j(t)\right].
\]
The expectation on the right is independent of $e_i$. Averaging this sign and integrating over $I$ proves the centring identity.
\end{proof}

In this section we select at most one point $x$ from the profile at a deterministic time $s$.
We then wait until $l=s+\varepsilon$ to make the change of noise on $(l,l+\varepsilon]$.
If no point is selected we do nothing.
Conditioning first at $l$ and then at $s$ shows that the marginal law and the centring identity hold over the whole interval from $s$ to $s+2\varepsilon$.
They can be iterated for choices based on the observed profiles.
We write $w_\varepsilon$ for the single spatial weight and $\lambda_*=(2D)^{-1}$.

\subsection{Choosing a centre from the observed profile}\label{s6.2}

We return to $0<\gamma<1/2$. Let $X$ be the unforced regularized solution from $f$.
We look for a crossing of the level $\varepsilon^k$ by $P_\varepsilon X_s$ and need control of broader averages at the same point.
Recall from Section~\ref{s5.6} that $h_j=2^{-j}$ and put $\varepsilon=h_N$, $\alpha=1-\gamma=q/2$.
Then $k\alpha=1/4$ and
\[
 B_j^b(v,x)=\sqrt{\pi/b}\,h_j^{-k}P_{h_j/(2b)}v(x).
\]
We use Lemma~\ref{l5.2} for the heat martingale $P_{d-r}X_{s+r}(z)$, $0\le r\le l\le d$, with terminal measure $\delta_z$ at time $s+d$.
Here $A=\int_0^l(2\pi(d-r))^{-1/2}\,dr$.
On disjoint deterministic time intervals let $D_j$ denote the absolute increments of the $\alpha$th powers of such martingales divided by deterministic upper bounds on $\sqrt A$, up to a fixed factor.
Centres and terminal times may vary from one interval to the next.
For each finite deterministic collection $I$, integrating the conditional tail \eqref{e5.9} and conditioning successively give
\begin{equation}\label{e6.3}
 \E\exp\left(c_1\sum_{j\in I}D_j^2\right)\le C_1^{\# I}.
\end{equation}
We shall apply this bound to deterministic grids before choosing a crossing.

\begin{proposition}[A crossing with controlled heat averages]\label{p6.2}
There exist $R_*>2$, $C_0,c_0>0$ and $N_0$ such that for $N\ge N_0$ and $0<\eta\le\eta_0(\varepsilon)$, with $\eta_0(\varepsilon)>0$ deterministic, the following holds for each deterministic $s\in[1,2]$.
With probability at least $c_0$ one can select $x\in[-1,R_*]$ from $X_s$ satisfying
\begin{equation}\label{e6.4}
 P_\varepsilon X_s(x)=\varepsilon^k,\qquad
 \sum_{j=0}^n B_j^{1/64}(X_s,x)^q\le C_0(n+1)
 \quad (0\le n\le N).
\end{equation}
The same thresholds and a Borel selection rule work for all these $s$.
\end{proposition}

\begin{proof}
We first locate a crossing. A narrow heat kernel lets us work backwards in time from any such point.
A wider kernel then brings the estimates forward to the observation time.

\paragraph{Existence of a crossing.}
First let $U$ solve the unregularized equation from $f$.
For $s\in[1,2]$, $0<\varepsilon\le1$, the mean $P_{s+\varepsilon} f(0)$ of $P_\varepsilon U_s(0)$ is bounded below by a positive constant.
Its second moment is uniformly bounded by \eqref{e2.1}.
Thus, for some $p_{\rm pos}>0$ and all sufficiently small $\varepsilon$,
\[
 \PP(P_\varepsilon U_s(0)>2\varepsilon^k)\ge p_{\rm pos} .
\]
Choose $R_*>2$ so large that the probability of any positive point in $[1,2]\times[R_*-1,R_*+1]$ is at most $p_{\rm pos}/4$.
This follows from Lemma~\ref{l3.2} with $h=1$, $A=4$ since $P_4f(R_*)\to0$.
By \eqref{e2.1} take a deterministic $B$ so that $\sup_{s\le2}|U_s|_{1,\infty}\le B$ except on an event of probability at most $p_{\rm pos}/4$.
When both the norm bound and the zero-box condition hold,
\[
 P_\varepsilon U_s(R_*)\le B e^{R_*}
             \int_{|z|>1}p_\varepsilon(z)e^{|z|}\,dz
             \le C_{R_*,B}e^{-1/(4\varepsilon)}<\varepsilon^k/2
\]
for all large $N$. Hence the two strict inequalities at $0$ and $R_*$ hold together with probability at least $p_{\rm pos}/2$.
For fixed such $\varepsilon$ they hold with probability at least $b_*=p_{\rm pos}/4$ for $X$ whenever $0<\eta\le\eta_0(\varepsilon)$, uniformly in $s$.
Otherwise take a sequence with $\eta\downarrow0$, $s\to s_*\in[1,2]$.
Section~\ref{s2.4} and Theorem~\ref{t1.2} give convergence in law to $U$.
The heat evaluations are continuous in the path and time jointly, so the open-set inequality gives a contradiction.

\paragraph{Working backwards from a crossing.}
We next prove that, with probability at least $1-b_*/2$, all crossing points satisfy the second part of \eqref{e6.4}.
For each $x\in[-1,R_*]$ let $x_j=\delta\sqrt{h_j}\lfloor x/(\delta\sqrt{h_j})\rfloor$, where $\delta>0$ will be fixed.
The possible strings $(x_0,\ldots,x_n)$ number at most $C_{\delta}2^{n/2}$, by counting all breakpoints.
Set $t_j=s-h_j$ for all $j\ge0$, including $j>N$, and put
\[
 M_j=P_{A_0h_j}X_{t_j}(x_j),\qquad
 L_j=P_{40h_j}X_{t_j}(x_j),\qquad
 W_j=h_j^{-1/4}M_j^\alpha,\qquad H_j=h_j^{-1/4}L_j^\alpha .
\]
Take $A_0<1$ sufficiently close to one and then $\delta$ sufficiently small. The kernel comparison
\[
 p_u(y-x)\le \sqrt{v/u}\,
       e^{(x-z)^2/(2(v-u))}p_v(y-z),\qquad 0<u<v ,
\]
shows $M_j\le C_*P_{(1+A_0)h_j/2}X_{t_j}(x_{j+1})$ with $\theta=C_*^\alpha 2^{-1/4}<1$. Indeed $|x_j-x_{j+1}|\le\delta\sqrt{h_j}$, so we may use
\[
 C_*=\sqrt{(1+A_0)/(2A_0)}\,\exp\{\delta^2/(1-A_0)\}.
\]
The quantity $P_{(1+A_0)h_j/2}X_{t_j}(x_{j+1})$ is the initial mean of the heat martingale ending at $M_{j+1}$. Equation \eqref{e5.9} gives
\[
 W_j\le\theta W_{j+1}+C D_j,\qquad 0\le j<N ,
\]
where $D_j$ is the absolute power increment divided by $h_j^{1/4}$.
For the last step take the heat martingale starting at $P_{3\varepsilon/2}X_{t_N}(x_N)$ and ending at $P_{\varepsilon/2}X_s(x_N)$. Then
\[
 M_N\le C P_{3\varepsilon/2}X_{t_N}(x_N),\qquad
 P_{\varepsilon/2}X_s(x_N)\le C P_\varepsilon X_s(x)=C\varepsilon^k
\]
by the two kernel comparisons at a crossing.
Since $k\alpha=1/4$, these estimates give $W_N\le C(1+D_N)$ at every crossing, with the same convention for $D_N$.
For each fixed string the times are disjoint, so \eqref{e6.3} applies to every initial segment.
By the string count and Markov's inequality, outside an event of arbitrarily small probability
\[
 \sum_{j=0}^n D_j^2\le C(n+1)\qquad(0\le n\le N)
\]
simultaneously for all strings. Indeed the failure bound is at most
\[\sum_{n\ge0}C_{\delta}2^{(n+1)/2}C_1^{n+1}e^{-c_1 C(n+1)}.\]
The extra centre $x_{n+1}$ is included for the last increment when $n<N$. Iterating backwards, the triangle inequality in $\ell^2$ gives
\[
 \left(\sum_{j=0}^n W_j^2\right)^{1/2}
 \le C\sum_{l\ge0}\theta^l\sqrt{n+l+1}\le C'\sqrt{n+1}
\]
at all crossings, using zero extension past $N$ and including a unit term at $N$.

\paragraph{Returning to the observation time.}
We first widen the Gaussian. For $1\le j\le N$ the heat martingale ending at $L_j$ starts at time $t_{j-1}$ with mean $P_{(41/2)h_{j-1}}X_{t_{j-1}}(x_j)$.
This is bounded by $C_\zeta M_{j-1}+\zeta L_{j-1}$ for every $\zeta>0$.
In units of $\sqrt{h_{j-1}}$, the ratio of its kernel to the variance $40$ kernel tends uniformly to zero at infinity for the allowed shifts.
On the remaining compact set use the variance $A_0$ kernel.
Choose $2^{1/4}\zeta^\alpha<1/2$. This yields
\[
 H_j\le C W_{j-1}+\tfrac12 H_{j-1}+C D'_j,
\]
where $D'_j$ is the corresponding absolute power increment divided by $h_j^{1/4}$.
The preceding partial-sum argument applies to $D'_j$.
The initial $H_0$ is bounded uniformly in $x$ outside an event of arbitrarily small probability.
To see this, use Section~\ref{s2.1} for the supremum of $|X_r|_{1,\infty}$ on $[0,2]$ and integrate $e^{|y|}$ against the variance $40$ Gaussian with centre in the fixed bounded set of $x_0$ values.
Forward iteration gives $\sum_{j=0}^n H_j^2\le C(n+1)$ at all crossings.

Finally $P_{32h_j}X_s(x)\le C P_{33h_j}X_s(x_j)$.
The latter heat martingale starts at $t_j$ with mean at most $C L_j$.
Divide its time interval at the points $t_{j+l}$, $l\ge0$.
On $[t_{j+l},t_{j+l+1}]$ the $A$ in \eqref{e5.9} is at most $C\sqrt{h_j}\,2^{-l}$.
Let $D''_{j,l}$ be the absolute power increment divided by $h_j^{1/4}2^{-l/2}$.
For fixed $l$, these intervals are disjoint as $j$ varies.
By \eqref{e6.3} and the same string count,
\[
 \sum_{j=0}^n (D''_{j,l})^2\le C(n+l+1)
\]
simultaneously for all strings, $0\le n\le N$, $l\ge0$, outside an event of arbitrarily small probability. Indeed, the failure probability is at most
\[
 \sum_{n,l\ge0} C_\delta\, 2^{n/2} C_1^{n+1}\exp\{-c_1 C(n+l+1)\},
\]
which tends to zero as $C\to\infty$. By continuity at $s$ and the triangle inequality,
\[
 \left(\sum_{j=0}^n [h_j^{-k}P_{32h_j}X_s(x)]^{2\alpha}\right)^{1/2}
 \le C\sqrt{n+1}+C\sum_{l\ge0}2^{-l/2}\sqrt{n+l+1}
 \le C'\sqrt{n+1}.
\]
All constants can be fixed to make the total exceptional probability at most $b_*/2$. The second assertion of \eqref{e6.4} follows since $2\alpha=q$. 

\paragraph{The selection rule.}
Check that $\sup_{[-1,1]}P_\varepsilon X_s>\varepsilon^k$ and $P_\varepsilon X_s(R_*)<\varepsilon^k$.
If either fails, do nothing. Otherwise take the rightmost point of $[-1,R_*]$ where $P_\varepsilon X_s\ge\varepsilon^k$.
Its value is exactly $\varepsilon^k$ by continuity and the strict upper bound at $R_*$.
This is a Borel selection, as seen by taking maxima over compact subintervals.
Retain the point only when all the partial-sum bounds hold.
The rule uses the current profile alone and succeeds with probability at least $c_0=b_*/2$.
\end{proof}

\subsection{Creating an ordered mass difference after a delay}
The delay of length $\varepsilon$ avoids the need for a uniform bound on the last term $B_N^{1/64}$.
We apply Lemma~\ref{l6.1} on $(s+\varepsilon,s+2\varepsilon]$.
There is no other perturbation during $[s,s+2\varepsilon]$.
\begin{proposition}[The initial mass difference]\label{p6.3}
Let $v$ be the profile at $s$, bounded, continuous, nonnegative and integrable, and suppose \eqref{e6.4} holds with $X_s=v$ at $x$.
Let $X_0^+,Y_0$ be the profiles at $s+2\varepsilon$ with signs $+1,-1$ respectively, using the same noise.
Set $Z_0=X_0^+-Y_0$, $M_0=\int Z_0$, $\rho_0=Z_0/M_0$ on $\{M_0>0\}$.
For $D$ fixed sufficiently large and $\eta/\varepsilon^k$ sufficiently small, there are $c,C,p_0,b_3>0$, independent of the profile, centre, $N$ and $\eta$, such that $Z_0\ge0$ and with conditional probability at least $p_0$ given the selection history through $s$,
\begin{equation}\label{e6.5}
 \begin{gathered}
 c\varepsilon^a\le M_0\le C\varepsilon^a,\qquad
 \int e^{b_3(y-x)^2/\varepsilon}\rho_0(y)\,dy\le C,\\
 \sum_{j=0}^n B_j^{1/32}(Y_0,x)^q\le C(n+1)
 \qquad(0\le n\le N).
 \end{gathered}
\end{equation}
The conditioning here precedes disclosure of the fresh sign and future noise.
\end{proposition}

\begin{proof}
We condition throughout on the stated past.
In the units of the window set $\widehat v(y)=\varepsilon^{-k}v(x+\sqrt\varepsilon y)$.
The unforced field $U$ in these units has parameter $\xi=\eta/\varepsilon^k$ and initial condition $\widehat v$ with $P_1\widehat v(0)=1$.
The interval of perturbation is $[1,2]$ and the source mass in these units is divided by $\varepsilon^a$.
Indeed the shifted noise multiplier rescales by $\varepsilon^{3/4}$, $k(1-\gamma)=1/4$, and the two stopping thresholds become $D,D$.
More explicitly, the coordinate is divided by $\sqrt\varepsilon$ and the integral in the second stopping rule scales by $\varepsilon^{3/2-1/4+k\gamma}=\varepsilon^{a+1/2}$. 

\paragraph{The mass created by the perturbation.}
For $3/2\le r\le2$, $|y|\le1$, the heat mean $m=P_r\widehat v(y)$ is bounded below by a positive constant by kernel comparison.
The isometry, \eqref{e5.8} and Jensen's inequality give
\[
 \mathbb E U_r(y)^2\le m^2+C\sqrt r\,m^p.
\]
Thus $\mathbb P(U_r(y)\ge m/2)\ge c>0$ uniformly, without an upper bound on $m$.
For all sufficiently small $\xi$, the integrand $\sigma_\xi(U_r(y))$ dominates a fixed positive constant on this event.
With the weight $w$ of Section~\ref{s6.1}, put $J_r=\int_1^r\int w(y)\sigma_\xi(U_l(y))\,dy\,dl$.
For some $c_1,c_2>0$, $\mathbb P(J_2\ge c_1)\ge c_2$.
In fact the integral on the smaller rectangle with $\sigma_\xi(U)$ replaced by $\min(1,\sigma_\xi(U))$ is bounded and has mean bounded away from zero.

Let $\bar\nu$ be the reference stopping time when $J$ reaches $D$ or $|\bar C|$ reaches $D$, capped at $2$, where $\bar C$ is the Brownian coordinate of the reference noise starting at time one.
Choose $D>c_1$ large enough that $\mathbb P(\sup_{[1,2]}|\bar C|\ge D)\le c_2/2$.
Then $\mathbb E J_{\bar\nu}\ge c_1c_2/2$.

Write $X^+,X^-$ for the two fields in these units.
Their additive sources $F^+,F^-$ have opposite signs, $F^+\ge0\ge F^-$, so comparison gives $Z=X^+-X^-\ge0$.
Write $S=F^+-F^-$, $g=\sigma_\xi(X^+)- \sigma_\xi(X^-)$.
The stopped likelihood $1+e\lambda_*\bar C$ cancels the denominator in each source before its stop. Hence
\[
 \mathbb E\int_1^2\!\int S=2\lambda_*\mathbb E J_{\bar\nu}\ge c>0,
 \qquad \int_1^2\!\int S\le2
\]
with $\lambda_*=1/(2D)$. For $1\le r\le2$, the heat formula for $\mathbb E Z_r$ and the support $[-2,2]$ of the mask give
\[
 \int e^{b_3 y^2}\mathbb E Z_r(y)\,dy
 \le 2\sup_{0\le u\le1,\ |y|\le2}P_u(e^{b_3(\cdot)^2})(y)\le C
\]
for example with $b_3=1/8$. Since $g^2\le Z^p$, Jensen and H\"older give
\[
 \mathbb E\int g_r(y)^2\,dy
 \le \int (\mathbb E Z_r(y))^p\,dy
 \le \left(\int e^{b_3 y^2}\mathbb E Z_r(y)\,dy\right)^p
     \left(\int e^{-p b_3 y^2/(1-p)}\,dy\right)^{1-p}\le C .
\]
Thus $\int Z_2$ has mean bounded below and second moment bounded above, by the mass identity and the isometry.
Apply Paley--Zygmund to bound $\int Z_2$ below, then Markov's inequality to bound $\int e^{b_3y^2}Z_2(y)\,dy$ above.
Dividing the latter by the lower mass bound controls the normalized difference.
In the original units this gives the first line of \eqref{e6.5} with probability at least $2p_0>0$ for suitable constants.

\paragraph{The background at the end of the interval.}
Let $\bar X$ be the unforced process from $v$ in the original units at time $s$.
By \eqref{e6.2} the law with the minus sign has density at most $3/2$ relative to this path law.
The backward heat martingale ending at $P_{16h_j}\bar X_{s+2\varepsilon}(x)$ starts at $P_{16h_j+2\varepsilon}v(x) \le C P_{32h_j}v(x)$.
In \eqref{e5.9}, $A\le C\varepsilon/\sqrt{h_j}$.
A union bound shows that outside an event of probability at most $p_0/2$, simultaneously for $0\le j\le N$,
\[
 [h_j^{-k}P_{16h_j}\bar X_{s+2\varepsilon}(x)]^{\alpha}
 \le C [h_j^{-k}P_{32h_j}v(x)]^\alpha
       + C\sqrt{j+1}\,(\varepsilon/h_j)^{1/2}.
\]
Square, sum through $n$, and use \eqref{e6.4} and $\sum_{j\le n}(j+1)2^{j-N}\le 2(n+1)$.
Transfer the resulting partial-sum estimate to $Y_0$ and intersect with the first event.
This proves \eqref{e6.5}.
\end{proof}

\subsection{Conditioning on the noise and averaging over the signs}\label{s6.4}

We isolate the argument of Li and Sun \cite[proof of Proposition~5.1 and Lemma~5.3]{LS}.
It applies both to a single perturbation at each time and to several simultaneous perturbations.
There are two different orders of conditioning.
For the separation estimate we know the whole white noise and reveal one sign at a time.
To remove the drift we know only the noise up to the start of a time interval and average over all its signs.

\begin{lemma}[Sign projection and cancellation of the drift]\label{l6.4}
For a bounded rectangle $\mathcal D$ put $\mathcal L=L^2(\mathcal D)$.
Let $e=(e_1,\ldots,e_n)$ be an array of independent fair signs and let $e'$ be an independent copy.
Assume that the pair $(e,e')$ is independent of the sigma-field $\mathcal H_0$.
For each $a\in\{-1,1\}^n$ let $\Phi(a)\in L^2(\Omega,\mathcal H_0,\PP;\mathcal L)$.
Set $V=V^1=\Phi(e)$ and $V^2=\Phi(e')$.
Let $V^{i,\pm}$ be obtained from $\Phi(e)$ by setting $e_i=\pm1$ and retaining all other signs.
Set $\mathcal H_i=\mathcal H_0\vee\sigma(e_1,\ldots,e_i)$.
If $G_i\in L^2(\Omega,\mathcal H_{i-1},\PP;\mathcal L)$ and deterministic numbers $b_i\ge0$ satisfy
\[
 \E\langle G_i,V^{i,+}-V^{i,-}\rangle_{\mathcal L}\ge c b_i,\qquad
 \E\|G_i\|_{\mathcal L}^2\le C b_i
\]
for $c,C>0$, then $\E\|V^1-V^2\|_{\mathcal L}^2\ge (c^2/(2C))\sum_i b_i$.

For the second estimate, let a source $F$ be supported on finitely many disjoint deterministic time intervals $I_j$ in chronological order.
Suppose the integrals $\int_{I_j}\langle F_s,\phi\rangle\,ds$ are martingale differences for a filtration indexed by these intervals.
If $v_j=\int_{I_j}\|F_s\|_1\,ds$ and $\phi$ is bounded, then
\[
 \E\sup_{t\ge0}\left|\int_0^t\langle F_s,\phi\rangle\,ds\right|^2
 \le 10\|\phi\|_\infty^2\,\E\sum_j v_j^2 .
\]
\end{lemma}

\begin{proof}
The successive differences of $\E[V\mid\mathcal H_i]$ equal $e_i\Delta_i/2$ with $\Delta_i=\E[V^{i,+}-V^{i,-}\mid\mathcal H_{i-1}]$.
Given $\mathcal H_0$, the arrays retain their product law, so $V^1$ and $V^2$ are independent copies of $V$ under the conditional law.
Orthogonality of the successive differences now gives
\[
 \E\|V^1-V^2\|_{\mathcal L}^2
 =2\E\|V-\E[V\mid\mathcal H_0]\|_{\mathcal L}^2
 =\tfrac12\sum_i\E\|\Delta_i\|_{\mathcal L}^2 .
\]
By measurability of $G_i$, $\E\langle G_i,V^{i,+}-V^{i,-}\rangle_{\mathcal L}=\E\langle G_i,\Delta_i\rangle_{\mathcal L}$.
Cauchy--Schwarz gives the first assertion, omitting indices with $b_i=0$.
For the second, Doob's inequality bounds the expected squared maximum at interval ends by $4\|\phi\|_\infty^2\E\sum_j v_j^2$.
The maximum absolute contribution from an incomplete interval is at most $\|\phi\|_\infty\max_j v_j$.
Combining the two bounds proves the claim.
\end{proof}

\subsection{Separation from the tent function}\label{s6.5}
\begin{proposition}[Separation from the tent function]\label{p6.5}
Take $f(y)=(1-|y|)_+$. There exist two solutions with the same initial profile $f$ and the same white noise with strictly positive expected squared $L^2$ distance on
\[
 \mathcal D=[1,4]\times[-3,R_*+1].
\]
\end{proposition}

\begin{proof}
At depth $N$ use the grid
\[
 s_i=1+3(i-1)\varepsilon^a\le 2,\qquad i=1,\ldots,n_\varepsilon,
\]
where $n_\varepsilon$ is the number of points.
At each $s_i$ apply Proposition~\ref{p6.2} and the rule of Section~\ref{s6.1}.
Take $D$ as in Proposition~\ref{p6.3}.
Choose $0<\kappa<1-a$ and use Proposition~\ref{p5.9} with $\delta=1/10$ and with the constants given by \eqref{e6.5}.
The partial-sum bound there implies \eqref{e5.32} by Jensen since $q>1$.
At each large $N$ choose $0<\eta\le\min(\eta_0(\varepsilon),\varepsilon^{k+1})$, where $\varepsilon=2^{-N}$.
This suffices for all the normalized smallness requirements when $N$ is large.
In particular the constants in Proposition~\ref{p5.6} are chosen for a fixed normalized problem before $N$ increases.

Use the same white noise $W$ for the two copies.
Take the $2n_\varepsilon$ signs $e_i^1,e_i^2$, $1\le i\le n_\varepsilon$, to be independent and fair, with the entire collection independent of $W$.
Apply the same construction to each array, leaving the fields unforced outside the indicated layers.
In the stochastic equations we use the filtration generated by both sign arrays and the noise up to the current time, augmented in the usual way.
To average out an individual sign we instead condition on
\[
 \mathcal P_i=\sigma(W|_{[0,s_i]},e^1_j,e^2_j:j<i).
\]
Denote the restrictions to $\mathcal D$ by $V^1,V^2$. Every selected centre $x_i$ lies in $[-1,R_*]$, so its unit neighbourhood lies in $[-3,R_*+1]$.

For a generic copy let $A_i$ be the event that the $i$th point is selected. The marginal law in Lemma~\ref{l6.1} and Proposition~\ref{p6.2} give
\begin{equation}\label{e6.6}
 \varepsilon^a\sum_{i=1}^{n_\varepsilon}\mathbb P(A_i)
 \ge c_0\varepsilon^a n_\varepsilon\ge c_0/3.
\end{equation}

\paragraph{Quantifying the effect of a single sign.}
For a fixed $i$ keep all the other signs the same and use $+1$ or $-1$ at $i$.
Write $V^{i,+},V^{i,-}$ for the resulting two restrictions.
Their later selections are made from their own profiles.
The heat equation between and beyond the windows always uses the same underlying $W$.
On $A_i$ put $l_i=s_i+2\varepsilon$, let $x_i$ be the selected centre, and let $B_i$ denote the success event in \eqref{e6.5}, using both possible profiles at $l_i$.

Both endpoint profiles are bounded and integrable almost surely.
Indeed the law of each endpoint with the sign prescribed is dominated by twice its law after averaging that sign.
Sections~\ref{s2.2} and~\ref{s6.1} therefore give the claim at the finitely many deterministic times in question.
Start the \emph{unforced} pair from these profiles, with time and space shifted by $l_i,x_i$, and let $E_{i,t}$ be the event $E_t$ of Corollary~\ref{c5.10} for this pair.

As in \cite[proof of Proposition~5.1, (5.8)--(5.9)]{LS}, we distinguish the conditioning used to estimate the effect of one sign from the conditioning used in the projection.
Let $\mathcal K_i$ be generated by the noise through $l_i$ and both sign arrays.
On $A_i\cap B_i$ the centre and the two endpoints are then known.
Conditionally on $\mathcal K_i$, the future noise translated by $(l_i,x_i)$ is white by independence and spatial translation invariance.

The subsequent sources are predictable in this conditional experiment, even though the two trajectories make their own later selections.
The $j$th possible subsequent window starts at elapsed time $3j\varepsilon^a-\varepsilon\ge2j\varepsilon^a$.
By \eqref{e6.1} the source variation through time $t$ is at most $t/2$ for each trajectory.
Thus \eqref{e5.38} holds with $C_B=1$.
Given $\mathcal K_i$, the endpoint profiles are bounded and integrable, and at fixed $\varepsilon,\eta$ the later multipliers are bounded with bounded space--time support.
Section~\ref{s2.2} therefore gives the required pointwise moment bounds for the sources under this conditional law.
With $H$ from Corollary~\ref{c5.10} put
\[
 G_i(l_i+t,y)=
 \mathbf1_{\{H\le t\le2H\}}\mathbf1_{A_i}\mathbf1_{B_i}
 \mathbf1_{E_{i,t}}\mathbf1_{\{|y-x_i|\le1\}},
\]
extended by zero when the experiment is undefined.
Its support lies in $\mathcal D$ for all large $N$.
Apply \eqref{e5.39}--\eqref{e5.40} conditionally on $\mathcal K_i$ and integrate over $[H,2H]$.
With the norms and pairings in $L^2(\mathcal D)$ this gives
\[
\begin{aligned}
 \E[\langle G_i,V^{i,+}-V^{i,-}\rangle\mid\mathcal K_i]
 &\ge \tfrac12 H\ind_{A_i\cap B_i}M_0,\\
 \E[\|G_i\|^2\mid\mathcal K_i]
 &\le 2HC_H\varepsilon^a\ind_{A_i\cap B_i}.
\end{aligned}
\]
Here $M_0$ is taken to be zero off $A_i$. Since $A_i\in\mathcal P_i$, Proposition~\ref{p6.3} gives
\[
 \PP(A_i\cap B_i)=\E[\ind_{A_i}\PP(B_i\mid\mathcal P_i)]
 \ge p_0\PP(A_i).
\]
Taking expectations and using $M_0\ge c\varepsilon^a$ on $A_i\cap B_i$ yields
\begin{align}
 \mathbb E\langle G_i,V^{i,+}-V^{i,-}\rangle_{L^2(\mathcal D)}
    &\ge cH\varepsilon^a\mathbb P(A_i),\label{e6.7}\\
 \mathbb E\|G_i\|_{L^2(\mathcal D)}^2
    &\le C_H\varepsilon^a\mathbb P(A_i).\nonumber
\end{align}

Apply Lemma~\ref{l6.4} with $\mathcal H_0=\sigma(W)$ and $b_i=\varepsilon^a\PP(A_i)$.
Each $G_i$ is $\mathcal H_{i-1}$-measurable since both possible endpoints use only the earlier signs and the common noise, and the subsequent test uses only the unforced pair.
By \eqref{e6.7} and \eqref{e6.6},
\begin{equation}\label{e6.8}
 \E\|V^1-V^2\|_{L^2(\mathcal D)}^2\ge c_H\varepsilon^a\sum_i\PP(A_i)\ge c_*>0 .
\end{equation}
The conditioning on the full noise is used only in the projection. All estimates on future increments were made before those increments were revealed.

\paragraph{Removing the perturbations.}
For each copy $j$, the source $F^j$ integrated against $\phi\in C_c^\infty(\R)$ over layer $i$ has conditional mean zero given $\mathcal P_i$ by \eqref{e6.2} and the calculation following it.
With $\mathcal P_{n_\varepsilon+1}$ containing the noise through the last layer and all signs, these integrals are martingale differences.
The variation on each layer is at most $\varepsilon^a$ by \eqref{e6.1}.
The second assertion of Lemma~\ref{l6.4} gives
\begin{equation}\label{e6.9}
 \mathbb E\sup_{t\ge0}\left|\int_0^t\langle F_s^j,\phi\rangle\,ds\right|^2
 \le C_\phi(n_\varepsilon+1)\varepsilon^{2a}
 \le C'_\phi\varepsilon^a .
\end{equation}
This suffices even when the total variations stay bounded away from zero.

\paragraph{Passing to the limit.}
In the full filtration the driving white noise is common to the two approximants.
By the sign-averaged identity \eqref{e6.2}, each field has precisely the unforced regularized path law.
Thus Section~\ref{s2.1} gives tightness and the requisite local fourth moments, uniformly in $N$.
By \eqref{e6.9}, the tested cumulative sources converge to zero in the required $L^2$ supremum norm.
Section~\ref{s2.4} gives a pair of nonnegative solutions of \eqref{e1.1} with a common white noise.
The squared $L^2(\mathcal D)$ distance is continuous for locally uniform convergence.
Its square has uniformly bounded expectation by the local fourth moments.
Thus \eqref{e6.8} passes to the limit.
\end{proof}

\begin{proof}[Proof of Theorem~\ref{t1.1}(i) for $0<\gamma<1/2$]
Proposition~\ref{p6.5} rules out alternative (a) of Theorem~\ref{t1.3}.
We use the limiting pair only to establish that pathwise uniqueness fails.
Conditional independence given the noise need not be preserved by weak convergence.
The pair in \eqref{e1.2} is obtained by sampling anew from the conditional law in alternative (b), for each nonzero initial function.
By Lemma~\ref{l2.4} for every nonzero $f$ and every $T>0$ there is no strong solution from $f$ on $[0,T]$.
\end{proof}

\section{Selection of perturbation sites}\label{s7}

A perturbation of duration $\varepsilon$ has mass of order $\varepsilon^a$.
At $\gamma=1/2$ these two scales agree.
For $\gamma>1/2$ the mass is smaller, and we will need several perturbations at the same time.
Proposition~\ref{p7.1} quantifies this requirement.
Proposition~\ref{p7.2} gives a lower bound on the conditional probability of finding a suitable site at the next spatial scale.
We use this bound in Proposition~\ref{p7.3} to select sites in chronological order.

The order of the choices matters. With the constants of Proposition~\ref{p7.2} fixed, choose $2<\beta<3-p_*$, where $p_*=2\ell-1$ as in the discussion of \eqref{e1.8}, and then a sufficiently large dyadic scale ratio $L$.
The neighbourhood of $1/2$ in Proposition~\ref{p7.2} depends on $L$.
Once $L$ and the resulting bounds on the Gaussian averages are fixed, we choose the range of powers for the growth and separation estimates in Section~\ref{s8}.
Only then do we let the depth tend to infinity, as detailed in Section~\ref{s8.6}.

\subsection{The number of perturbations needed}

\begin{proposition}[Comparison with prescribed sources]\label{p7.1}
Let $X^1,X^2$ be nonnegative regularized solutions with the same coefficient $\sigma_{\eta,\gamma}$ and white noise, started from bounded continuous integrable profiles $v_1,v_2$.
Include the entire drift apart from the heat operator in the predictable sources $F^1,F^2$, assumed to satisfy the source conditions of Section~\ref{s2.2}. Then
\[
 \E|X^1_t-X^2_t|(x)\le
 P_t|v_1-v_2|(x)+\int_0^t P_{t-r}\E|F^1_r-F^2_r|(x)\,dr .
\]
In particular, if the initial profiles agree and the expected total variation of the source difference on $[0,T]$ tends to zero, the two fields agree on $[0,T]$ in any continuous joint limit.
\end{proposition}
\begin{proof}
Use the same noise for the upper and lower solutions with initial profiles $v_1\vee v_2,v_1\wedge v_2$ and sources $F^1\vee F^2,F^1\wedge F^2$, respectively.
These solutions may take either sign.
Treating the sources as given predictable processes, the comparison in Section~\ref{s2.2} bounds $|X^1-X^2|$ by the gap between the two solutions.
Taking expectations in their mild equations proves the estimate.
For equal initial data, the expected space--time integral of the absolute difference is at most $T\E\int_0^T\int|F^1-F^2|$.
On compact cylinders the integral is a nonnegative continuous functional for locally uniform convergence.
The last assertion follows by the Portmanteau theorem and continuity.
\end{proof}

With at most $C\varepsilon^{-1}$ windows and source variation at most $C\varepsilon^{k+1/2}$ per window, the total variation is $O(\varepsilon^{k-1/2})$.
Thus Proposition~\ref{p7.1} rules out separation by such a construction for $\gamma>1/2$, even if the choices depend on the observed fields.

\subsection{A test at the next spatial scale}\label{s7.2}

We look for a profile with enough mass near the proposed centre to initiate a perturbation, and with a Gaussian average small enough to control the background.
The two tests must give a lower bound on the probability of finding another such profile at the next scale, uniformly over all profiles passing the present tests.

Fix $b_{\rm G}=1/1024$ and a smooth function $0\le\psi\le1$ supported on $[-1,1]$ and equal to one on $[-1/2,1/2]$.
Here $\psi$ is a test function. Immigration is zero throughout this section. For $v\in\tem$ put
\[
 A_{r,x}(v)=r^{-2a}\langle v,\psi((\cdot-x)/r)\rangle,\qquad
 B_{r,x}(v)=r^{-2a}\langle v,e^{-b_{\rm G}(\cdot-x)^2/r^2}\rangle ,
 \quad a=k+\tfrac12 .
\]
We say that $v$ passes the test at $(r,x)$ if $A_{r,x}(v)\ge c_*$ and $B_{r,x}(v)\le R_0$. Put $p_*=2\ell-1\in(0,1)$, where $\ell$ is the exponent of Lemma~\ref{lA.1}.

\begin{proposition}[A lower bound for the next test]\label{p7.2}
There exist $0<c_*<1$, $R_0\ge 2$ and $c_g>0$ such that for every sufficiently large dyadic integer $L$ there are $\delta_L\in(0,1/10]$ and $\eta_L>0$ with the following property.
Suppose $|\gamma-1/2|\le\delta_L$ and $v$ passes the test at $(1,0)$.
If $X$ is the unforced regularized solution with $0<\eta\le\eta_L$ from a bounded continuous integrable $v\ge0$, then
\[
 \inf_{1\le t\le2,\ |x|\le1}
 \PP_v\{A_{1/L,x}(X_t)\ge c_*,\ B_{1/L,x}(X_t)\le R_0\}\ge c_g L^{-p_*}.
\]
The same bound holds for the solution of \eqref{e1.1} from any $v\in\tem$ passing the test at $(1,0)$.
The tent function $(1-|y|)_+$ passes the test at $(1,0)$ strictly.
\end{proposition}

\begin{proof}
First take $v$ bounded and integrable.
We obtain the estimate with stricter thresholds for the square-root equation.
We keep $L$ fixed when we pass to the other powers.

\paragraph{The square-root equation.}
For bounded continuous integrable $w\ge0$ let $U$ solve \eqref{e1.1} with $\gamma=1/2$ and initial function $w$. For any $t>0$ and finite nonnegative measure $H$,
\[
 \E_w \exp(-\langle U_t,H\rangle)=\exp(-\langle w,V_t(H)\rangle),
\]
where $V$ is the absorption flow of Appendix~\ref{sA}.
Indeed for smooth compactly supported $H\ge0$ the drift of $\langle U_s,V_{t-s}(H)\rangle$ equals half its bracket rate.
The negative exponential is therefore a bounded local martingale.
Spatial cutoffs can be removed using $\E_w\|U_s\|_1=\|w\|_1$ and the boundedness of $V$ and its spatial derivative up to time $t$.
The derivative bound follows from the mild equation and $\|\partial_xp_s\|_1\le Cs^{-1/2}$.

For general $H$, first take compact cutoffs of $P_h H$ and then let $h\downarrow0$.
Supremum contraction of the flow handles the cutoffs, and Appendix~\ref{sA} gives convergence at time $t>0$.
On the random side $P_h U_t(y)\to U_t(y)$ by continuity and tempered growth.
The uniform pointwise second moment from \eqref{e3.2} gives convergence in $L^1$ and permits integration against $H$.

Set $r=L^{-1}$, $q_{\rm at}=r^{-1}$ and fix $t\in[1,2]$, $|x|\le1$.
Take the prospective child $x$ as the new origin.
In these coordinates split the translated initial profile into $\nu+\zeta$, where $\nu$ has mass $c_*$ and support in $[-2,2]$.
We may take the translate of $c_*\psi v/\langle v,\psi\rangle$ for $\nu$.
By multiplication of the Laplace functionals, the sum of independent fields from $\nu$ and $\zeta$ at time $t$ has the required law.
The first component will supply the local mass.
We need only an upper bound on the Gaussian average of the second.

\paragraph{The component of mass $c_*$.}
For the field from $\nu$, write
\[
 G_A(y)=r^{-2}\psi(y/r),\quad G_B(y)=r^{-2}e^{-b_{\rm G} y^2/r^2},
 \qquad A=\langle U_t,G_A\rangle,\quad B=\langle U_t,G_B\rangle .
\]
These are the two child tests since $2a=2$ at the square root.
Following \cite[Section~3]{LS}, weight the field by $\mathcal L=q_{\rm at}^{2\ell}U_t(0)e^{-q_{\rm at} U_t(0)}$.
We use bounded functions of the two tests.
Uniformly in $0<c_*\le1$, $0<u\le1$ and small $r$, we claim that
\begin{equation}\label{e7.1}
\begin{gathered}
 \E_\nu\mathcal L\le C c_*,\qquad
 \E_\nu[\mathcal L(1-e^{-A})]\ge c_1 c_*,\\
 \E_\nu[\mathcal L(1-e^{-uB})]\le C c_*u .
\end{gathered}
\end{equation}

For $G=G_A$ or $G_B$ put $V_s^u=V_s(q_{\rm at}\delta_0+uG)$, $W_s^u=V_s^u-V_s^0$, $D_s^u=K^{V^u}_{0,s}\delta_0$ and $K=K^{V^0}$.
Take the right derivative of the Laplace functional with respect to the strength of the atom, holding $r$ and $G$ fixed, and evaluate at $q_{\rm at}=r^{-1}$.
Appendix~\ref{sA} gives
\[
 F_G(u):=\E_\nu[\mathcal L e^{-u\langle U_t,G\rangle}]
       =q_{\rm at}^{2\ell}e^{-\langle\nu,V_t^u\rangle}\langle\nu,D_t^u\rangle .
\]
Lemma~\ref{lA.1} gives $q_{\rm at}^{2\ell}\langle\nu,D_t^0\rangle\le Cc_*$, proving the first bound.
By the difference formula in Appendix~\ref{sA} and variation of constants,
\[
 W_s^u=uK^{(V^u+V^0)/2}_{0,s}G,\qquad
 D_t^0-D_t^u=\int_0^t K_{s,t}(W_s^uD_s^u)\,ds .
\]
The latter identity also follows by subtracting the two Feynman--Kac weights. The killing rates have integrable supremum norms on $[0,t]$ for fixed $r$.

Take $G=G_A$ and $u=1$. Since $V_s^1\le q_{\rm at} p_s+P_s G_A$, we have $\int_0^{2r^2}\|V_s^1\|_\infty ds\le C(q_{\rm at} r+1)$.
For $r^2\le s\le 2r^2$ and $|y|\le r$, comparison with the free heat kernel yields
\[
 D_s^1(y)\ge c/r,\qquad W_s^1(y)\ge c/r^2 .
\]
Here $G_A=r^{-2}$ on $[-r/2,r/2]$. On the same region Lemma~\ref{lA.1} gives $\langle\nu,K_{s,t}\delta_y\rangle\ge c c_* r^{2\ell}$ since $t\ge4s$ for small $r$.
Using $V_t^0\le2/t$ and restricting the integral for $D_t^0-D_t^1$ to this region gives
\[
 \begin{aligned}
 F_{G_A}(0)-F_{G_A}(1)
 &\ge q_{\rm at}^{2\ell}e^{-\langle\nu,V_t^0\rangle}\langle\nu,D_t^0-D_t^1\rangle\\
 &\ge c c_* q_{\rm at}^{2\ell} r^{2\ell}r^{-3}r^3=c c_* .
 \end{aligned}
\]

For $G=G_B$ put $E_s=K_{0,s}G_B$. Free heat domination and Lemma~\ref{lA.1} give
\[
 \|E_s\|_\infty\le C\min\{r^{-2},r^{2\ell-1}s^{-1/2-\ell}\},
 \qquad \int_0^2\|E_s\|_\infty\,ds\le C .
\]
For the second term in the minimum integrate $s^{-1/2-\ell}(r^2+y^2)^\ell G_B(y)$ in $y$.
The time integral is bounded by splitting at $r^2$ and using $\ell>1/2$.
Now $0\le W_s^u\le uE_s$ and $D_s^u\le D_s^0$.
Since $K_{s,t}D_s^0=D_t^0$,
\[
 0\le D_t^0-D_t^u\le uD_t^0\int_0^t\|E_s\|_\infty\,ds\le CuD_t^0 .
\]
Together with $\langle\nu,W_t^u\rangle\le u\langle\nu,E_t\rangle\le Cu$, this proves $F_{G_B}(0)-F_{G_B}(u)\le C c_*u$ and hence \eqref{e7.1}.

In the middle expectation of \eqref{e7.1}, the contribution from $A<3c_*$ is at most $3c_*\E_\nu\mathcal L\le C c_*^2$.
For $R_0\ge4$ the contribution from $B>R_0/4$ is at most
\[
 \frac{F_{G_B}(0)-F_{G_B}(4/R_0)}{1-e^{-1}}\le C c_*/R_0 .
\]
Choose $c_*<3/4$ small and then $R_0$ large so the two contributions together are at most $c_1 c_*/2$. Since $\mathcal L\le C q_{\rm at}^{2\ell-1}$,
\[
 \PP_\nu(A\ge3c_*,\ B\le R_0/4)\ge c r^{p_*} .
\]
These choices give strict inequalities at the root for the tent function, whose mass on $[-1/2,1/2]$ is $3/4$ and whose total mass is one.

\paragraph{The remaining component.}
We show $\PP_\zeta(B\le R_0/4)\ge c(R_0)>0$, with $B$ now evaluated on the field from $\zeta$. Write $J=[-1,1]$. For fixed $M>0$ and sufficiently small $r$,
\[
 MG_B(y)\le Mr^{-2}\1_J(y)+e^{-y^2}.
\]
The absorption flow is subadditive by comparison with the sum of two solutions.
For every bounded nonnegative initial function supported on $J$, a common upper bound on the flow at time $s>0$ is
\[
 C s^{-1}\exp\{-3\operatorname{dist}(y,J)^2/(8s)\}.
\]
Indeed, writing $z=\operatorname{dist}(y,J)^2/s$, the residual of the equation divided by this function and multiplied by $s$ equals $-1+C/2$ in the interior of $J$ and $-5/8+3z/32+(C/2)e^{-3z/8}$ outside.
Both are nonnegative for one large $C$, and the spatial derivative is continuous at the endpoints.
Comparison after a small positive time shift and passage to zero give the bound.

Consequently $V_t(MG_B)(y)\le C e^{-y^2/16}$ for $1\le t\le2$, using the free heat bound on the second term.
The constant is independent of $M$. Since $|x|\le1$, the parent test gives $\langle\zeta,V_t(MG_B)\rangle\le C R_0$ in the translated coordinates. Hence
\[
 \PP_\zeta(B\le R_0/4)\ge \E_\zeta e^{-MB}-e^{-MR_0/4}
                   \ge e^{-C R_0}-e^{-MR_0/4}.
\]
Choose $M$ large and then $r$ small. Independence now gives probability at least $c r^{p_*}$ for $A\ge3c_*, B\le R_0/2$ under the full square-root law.

\paragraph{Transfer to nearby powers.}
Return to the parent coordinates and fix $L$.
Take a continuous cutoff on $[0,\infty)^2$ with values in $[0,1]$, equal to one for $A\ge2c_*, B\le2R_0/3$ and zero outside $A>c_*, B<R_0$.
We may take a product of two functions with limits at infinity and approximate it uniformly by a polynomial in $e^{-A},e^{-B}$.
In both laws use the normalization $r^{-2a}$ for the power $\gamma$ under consideration.
Since $r^{-2a}/r^{-2}\to1$ as $\gamma\to1/2$, the preceding square-root event still lies where the cutoff equals one for $\gamma$ close enough to $1/2$.

Each monomial uses a nonnegative terminal test $H$ which is a linear combination of the two normalized test functions.
For the regularized solution $X$ the backward exponential test bounds the absolute difference between $\E_v e^{-\langle X_t,H\rangle}$ and $e^{-\langle v,V_t(H)\rangle}$ by
\[
 \tfrac12\int_0^t\!\int V_{t-s}(H)(y)^2
       \E_v|\sigma_{\eta,\gamma}(X_s(y))^2-X_s(y)|\,dy\,ds .
\]
For $2/5\le\gamma\le3/5$, $0<\eta\le1$ and $z\ge0$,
\[
 |\sigma_{\eta,\gamma}(z)^2-z|\le C(|2\gamma-1|+\eta^{2/5})(1+z^2).
\]
Indeed $0\le z^\gamma-\sigma_{\eta,\gamma}(z)\le\eta^\gamma$ and $\sup_{4/5\le u\le6/5}z^u|\log z|\le C(1+z^2)$ for $z>0$.
For sufficiently large $L$, $V_{t-s}(H)\le P_{t-s}H\le C_L e^{-y^2/32}$ uniformly in $|x|\le1$ and $\gamma$ in this range, with the constant also depending on the monomial.
Put $m_s=P_sv$ and $\widehat b_s=(b_{\rm G}^{-1}-2s)^{-1}$.
Completing the square yields
\[
 \int m_s(y)e^{-\widehat b_s y^2}\,dy\le R_0,\qquad
 \sup_y m_s(y)e^{-\widehat b_s y^2}\le (2\pi s)^{-1/2}R_0 .
\]
The first inequality of \eqref{e3.2}, including its extension below $1/2$, gives
\[
 \int e^{-2\widehat b_s y^2}\E_v X_s(y)^2\,dy
 \le C\big(R_0^2s^{-1/2}+R_0s^k\big),\qquad 0<s\le2 .
\]
This bound is integrable at zero and $2\widehat b_s<1/16$.
The exponential test is justified by spatial cutoffs as above, using these moment bounds for the bracket.
Its error is at most $C_{L,R_0}(|2\gamma-1|+\eta^{2/5})$ for each monomial, uniformly in the input.
For fixed $L$ approximate the cutoff to within $cL^{-p_*}/8$ by a polynomial $\sum_{i,j}d_{ij}(e^{-A})^i(e^{-B})^j$, with $c$ from the square-root estimate.
Let $C'_L$ be the sum of the monomial error constants weighted by $|d_{ij}|$.
This finite constant is uniform in $v,t,x$ and in the indicated range of powers.
Choose $\delta_L,\eta_L>0$ small enough that, for $|\gamma-1/2|\le\delta_L$,
\[
 \frac23\le L^{2a-2}\le\frac43,\qquad
 C'_L(2\delta_L+\eta_L^{2/5})\le cL^{-p_*}/4 .
\]
The first condition sends $A\ge3c_*, B\le R_0/2$ in the square-root normalization into the region where the cutoff equals one in the new normalization.
The two approximation errors and the polynomial comparison cost at most $cL^{-p_*}/2$ in total.
Thus $c_g=c/2$ is independent of $L$.

\paragraph{The original equation.}
For any $v\in\tem$ passing the parent test choose continuous compact cutoffs $0\le\chi_n\le1$ equal to one on $[-n,n]$.
The local mass is unchanged by this truncation and the Gaussian average can only decrease.
By Section~\ref{s2.4} and Theorem~\ref{t1.2}, the regularized laws from $\chi_n v$ with $\eta_n\downarrow0$ converge to the law from $v$ in \eqref{e1.1}.
At fixed $t,x$ the child test is a closed condition in the tempered path topology.
The Portmanteau theorem therefore gives the same lower bound for the original equation.
This passage is made separately for each input.
The resulting constant is uniform, as needed for a restart.
\end{proof}

\subsection{Keeping the coarser Gaussian bounds at each restart}\label{s7.3}

For perturbations we also need Gaussian bounds at all scales between the root and the last site.
We keep the centre of each ancestor fixed and allow its bound to increase slightly at each step.
We show that these extra requirements cost at most half the lower bound of Proposition~\ref{p7.2}.

Let $1/2\le\gamma\le3/5$, $d=2\gamma-1$, and let $X$ be the unforced regularization from a bounded continuous integrable profile $v\ge0$.
Write $g_c(y)=\exp(-cy^2)$. Suppose $1/1024\le c\le c'\le1/256$, $0<T\le2$, $(c')^{-1}+2T\le c^{-1}$ and $\langle v,g_c\rangle\le R$, $R\ge1$. Then
\begin{equation}\label{e7.2}
 \langle v,P_Tg_{c'}\rangle\le R,\qquad
 \E\big|\langle X_T,g_{c'}\rangle-\langle v,P_Tg_{c'}\rangle\big|^2
 \le C R^{1+d} T^{1-d/2}.
\end{equation}
Indeed $P_tg_b=(1+2bt)^{-1/2}g_{b/(1+2bt)}$.
For $0<w<T$ put $\widehat c_w=(c^{-1}-2w)^{-1}$ and $m_w=P_wv$.
As in the proof above, $P_{T-w}g_{c'}\le g_{\widehat c_w}$, $\int m_w g_{\widehat c_w}\le R$ and $\|m_wg_{\widehat c_w}\|_\infty\le (2\pi w)^{-1/2}R$.
By the isometry for the backward heat test and \eqref{e3.2}, the variance is bounded by
\[
 C\int_0^T\!\left[R^{1+d}w^{-d/2}+Rw^{kd}\right]\,dw ,
\]
giving \eqref{e7.2}. This estimate holds conditionally at deterministic restarts and is uniform in $\eta>0$.
Rescaling about a site $(s_i,x_i)$ of radius $l_i$ replaces $X$ by $l_i^{-2k}X_{s_i+l_i^2t}(x_i+l_i y)$ and $\eta$ by $\eta/l_i^{2k}$.

Consider a fixed path of sites $(s_n,x_n)$ with radii $l_n=L^{-n}$, $s_{n+1}-s_n\in[l_n^2,2l_n^2]$ and $|x_{n+1}-x_n|\le l_n$.
At each site require the local test of Proposition~\ref{p7.2} at $(l_n,x_n)$.
Assume the power and the normalized regularization at each parent are in its range, so the conditional probability for each child is at least $p_L=c_g L^{-p_*}$ when its parent has passed.

Set $c_0=b_{\rm G}$ and
\[
 c_{j+1}^{-1}=c_j^{-1}-4L^{-2j}\quad(j\ge0),\qquad
 R_{j+1}=R_j(1+L^{-j/6})\quad(j\ge1).
\]
We choose $R_1\ge2R_0$ below. The $c_j$ lie in $[1/1024,1/256]$ and $R_\infty=\sup_{j\ge1}R_j<\infty$ at fixed $L,R_1$.
In addition to the local test at depth $n$, require
\[
 l_i^{-2a}\langle X_{s_n},
           g_{c_{n-i}}((\cdot-x_i)/l_i)\rangle\le R_{n-i},
           \qquad 0\le i<n .
\]
Condition on the history through $s_n$ on which all tests have passed.
For an ancestor of age $j=n-i$ the elapsed time to the next observation in its units is at most $2L^{-2j}$.
By \eqref{e7.2} and Chebyshev's inequality, for $j\ge1$ its conditional failure probability is at most
\[
 C\frac{R_j^{1+d}L^{-2j(1-d/2)}}{R_j^2L^{-j/3}}
 \le C L^{-22j/15}
\]
since $d\le1/5$. For $j=0$ the local test at the current site gives a failure probability at most $C R_0^{1+d}/(R_1-R_0)^2$.
As $p_*<1$, first choose $L$ large enough that the sum for $j\ge1$ is at most $p_L/4$, then choose $R_1$ so that the cost at $j=0$ is at most $p_L/4$.
The conditional probability of passing all tests at the child is at least $p_L/2$ by a union bound.

At the last site $(s_N,x_N)$ put $\varepsilon=l_N^2$. For $\varepsilon\le h\le1$ choose $i$ with $l_i^2/L^2<h\le l_i^2$. Since $|x_N-x_i|\le2l_i$,
\[
 \exp\{-|y-x_N|^2/(64h)\}
 \le e^{1/16}\exp\{-|y-x_i|^2/(128l_i^2)\}.
\]
Using $c_{N-i}\le1/256$ gives the simultaneous estimate
\[
 \sup_{\varepsilon\le h\le1}
 h^{-a}\int \exp\{-|y-x_N|^2/(64h)\}X_{s_N}(y)\,dy
 \le e^{1/16}L^{2a}\max(R_0,R_\infty).
\]
The right side is independent of the depth and the regularization.

\subsection{Selecting perturbations in chronological order}\label{s7.4}

We need a selection rule that retains enough sites in expectation and bounds the number in every parabolic ball on each path.
The time spacing will allow us to control the second moment without any assumption of spatial independence.

Use the metric $d((s,x),(t,y))=\max\{|s-t|^{1/2},|x-y|\}$.
Fix a sufficiently large dyadic integer $L$, set $r_j=L^{-j}$ and put $\varepsilon=r_n^2$ at depth $n$.
Start at a root $(t_0,0)$ with $0\le t_0<1/2$.
Its eligibility is determined by the field through $t_0$ and has probability at least $p_0>0$.
Each node $v$ at depth $j$ has $N=N_tN_x$ children with centres
\[
 (t_v+i r_{j+1}^2,x_v+i' r_{j+1}),\qquad
 i\in4\Z\cap[L^2,2L^2],\quad i'\in 5\Z\cap[-L,L],
\]
where $N_t,N_x$ count the time and space indices.
The subtree of $v$ lies in $[t_v,t_v+3r_j^2]\times[x_v-4r_j/3,x_v+4r_j/3]$ by summing geometric series.
The subtrees of siblings with the same time are spatially separated by at least $2r_{j+1}$.
For siblings at different times the earlier subtree finishes at least $r_{j+1}^2$ before the later child is inspected.
Every node time belongs to $t_0+\varepsilon\Z$.

We construct the rule under the unforced law of a single field.
Assign independent uniform marks to the nodes for thinning and a second set of independent marks to the leaves for making proposals.
All marks are independent of the field.
Let $\mathcal F_s$ record the observed field and the marks revealed by time $s$.
Each child $w$ of an eligible node $v$ must pass an additional test $A_w$ determined by the field through $t_w$ and the previously revealed thinning marks.
It uses neither the new marks at $t_w$ nor any proposal marks.
Suppose that on eligibility of $v$,
\begin{equation}\label{e7.3}
 p_w=\PP(A_w\mid\mathcal F_{t_v})\ge q_L>0 .
\end{equation}
The lower bound may depend on $L$ but is independent of $n,v,w$. With $k=1/[4(1-\gamma)]$ put $m=r_n^{2k+1}$ and assume
\begin{equation}\label{e7.4}
 N_t q_L>1,\qquad \mu=N q_L>L^\beta,\qquad \beta>2k+1.
\end{equation}

\begin{proposition}[Selection in chronological order]\label{p7.3}
Under \eqref{e7.3} and \eqref{e7.4}, for all sufficiently large $n$ there is a chronological selection of eligible leaves $\mathcal S$ with constants independent of $n$ such that
\begin{align}
 \E[m\#\mathcal S]&\ge p_0/2,\qquad
 m\#(\mathcal S\cap B_d(z,r))\le m+C r^\beta
 \quad(z\in\R^2,\ r>0), \label{e7.5}\\
 d(v,w)&\ge c m^{1/\beta}
      \qquad(v,w\in\mathcal S,\ v\ne w). \notag
\end{align}
In particular, windows with spatial radius $O(r_n)$ in the same layer have disjoint supports for all large $n$.
\end{proposition}
\begin{proof}
\emph{Thinning.}
Retain the eligible root. For a parent history $h$ through $t_v$, let $K_{v,w}(h,dz)$ be the conditional law of the observations through $t_w$ following that history, including any intervening thinning marks needed for $A_w$.
The observed histories take values in standard Borel spaces. We can take
\[
 p_w(h)=\int\ind_{A_w}(h,z)\,K_{v,w}(h,dz)
\]
as a Borel function by \cite[Lemmas~1.37--1.38 and Theorem~5.3]{Kallenberg}.
For the regularizations, this kernel is obtained from the path law in Section~\ref{s2.2} and the independent mark laws.
It includes the whole intervening field path if the test uses intermediate times.
Under the unforced law the proposal marks are independent of the field and all thinning marks.
We may therefore compute $p_w$ from the field and thinning history alone, with the same conditional probability given $\mathcal F_{t_v}$.
Thus the retained tree is independent of the proposal marks, and the conditional retention probability on a retained parent remains $q_L$ even given all proposal marks.

Retain a child of a retained node if $A_w$ occurs and its fresh mark is at most $q_L/p_w$ on $\{p_w\ge q_L\}$, taking the ratio as zero otherwise.
Discard all children of discarded nodes.
For the retention indicators $I_v$,
\[
 \E[I_w\mid\mathcal F_{t_v}]
 =I_v\ind_{\{p_w\ge q_L\}}(q_L/p_w)\,p_w=q_L I_v
 \quad\text{a.s.}
\]
For a node $v$ let $D_j(v)$ be the number retained $j$ generations below it, with $D_0(v)=I_v$. Iteration yields $\E[D_j(v)\mid\mathcal F_{t_v}]=\mu^j I_v$.

\paragraph{Second moments.}
We claim
\begin{equation}\label{e7.6}
 \E[D_j(v)^2\mid\mathcal F_{t_v}]\le C_*\mu^{2j} I_v,
 \qquad C_*=\max\{1,q_L^{-1}(1-(N_t q_L)^{-1})^{-1}\}.
\end{equation}
For $j\ge1$ expand the square of $\sum_w D_{j-1}(w)$ over children of $v$.
For $t_w<t_{w'}$ the earlier count is measurable at $t_{w'}$, so conditioning first there and then at $t_v$ gives
\[
 \E[D_{j-1}(w)D_{j-1}(w')\mid\mathcal F_{t_v}]
 =\mu^{j-1}\E[D_{j-1}(w)I_{w'}\mid\mathcal F_{t_v}]
 \le q_L\mu^{2j-2}I_v .
\]
Here we used only $I_{w'}\le1$. For the $N_tN_x^2$ ordered pairs with equal child times, including equal children, conditional Cauchy--Schwarz and induction give an upper bound $C_*q_L\mu^{2j-2}I_v$ per pair.
Dividing by $\mu^{2j}$ yields $(q_L^{-1}+C_*/(N_t q_L))I_v\le C_*I_v$, as claimed.

\paragraph{Proposals and acceptance.}
At each retained leaf make a proposal if its second mark is at most $\xi=(m\mu^n)^{-1}\le1$.
The retained tree is independent of all proposal marks.
Thus the expected proposed mass is at least $p_0$.
Grouping distinct ordered pairs by the depth $i$ of their last common ancestor $u$ gives
\begin{align*}
 \E\sum_{v\ne w\ \mathrm{proposed}}m^2 d(v,w)^{-\beta}
 &\le m^2\xi^2\sum_{i=0}^{n-1}L^{(i+1)\beta}
       \E\sum_{|u|=i}D_{n-i}(u)^2 \\
 &\le C_* L^\beta\sum_{i=0}^{n-1}(L^\beta/\mu)^i
 \le C_{**}.
\end{align*}
The first line uses the separation of the child subtrees. For the second use \eqref{e7.6} and $\E\sum_{|u|=i}I_u\le\mu^i$.

Order proposals by increasing time, breaking ties in increasing spatial order.
Accept $w$ if $\sum_{v\ \mathrm{already\ accepted}}m d(v,w)^{-\beta}\le K_{\rm sel}$.
The expected discarded mass is at most $C_{**}/K_{\rm sel}$.
Take $K_{\rm sel}\ge2C_{**}/p_0$. Applying the test to the last accepted point of any ball gives \eqref{e7.5} with $C=K_{\rm pack}=2^\beta K_{\rm sel}$.
Applying it to the later member of a pair gives the stated separation.
Since $\beta>2k+1$, $m^{1/\beta}/r_n\to\infty$.
\end{proof}

For the perturbations in Section~\ref{s8.5}, the same rule is applied to the observed marginal field.
Lemma~\ref{l8.5} shows by averaging the new signs at each grid time that, conditional on the entire array of selection marks, the field has the unforced law.
Hence the joint law of the field and the marks, and so the law of the selections, is unchanged.
The filtration in the tree calculation reveals only the marks used so far and no perturbation signs.

Under the assumptions on $\gamma$ and the normalized regularization in Section~\ref{s7.3}, we can take $q_L=(c_g/2)L^{-p_*}$ in \eqref{e7.3}.
Since $N_t\asymp L^2$ and $N_x\asymp L$, we have $N_t q_L>1$ and $N_t N_x q_L>L^\beta$ for any fixed $2<\beta<3-p_*$ once $L$ is sufficiently large.
With $L$ fixed, $2k+1<\beta$ for $\gamma$ sufficiently close to $1/2$ from above, as required in \eqref{e7.4}.

\section{Nonuniqueness at and just above the square root}\label{s8}

The construction in Section~\ref{s7} gives enough sites for perturbations.
We must still show that changing the sign at one of these sites has a lasting effect when the other perturbations are present.
We first follow the difference produced by a single perturbation in isolation.
Its mass, divided by the initial mass, gives the density for a change of measure.
Under this measure we estimate both the growth of the mass and the effect of perturbations far from the chosen site.
We return to the original probability measure in Section~\ref{s8.5} to prove separation.

\subsection{Logarithmic growth on one scale}

Let $X\ge Y$ be two unforced regularized solutions from bounded continuous integrable nonnegative profiles, driven by the same white noise.
Write $\sigma_\eta=\sigma_{\eta,\gamma}$ and put
\[
 Z=X-Y,\qquad g=\sigma_\eta(X)-\sigma_\eta(Y),\qquad
 M_t=\int Z_t,\qquad z=M_0>0,\qquad A_t=M_t/z .
\]
By comparison and \eqref{e2.5}, $A$ is a nonnegative square-integrable martingale.
As in Section~\ref{s5.6}, let $d\Q=A_1\,d\PP$ and put $\rho_t=Z_t/M_t$, with value zero when $M_t=0$.

At $\gamma=1/2$, Li and Sun \cite[Lemma~4.4]{LS} obtain a lower bound of order $\log K$ for the expected logarithmic gain truncated at $K$, provided $z$ and $\eta$ are sufficiently small depending on $K$.
The coefficient $1/2$ in their cross variation estimate is critical \cite[Remark~4.5]{LS}.
Here, with $\xi=2\gamma-1$, the gain will involve the integral of $\lambda^{-\xi}/(1+\lambda)$ from $1$ to $K$.
For each fixed $\xi>0$ this integral stays bounded as $K$ increases.
The iteration in Proposition~\ref{p8.3} requires only the fixed logarithmic gain $G=4$.
For any prescribed finite $G$, we first choose $K$ large enough to exceed this gain at $\xi=0$ and then restrict $\gamma$, $\eta$ and $z$ with $K$ fixed.

\begin{theorem}[Logarithmic gain near the square root]\label{t8.1}
Fix $b_0\in(0,1/8)$, $R\ge1$ and $G>0$. There are $K>2$, $z_*>0$, $\eta_*>0$, and $\delta_*>0$ such that
\[
 \E_\Q[\min\{K,\log(M_1/z)\}]\ge G
\]
whenever
\[
\begin{gathered}
 1/2\le\gamma\le1/2+\delta_*,\qquad
 0<\eta\le\eta_*,\quad 0<z\le z_*,\\
 \int Y_0(y)e^{-b_0y^2}\dd y\le R,\qquad
 \int y^2 Z_0(y)\dd y\le Rz .
 \end{gathered}
\]
The constants are independent of the profiles and of $z$.
\end{theorem}

\begin{proof}
Throughout the proof let $1/2\le\gamma\le3/4$ and $0<\eta\le1$. Constants indexed by $R$ may also depend on $b_0$.

\emph{A mixed moment.} By concavity,
\[
 0\le\sigma_\eta(Y)g\le\gamma(Y+\eta)^\xi Z
 \le \big(\tfrac12+C\xi(1+Y)\big)Z.
\]
For $Y+\eta\le1$ use $\gamma=(1+\xi)/2$.
For $u=Y+\eta>1$ use $u^\xi-1\le\xi u^{1/2}\log u\le C\xi u$.
To control the error proportional to $YZ$, put $H_s(y)=z^{-1}\E[Y_s(y)Z_s(y)]$.
The cross-isometry for the two mild equations, $\E Z_s=zP_s\rho_0$ and $p_v^2=(2\sqrt{\pi v})^{-1}p_{v/2}$ give
\begin{align*}
 H_s(y)
 &\le (P_sY_0)(y)(P_s\rho_0)(y)\\
 &\quad+C\int_0^s(s-r)^{-1/2}
        P_{(s-r)/2}\bigl(P_r\rho_0+H_r\bigr)(y)\dd r .
\end{align*}
The half-speed heat kernel suggests the weight
\[
 \omega_s(y)=P_{(1-s)/2}(e^{-|\cdot|^2/3})(y)
   =\sqrt{3/(4-s)}\,e^{-y^2/(4-s)}.
\]
Then $P_{(s-r)/2}\omega_s=\omega_r$. Completing the square gives
$P_sY_0(y)\le C R s^{-1/2}\exp\{b_0y^2/(1-2b_0s)\}$. Since $b_0<1/8$, multiplication by $\omega_s$ absorbs this exponential. Thus $h_s=\int\omega_s H_s$ satisfies
\[
 h_s\le C_Rs^{-1/2}+C\int_0^s(s-r)^{-1/2}h_r\,dr .
\]
At fixed regularization and for fixed profiles, $H$ is bounded on $[0,1]\times\R$ by the pointwise Picard estimates, so the remainder in the iteration tends to zero.
Summing the convolutions as in Lemma~\ref{l2.1} gives the uniform bound
\begin{equation}\label{e8.1}
 h_s\le C_R s^{-1/2}.
\end{equation}

\emph{The Laplace estimate.} Put $J=[-1,1]$ and fix a nonzero smooth $0\le\varphi\le\1_J$ with $|\varphi''|\le C\sqrt\varphi$, for instance the fourth power of a smooth bump.
For $1/2\le t\le1$, $1\le\lambda\le K$ and a smooth $0\le\chi\le\1_J$, put
\[
 \widehat V_s=V_{t-s}(\lambda\chi),\qquad \psi_s=P_{t-s}\varphi,\qquad
 D_s=e^{-\langle Y_s,\widehat V_s\rangle}\langle Z_s,\psi_s\rangle/z,
\]
where $V_r(H)$ denotes the solution at time $r$ of $\partial_r V=\tfrac12\Delta V-\tfrac12V^2$ from $H$. By It\^o's formula the drift of $D_s$ is
\[
 \tfrac12 D_s\langle\sigma_\eta(Y_s)^2-Y_s,\widehat V_s^2\rangle
 -z^{-1}e^{-\langle Y_s,\widehat V_s\rangle}
          \langle \widehat V_s\psi_s,\sigma_\eta(Y_s)g_s\rangle .
\]
We bound the negative contributions to this drift. For $y\ge0$,
\[
 y-\sigma_\eta(y)^2\le \xi/e+2\eta^\gamma y^\gamma,
\]
since $y-y^{1+\xi}\le\xi/e$ and $0\le y^\gamma-\sigma_\eta(y)\le\eta^\gamma$.
In the first term use $y^\gamma\le1+y$, $\langle Z_s,\psi_s\rangle/z\le A_s$, $\E A_s=1$ and
\[
 \int \widehat V_s^2\le K^2|J|,\qquad
 e^{-\langle Y_s,\widehat V_s\rangle}\langle Y_s,\widehat V_s^2\rangle\le K/e.
\]
Its expected negative part is at most $CK^2(\xi+\sqrt\eta)$.

The minus sign in the cross variation calls for the upper bound on $\sigma_\eta(Y)g$. It bounds the absolute value of the second term by
\[
 \tfrac12\|\widehat V_s\|_\infty D_s+
 \frac{C\xi}{z}\langle Z_s,(1+Y_s)\widehat V_s\rangle.
\]
Since $\widehat V_s(y)\le K P_{t-s}\1_J(y)\le CK e^{-y^2/3}\le CK\omega_s(y)$, the last summand has expectation at most $C_R K\xi(1+s^{-1/2})$ by \eqref{e8.1}.
The calculation is justified by localization.
Indeed $D\le A$ gives uniform integrability at bounded stopping times, and the positive part of the first drift term is integrable by $\sigma_\eta(y)^2\le1+y^2$ and the fixed-profile moment estimates.

Comparison with the spatially constant solution gives $\|\widehat V_s\|_\infty\le\lambda/(1+\lambda(t-s)/2)$.
Hence the homogeneous decay factor from $0$ to $t$ in the lower bound for $\E D_t$ is $(1+\lambda t/2)^{-1}$, and the factors multiplying the errors are at most one.
Moreover $D_0\ge c_R>0$ uniformly in $\lambda,\chi,t$.
Indeed the supersolution in Section~\ref{s7.2} gives $\widehat V_0(y)\le C e^{-3y^2/16}$ since $\operatorname{dist}(y,J)^2\ge y^2/2-1$.
Also $\rho_0([-\sqrt{2R},\sqrt{2R}])\ge1/2$ and $P_t\varphi$ has a positive uniform minimum there.
Approximating $\1_J$ by smooth cutoffs, with $D_t\le A_t$, now gives
\begin{equation}\label{e8.2}
 \E[m_t e^{-\lambda Y_t(J)}]\ge
 \frac{c_R}{1+\lambda}-D_R K^2(\xi+\sqrt\eta),\qquad
 m_t=\langle Z_t,\varphi\rangle/z ,
\end{equation}
where $c_R,D_R$ are independent of $K$, $\eta$ and the initial mass $z$.

\emph{From the Laplace estimate to the gain.} Let $a_s=z^{-2}\int\varphi^2 g_s^2$ be the bracket rate of $m$, and put
\[
 T_K(v)=v\min(K,\log_+v),\qquad B_K=\E T_K(A_1).
\]
We claim that
\begin{equation}\label{e8.3}
 \E\int_0^1\frac{a_s}{m_s}\1_{\{0<m_s<e^K\}}\dd s\le C(1+B_K),
 \qquad
 \E[A_s\1_{\{A_s>e^{K/2}\}}]\le 2(B_K+2)/K .
\end{equation}
Let $\Phi_K$ agree with $v\log v$ up to $e^K$ and continue by its tangent.
Use the continuous extensions at zero for $\Phi_K$ and $T_K$.
Since $-1/e\le\Phi_K(v)-T_K(v)\le v$, conditional Jensen gives
\[
 \E T_K(A_s)\le \E\Phi_K(A_1)+1/e\le B_K+1+1/e.
\]
This proves the second bound. For the first, apply It\^o's formula to $\Phi_K(m_s+\zeta)$, $0<\zeta<1$.
The derivative is continuous at $e^K$ and the second derivative away from that point is $v^{-1}\1_{\{0<v<e^K\}}$ for $v>0$.
In particular there is no local time term at $e^K$.
The drift of $m$ has absolute value
$|\langle Z_s,\varphi''\rangle|/(2z)\le C\sqrt{m_sA_s}$.
After multiplication by $|\Phi_K'(m_s+\zeta)|$ this is bounded by $C\sqrt{A_s}$ on $\{m_s\le1\}$, and by $C(A_s+T_K(A_s))$ elsewhere since $m_s\le A_s$.
Both bounds are integrable uniformly in $\zeta$.
At fixed $\zeta,K$ the derivative is bounded on $[\zeta,\infty)$ and $m$ has integrable bracket.
The terminal term converges in $L^1$ by domination by $C_K(1+A_1)$, and $\E\Phi_K(m_1)\le B_K+1$ by monotonicity of $T_K$.
Fatou's lemma for the bracket term as $\zeta\downarrow0$ proves \eqref{e8.3}.

The lower secant bound $g\ge\gamma(X+\eta)^{\gamma-1}Z$ gives, by Cauchy--Schwarz on $J$ and Jensen for the power $q=2(1-\gamma)$,
\[
 m_s^2\le \gamma^{-2}a_s |J|^{1-q}(Y_s(J)+M_s+\eta |J|)^q .
\]
If $z e^{K/2}+\eta|J|\le K^{-1}$, it follows on $\{A_s\le e^{K/2},m_s>0\}$ that
\[
 \frac{a_s}{m_s}\ge c\,m_s(Y_s(J)+K^{-1})^{-q}
       \ge c'\,m_s\int_1^K \lambda^{q-1}e^{-\lambda Y_s(J)}\dd\lambda .
\]
Indeed the integral is bounded by both $K^q/q$ and $\Gamma(q)Y_s(J)^{-q}$, uniformly for $1/2\le q\le1$.
Integrate over $1/2\le s\le1$ and take expectations.
Removing the restriction $A_s\le e^{K/2}$ on the right costs at most $2(B_K+2)$ by \eqref{e8.3}, since $m_s\le A_s$ and $\int_1^K\lambda^{q-1}\,d\lambda\le K$.
As $q-1=-\xi$, \eqref{e8.2} and \eqref{e8.3} imply
\[
 C(1+B_K)\ge\tfrac12\int_1^K\lambda^{-\xi}
       \left[\frac{c_R}{1+\lambda}-D_R K^2(\xi+\sqrt\eta)\right]d\lambda .
\]
Here $C$ is uniform in $K,z$, $0<\eta\le1$ and $\gamma\in[1/2,3/4]$.
Indeed the expected drift bound for $\Phi_K$ uses $\E A_s=1$ and $\E T_K(A_s)\le B_K+1+1/e$, and the secant estimate uses $1/2\le q\le1$.
Choose $K>2$ so that $(c_R/4e)\log((K+1)/2)>C(1+G+1/e)$.
With this $K$ fixed, choose $\delta_*\le1/4$ and $\eta_*\le1/(4K)$ so small that throughout the specified range
\[
 \xi\log K\le1,\qquad
 D_RK^2(\xi+\sqrt\eta)\le c_R/[2(1+K)].
\]
Take $z_*=e^{-K/2}/(2K)$ to ensure $ze^{K/2}+\eta|J|\le K^{-1}$.
The integral including its factor $1/2$ is then at least $(c_R/4e)\log((K+1)/2)$.
Since $\E_\Q\min(K,\log A_1)\ge B_K-1/e$, the theorem follows.
\end{proof}

\subsection{Control at successive time scales}
\label{s8.2}

To apply Theorem~\ref{t8.1} repeatedly, we need the bounds on the background $Y$ and on the spread of $\rho$ at the beginning of most steps.
The times of these steps accumulate near zero as the mesh decreases.
We will control the averages over every initial segment of the scales, starting with the largest.

For the rest of this section take $1/2\le\gamma\le3/5$, subject to further restrictions below.
Write $k=1/[4(1-\gamma)]$ and $a=k+1/2$ for the density and mass exponents, respectively.
We keep the ordered pair and the measure $\Q$ on $[0,1]$ from the preceding subsection.
By \eqref{e5.27} and \eqref{e5.29}, for $s\le t$ and nonnegative Borel $\phi$,
\begin{equation}
\begin{gathered}
\mathbb E_{\mathbb Q}\big[\langle\rho_t,\phi\rangle\mid\mathcal F_s\big]
=\langle\rho_s,P_{t-s}\phi\rangle,\qquad
\partial_tY=\tfrac12\partial_{xx}Y+\sigma_\eta(Y)\dot W^{\mathbb Q}+G^{\Q},\\
0\le G^{\Q}=\frac{\sigma_\eta(Y)(\sigma_\eta(X)-\sigma_\eta(Y))}{M}
\le\gamma Y^{2\gamma-1}\rho .
\end{gathered}
\label{e8.4}
\end{equation}
In fact $M$ has strictly positive minimum under $\Q$ on $[0,1]$, so the localization of Section~\ref{s5.6} applies.
The bound on $G^{\Q}$ follows from $\sigma_\eta(Y)\le Y^\gamma$ and $g\le\gamma(Y+\eta)^{\gamma-1}Z$ on $\{Y>0\}$.
At $Y=0$ the drift is zero, with the convention $Y^0=1$ when $\gamma=1/2$.
Rescaling the field to $h^{-k}Y_{ht}(\sqrt h\,x)$ replaces $\eta$ by $\eta/h^k$ and $\rho_t(x)$ by $\sqrt h\,\rho_{ht}(\sqrt h\,x)$.
The drift retains the same form since $1-k+2k\gamma-a=0$.

\begin{lemma}[Control at successive scales]\label{l8.2}
Set $h_j=2^{-j}$, $\varepsilon=h_N$, $t_j=h_j-\varepsilon$, and define $B_j^b(v)=h_j^{-a}\langle v,e^{-b|\cdot|^2/h_j}\rangle$. Suppose that
\begin{equation}
\sum_{j=0}^l B_j^{1/32}(Y_0)\le R_0(l+1)\quad(0\le l\le N),
\qquad
\langle\rho_0,e^{b_3|\cdot|^2/\varepsilon}\rangle\le R_0
\label{e8.5}
\end{equation}
for fixed $b_3>0$. For every $\delta_0>0$ there exists $C=C(R_0,b_3,\delta_0)$ such that with $\mathbb Q$-probability at least $1-\delta_0$,
\begin{equation}
\sum_{j=0}^l \left(B_j^{3/25}(Y_{t_j})+h_j^{-1}\langle\rho_{t_j},|\cdot|^2\rangle\right)\le C(l+1)
\qquad(0\le l\le N).
\label{e8.6}
\end{equation}
\end{lemma}
\begin{proof}
\emph{The rescaled background.} Write $b=1/10$, $\delta=2\gamma-1$ and $\|f\|_b=\sup_x e^{-b x^2}|f(x)|$.
At scale $j$ let $y_j(s,x)=h_j^{-k}Y_{h_js}(\sqrt{h_j}x)$ and denote the rescaled white noise by $W_j^\Q$. Put
\[
A_j(s)=1+\sup_{0<u\le s}\sqrt u\|y_j(u)\|_b,\qquad S_j=A_j(1).
\]
Tempered path continuity makes $A_j$ finite, continuous and nondecreasing, with $A_j(0)=1$. Completing the square gives
\[
 \sqrt s\,\|P_sy_j(0)\|_b\le C B_j^{1/32}(Y_0),\qquad
 e^{-b x^2}P_v(e^{\delta b|\cdot|^2}\pi)(x)\le C v^{-1/2}
\]
for $0<s,v\le1$ and every probability density $\pi$. Indeed $(1/32)/(1-2/32)=1/30<b$ and $\delta b/(1-2\delta b)<b$. By \eqref{e8.4} the drift contributes at most
$CS_j^\delta\sqrt s\int_0^s(s-u)^{-1/2}u^{-\delta/2}du\le CS_j^\delta$
to the weighted norm at time $s$.

For the stochastic convolution divide the coefficient by the running bound. On $I_n=(h_n/2,h_n]$, $h_n=2^{-n}$, $n\ge0$, we have
\begin{equation}\label{e8.7}
 \xi_j(u,z)=\frac{\sigma_{\eta/h_j^k}(y_j(u,z))}{A_j(u)^\gamma},
 \qquad |\xi_j(u,z)|\le C h_n^{-\gamma/2} e^{\gamma b z^2}.
\end{equation}
For fixed $s\in[h_n/2,1]$ and $x\in\R$ let
\[
 F_{s,x}(v)=\int_{h_n/2}^{v\wedge s}\!\int
       p_{s-u}(x-z)\xi_j(u,z)\,W_j^\Q(du,dz),\qquad h_n/2\le v\le h_n.
\]
Use a continuous martingale version in $v$ for each rational pair $(s,x)$ and set
\[
 V_{j,n}=\sup_{s,x}\sqrt s\,e^{-b x^2}\sup_{h_n/2\le v\le h_n}|F_{s,x}(v)|,
\]
where the outer supremum is over these pairs.
Restoring the factor $A_j^\gamma$ by integration by parts in $v$ bounds the contribution of $I_n$ by $2S_j^\gamma V_{j,n}$ in the weighted norm.

For each such $(s,x)$ with $s>0$, the omitted integral over $(0,\epsilon)$ tends to zero in probability as $\epsilon\downarrow0$.
Stop first at a bound on $A_j$. The heat kernel is away from its time singularity, and the isometry gives a bound proportional to $\int_0^\epsilon u^{-\gamma}du$ for the second moment, by the Gaussian estimate below.
A common subsequence for the countable set of pairs and continuity of $y_j$ therefore give
\begin{equation}
S_j\le C(1+B_j^{1/32}(Y_0))+CS_j^\delta+2S_j^\gamma\sum_{n\ge0} V_{j,n}.\label{e8.8}
\end{equation}

\emph{A conditional bound on one time interval.} We show that
\begin{equation}
\big(\mathbb E_{\mathbb Q}[V_{j,n}^p\mid\mathcal F_{h_{j+n+1}}]\big)^{1/p}
\le C_p h_n^{1/5},\qquad p\ge20.\label{e8.9}
\end{equation}
In rescaled time the conditioning is at $h_n/2$.
Denote the corresponding conditional $L^p$ norm by $\|\cdot\|_{p\mid h_n/2}$.
For a finite set $E$ of the pairs $(s,x)$, the maximum of $\sqrt{s}e^{-b x^2}|F_{s,x}(v)|$ over $E$ is a nonnegative submartingale in $v$.
Applying Doob's inequality conditionally and then taking increasing finite sets gives
\[
 \|V_{j,n}\|_{p\mid h_n/2}
 \le \frac{p}{p-1}\left\|\sup_{s,x}\sqrt{s}e^{-b x^2}|F_{s,x}(h_n)|\right\|_{p\mid h_n/2}.
\]
It remains to estimate the two-parameter field $F_{s,x}(h_n)$.

For $0<v\le1$ the heat kernel and its first space and time derivatives are bounded by $C p_{5v/4}$ times $1,v^{-1/2},v^{-1}$, respectively.
Completing the square gives
\[
\|p_{5v/4}(x-\cdot)e^{\gamma b|\cdot|^2}\|_2\le C v^{-1/4}e^{c_b x^2},
\quad c_b=\frac{\gamma b}{1-(5/2)\gamma b}<3/40<b,
\qquad v\le1.
\]
Consider first $h_n/2\le s\le\min(2h_n,1)$ and $m\sqrt{h_n}\le x\le(m+1)\sqrt{h_n}$, $m\in\Z$. In this rectangle the conditional $L^p$ norm at any point is at most
\[
 C_p h_n^{1/4-\gamma/2}\exp\{c_b(|m|+1)^2h_n\}.
\]
Indeed apply conditional BDG using \eqref{e8.7} and integrate the squared kernel bound in time.
For a change in $s$ of size $d$, the recent part of the squared-integral estimate costs at most $C\sqrt d$ after removal of the common factor $h_n^{-\gamma}\exp\{2c_b(|m|+1)^2h_n\}$.
This includes any change of the upper integration limit $h_n\wedge s$.
For lags exceeding $d$, the time derivative costs at most $Cd^2\int_d^\infty v^{-5/2}dv=C'\sqrt d$.
For a spatial increment of size $e$ the same split at lag $e^2$ costs $Ce$, using $e^2\int_{e^2}^\infty v^{-3/2}dv=2e$ on the older part.
Thus the conditional increment norm is bounded by the preceding display times
\[
 (|s-s'|/h_n)^{1/4}+(|x-x'|/\sqrt{h_n})^{1/2}.
\]

On the rescaled rectangle the maximum of the grid increments at dyadic level $l$ costs a further factor $C2^{l(2/p-1/4)}$, summable for $p\ge20$.
This bounds the conditional norm of the supremum by the same pointwise bound up to a constant, as in Lemma~\ref{l2.1}.
The resulting continuous version agrees at every rational pair on a common event.
Taking the $\ell^p$ sum of the weighted bounds over the spatial intervals costs at most $C_p h_n^{-1/(2p)}$, since
\[
 \sum_{m\in\mathbb Z}
 e^{p h_n(c_b(|m|+1)^2-b(|m|-1)_+^2)}
 \le C_p h_n^{-1/2}.
\]
Including $\sqrt s\le\sqrt{2h_n}$, we obtain the bound $C_p h_n^{3/4-\gamma/2-1/(2p)}\le C_p h_n^{17/40}$.

For $s\in[R,2R]\cap[0,1]$ with dyadic $R\ge2h_n$, all kernel times lie between $R/2$ and $2R$.
Use spatial intervals $[m\sqrt R,(m+1)\sqrt R]$.
The time integral now has length at most $h_n$.
The same kernel bounds give a conditional norm at one point of at most
\[
 C_p h_n^{(1-\gamma)/2}R^{-1/4}\exp\{c_b(|m|+1)^2R\}.
\]
For increments multiply this bound by $|s-s'|/R+|x-x'|/\sqrt R$, using the two first derivatives.
The grid argument and spatial summation with $R$ in place of $h_n$, followed by multiplication by $\sqrt{2R}$, give $C_p h_n^{(1-\gamma)/2}R^{1/4-1/(2p)}$.
Summing over dyadic $R\le1$ proves \eqref{e8.9}, since $(1-\gamma)/2\ge1/5$.

\emph{Summation over scales.} Put $U_{j,n}=2^{n/5}V_{j,n}$ and $\ell_\gamma=1/(1-\gamma)\le5/2$.
The sum in \eqref{e8.8} is finite almost surely by \eqref{e8.9}.
Young's inequality and Jensen's inequality for the summable weights $2^{-n/5}$ give
\[
S_j\le C\left(1+B_j^{1/32}(Y_0)+\sum_{n\ge0}2^{-n/5}U_{j,n}^{\ell_\gamma}\right).
\]
For $1\le m\le N+1$ let
\[
 L_m=\sum_{j=0}^{m-1}\sum_{n\ge0}2^{-n/5}U_{j,n}^{\ell_\gamma}
\]
and let $T_m$ denote the sum obtained by subtracting from each $U_{j,n}^{\ell_\gamma}$ its conditional mean given $\F_{h_{j+n+1}}$.
The heat kernel may have a later terminal time, but the noise integral stops by $h_{j+n}$ in the original time units.
Hence $U_{j,n}$ is $\F_{h_{j+n}}$-measurable.
For fixed $n$ the centred powers are martingale differences in decreasing order of $j$.
Their second moments and the conditional means just subtracted are uniformly bounded by \eqref{e8.9}.
Orthogonality in $j$ followed by Minkowski's inequality in $n$ gives
\[
 L_m\le Cm+T_m,\qquad
 \|T_m\|_{L^2(\Q)}\le C\sqrt m\sum_{n\ge0}2^{-n/5}\le C'\sqrt m .
\]

We use the dyadic argument of Li and Sun \cite[proof of Proposition~4.3, (4.12)]{LS}.
Let $\mathcal D_N$ consist of the powers of two up to $N+1$ and the endpoint $N+1$.
The least $M\in\mathcal D_N$ with $M\ge m$ satisfies $M\le2m$.
The uncentred sums $L_m$ are nondecreasing, so for $A>0$,
\[
 \Q\{\exists\,m\le N+1:L_m>2(C+A)m\}
 \le\sum_{M\in\mathcal D_N}\Q\{T_M>AM\}
 \le \frac{C'}{A^2}\sum_{M\in\mathcal D_N}\frac1M\le\frac{C''}{A^2}.
\]
Choose $A$ to make this probability at most $\delta_0/2$.
On the complementary event, \eqref{e8.5} and the bound for $S_j$ give $\sum_{j=0}^l S_j\le C(l+1)$ for every $l\le N$.
For $j<N$, $t_j/h_j\ge1/2$ and $3/25>b$, so $B_j^{3/25}(Y_{t_j})\le CS_j$.
The remaining term occurs only for $l=N$.
Since $t_N=0$, it is at most $B_N^{1/32}(Y_0)\le R_0(N+1)$.

Finally put $R_j=h_j^{-1}\langle\rho_{t_j},|\cdot|^2\rangle$.
The spatial moment argument in Section~\ref{s5.7} uses only the conditional heat identity and the exponential moment of $\rho_0$, available here from \eqref{e8.4} and \eqref{e8.5}.
In particular $\sup_j\E_\Q R_j^2\le C$ and $\operatorname{Cov}_{\Q}(R_j,R_i)=2^{j-i}\operatorname{Var}_{\Q}(R_i)$ for $i\ge j$. Consequently
\[
 \operatorname{Var}_{\Q}\left(\sum_{j<m} R_j\right)
 \le C\sum_{i,j<m}2^{-|i-j|}\le C'm .
\]
The same argument on $\mathcal D_N$ applied to the nonnegative sums of $R_j$, with failure probability at most $\delta_0/2$, proves \eqref{e8.6}.
\end{proof}

\subsection{Growth of the ordered difference}
\label{s8.3}

Lemma~\ref{l8.2} allows us to fix the bound $R$ on the background and the spatial moment before applying Theorem~\ref{t8.1} with the gain required by Lemma~\ref{l5.8}.
The resulting restriction on $\gamma$ is independent of the number of steps.

\begin{proposition}[Growth of the ordered difference]\label{p8.3}
For each $\kappa,\delta_0>0$, and any fixed $a_->0,R_0,b_3>0$, there are $\gamma_*>1/2$, $\xi_*,c_*>0$ such that for inputs obeying \eqref{e8.5} and $M_0\ge a_-\varepsilon^{a}$,
\begin{equation}
\mathbb Q\left(M_s\ge c_*(\varepsilon+s)^{a+\kappa}
\ \hbox{ for every }0\le s\le 1-\varepsilon\right)\ge1-\delta_0
\qquad\left(1/2\le\gamma\le\gamma_*,\ \eta/\varepsilon^k\le\xi_*\right).
\label{e8.10}
\end{equation}
The constants are uniform in the dyadic depth $N$.
\end{proposition}
\begin{proof}
We may assume $0<\delta_0<1$. Choose $\zeta,\zeta'$ as in Lemma~\ref{l5.8} and let $C_1$ be the constant in \eqref{e8.6} with failure probability $\delta_0/3$.
Set $R=C_1/\zeta+1$. Apply Theorem~\ref{t8.1} with $b_0=3/25<1/8$ and $G=4$ to obtain $K,z_*,\eta_*,\delta_*$.
Put $\xi_*=\eta_*$ and $\gamma_*=\min(3/5,1/2+\delta_*)$.

Use the notation of Lemma~\ref{l5.8} with $a\le9/8$.
At $t_j$ restart the ordered pair and rescale by time $h_j$, space $\sqrt{h_j}$ and height $h_j^k$.
The profiles are bounded and integrable by Section~\ref{s2.2}.
Since $t_{j-1}-t_j=h_j$, the density for this step is $M_{t_{j-1}}/M_{t_j}$, the rescaled initial mass is $e^{\Gamma_j}$ and the regularization parameter is $\eta/h_j^k\le\xi_*$.
Thus $\mu_j\ge4$ whenever
\[
 \Gamma_j\le\log z_*,\qquad B_j^{3/25}(Y_{t_j})+R_j\le R,
\]
where $R_j=h_j^{-1}\langle\rho_{t_j},|\cdot|^2\rangle$.
On \eqref{e8.6} there are at most $\zeta(l+1)$ bad indices among $1\le j\le l$ for every $l\le N$.
Lemma~\ref{l5.8} with $c_0=a_-$ and $\delta'=\delta_0/3$ now excludes failure of \eqref{e8.10} at an additional cost of at most $2\delta_0/3$.
\end{proof}

\subsection{A tail bound under the difference-mass change of measure}\label{s8.4}

In comparing the isolated perturbation with the full system, the change of measure adds a drift to the error equation.
We need a bound on this drift away from the site of the perturbation, taken here to be the origin.

With $a=k+1/2$ put $d=2\gamma-1$, $h_s=\varepsilon+s$ and $m=\varepsilon^a$. For the unforced pair of \eqref{e8.4} assume
\[
 c_1m\le M_0\le C_1m,\qquad
 \int e^{b_3 y^2/\varepsilon}Z_0(y)\,dy\le C_1 m.
\]
Fix $0<\kappa<2(1-\gamma)$ and $c_0>0$. Write
\[
 \tau=\inf\{s\in[0,1/2]:M_s\le c_0 h_s^{a+\kappa}\},\qquad
 E_s=\{s<\tau\},\qquad f_s=\1_{E_s}g_s/M_s,
\]
with $\inf\varnothing=\infty$ and zero quotient at zero mass.
The shift $f$ is used up to $\tau$. In stochastic integrals we take the predictable version with $\1_{\{s\le\tau\}}$, which differs only on the graph of $\tau$.

For $1\le p\le2$, \eqref{e3.2} applied to $Z$ and interpolation with its heat mean give
\begin{equation}
 \E Z_s(y)^p\le C\big((P_sZ_0(y))^p+(P_sZ_0(y))s^{k(p-1)}\big).
\label{e8.11}
\end{equation}
Indeed $0\le g\le Z^\gamma$, and at fixed regularization Lipschitz continuity gives the moment finiteness used in Lemma~\ref{l3.1}.
For $A_R=\{y:|y|>R\}$, splitting the initial variable at $R/2$ and using the Gaussian moment gives
\[
 \sup_{A_R}P_sZ_0\le C m s^{-1/2}e^{-cR^2/h_s},\qquad
 \int_{A_R}P_sZ_0\le C m e^{-cR^2/h_s}.
\]
Put $l=1/(1-\gamma)\le5/2$, so $1+ld\le3/2$. On $E_s$, Jensen's inequality for the probability density $\rho_s$ gives
\[
 \left(\int_{A_R}f_s^2\right)^l
 \le M_s^{-l}\left(\int_{A_R}Z_s^d\rho_s\right)^l
 \le M_s^{-l-1}\int_{A_R} Z_s^{1+ld}.
\]
One power of $M_s$ cancels against the time-$s$ density. Thus
\begin{align*}
 \E_\Q\left(\int_{A_R} f_s^2\right)^l
 &\le (c_0 h_s^{a+\kappa})^{-l}M_0^{-1}
           \E\int_{A_R}Z_s^{1+ld} \\
 &\le C h_s^{-l(a+\kappa)} e^{-cR^2/h_s}
               \big[(m s^{-1/2})^{ld}+s^{kld}\big]
\end{align*}
by \eqref{e8.11} and the heat bounds. Since $m s^{-1/2}\le h_s^k(h_s/s)^{1/2}$ and $kd=a-1$, it follows that
\begin{equation}
 \big\|\|\mathbf1_{A_R} f_s\|_2\big\|_{L^{2l}(\Q)}
 \le C e^{-cR^2/h_s} h_s^{-(1+\kappa)/2}
             \big[1+(h_s/s)^{d/4}\big].
\label{e8.12}
\end{equation}
The time factor on the right belongs to $L^{r'}(0,1/2)$ uniformly in $\varepsilon$, where $r'=2/(2-d)$.
Indeed $A=(1+\kappa)r'/2<1$ by the choice of $\kappa$, and $B=dr'/4<1$.
Its $r'$th power has integral at most
\[
 C\varepsilon^{-A+B}\int_0^\varepsilon s^{-B}\,ds
 +C\int_\varepsilon^{1/2}s^{-A}\,ds\le C
\]
for $0<\varepsilon\le1/2$.

Let $D$ be a nonnegative error field with noise coefficient $|j_s|\le C D_s^\gamma$. Put
\[
 \mathcal N_2=\big\|\sup_{s\le1/2}\|D_s\|_1\big\|_{L^2(\Q)}
 +\big\|\|D\|_{L^2([0,1/2]\times\R)}\big\|_{L^2(\Q)}.
\]
By Cauchy--Schwarz and spatial interpolation,
\[
 \int_{A_R}|j_s f_s|\le C\|\1_{A_R}f_s\|_2
                  \|D_s\|_1^{1-\gamma}\|D_s\|_2^d.
\]
Use H\"older in time with exponents $r'$ and $2/d$, taking the supremum of the mass factor.
In probability use the exponents $2l,2/(1-\gamma),2/d$ for the three factors, whose reciprocals sum to $1/2$.
Since $r'\le 2l$, Minkowski's inequality allows us to take the $L^{2l}(\Q)$ norm of the first factor before its time norm.
By \eqref{e8.12} and $h_s\le h_t$ for $s\le t$, this gives
\begin{equation}
 \left\|\int_0^t\!\int_{A_R}|j_s f_s|\,dy\,ds\right\|_{L^2(\Q)}
 \le C e^{-cR^2/h_t}\mathcal N_2^\gamma,\qquad 0<t\le1/2.
\label{e8.13}
\end{equation}
At $d=0$ interpret $2/d=\infty$, use $g_s^2\le Z_s$ and the heat mean in \eqref{e8.12}, take $l=2$, $r'=1$ and omit the factor with exponent $d$.
The bound holds with any further stopping of the integrands, without independence between $D$ and the ordered pair.
The constants are uniform for fixed input bounds and a common positive lower bound on $2(1-\gamma)-\kappa$.

\subsection{Simultaneous perturbations}\label{s8.5}

Li and Sun \cite[Proposition~3.1]{LS} select at most one centre at each time.
We now allow several. Changing one sign can change the stopping times at the other centres, even when the spatial supports are disjoint.
It can also alter every later choice of sites.
To separate these two effects, we apply the chosen perturbation in isolation and compare the resulting ordered pair with the two actual fields.
We estimate the error during the first layer under the original law.
At later times we use the law tilted by the mass of the isolated difference.

Put $k=1/[4(1-\gamma)]$, $a=k+1/2$, $\varepsilon=2^{-N}$, $m=\varepsilon^a$, $h_j=2^{-j}$, and
\[
 B_j^b(v,x)=h_j^{-a}\int_{\mathbb R}e^{-b(y-x)^2/h_j}v(y)\,dy .
\]
Write $\sigma_\eta(v)=(v_++\eta)^\gamma-\eta^\gamma$.
Let $u_0\in C_{\rm tem}^+$ and let the initial functions be compact truncations $u_0^{(n)}=\chi_n u_0$, where the cutoffs $\chi_n\in C_c(\R)$ take values in $[0,1]$ and equal one on $[-n,n]$.
The regularized process is the solution driven by white noise with diffusion coefficient $\sigma_\eta$, heat operator $\Delta/2$ and initial function $u_0^{(n)}$ at refinement $n$.

\begin{theorem}[Separation by simultaneous perturbations]\label{t8.4}
Fix $2<\beta<3$ and $c,R>0$. There is a $\gamma_0>1/2$ with the following property.
Fix $1/2\le\gamma\le\gamma_0$. Suppose that at refinements $n\to\infty$, along a sequence of dyadic $\varepsilon\downarrow0$, with $\eta=\eta_\varepsilon>0$, $\eta/\varepsilon^k\to0$, the regularized process admits the following selection rule.
At deterministic times $s\in[1,3]$ spaced by at least $\varepsilon$, a finite set of centres $x\in[-2,2]$ is chosen using the observed field through $s$ and independent auxiliary uniforms.
These marks are fixed in advance, independent of the noise and all perturbation signs.
Future choices based on profiles are not revealed at this time.
A chosen site $i=(s,x)$ satisfies, for the observed profile $v$ at $s$,
\begin{equation}\label{e8.14}
 \int_{|y-x|\le\sqrt\varepsilon}v(y)\,dy\ge cm,\qquad
 B_N^{1/64}(v,x)\le R,\qquad
 \sum_{j=0}^l B_j^{1/64}(v,x)\le R(l+1)\quad(0\le l\le N).
\end{equation}
For the selected set $\mathcal A$ suppose that
\begin{equation}\label{e8.15}
 m\,\mathbb E\#\mathcal A\ge c',\qquad
 m\,\#(\mathcal A\cap B_d(z,r))\le m+K_{\rm pack} r^\beta\quad(r>0)
\end{equation}
almost surely for the second bound, with $c'>0,\ K_{\rm pack}<\infty$ independent of $\varepsilon$.
Here $d((s,x),(t,y))=|s-t|^{1/2}\vee |x-y|$.
Then the equation with coefficient $u^\gamma$ admits two nonnegative continuous tempered solutions with the same $u_0$ and the same white noise such that
\[
 \mathbb E\int_1^4\int_{-4}^4 |u^1_t(y)-u^2_t(y)|^2\,dy\,dt>0.
\]
The choice of $\gamma_0$ depends on $c,R,\beta$, and is independent of $c'$ and $K_{\rm pack}$.
\end{theorem}

We follow the projection argument of \cite[Proposition~5.1]{LS}.
The test for a single sign will be built entirely from the isolated pair.
Lemma~\ref{l8.7} controls the interaction within one layer.
The main estimate, Lemma~\ref{l8.8}, shows that the test still detects the sign after all subsequent perturbations.

\subsubsection{The construction and the information used at each step}

Choose $1/\beta<\theta<1/2$ and $0<\kappa<\min(\theta\beta-1,4/5)$.
Since $a=1$ at $\gamma=1/2$, we can take a closed right neighbourhood of $1/2$ in $[1/2,3/5]$ on which
\[
 a+\kappa<\theta\beta,\qquad \kappa<2(1-\gamma).
\]
We will restrict this neighbourhood once more when applying \eqref{e8.10}.
Enlarge $K_{\rm pack}$ to at least one. By \eqref{e8.15} distinct sites are at distance at least $d_\varepsilon=(m/K_{\rm pack})^{1/\beta}$.
On this closed interval of powers,
\[
 \Delta_*=\inf_\gamma(1-2a/\beta)>0,\qquad
 \inf_\gamma(\theta\beta-a-\kappa)>0,\qquad
 \inf_\gamma(2(1-\gamma)-\kappa)>0 ,
\]
since $a+\kappa<\theta\beta$ and $\theta<1/2$.
In particular $d_\varepsilon^2/\varepsilon\ge K_{\rm pack}^{-2/\beta}\varepsilon^{-\Delta_*}$.

Enforce \eqref{e8.14} and the packing bound on every history by discarding any proposed site that violates them.
This leaves the stated selection law unchanged.
For measurability one can check open balls with rational centres and radii and pass to limits.
In each layer order the centres from left to right and pad the list to $\lceil C\varepsilon^{-1/2}\rceil$ slots.
Assign independent fair signs to the slots in advance, independently of the noise and selection uniforms.
Number the slots in order of time and then from left to right, including unused slots.
When a sign is changed, later sites may move, but their signs are still assigned by rank.

For a slot $i$ in the layer starting at $s$, Table~\ref{tab2} lists the information we use at each step.
All three sigma-fields are completed and contain the full array of selection uniforms.
\begin{center}
\small
\refstepcounter{table}\label{tab2}
\textbf{Table \thetable.} Conditioning in the proof of Theorem~\ref{t8.4}\par\smallskip
\renewcommand{\arraystretch}{1.12}
\begin{tabular}{@{}p{.12\linewidth}p{.43\linewidth}p{.38\linewidth}@{}}
\toprule
$\sigma$-field & Other information given & Use in the proof\\
\midrule
$\mathcal G_s$ & Noise through $s$ and signs of earlier layers & Average over the current signs to recover the marginal law.\\[2pt]
$\mathcal J_i$ & Noise through $s$ and all signs except $e_i$, including later signs & Compare the two choices of $e_i$, averaging over noise after $s$.\\[2pt]
$\mathcal H_{i-1}$ & The entire noise and the signs of slots $j<i$ & Construct a test before revealing $e_i$ in the projection argument.\\
\bottomrule
\end{tabular}
\end{center}
The list for the current layer is $\mathcal G_s$-measurable.
The increments of $W$ after $s$ are independent of $\mathcal J_i$ and hence of $\mathcal G_s$.
For the evolution itself we may include all signs and uniforms in the initial sigma-field of the white-noise filtration.

On $(s,s+\varepsilon]$ use Lemma~\ref{l6.1} with $l=s$, the observed profile $v$ and the selected centres.
The spatial weights $w_i$ have disjoint supports for small $\varepsilon$.
We call the change localized by $w_i$ the $i$th mask.
Write $U$ for the resulting field and $\bar U$ for the unforced reference field from $v$.
Retain the notation $W',C_i,b_i,\nu_i,F_i$ of Section~\ref{s6.1}.
We fix $D>1$ in Lemma~\ref{l8.6} below and take $\lambda=(2D)^{-1}$.
In gaps between layers use the original noise.

\begin{lemma}[Marginal law and cancellation]\label{l8.5}
Conditional on all the selection uniforms, the perturbed field has the law of the unforced regularized solution.
For every bounded deterministic spatial test $\phi$, the integral of the source against $\phi$ over a complete layer has conditional mean zero given $\mathcal G_s$. Moreover,
\begin{equation}\label{e8.16}
 \mathbb E\sup_t\left|\int_0^t\int \phi\sum_i F_i\right|^2
 \le C_\phi \varepsilon^k\longrightarrow0 .
\end{equation}
\end{lemma}

\begin{proof}
Given $\mathcal G_s$, averaging \eqref{e6.2} over the current signs gives the unforced transition law.
Iterating, including the gaps, proves the assertion conditional on all uniforms.
In particular the joint law of the field and the marks is the one used for selection in Section~\ref{s7.4}.
At fixed mesh the required bounded, continuous, integrable profiles at deterministic layer starts follow inductively from Section~\ref{s2.2} and compact support of the initial function.

By Lemma~\ref{l6.1} the complete layer integrals have conditional mean zero.
They are martingale differences as we reveal the signs and noise through successive layers.
By \eqref{e6.1} and the number of slots, the total variation $V_s$ in one layer is at most $C\varepsilon^k$.
Packing in a fixed ball gives $\sum_s V_s\le C$, so $\sum_s V_s^2\le C\varepsilon^k$.
The second assertion of Lemma~\ref{l6.4} gives \eqref{e8.16}.
\end{proof}

\subsubsection{The effect of an isolated perturbation}

Condition on $\mathcal G_s$ and fix a selected slot $i=(s,x)$.
On this layer alone construct $I^+,I^-$ from $v$ with only its own mask, using the same $W$, and fixing its sign to $+1,-1$, respectively.
The prescribed sources have opposite signs, so $I^+\ge I^-$.
Set $X_0=I^+_{s+\varepsilon},\ Y_0=I^-_{s+\varepsilon},\ Z_0=X_0-Y_0,\ M_0=\int Z_0$.

At fixed mesh and regularization, all actual endpoints are bounded, continuous and integrable almost surely by Lemma~\ref{l8.5} and Section~\ref{s2.2}.
The padded sign array is finite and every configuration has positive probability.
By independence, on a single set of noise and marks of full measure the assertion thus holds for every sign configuration.
Given $\mathcal G_s$, the single factor in \eqref{e6.2} bounds each isolated endpoint law by $3/2$ times the unforced transition law from $v$, as in \cite[proof of Lemma~4.1, Step~2]{LS}.
This proves the assertion also for $X_0,Y_0$, simultaneously over the finitely many selected slots.
No uniform moment estimate over the sign configurations is needed.

\begin{lemma}[Initial mass and spatial bounds]\label{l8.6}
On the event that slot $i$ is selected, the following bounds hold with conditional probability at least $p_0>0$ given $\mathcal G_s$.
\begin{equation}\label{e8.17}
 \begin{gathered}
 c_1m\le M_0\le C_1m,\qquad
 \int e^{b_3(y-x)^2/\varepsilon}Z_0(y)\,dy\le C_1m,\\
 \sum_{j=0}^l B_j^{1/32}(Y_0,x)\le C_1(l+1)\quad(0\le l\le N).
 \end{gathered}
\end{equation}
Here $b_3>0$, and all constants can be fixed uniformly for $1/2\le\gamma\le3/5$ and $\eta/\varepsilon^k$ sufficiently small.
\end{lemma}

\begin{proof}
All expectations in this proof are conditional on $\mathcal G_s$.
Let $V$ be the unforced reference field $\bar U$ rescaled about $(s,x)$ by time $h_j$, space $\sqrt{h_j}$ and amplitude $h_j^{-k}$.
Its coefficient is $\sigma_{\eta/h_j^k}$.
Write $B=B_j^{1/64}(v,x)$. Completing the square gives $P_r V_0(y)\le C B r^{-1/2}\exp(y^2/(64-2r))$ for $0<r\le1$.
Thus \eqref{e3.2} gives
\[
 \sup_{0<r\le1,\,y\in\R}\sqrt r\, e^{-y^2/32}\|V_r(y)\|_{L^2}\le C(1+B).
\]
At the finest scale
\[
 J=\frac{1}{m\sqrt\varepsilon}\int_s^{s+\varepsilon}\int
        w_i\sigma_\eta(\bar U)
   =\int_0^1\int w(y)\sigma_{\eta/\varepsilon^k}(V_r(y))\,dy\,dr.
\]
On $[1/2,1]\times[-1,1]$ the heat mean is bounded below by a positive constant by \eqref{e8.14}, and the second moment is bounded above.
Paley--Zygmund gives $\mathbb E J\ge c_2>0$ for small $\eta/\varepsilon^k$, while $\mathbb E J^2\le C\int_0^1r^{-\gamma}\,dr\le C'$.
The probability of either early stop is $O(D^{-2})$ by Doob and Markov.
Fix $D$ large enough to have $\mathbb E[J\mathbf1_{\{\bar\nu_i=s+\varepsilon\}}]\ge c_2/2$.
Writing $F^e$ for the isolated source with sign $e\in\{-1,1\}$, the single-factor cancellation gives
\[
 e\,\E\int_s^{s+\varepsilon}\!\int F^e
 =\frac{\lambda}{\sqrt\varepsilon}\overline{\E}
       \int_s^{\bar\nu_i}\!\int w_i\sigma_\eta(\bar U)
 \ge \lambda c_2m/2.
\]
Subtracting the two mass identities gives $\E M_0\ge\lambda c_2m$.

To bound its second moment, rescale the nonnegative difference on this layer to unit scale and call it $Z$.
Its nonnegative source has total mass at most two and the absolute noise coefficient is at most $Z^\gamma$.
Write $A=\sup_{r\le1}\|Z_r\|_1,\ B'=\|Z\|_{L^2([0,1]\times\mathbb R)}$.
Its bracket integrand integrated in space and time is bounded by $A^{2-2\gamma}(B')^{4\gamma-2}$ by interpolation.
The mass maximal inequality and the isometry for the heat convolution in space--time $L^2$ give
\[
 \|A\|_{L^2}+\|B'\|_{L^2}
 \le C+C(\|A\|_{L^2}+\|B'\|_{L^2})^\gamma.
\]
Indeed $\int_0^1\|p_r\|_2^2\,dr<\infty$, which also bounds the deterministic convolution by Minkowski.
One may stop at a bound on the two norms and continue by heat flow before taking limits.
Thus $\mathbb E M_0^2\le C m^2$. Testing the nonnegative difference against the backward heat flow of $e^{b_3(y-x)^2/\varepsilon}\wedge L$, with $0<b_3<1/8$, costs at most $Cm$ in expectation because this heat flow is bounded on the source support.
Let $L\to\infty$. Paley--Zygmund and Markov now give the first line of \eqref{e8.17} with probability at least $2p_0>0$.

For the last line we use the argument at the end of the proof of \cite[Lemma~4.2]{LS}.
Use the same reference field $\bar U$ for all scales.
Test it at scale $j$ against $e^{-y^2/32}$ at time $u=\varepsilon/h_j$.
Its heat contribution is at most $B_j^{1/64}(v,x)$.
The variance of the noise $N_j$ is at most
\[
 C(1+B)^{2\gamma}\int_0^u r^{-\gamma}
     \int e^{-2y^2/34} e^{2\gamma y^2/32}\,dy\,dr
 \le C(1+B)^{2\gamma}(\varepsilon/h_j)^{1-\gamma}.
\]
Here $P_{u-r}e^{-|\cdot|^2/32}\le e^{-|\cdot|^2/34}$.
Write $\overline{\E}$ for reference expectation given $\mathcal G_s$.
By \eqref{e8.14} the heat contributions sum to at most $R(l+1)$ over $0\le j\le l$, and $B\le R(j+1)$. Consequently
\[
\begin{aligned}
 \max_{0\le l\le N}\frac{1}{l+1}\sum_{j=0}^l
 B_j^{1/32}(\bar U_{s+\varepsilon},x)
 &\le R+\sum_{j=0}^N\frac{|N_j|}{j+1},\\
 \overline{\E}\sum_{j=0}^N\frac{|N_j|}{j+1}
 &\le C\sum_{j=0}^N (j+1)^{\gamma-1}2^{-(N-j)(1-\gamma)/2}
 \le C\sum_{d\ge0}2^{-d/5}.
\end{aligned}
\]
The first inequality uses $1/(l+1)\le1/(j+1)$ for $j\le l$.
By Markov's inequality and the likelihood bound $3/2$ for the isolated minus endpoint, the conditional probability that $Y_0$ violates the last line of \eqref{e8.17} is at most $3C'/(2(C_1-R))$ for $C_1>R$.
Increase $C_1$ to make this at most $p_0$.
Subtracting this probability from the lower bound $2p_0$ for the first line proves the lemma.
\end{proof}

\subsubsection{Interactions within a time interval}

On the event that slot $i$ was selected, condition on $\mathcal J_i=\mathcal G_s\vee\sigma(e_j:j\ne i)$.
Write $T^\pm$ for the actual simultaneous trajectories with the chosen sign fixed to $\pm1$, all selection rules applied to their own histories.
For a fixed $e\in\{-1,1\}$ let $T,I$ denote the actual and isolated trajectories.
Let the endpoint error be
\[
 R_{\rm err}(y)=|T^+_{s+\varepsilon}(y)-X_0(y)|
       +|T^-_{s+\varepsilon}(y)-Y_0(y)|.
\]

\begin{lemma}[Interaction in the initial layer]\label{l8.7}
With expectations conditional on $\mathcal J_i$, for each $A_*>0$ we have
\begin{equation}\label{e8.18}
 \mathbb E\int_s^{s+\varepsilon}\int|F_i^T-F_i^I|
      \le C_{A_*}\varepsilon^{A_*}.
\end{equation}
The bound is uniform in the input profile and the fixed signs. For $h\in[\varepsilon,1]$ and fixed $L\ge1$, we have
\begin{equation}\label{e8.19}
 \mathbb E\|R_{\rm err}\|_1\le C,\qquad
 \mathbb E\int_{|y-x|\le Lh^\theta}R_{\rm err}(y)\,dy\le C_L h^{\theta\beta}.
\end{equation}
\end{lemma}

\begin{proof}
Up to the smaller $\zeta$ of the two stopping times for this mask, the coordinates agree by disjointness and pathwise uniqueness for the coordinate SDE.
Hence the two multipliers on this mask agree up to $\zeta$.
Call their common value, put equal to zero after $\zeta$, $b$.
Under the change of law
\[
 \frac{d\mathbb P'}{d\mathbb P}
 =\exp\left\{-\int b\,dW-\tfrac12\int b^2\right\}
 =(1+e\lambda C_i(\zeta)/\sqrt\varepsilon)^{-1}
\]
the noise $W+b\,dr\,dy$ is white. The equality follows by taking the logarithm of the affine coordinate along its shifted SDE, and the density and its reciprocal are bounded by two.
Up to $\zeta$ the difference is now driven by this common white noise with the other masks as the only sources.

Start at the deterministic layer time with that white noise under $\mathbb P'$.
Use the bounded predictable multiplier $\mathbf1_{\{r\le\zeta\}}\sum_{l\ne i} b_l^T$ for $T'$ and zero for $I'$.
Both are nonnegative by comparison. Stopped uniqueness gives $T'=T,I'=I$ through $\zeta$.
Thus the entire drift of $T'$ is the prescribed source $\mathbf1_{\{r\le\zeta\}}\sum_{l\ne i}F_l^T$.
These sources have the required moments at fixed regularization since the change of measure has bounded density.
By the absolute difference estimate of Proposition~\ref{p7.1},
\[
 \mathbb E' |T'_r-I'_r|(y)
 \le\int_s^r P_{r-v}\mathbb E'
      \left[\mathbf1_{\{v\le\zeta\}}\sum_{l\ne i}|F_l^T(v)|\right](y)\,dv.
\]
On the support of $w_i$ the right side is bounded by $C\varepsilon^{-1/2}e^{-c_3d_\varepsilon^2/\varepsilon}$ because the other supports are at distance at least $d_\varepsilon/2$, their total variation is bounded and the heat times are at most $\varepsilon$.
The comparison requires only prescribed predictable sources and is uniform in $\eta$.
Put $L_*=\int_s^\zeta\int w_i\,|\sigma_\eta(T)-\sigma_\eta(I)|$.
Up to $\zeta$ we may replace $T,I$ by $T',I'$.
Using the bounded density $d\PP/d\PP'$, the inequality $|\sigma_\eta(v)-\sigma_\eta(v')|\le|v-v'|^\gamma$ and Jensen's inequality under $\PP'$, we obtain
\[
 \E L_*\le C\varepsilon^{5/4-\gamma/2}
    \exp\{-c K_{\rm pack}^{-2/\beta}\varepsilon^{-\Delta_*}\}
 \le C_{A_*}\varepsilon^{A_*}.
\]
Here $\|w_i\|_1=\varepsilon^{1/4}\|w\|_1$ and $\gamma\ge1/2$.
For fixed packing constant $K_{\rm pack}$ the last bound holds uniformly over the chosen interval of powers, the input profiles and the regularization parameters.
If the earlier stop is due to the coordinate or the layer end, both stop together.
Otherwise the first accumulated nonnegative integral has reached $Dm\sqrt\varepsilon$ and the other is within $L_*$ of that cap.
Its remaining integral until its own stop is thus at most $L_*$.
The source discrepancy, before and after the first stop combined, is at most $4\lambda L_*/\sqrt\varepsilon$.
This proves \eqref{e8.18} by increasing $A_*$.

Apply the absolute difference estimate under the original law to the full additive sources.
The chosen mask costs \eqref{e8.18}.
Other centres within $3Lh^\theta$ cost at most $C_Lh^{\theta\beta}$, since the centre itself accounts for the single $m$ in \eqref{e8.15}.
The remaining sources contribute at most $C e^{-c_4 h^{2\theta}/\varepsilon}$ by the heat tail.
The global estimate follows from bounded total variation.
This proves \eqref{e8.19} without imposing any further condition on the actual endpoints.
\end{proof}

\subsubsection{The effect of later perturbations}

Move the space--time origin to $(s+\varepsilon,x)$.
Write $B_i$ for the event \eqref{e8.17}.
Put $\F^{(i)}_r=\mathcal J_i\vee\W_{s+\varepsilon+r}$ for $0\le r\le1$.
For each prescribed value $e_i=\pm1$, the actual and isolated endpoints are $\F^{(i)}_0$-measurable. In particular $B_i\in\F^{(i)}_0$.
Write $\PP_0$ for the conditional law of the future noise given $\F^{(i)}_0$ and $\E_0$ for its expectation.
By independence of future increments and spatial translation invariance, the shifted noise is white under $\PP_0$.
With the initial history fixed, we use the usual augmentation of its natural filtration for $(\F^{(i)}_r)$.
On $B_i$ run the unforced solutions $X,Y$ from $X_0,Y_0$ with this common noise.
Set $Z=X-Y$, $M_t=\int Z_t$ and define $\Q_0$ on the fixed time interval $[0,1]$ by
\[
 \frac{d\Q_0}{d\PP_0}=\frac{M_1}{M_0}.
\]
Its density process is $M_t/M_0$. All uses of $\Q_0$ below refer to these same endpoints and this same horizon.

By \eqref{e8.17} we may take $R_0=\max(C_1,C_1/c_1,1)$ in \eqref{e8.5} and $a_-=c_1$ in Proposition~\ref{p8.3}.
Indeed the exponential moment of $\rho_0$ is bounded by dividing the corresponding integral of $Z_0$ by $M_0$.
These constants do not depend on $K_{\rm pack}$ or $c'$.
Apply \eqref{e8.10} with failure probability $1/10$, reducing $\gamma_0$ using only $c,R,\beta$.
As in Section~\ref{s8.4}, put $h_t=\varepsilon+t$ and
\[
 \tau=\inf\{t\le 1/2:M_t\le c_0h_t^{a+\kappa}\},\qquad
 E_t=\{t<\tau\},
\]
where $\inf\varnothing=\infty$. Take $c_0$ strictly between zero and the smaller of $c_1$ and the constant in \eqref{e8.10}.
Then $\Q_0(E_{1/2})\ge9/10$ for $\varepsilon<1/2$.

Let $\chi_t(y)=\chi(y/h_t^\theta)$, where $0\le\chi\le1$ is smooth, equals one on $[-1,1]$ and vanishes outside $[-2,2]$.
For $0\le t\le1/2$ the tilted heat mean of $Z_t/M_t$ and \eqref{e8.17} give
\begin{equation}\label{e8.20}
 \mathbb E_0[\mathbf1_{E_t}\langle Z_t,\chi_t\rangle]
 \ge M_0(9/10-Ce^{-c_5h_t^{2\theta-1}}),\qquad
 \mathbb P_0(E_t)\le M_0/(c_0 h_t^{a+\kappa}).
\end{equation}

For the first bound, the expected fraction of the mass outside $[-h_t^\theta,h_t^\theta]$ under $\Q_0$ is at most $C\exp(-c_5 h_t^{2\theta-1})$ by the Gaussian tail and the exponential moment of $\rho_0$.
For the second, use $M_t>c_0h_t^{a+\kappa}$ on $E_t$.

Write $\widetilde X,\widetilde Y$ for the actual continuations with the two choices of sign, driven by the same future noise.
Denote their sources by $F^X,F^Y$. In each continuation we recompute all later choices from its own path.

\begin{lemma}[Separation after later perturbations]\label{l8.8}
There exist $H\in(0,1/4)$, $c_6>0$ and $0<C_H<\infty$ such that, on the event that slot $i$ is selected, for all sufficiently small $\varepsilon$ and $\eta/\varepsilon^k$ and all $H\le t\le 2H$,
\begin{equation}\label{e8.21}
 \begin{aligned}
 \E\big[\ind_{B_i}\ind_{E_t}
     \langle\widetilde X_t-\widetilde Y_t,\chi_t\rangle
                   \,\big|\,\mathcal J_i\big]&\ge c_6m,\\
 \PP(B_i\cap E_t\mid\mathcal J_i)&\le C_Hm .
 \end{aligned}
\end{equation}
These estimates average over both the initial layer and the future noise.
The constants and the two smallness thresholds may depend on $c,R,\beta,\theta,\kappa$ and $K_{\rm pack}$.
They are uniform over the chosen interval of powers, the selected slots and the admissible histories, and independent of the depth $N$ and the lower bound $c'$ in \eqref{e8.15}.
\end{lemma}

We work on the event that slot $i$ is selected.
The derivatives of $\chi_t$ are supported on a moving annulus.
To control the error there under $\Q_0$, we first bound the drift introduced by the change of measure.
We then return to $\PP_0$ and use packing to control the sources inside the support of $\chi_t$.

\paragraph{Comparison with the isolated pair.}
For either choice of the sign the site under study belongs to the past of every later selection.
Hence the total variation of both future sources is bounded, and through $t$ in $|y|\le Lh_t^\theta$ it is bounded by $C_Lh_t^{\theta\beta}$, by subtracting the centre in \eqref{e8.15}.
Indeed all contributing later sites are within parabolic distance $(L+3)h_t^\theta$ of this site, including the shift of time origin.

Use upper solutions $X^+,Y^+$ from $X_0\vee\widetilde X_0,Y_0\vee\widetilde Y_0$, driven by the positive parts of the respective prescribed sources.
The two initial maxima belong to the same class as the four endpoints by the observation preceding Lemma~\ref{l8.6}.

Given the layer history and the signs, the actual fields evolve with bounded predictable multipliers of bounded spatial support at fixed mesh.
By Section~\ref{s2.2} their sources have bounded pointwise moments on this conditional space.
The same section gives finite second moments of the space--time $L^2$ norms of the actual and upper fields.
Lipschitz continuity and $\sigma_\eta(0)=0$ give the corresponding estimate for their noise coefficients.
Thus the comparison and the mass identity \eqref{e2.5} apply to the following sum of nonnegative differences.
\[
 D_t=(X^+_t-\widetilde X_t)+(Y^+_t-Y_t)\ge0,\qquad
 D_0\le R_{\rm err},\qquad \widetilde X_t-\widetilde Y_t\ge Z_t-D_t.
\]
Indeed $\widetilde X-\widetilde Y-Z+D=(X^+-X)+(Y^+-\widetilde Y)\ge0$ by comparison.
The source of $D$ is $S=(F^X)^-+(F^Y)^+$ and its noise coefficient $j$ satisfies $0\le j\le C D^\gamma$.

Write $D^\tau$ for the process equal to $D$ through $\tau$ and continued by heat flow thereafter.
Let $\mathcal N_2$ denote the sum of the two norms in Section~\ref{s8.4} under $\Q_0$, and let $f$ be the shift defined there.

\begin{auxlemma}[Global error under the tilted law]\label{l8global}
On $B_i$, for $0<t\le1/2$ and $u\ge0$,
\[
\begin{aligned}
 \mathcal N_2(D^\tau)&\le C(1+\|R_{\rm err}\|_1),\\
 \left\|\int_0^{t\wedge\tau}\!\int_{|y|>u}|j_r f_r|\,dy\,dr\right\|_{L^2(\Q_0)}
 &\le C e^{-cu^2/h_t}(1+\|R_{\rm err}\|_1)^\gamma .
\end{aligned}
\]
\end{auxlemma}
\begin{proof}
Under $\Q_0$, Section~\ref{s5.3} gives $W^{\Q_0}=W-(g/M)\,dr\,dy$.
On $B_i$ we have $M_r\ge c_0\varepsilon^{a+\kappa}$ through $\tau\wedge1/2$.
Thus for $\phi\in C_c^\infty(\R)$ and $r\le1/2$,
\[
\begin{aligned}
 d\langle D^\tau_r,\phi\rangle
 &=\tfrac12\langle D^\tau_r,\phi''\rangle\,dr
   +\ind_{\{r\le\tau\}}\langle S_r+j_rf_r,\phi\rangle\,dr\\
 &\quad+\ind_{\{r\le\tau\}}\int \phi(y)j_r(y)\,W^{\Q_0}(dr,dy).
\end{aligned}
\]
The lower bound on $M$ justifies the substitution at fixed mesh.
For a uniform bound we use \eqref{e8.13}.
To localize the estimate, fix $n>\|R_{\rm err}\|_1$ and put
\[
 \rho_n=\tau\wedge\tfrac12\wedge
    \inf\left\{t:\|D_t\|_1+
         \int_0^t\!\int(D_r^2+j_r^2)\,dy\,dr\ge n\right\}.
\]
Keep the original error through $\rho_n$ and then set $D^{(n)}_t=P_{t-\rho_n}D_{\rho_n}$.
Equivalently, stop the source and noise integrands at $\rho_n$ and retain the heat operator.
The two descriptions agree by uniqueness for the weak heat equation on each path, first using a countable determining class of smooth tests.
Since the total mass is continuous by Section~\ref{s2.3} and $\int_0^1\|p_r\|_2^2\,dr<\infty$,
\[
 \sup_{t\le1/2}\|D^{(n)}_t\|_1\le n,\qquad
 \int_0^{1/2}\|D^{(n)}_t\|_2^2\,dt\le n+Cn^2.
\]

Put $\mathcal N=\mathcal N_2(D^{(n)})$.
The initial heat term and the prescribed source cost at most $C(\|R_{\rm err}\|_1+1)$ by the integrated variation bound and Minkowski's inequality.
The space--time second moment of the stochastic convolution and the second moment of the mass martingale maximum are each bounded by
\[
 C\E_{\Q_0}\int_0^{\rho_n}\!\int j_r^2\,dy\,dr\le C \mathcal N^{2\gamma},
\]
by the heat kernel isometry, Doob's inequality and interpolation.
Indeed, for $d=2\gamma-1$,
\[
 \int_0^{\rho_n}\!\int j_r^2\,dy\,dr
 \le C\left(\sup_{r\le1/2}\|D^{(n)}_r\|_1\right)^{2(1-\gamma)}
       \left(\int_0^{1/2}\|D^{(n)}_r\|_2^2\,dr\right)^d .
\]
This follows by spatial interpolation and H\"older's inequality in time, omitting the last factor at $d=0$.
Taking expectations gives the bound above since $1-\gamma+d=\gamma<1$.
For the additional drift apply \eqref{e8.13} to $\ind_{\{r\le\rho_n\}}j_r$, which is bounded in absolute value by $C(D^{(n)}_r)^\gamma$. This gives
\[
 \left\|\int_0^{t\wedge\rho_n}\!\int_{|y|>u}|j_r f_r|\,dy\,dr\right\|_{L^2(\Q_0)}
       \le C e^{-cu^2/h_t}\mathcal N^\gamma .
\]
Taking $u=0$ and using the same heat kernel estimate as for the prescribed source gives $\mathcal N\le C(1+\|R_{\rm err}\|_1+\mathcal N^\gamma)$.
Absorb the last term. At fixed regularization the original mass maximum and the two integrated squares are finite almost surely under $\PP_0$, hence also under $\Q_0\ll\PP_0$.
Thus $\rho_n$ eventually equals $\tau\wedge1/2$ almost surely.
Fatou's lemma gives the claimed bound for $D^\tau$ and the corresponding drift estimate.
Since $\gamma\le3/5$, absorption is uniform in $\gamma$.
The constants may depend on the packing constant $K_{\rm pack}$ and the bounds in \eqref{e8.17}, but are independent of $n,\varepsilon,\eta$ and the realized endpoints.
\end{proof}

The drift estimate of Lemma~\ref{l8global} controls the error far from the chosen centre.
On the annulus where $\chi_t$ varies, the remaining contributions come from the initial discrepancy and the later sources.

\begin{auxlemma}[Error on the moving annulus]\label{l8annulus}
For $0<t\le1/2$ let $I_t=\{y:h_t^\theta\le |y|\le 2h_t^\theta\}$ and put $D_t(I_t)=\int_{I_t}D_t(y)\,dy$.
Then
\[
 \E\left[\ind_{B_i}\E_{\Q_0}[\ind_{E_t}D_t(I_t)]
                \,\middle|\,\mathcal J_i\right]\le C h_t^{\theta\beta}.
\]
The inner expectation is evaluated only on $B_i$.
\end{auxlemma}
\begin{proof}
Choose a smooth $0\le\phi_t\le1$ equal to one on $I_t$ and supported on $3h_t^\theta/4\le |y|\le3h_t^\theta$.
Since $\ind_{E_t}D_t(I_t)\le\langle D^\tau_t,\phi_t\rangle$, testing the equation for $D^\tau$ against $P_{t-r}\phi_t$ gives
\[
 \E_{\Q_0}[\ind_{E_t}D_t(I_t)]
 \le \langle D_0,P_t\phi_t\rangle+
 \E_{\Q_0}\int_0^{t\wedge\tau}
       \langle S_r+|j_rf_r|,P_{t-r}\phi_t\rangle\,dr .
\]
The preceding estimates give an integrable drift and a square-integrable stochastic integral for this bounded test.
The initial heat term costs $C R_{\rm err}([-4h_t^\theta,4h_t^\theta])+Ce^{-c h_t^{2\theta-1}}\|R_{\rm err}\|_1$, with $R_{\rm err}(A)=\int_A R_{\rm err}(y)\,dy$.
The source costs $C h_t^{\theta\beta}$ by packing inside the same interval and the heat tail outside.
For the additional drift use Lemma~\ref{l8global} with $u=h_t^\theta/2$ outside $|y|\le h_t^\theta/2$ and with $u=0$ and the heat tail inside. Thus
\[
 \mathbb E_{\mathbb Q_0}[\mathbf1_{E_t}D_t(I_t)]
 \le C\left[h_t^{\theta\beta}+R_{\rm err}([-4h_t^\theta,4h_t^\theta])
                +(1+\|R_{\rm err}\|_1)e^{-c h_t^{2\theta-1}}\right].
\]

The tilted law depends on the endpoints of the initial layer.
For every nonnegative $\F^{(i)}_t$-measurable $A$, the density process and the tower property give
\[
 \E\!\left[\ind_{B_i}\E_{\Q_0} A\mid\mathcal J_i\right]
 =\E\!\left[\ind_{B_i}(M_t/M_0)A\mid\mathcal J_i\right],
\]
with both integrands set to zero off $B_i$.
We average the annular estimate over the layer under its original conditional law.
Only the first moments in \eqref{e8.19} enter, since the dependence on $\|R_{\rm err}\|_1$ is at most linear.
As $2\theta<1$, the exponential term is bounded by a constant times $h_t^{\theta\beta}$, proving the claim.
\end{proof}

\begin{proof}[Proof of Lemma~\ref{l8.8}]
We use the stopped test in \cite[proof of Proposition~5.2, Step~3]{LS}, retaining the initial discrepancy.
Under $\PP_0$ test the original error process $D$ at $t\wedge\tau$ against $\chi_{t\wedge\tau}$.
The stopped terminal term on $\{\tau\le t\}$ is nonnegative, so optional stopping gives
\[
 \E_0[\mathbf1_{E_t}\langle D_t,\chi_t\rangle]
 \le \langle D_0,\chi_0\rangle+
 \int_0^t \E_0\big[\mathbf1_{E_r}
 (C h_r^{-1}D_r(I_r)+\langle S_r,\chi_r\rangle)\big]\,dr .
\]
The stochastic term has mean zero by the fixed-regularization second-moment bound.
The derivative of $\chi_r$ is supported on $I_r$ and $h_r^{-2\theta}\le h_r^{-1}$.
On $B_i$ we have $M_0\le C_1m$ and the density of $\Q_0$ relative to $\PP_0$ on $\F^{(i)}_r$ is $M_r/M_0$.
Since $M_r>c_0h_r^{a+\kappa}$ on $E_r$, for every nonnegative $\F^{(i)}_r$-measurable $A$ we obtain
\[
 \E_0[\mathbf1_{E_r}A]
 =\E_{\mathbb Q_0}[\mathbf1_{E_r}(M_0/M_r)A]
 \le C m h_r^{-a-\kappa}\E_{\mathbb Q_0}[\mathbf1_{E_r}A].
\]
Here the quotient is defined to be zero off $E_r$.
For $v=2^j\varepsilon$, $j\ge0$, put $J_v=\{0\le r\le t:v\le h_r<2v\}$.
Multiply by $\ind_{B_i}$ and take the conditional expectation over the layer given $\mathcal J_i$.
By Lemma~\ref{l8annulus}, the derivative term on $J_v$ contributes at most
\[
 C m v^{-a-\kappa-1}|J_v|v^{\theta\beta}
 \le C m v^{\theta\beta-a-\kappa}.
\]
For the source term, all $\chi_r$ on $J_v$ are supported in $|y|\le2(2v)^\theta$.
The local variation bound through $t\wedge(2v-\varepsilon)$ gives, on every nonempty band,
\[
 \int_{J_v}\E_{\Q_0}[\ind_{E_r}\langle S_r,\chi_r\rangle]\,dr
 \le \E_{\Q_0}\int_{J_v}\langle S_r,\chi_r\rangle\,dr
 \le C v^{\theta\beta}.
\]
Here we used Tonelli's theorem for the same probability $\Q_0$ at all times in the band.
The packing bound controls this integral for each realization, including when the future sites depend on the noise.
The source contribution is therefore at most $Cm v^{\theta\beta-a-\kappa}$ as well.

Put $\omega=\theta\beta-a-\kappa>0$.
The interval of powers fixed above gives $\inf_\gamma\omega>0$.
By $D_0\le R_{\rm err}$ and \eqref{e8.19}, the averaged initial term is at most $C\varepsilon^{\theta\beta}=Cm\varepsilon^{\kappa+\omega}$.
Summing the geometric series over $v\le h_t$ gives
\[
\E\left[\ind_{B_i}\ind_{E_t}\langle D_t,\chi_t\rangle
             \,\middle|\,\mathcal J_i\right]
 \le C m h_t^\omega .
\]
Given $\mathcal G_s$, the isolated pair uses only the layer noise, independent of the remaining signs.
Hence $\PP(B_i\mid\mathcal J_i)\ge p_0$ by Lemma~\ref{l8.6}.
For $\varepsilon<H$ and $H\le t\le2H$, we have $h_t\le3H$.
By \eqref{e8.20}, $M_0\ge c_1m$ on $B_i$ and $\widetilde X_t-\widetilde Y_t\ge Z_t-D_t$, the first expectation in \eqref{e8.21} is bounded below for small $H$ by
\[
 m\left[c_1p_0\big(9/10-Ce^{-c_5(3H)^{2\theta-1}}\big)-C(3H)^\omega\right].
\]
Choose $H$ so the bracket is strictly positive. The second bound in \eqref{e8.21} follows from \eqref{e8.20} and $M_0\le C_1m$ on $B_i$.
\end{proof}

\subsubsection{Projection onto one sign and passage to the limit}

\begin{proof}[Proof of Theorem~\ref{t8.4}]
Restore the original space and time coordinates.
Let $\mathcal H_0$ be generated by the white noise $W$ and all the selection uniforms, which the two fields share.
Take two independent copies of the full array of slot signs, with the pair independent of $\mathcal H_0$.
Denote the restrictions of the resulting fields to $\mathcal D=[1,4]\times[-4,4]$ by $V^1,V^2$ and write $V$ for a generic copy.
Apply Lemma~\ref{l6.4}, revealing the signs in order of layers and then of slots.
In $V^{i,\pm}$ all other signs are retained and all actual selections and stopping decisions are recomputed.
On the event $A_i$ that slot $i$ is selected, use the test
\[
 G_i(s+\varepsilon+t,y)
  =\mathbf1_{\{H\le t\le2H\}}\mathbf1_{B_i}\mathbf1_{E_t}\chi_t(y-x)
\]
for the isolated experiment, taking it zero elsewhere and off $A_i$.
Its support lies in $\mathcal D$. It is $\mathcal H_{i-1}$-measurable because the isolated pair uses only the layer input, its chosen centre and the common noise.
This holds even though the other masks may change their stopping times after a flip.

The slot selection event belongs to $\mathcal G_s$.
By Lemma~\ref{l8.8}, estimate \eqref{e8.21} is conditional on $\mathcal J_i$ and integrates over the noise from $s$ onwards.
Integrate \eqref{e8.21} over $[H,2H]$ and take expectations to obtain
\[
 \mathbb E\langle G_i,V^{i,+}-V^{i,-}\rangle_{L^2(\mathcal D)}
 \ge c_6 Hm\,\mathbb P(A_i),\qquad
 \mathbb E\|G_i\|_{L^2(\mathcal D)}^2\le C_Hm\,\mathbb P(A_i).
\]
Lemma~\ref{l6.4} with $b_i=m\PP(A_i)$ gives a lower bound $c_H m\sum_i\PP(A_i)$ for $\E\|V^1-V^2\|_{L^2(\mathcal D)}^2$.
By the marginal identity and \eqref{e8.15}, this lower bound is at least $c_H c'>0$, uniformly in the mesh.

By Lemma~\ref{l8.5}, each marginal has the unforced regularized law.
Hence the tightness estimates of Section~\ref{s2.1} apply.
In the filtration containing the independent sign arrays and auxiliary uniforms, the two fields have the same underlying white noise $W$ and the additional sources just estimated.
Equation~\eqref{e8.16} verifies the tested drift hypothesis of Section~\ref{s2.4}, so any joint limit is driven by the same white noise.
The uniform fourth moments on $\mathcal D$ ensure uniform integrability of $\|V^1-V^2\|^2$.
Its positive lower bound passes to the joint limit.
\end{proof}

\subsection{Choice of parameters and completion of the proof}\label{s8.6}
\begin{proof}[Proof of Theorem~\ref{t1.1}(i) for $1/2\le\gamma\le\gamma_1$]
By Theorem~\ref{t1.3} it suffices to separate a pair from one initial function.
Take $u_0(y)=(1-|y|)_+$ and root the construction at $(0,0)$.
We give the order of the choices since the estimate in Proposition~\ref{p8.3} requires fixed input bounds.

\paragraph{The spatial scale and the tests.}
Fix $c_*,R_0,c_g$ from Proposition~\ref{p7.2}.
Put $p_*=2\ell-1$ and choose $2<\beta<3-p_*=4-2\ell$.
Choose one large dyadic integer $L$ for the local test and the ancestor estimates so that
\[
 q_L=(c_g/2)L^{-p_*},\qquad N_t q_L>1,\qquad N_tN_x q_L>L^\beta.
\]
This is possible since $N_t\asymp L^2$ and $N_x\asymp L$.
With $L$ fixed, take $\delta_L,\eta_L$ from Proposition~\ref{p7.2}.
Now choose $R_1$ and the remaining ancestor bounds as in Section~\ref{s7.3}, using $R_0^{2\gamma}\le R_0^{6/5}$ in the estimate for the current site.
Since $2a\le9/4$ for $1/2\le\gamma\le3/5$, every retained leaf satisfies \eqref{e8.14} with
\[
 c=c_*,\qquad R=e^{1/16}L^{9/4}\max(R_0,R_\infty).
\]

\paragraph{The range of powers.}
With these bounds fixed, take $1/\beta<\theta<1/2$ and $0<\kappa<\min(\theta\beta-1,4/5)$.
Fix the constants in \eqref{e8.17} on $[1/2,3/5]$ and let $\xi_0>0$ be the corresponding upper bound on $\eta/\varepsilon^k$.
In Proposition~\ref{p8.3} take $a_-=c_1$, the bound $\max(C_1,C_1/c_1,1)$ in \eqref{e8.5}, $b_3$ from \eqref{e8.17} and $\delta_0=1/10$.
This fixes $\gamma_*,\xi_*$ before the depth is chosen.
With $\gamma_0$ from Theorem~\ref{t8.4}, choose
\[
 1/2<\gamma_1\le\min\{3/5,1/2+\delta_L,\gamma_*,\gamma_0\}
\]
so that throughout $[1/2,\gamma_1]$ we have
\[
 2a<\beta,\qquad a+\kappa<\theta\beta .
\]
Each restriction allows a right neighbourhood of $1/2$.
The probability that the root is eligible can affect $K_{\rm pack}$ through Proposition~\ref{p7.3}, and hence the choice of $H$ and the mesh threshold in Lemma~\ref{l8.8}.
Neither $K_{\rm pack}$ nor $c'$ in \eqref{e8.15} enters the choice of $\gamma_1$.
In particular $\gamma_1$ is independent of the eventual initial condition and time horizon.

\paragraph{The limit.}
At depth $n\ge1$ take $\varepsilon=L^{-2n}=2^{-N}$ with $N=2n\log_2 L$ and $\eta=\varepsilon^{k+1}$.
For all sufficiently large $n$, $\varepsilon\le\min\{\eta_L,\xi_0,\xi_*\}$.
At every parent the normalized regularization parameter is at most $\eta/\varepsilon^k=\varepsilon$, uniformly for $\gamma\in[1/2,\gamma_1]$.
Thus all transitions have conditional probability at least $q_L$ for large $n$ after imposing the ancestor bounds.
The root passes deterministically, and Proposition~\ref{p7.3} gives \eqref{e8.15} with $c'=1/2$ and finite $K_{\rm pack}$ independent of $n$.
All leaf times lie in $[1,2/(1-L^{-2})]\subset[1,3]$ and the centres lie in $[-2,2]$.

Theorem~\ref{t8.4} gives a pair separated in $[1,4]\times[-4,4]$.
This rules out alternative (a) of Theorem~\ref{t1.3}.
Alternative (b) gives the asserted pair and \eqref{e1.2} from every nonzero $f$.
If a solution on $[0,T]$ were measurable with respect to the white noise alone, uniqueness of the joint law would force $V_\gamma(f,T,x)=0$, a contradiction.
Finally $\gamma_1$ may be chosen at most $3/5$ and $\gamma_2\ge11/16$, so the two endpoints have the asserted order.
\end{proof}

\par\medskip
\appendix

\section{Deterministic estimates for a point source}\label{sA}

In Section~\ref{s7.2} we differentiate the log-Laplace functional with respect to the strength of an atom in the presence of a second, diffuse measure.
We give the short extension of \cite[Lemma~3.2(iii)]{LS} needed for this purpose.

For a finite nonnegative measure $\mu$ on $\R$, let $V_s(\mu)$ solve $\partial_s V=\tfrac12\Delta V-\tfrac12V^2$ with initial trace $\mu$.
By \cite[Lemma~3.2(i)]{LS}, $V_s(P_h\mu)$ converges in $L^1$ and uniformly as $h\downarrow0$ at each $s>0$, and
\[
 V_s(\mu)=P_s\mu-\tfrac12\int_0^s P_{s-v}\big(V_v(\mu)^2\big)\,dv,
 \qquad 0\le V_s(\mu)\le P_s\mu .
\]
In particular $\|V_s(\mu)-P_s\mu\|_1\le C\mu(\R)^2\sqrt s$, since $\|P_v\mu\|_2^2\le C v^{-1/2}\mu(\R)^2$.
Comparison of the smoothed solutions with the spatially constant solution gives $V_s(\mu)\le 2/s$.

Write $K^H_{v,s}$ for forward heat propagation from $v$ to $s$ with killing rate $H$.
For $V=V(\mu)$ and $\widetilde V=V(\mu+\nu)$, with $\nu$ a second finite nonnegative measure,
\[
 \widetilde V_s-V_s=K^{(\widetilde V+V)/2}_{0,s}\nu .
\]
Indeed, the difference satisfies this linear equation on $[u,s]$ for $u>0$.
At $u$ its $L^1$ distance from $P_u\nu$ is $O(\sqrt u)$ by the preceding estimate.
The same is true of the killed heat flow from $\nu$, since $\int_0^u\|\widetilde V_v+V_v\|_\infty\,dv=O(\sqrt u)$.
Heat domination on $[u,s]$ now gives the identity by letting $u\downarrow0$.

Taking $\nu=h\delta_x$ with $h>0$ yields $0\le\widetilde V_v-V_v\le h p_v(\cdot-x)$.
The integrated difference of the killing rates on $[0,s]$ is bounded in supremum norm by $Ch\sqrt s$.
Comparing the Feynman--Kac weights gives
\[
 \left.\frac{d}{dh}V_s(\mu+h\delta_x)\right|_{h=0+}
       =K^V_{0,s}\delta_x
\]
in $L^1\cap L^\infty$ for every $s>0$.

\begin{lemma}[Heat kernels with killing by a point-source solution]\label{lA.1}
Put $V_s^{q_{\rm at}}=V_s(q_{\rm at}\delta_0)$ for $q_{\rm at}>0$ and $F=\lim_{q_{\rm at}\uparrow\infty}V_1^{q_{\rm at}}$.
Let $-\ell$ be the largest eigenvalue of $\tfrac12\partial_{xx}-\tfrac{x}{2}\partial_x-F$ in $L^2$ of the standard Gaussian law.
Then $1/2<\ell<1$ and, writing $K^{q_{\rm at}}=K^{V^{q_{\rm at}}}$, we have
\[
 \|K^{q_{\rm at}}_{0,s}\delta_y\|_\infty
 \le C s^{-1/2}\min\{1,((q_{\rm at}^{-2}+y^2)/s)^\ell\},\qquad s>0 .
\]
For $q_{\rm at}^{-2}\le v\le 2q_{\rm at}^{-2}$, $|y|\le q_{\rm at}^{-1}$, $s\ge4v$ and $|z|\le R\sqrt s$,
\[
 (K^{q_{\rm at}}_{v,s}\delta_y)(z)\ge c_R s^{-1/2}(v/s)^\ell .
\]
\end{lemma}
\begin{proof}
Our heat operator and absorption coefficient agree with \cite[(1.6)--(1.7)]{Boundary}, so $\ell=\lambda_0(F)$ of Mueller, Mytnik and Perkins and the strict inequalities follow from \cite[Proposition~3.4(b)]{Boundary}.
The kernel bounds are \cite[Lemma~3.3]{LS}, respectively (3.7a) with $v=0$ and the final point-to-point estimate.
\end{proof}

\section{A conditional Gaussian test at a single point}\label{sB}

Consider the noise through time $t$ conditional on $U_t(x)>0$.
Fix any strictly positive direction.
Given the orthogonal coordinates, the law of the remaining coordinate is a mixture of truncated normal laws.
We show that the mixing measure is almost surely a point mass precisely when pathwise uniqueness holds.
A scalar quantity involving only the first two conditional moments of a bounded function of this coordinate detects this property.

\begin{theorem}[Conditional truncation at a fixed point]\label{tB.1}
Fix $0<\gamma<1$, $0\ne f\in\tem$, $t>0$ and $x\in\R$.
Let $e$ be a deterministic unit vector in $L^2((0,t]\times\R)$, strictly positive almost everywhere.
Put $\mathcal K=\sigma\{W(h):h\perp e\}$ on this interval and $Z=\overline\Phi(W(e))$, where $\overline\Phi$ is the standard normal upper tail.
Let $\mathsf S$ denote the law of the noise through $t$ conditional on $U_t(x)>0$, and put
\begin{equation}\label{eB.1}
 \mathcal D_{f,t,x,e}
 =3\E_{\mathsf S}Z^2-4\E_{\mathsf S}\big[(\E_{\mathsf S}[Z\mid\mathcal K])^2\big].
\end{equation}
Then $0\le\mathcal D_{f,t,x,e}<1/4$. The following are equivalent.
\begin{enumerate}
\item[(i)] Pathwise uniqueness holds for every initial function in $\tem$.
\item[(ii)] Under $\mathsf S$, the conditional law of $W(e)$ given $\mathcal K$ is standard Gaussian truncated to $[r,\infty)$ for some finite $\mathcal K$-measurable threshold $r$.
\item[(iii)] $\mathcal D_{f,t,x,e}=0$.
\end{enumerate}
\end{theorem}
In particular $\mathcal D_{f,t,x,e}>0$ for $0<\gamma\le\gamma_1$ and $\mathcal D_{f,t,x,e}=0$ for $\gamma_2\le\gamma<1$.
The conditional law in (ii) is taken after conditioning on positivity at just one point.
Corollary~\ref{cB.2} relates $\mathcal D_{f,t,x,e}$ to $Z_\gamma(f,t,x)$.

\begin{proof}[Proof of Theorem~\ref{tB.1}]
Let $\mathsf W$ denote white-noise law through $t$, and let
\[
 p(W)=\PP_f(U_t(x)>0\mid\W_t)=1-q_{t,x},\qquad b=\E_{\mathsf W}p.
\]
Here $b>0$ by the heat mean. Under the conditioning in the theorem the noise has density $p/b$ relative to $\mathsf W$.
We establish the two facts about $p$ needed to identify a threshold.

\paragraph{Monotonicity in the driving noise.}
Write $W+h$ for the addition of a deterministic $L^2$ density $h$ to the random measure. For every fixed $h\ge0$ in $L^2$ we have
\begin{equation}\label{eB.2}
 p(W+h)\ge p(W)\quad\mathsf W\text{-almost surely}.
\end{equation}
First take $h$ bounded with bounded spatial support.
At fixed regularization, replacing $W$ by $W+h$ adds the nonnegative drift $h\sigma_{\eta,\gamma}(U^\eta)$, evaluated at the shifted solution.
This follows by predictable approximation of the integral and equivalence of translated noise laws.
For compactly supported initial data the added drift is an admissible source, so Section~\ref{s2.2} gives the order of the two fields.
For tempered inputs first multiply the common initial function by compact cutoffs.
At fixed regularization the solutions converge in probability at the observation point, also under the translated noise law by equivalence.
This proves the order for all $f\in\tem$.

For $j\ge1$ let $F_j(u)=1-e^{-ju}$. As $\eta\downarrow0$, the random variables $F_j(U^\eta_t(x))$ converge weakly in $L^2(\mathsf W)$ to $\E_f[F_j(U_t(x))\mid\W_t]$ by joint convergence and cylinder approximation.
To pass the order to the limit, for any bounded nonnegative test $H$ and bounded Borel function $B$ of the noise use
\[
 \E_{\mathsf W}\big[H(W)B(W+h)\big]
 =\E_{\mathsf W}\big[H(W-h)e^{W(h)-\|h\|_2^2/2} B(W)\big].
\]
The multiplier of $B(W)$ on the right belongs to $L^2(\mathsf W)$.
Thus the conditional expectations inherit the order.
Let $j\uparrow\infty$ and use equivalence of the translated laws to obtain \eqref{eB.2}.
Finally $p(W+h_n)\to p(W+h)$ in $L^1$ whenever $h_n\to h$ in $L^2$, by bounded continuous cylinder approximation and the uniform second moment of the likelihoods.
This removes the restrictions on $h$.

\paragraph{The two limits along a positive direction.}
We claim that
\begin{equation}\label{eB.3}
 \lim_{\lambda\to\infty}\E_{\mathsf W}p(W-\lambda e)=0,\qquad
 \lim_{\lambda\to\infty}\E_{\mathsf W}p(W+\lambda e)=1 .
\end{equation}
It suffices to find translations of the corresponding sign for which the expectations are arbitrarily close to zero and one.
Indeed $h\wedge\lambda e\to h$ in $L^2$ for every $h\ge0$, since $e>0$ almost everywhere.
For each fixed $\lambda$ apply \eqref{eB.2} with increment $\lambda e-h\wedge\lambda e$ at $W+h\wedge\lambda e$ and $W-\lambda e$.
Equivalence of the shifted Gaussian laws and translation continuity give the two comparisons on taking limits.

For continuous compactly supported $g$ on $\R$, put $h_\epsilon(s,y)=\epsilon^{-1}\ind_{\{0<s\le\epsilon\}}g(y)$, where $0<\epsilon<\min(1,t/2)$.
Under the law $\Q_\epsilon$ of Lemma~\ref{l4.1} with this $g$, the probability of $U_t(x)>0$ equals $\E_{\mathsf W}p(W+h_\epsilon)$.
Write $\alpha=1-\gamma$ and $w_u=(f^\alpha+\alpha u g)^{1/\alpha}$.
In both choices below $w_u$ is bounded away from zero on $\{g\ne0\}$ uniformly in $0\le u\le1$ for each fixed $g$.
By Lemma~\ref{l4.1}, $\E_{\Q_\epsilon}|U_\epsilon(y)-w_1(y)|$ tends to zero uniformly on each compact interval.
The exponential moment bound in its proof controls the tails, and hence for $B=1,4$,
\[
 \E_{\Q_\epsilon}
 \left|P_{B(t-\epsilon)}U_\epsilon(x)-P_{Bt}w_1(x)\right|
 \longrightarrow0.
\]
The likelihood is measurable at time $\epsilon$, so conditional estimates for the subsequent evolution still apply.

For the negative translation take $g=-\chi(f^\alpha-d^\alpha)_+/\alpha$, where $d>0$ and $0\le\chi\le1$ is one on a large interval and compactly supported.
Then $w_1\le f$ and $w_1\le d$ on that interval.
Taking the interval large and $d$ small makes $P_{4t}w_1(x)$ arbitrarily small.
Lemma~\ref{l3.2} from time $\epsilon$ with $A=4$ and time increment $t-\epsilon$ now makes the probability of positivity at $(t,x)$ arbitrarily small.

For the positive translation take $g=A\psi$ with a nonzero continuous $\psi\ge0$ supported in a compact interval on which $f$ has a strictly positive minimum.
Then $P_t w_1(x)\to\infty$ as $A\to\infty$.
Conditional on the starting profile at $\epsilon$, Lemma~\ref{l3.1} bounds the probability of a zero at $(t,x)$ by
\[
 1\wedge C_t\big(m^{-2(1-\gamma)}+m^{-1}\big),\qquad m=P_{t-\epsilon}U_\epsilon(x),
\]
interpreted as one at zero. First let $\epsilon$ decrease to zero for fixed $A$, then let $A$ increase. This proves \eqref{eB.3}.

\paragraph{Identification of the conditional law.}
Use Gaussian product coordinates $(z,y)$ with $z=W(e)$ and $y$ the coordinates in a countable orthonormal basis of the orthogonal complement.
By \eqref{eB.2}, for almost every $y$ the section $p(\cdot,y)$ has a nondecreasing version.
Indeed we may impose the inequalities for all positive rational translations at once and convolve in the first variable with a smooth approximate identity.
The convolutions are nondecreasing by continuity and converge at Lebesgue points.
By \eqref{eB.3} along integer shifts and bounded convergence the limits at $-\infty$ and $+\infty$ on almost every line are zero and one.
Take the jointly measurable right-continuous version
\[
 p^+(z,y)=\limsup_{n\to\infty} n\int_z^{z+1/n}p(v,y)\,dv,
\]
assigning a unit step at zero on the exceptional lines and retaining the notation $p$. It is the distribution function of a probability measure $\mu_y$ on $\R$.

Write $\Gamma$ for standard Gaussian measure and $\bar p(y)=\int p(z,y)\,\Gamma(dz)$.
We have $0<\bar p(y)<1$ almost surely, so the laws of the orthogonal coordinates under $\mathsf S$ and $\mathsf W$ are equivalent.
Under $\mathsf S$ the conditional density of $W(e)$ given $y$, relative to $\Gamma$, is $p(z,y)/\bar p(y)$.
It gives a lower truncation precisely when $p(\cdot,y)$ is a single step from zero to one.
The height is determined by the limit at $+\infty$, and the threshold is the measurable function $\overline\Phi^{-1}(\bar p(y))$.
Thus (ii) is equivalent to $p(W)\in\{0,1\}$ almost surely, which by Theorem~\ref{t1.3} is equivalent to (i).

Finally the conditional distribution of $Z$ is a mixture of uniforms on $(0,C)$, where $C=\overline\Phi(r)$ and the mixing law of $r$ is
\[
 \frac{\overline\Phi(r)}{\bar p(y)}\,\mu_y(dr).
\]
Indeed, write $p(z,y)=\int\ind_{\{z\ge r\}}\mu_y(dr)$ and use Fubini.
The conditional first and second moments of $Z$ are respectively half the mixing mean of $C$ and one third of its mixing second moment.
Hence \eqref{eB.1} is the average conditional variance of $C$ under this mixture.
Since $0<C<1$, this variance is strictly less than $1/4$, and its average vanishes precisely when almost every $\mu_y$ is a point mass.
This completes the proof.
\end{proof}

\begin{corollary}\label{cB.2}
In the setting of Theorem~\ref{tB.1},
\[
 \PP_f(U_t(x)>0)\,\mathcal D_{f,t,x,e}\le Z_\gamma(f,t,x).
\]
\end{corollary}
\begin{proof}
Fix the orthogonal coordinates $y$. Under $\mu_y$ let $C=\overline\Phi(r)$ and take an independent copy $C'$.
Denote expectation for these variables by $E_y$ and put $m=E_y C=\bar p(y)$.
Integrating the two threshold indicators against standard Gaussian measure gives
\[
 \int p(z,y)(1-p(z,y))\,\Gamma(dz)
 =E_y(C-C')_+=\tfrac12E_y|C-C'|.
\]
In the mixture above the law of $C$ is weighted by $C/m$. Multiplying its variance by $m$ and using the constant predictor $m$ gives
\[
 \inf_{a\in\R}E_y[C(C-a)^2]
 \le E_y(C-m)^2=\tfrac12E_y(C-C')^2\le\tfrac12 E_y|C-C'|.
\]
Integrate over $y$ under the original Gaussian law. The density of the orthogonal coordinates under $\mathsf S$ is $m/\PP_f(U_t(x)>0)$, giving the claim.
\end{proof}

\section*{AI Statement}
\addcontentsline{toc}{section}{AI Statement}
The authors benefited from discussions with ChatGPT in developing the proof strategies and mathematical arguments presented in this paper. The authors established the results, worked out the principal proofs, and carefully reviewed and refined the arguments. They take full responsibility for the mathematical content and the final manuscript.

\clearpage
\begingroup
\small
\phantomsection\label{bibstart}\addcontentsline{toc}{section}{References}
\markboth{References}{References}

\endgroup
\end{document}